\documentclass[11pt,a4paper]{article}
\usepackage[UKenglish]{babel}
\usepackage{csquotes}
\usepackage[colorlinks,allcolors=blue]{hyperref}
\usepackage{amsmath,amsfonts,amssymb,bm,amsthm}
\usepackage{caption}
\usepackage{comment}

\usepackage{amsmath,amssymb,amsthm}
\usepackage{mathtools}
\usepackage{dsfont}
\usepackage{bm}
\usepackage{braket}
\usepackage{esint}
\usepackage{longtable}
\numberwithin{equation}{section}
\usepackage{graphicx}
\usepackage[table]{xcolor}

\usepackage{booktabs}
\usepackage{multicol}
\usepackage{enumitem}
\usepackage{setspace}
\usepackage{indentfirst}

\usepackage{comment}
\usepackage[toc,page]{appendix}

\usepackage[style=numeric,giveninits=true,maxbibnames=99,eprint=false,isbn=false]{biblatex}
\DeclareSourcemap{\maps[datatype=bibtex]{%
  \map{\step[fieldsource=entrykey,match=\regexp{\ABrezis\z},final]%
    \step[fieldset=series,fieldvalue={Universitext}]}%
  \map{\step[fieldsource=entrykey,match=\regexp{\ACohn\z},final]%
    \step[fieldset=series,fieldvalue={Birkhäuser Advanced Texts Basler Lehrbücher}]}%
  \map{\step[fieldsource=entrykey,match=\regexp{\Areed1980methods\z},final]%
    \step[fieldset=edition,fieldvalue={revised and enlarged ed.}]}%
  \map{\step[fieldsource=entrykey,match=\regexp{\Acapoferri2025high\z},final]%
    \step[fieldsource=title,match=\regexp{homogenisation},replace={homogenization}]}%
  \map{\pertype{book}%
    \step[fieldsource=series,final]%
    \step[notfield=maintitle,final]%
    \step[notfield=number,final]%
    \step[fieldsource=volume,fieldtarget=number]}}}
\DefineBibliographyStrings{UKenglish}{forthcoming = {to appear}}
\AtEveryBibitem{%
  \iffieldundef{doi}{}{\clearfield{url}}%
  \iffieldequalstr{entrykey}{reed1978analysis}{\clearfield{url}}{}%
  \iffieldequalstr{entrykey}{reed1980methods}{\clearfield{url}}{}%
  \ifentrytype{article}{\clearfield{number}}{}%
  \ifboolexpr{test {\ifentrytype{misc}} and test {\iffieldequalstr{eprinttype}{arxiv}}}
    {\clearfield{howpublished}\clearfield{doi}\clearfield{url}%
     \renewbibmacro*{organization+location+date}{%
       \printfield[arxiv-id]{eprint}%
       \setunit{\addspace}\printtext[parens]{\printdate}}}
    {}%
  \clearfield{addendum}%
  \ifboolexpr{test {\iffieldequalstr{entrykey}{BonhommeDuerinckxGloria2025}}
              and test {\iffieldequalstr{pubstate}{forthcoming}}}
    {\clearfield{doi}%
     \renewbibmacro*{issue+date}{%
       \setunit{\addcomma\space}\printfield{pubstate}\clearfield{pubstate}}}
    {}%
  \iffieldequalstr{entrykey}{Stein1970}{\clearfield{doi}}{}}

\DeclareFieldFormat[article]{eid}{article\addnbspace#1}
\DeclareFieldFormat{arxiv-id}{\href{https://arxiv.org/abs/#1}{\nolinkurl{arXiv:#1}}}
\renewbibmacro*{journal+issuetitle}{%
  \usebibmacro{journal}%
  \setunit{\addspace}\printfield{series}%
  \setunit{\addspace}\printfield{volume}%
  \setunit{\addspace}\usebibmacro{issue+date}%
  \setunit{\bibeidpunct}\printfield{eid}%
  \setunit{\addcolon\space}\usebibmacro{issue}%
  \newunit}
\renewbibmacro*{series+number}{%
  \printfield{series}%
  \setunit*{\addcomma\space}\printfield[volume]{number}%
  \newunit}
\appto\bibsetup{\setlength{\emergencystretch}{2em}}

\newtheorem{theorem}{Theorem}[section]
\makeatletter
\@addtoreset{proofpart}{theorem}
\makeatother
\newtheorem{corollary}[theorem]{Corollary}
\newtheorem{lemma}[theorem]{Lemma}
\newtheorem{proposition}[theorem]{Proposition}
\theoremstyle{definition}

\newtheorem{example}[]{Example}
\newtheorem{assumption}[theorem]{Assumption}
\newtheorem{definition}[theorem]{Definition}
\theoremstyle{remark}
\newtheorem{remark}[theorem]{Remark}
\newtheorem{notation}[theorem]{Notation}

\usepackage{orcidlink}

\usepackage[T1]{fontenc}
\usepackage[top=1in, bottom=1in, left=1in, right=1in]{geometry}
\usepackage{fancyhdr}
\usepackage{cancel}

\colorlet{revisioncolour}{red}

\newcommand{\paragraphtoc}[1]{}
\title{Homogenisation of high-contrast random systems\\ with partial degeneracy}
\author{
Matteo Capoferri\,\orcidlink{0000-0001-6226-1407}\thanks{Dipartimento di Matematica ``Federigo Enriques'', Università degli Studi di Milano, Via C.~Saldini 50, 20133 Milano, Italy \emph{and} Maxwell Institute for Mathematical Sciences, Edinburgh \&
Department of Mathematics,
Heriot-Watt University,
Edinburgh EH14 4AS,
UK;
\text{matteo.capoferri@unimi.it},
\url{https://mcapoferri.com}.
}
\and
Mikhail Cherdantsev\,\orcidlink{0000-0002-5175-5767}\thanks{
School of Mathematics,
Cardiff University,
Senghennydd Road,
Cardiff CF24~4AG,
UK;
\text{CherdantsevM@cardiff.ac.uk}.
}
	\and
	Matteo Savasta\thanks{MS: Department of Mathematics,
Heriot-Watt University,
Edinburgh EH14 4AS,
UK \emph{and} Dipartimento di Matematica ``Federigo Enriques'', Università degli Studi di Milano, Via C.~Saldini 50, 20133 Milano, Italy;
		\mbox{matteo.savasta@unimi.it, ms3031@hw.ac.uk}
	}
	\and
	Igor Vel\v{c}i\'c\,\orcidlink{0000-0003-2494-2230}\thanks{
Faculty of Electrical Engineering and Computing,
University of Zagreb, Unska 3, 
10000 Zagreb, Croatia;
\text{igor.velcic@fer.hr}.
}
}

\usepackage[normalem]{ulem}

\let\epsilon\varepsilon

\begin{document}

% \date{\today}
\date{11 December 2026}

\maketitle

\begin{abstract}
We study the homogenisation of high-contrast random systems with partial degeneracy. Our model consists in a matrix in which small inclusions are randomly dispersed; the tensor coefficients describing the property of the medium are uniformly elliptic in the matrix but may degenerate in certain directions inside the inclusions in the limit as the characteristic size of the inclusions tends to zero. We prove stochastic two-scale resolvent convergence of the high-contrast equations to a ``homogenised'' limiting operator, which intertwines microscopic and macroscopic scales.
Furthermore, we characterise the spectrum of the limiting operator and prove almost-sure convergence of spectra in the sense of Hausdorff. One of the key ingredients is a novel uniform Ehrling-type inequality on the orthogonal complement of the constrained space, combined with a duality argument. The abstract theory is complemented by a range of explicit examples, exhibiting new physical phenomena not present in the deterministic case.
\color{black}

\


\

{\bf 2020 MSC classes: }
primary 
74S25,  %Spectral and related methods applied to problems in solid mechanics
74A40;  	% Random materials and composite materials
secondary 
35B27,  %Homogenization in context of PDEs; PDEs in media with periodic structure 
74Q15,  %Effective constitutive equations in solid mechanics
35B40,  %Asymptotic behavior of solutions to PDEs
60H15,  %Stochastic partial differential equations
35P05. % General topics in linear spectral theory for PDEs
\end{abstract}

\

\tableofcontents

% !TEX root = main.tex
\section{Introduction}
\label{Introduction}

\emph{High contrast} homogenisation theory --- namely, the mathematical description of composite materials comprised of soft inclusions dispersed in a stiff matrix --- is by now a classical subject, dating back to the formulation of the double-porosity type problems in the 1960s and Zhikov's spectral analysis of the resulting two-scale limiting operator \cite{ZhikovExtension2000,Zhikov2004gaps} (see also~\cite{allaire:hal-01111805}). The distinctive feature of such models is the emergence, in the limit as the characteristic size $\epsilon$ of the inclusions tends to zero, of a \emph{coupled} macroscopic--microscopic operator whose spectrum differs substantially from that of a moderate-contrast composite: the soft inclusions act as a collection of micro-resonators and the effective dispersion is governed by a highly nonlinear function of the spectral parameter (Zhikov's $\beta$-function), so that spectral gaps may open in the limit.

When inclusions are arranged periodically, the homogenisation theory is very well understood, including the characterisation of the limit spectra \cite{CherednichenkoCooper2016}. Through the use of stochastic two-scale convergence \cite{ZhikovPiatnitski2006}, recent spectral results for random high-contrast media \cite{Cherdantsev25012019,cherdantsev2024,capoferri2025high} have been instrumental in extending substantial parts of the qualitative theory to the random setting. As far as the quantitative theory is concerned, 
building on the large-scale regularity theory of Gloria, Neukamm and Otto~\cite{GloriaNeukammOtto2020},
Bella, Capoferri, Cherdantsev and Vel\v{c}i\'{c}~\cite{BellaCapoferriCherdantsevVelcic2025} recently obtained
optimal bounds for the regularity radius and suboptimal growth estimates for the corrector in randomly perforated media. At the same time, Bonhomme, Duerinckx and Gloria~\cite{BonhommeDuerinckxGloria2025} proved qualitative homogenisation of the stochastic double-porosity model without assuming uniform boundedness or separation of the inclusions, as well as sharp error estimates for the two-scale expansion under stronger assumptions.

From a more markedly spectral-theoretic perspective, Capoferri and T\"aufer~\cite{CapoferriTaufer2025} established Anderson localisation near band edges for a high-contrast model with random spherical inclusions and sufficiently regular coefficient field.

\

In high-contrast models, the stiff component of the coefficients is elliptic in the matrix and vanishes in the inclusions. In the current paper, we consider high-contrast random systems of PDEs of linear elasticity type in which the stiff tensor may be only \emph{partially} degenerate in the inclusions, namely, it may have a nontrivial kernel there. Partial degeneracies of this kind arise naturally in anisotropic composites --- for instance in media that are soft along a distinguished direction, a mechanism proposed by Smyshlyaev \cite{Smyshlyaev2009} as a source of directional localisation of elastic waves --- and in composites with weakly compressible inclusions, whose incompressible limit gives rise to the constraint $\operatorname{div}_x\boldsymbol{u}=0$ inside the inclusions \cite{Cooper03072014}.

The two-scale analysis of partially degenerate \emph{periodic} problems was performed by Kamotski and Smyshlyaev in \cite{Kamotski25012019} under a quantitative non-degeneracy assumption \cite[Assumption 4.1]{Kamotski25012019}.
In our setting, we could impose an analogous coercivity condition (cf.~Remark~\ref{essentialass}), one which would guarantee the existence of correctors. However, a distinctive feature of the present work is that we make no such assumption: a projection formula (cf.~Appendix~\ref{sec:projection}) yields a positive definite, constant homogenised tensor, without the need to require the solvability of the corrector problem. This allows us to study new physical phenomena, for instance, Example~\ref{example8.3} violates the coercivity condition and exhibits a mechanism for
frequency-dependent polarisation: the microscopic displacement is constrained to the degeneracy axis, while the coupled eigenfunctions become predominantly aligned with such axis when resonant amplification dominates the transverse macroscopic response, in a precise quantitative sense. This suggests a mechanism for polarisation-selective filtering in suitable frequency ranges.

\

Our material model, rigorously described in Section~\ref{sec:statement}, is comprised of a stationary, ergodic collection of well-separated Lipschitz inclusions, carrying random material marks which encode information on the degeneracy of the tensor. For such a medium, we shall establish three main results (see Section~\ref{main_results} for a more technical and precise formulation):
\begin{enumerate}
\itemsep-0.3em
    \item[(i)] we prove that the resolvent of the $\epsilon$-scaled operator converges, in the sense of stochastic two-scale convergence, to the resolvent of a coupled macroscopic-microscopic two-scale operator;
    \item[(ii)] we explicitly characterise the spectrum of the limiting operator;
    \item[(iii)] under slightly stronger assumptions, verified by a range of meaningful examples, we prove convergence of spectra in the sense of Hausdorff as the parameter $\epsilon$ tends to zero to the spectrum of the limiting operator.
\end{enumerate}

The major technical obstruction to the classical approaches and techniques to the problem  occurs in the proof of Theorem~\ref{thm:hausdorff}, related to item (iii) above, where the viability of the path to two-scale compactness of eigenfunctions is prevented by the presence of stochastic partial degeneracy. We circumvent the issue by means of a novel Ehrling-type inequality in the orthogonal complement of the constrained  space, coupled with a duality argument that then upgrades the convergence in the whole space. This contributes in a nontrivial way to the development of the high-contrast stochastic homogenisation toolkit.

\

Theory and assumptions are tested against and illustrated by a range of physically meaningful examples, featuring a variety of geometric and stochastic microscopic scenarios, including mixing inclusion types, allowing for fixed and random degeneracy axes, and pentamode constraints. These examples illustrate different spectral properties in terms of Zhikov’s \(\boldsymbol\beta\)-matrix. We should emphasise that our examples show that \emph{stochastic} partial degeneracy can bring about new physical phenomena, not supported by the periodic setting.
These examples illustrate how stochasticity over partial degeneracy affects the spectrum through Zhikov's \(\boldsymbol\beta\)-matrix. Example~\ref{example8.8} illustrates the effect of randomness in the
degeneracy axis alone. All inclusions are translates of the same
spheroid, while the degeneracy axis varies randomly from one inclusion to another. Each local eigenvalue that varies with the angle between the two axes gives rise to a band of positive width in the microscopic spectrum.

\

The paper is structured as follows.

Section~\ref{sec:statement} introduces the random medium, formulates the
differential problem and recalls the tools of stochastic two-scale convergence.
Section~\ref{main_results} states our three main theorems.
In Section~\ref{Homogenisation and limiting operator} we identify the
homogenised tensor and prove stochastic two-scale resolvent convergence
(Theorem~\ref{MainTheoremHomogenisation}).
In Section~\ref{sec:spectral} we use the $\boldsymbol{\beta}$-matrix to
characterise the spectrum of the limiting operator
(Theorem~\ref{spectrumlimit}). The identification of the microscopic
spectrum with the closure of the union of the individual inclusion spectra
is proved in Appendix~\ref{AppendixF}.
Section~\ref{Convergence of spectra} completes the proof of almost-sure
Hausdorff convergence of the spectra under the additional assumptions of
Theorem~\ref{thm:hausdorff}.
Section~\ref{examples} illustrates these results for several types of
degeneracy. The five appendices collect auxiliary results and proofs.
%Four appendices collect, respectively, the spectral theory of the constrained inclusion operators (Appendix~\ref{AppendixC}), the projection formula for the homogenised tensor (Appendix~\ref{sec:projection}), a uniform Ehrling constant under stronger assumptions on the geometry of the inclusions and the tensors (Appendix~\ref{sec:appG}), and the proof of the almost-sure determinism of the microscopic spectrum together with auxiliary resolvent estimates (Appendix~\ref{AppendixF}).

\color{black}

\section{Statement of the problem}\label{sec:statement}
\label{Statement of the problem}

\subsection{Assumptions on the inclusions}\label{Assumptions}
Let $S\subset \mathbb{R}^d$ be a bounded Lipschitz open set. For a measurable set $A\subset \mathbb{R}^d$, we denote its Lebesgue measure by $\lvert A \rvert$, its closure by $\bar{A}$, and its characteristic function by $\mathds{1}_A$. We use bold letters to denote standard spaces of vector and tensor valued functions. For instance, 
\begin{equation}
	\mathbf{L}^2(S) \coloneqq L^2(S,\mathbb{R}^d), \;\;\;\left[\mathbf{L}^2(S)\right]^d \coloneqq L^2(S,\mathbb{R}^{d^2}),\;\;\; \mathbf{H}^{1}(S)\coloneqq H^{1}(S,\mathbb{R}^d), \;\;\; \mathbf{C}^\infty_0(S) \coloneqq C^\infty_0(S,\mathbb{R}^d)\,.
\end{equation} 
Furthermore, we use the notation $(\nabla_x\mathbf u)_{ij}=\partial_{x_j} u_i$, $(\mathbf a\otimes\mathbf b)_{ij}=a_i b_j$, $e_x(\mathbf u):=\tfrac12(\nabla_x\mathbf u+\nabla_x\mathbf u^{\mathsf T})$, and the Frobenius contraction $A:B:=\sum_{i,j}A_{ij}B_{ij}$ for matrices. Matrix divergence acts row-wise. The same conventions apply to stochastic derivatives.

We define $\tilde{\Omega}$ to be the set of all admissible collections of randomly distributed inclusions in $\mathbb{R}^d$, \textit{i.e.} elements $\tilde{\omega}\in \tilde{\Omega}$ are subsets of $\mathbb{R}^d$ satisfying appropriate geometric conditions detailed below.

\begin{assumption}\label{assumption1}
	For all $\tilde{\omega} \in \tilde{\Omega}$ the set $\mathbb{R}^d\setminus \tilde{\omega}$ is connected, and $\tilde{\omega}$ is a disjoint union
	\begin{equation}
		\tilde{\omega} = \bigsqcup_{k\in \mathbb{N}} \omega^k
	\end{equation}
	of connected open sets $\omega^k$ (the inclusions) satisfying the following properties.
	\begin{enumerate}[label=(\alph*)]
		 \item There exist constants
$r_*>0$ and $L_*>0$ such that, for every $\tilde\omega\in\tilde\Omega$,
every $k\in\mathbb N$, and every $p\in\partial\omega^k$, one can choose
orthonormal coordinates $y=(y',y_d)$ centred at $p$ in which
\[
\omega^k\cap B_{r_*}(0)
=
\{y\in B_{r_*}(0)\mid y_d>\varphi(y')\},
\]
where $\varphi\colon B_{r_*}^{d-1}(0)\to\mathbb R$ satisfies
$\varphi(0)=0$ and $\operatorname{Lip}(\varphi)\le L_*$.
		\item We have $\operatorname{diam}\omega^k<\frac{1}{2}$ for every $k\in\mathbb N$.
		\item There exists $\tau>0$, uniform in $\tilde{\omega}$, such that $\operatorname{dist}(\omega^k,\omega^j)>\tau$ for all $j\neq k$.
	\end{enumerate}
\end{assumption}

Henceforth, we require Assumption~\ref{assumption1} to hold.

\

Under Assumption~\ref{assumption1}, the construction in
\cite[Section~3.2]{cherdantsev2024} yields constants
$0<\sigma_1<\sigma_2<\tau/3$, depending only on $d,r_*,L_*,\tau$,
such that for every $\tilde\omega\in\tilde\Omega$ and every $k\in\mathbb N$
there exists a bounded connected open set $\mathcal B^k$ satisfying
\begin{equation}\label{collar}
  \{x:\operatorname{dist}(x,\omega^k)<\sigma_1\}
  \subset \mathcal B^k
  \subset \{x:\operatorname{dist}(x,\omega^k)<\sigma_2\}.
\end{equation}

The construction in~\cite{cherdantsev2024} also implies the following.

\begin{proposition}[Uniform Lipschitz collars]
\label{prop:collar}
The sets $\mathcal{B}^k$ can be chosen so that the following properties are satisfied. The collars $\mathcal{C}^k\coloneqq\mathcal B^k\setminus\overline{\omega^k}$ are connected, and both
$\mathcal B^k$ and $\mathcal{C}^k$ have uniform Lipschitz
character, with chart radii and Lipschitz constants depending
only on $d,r_*,L_*,\tau$.
Moreover, the sets $\mathcal B^k$ are pairwise disjoint and
satisfy
\[
\mathcal B^k\cap\tilde\omega=\omega^k,
\qquad
\operatorname{diam}\mathcal B^k<\tfrac12+2\sigma_2\,.
\]
\end{proposition}

\begin{remark}[Uniform extension and Korn bounds]\label{rem:assumption2delivers}
The geometric assumptions on the inclusions bring about important analytic consequences, which we will be exploiting throughout the paper. In particular, there is a constant $C_{\mathrm{geo}}$, depending only on $d,r_*,L_*,\tau$, such that:
\begin{enumerate}[label=(\alph*)]
\item There exists a linear extension map $E^k_*:\mathbf H^1(\mathcal{C}^k)\to\mathbf H^1(\mathcal B^k)$ such that $E^k_*\boldsymbol u=\boldsymbol u$ on $\mathcal{C}^k$ and
\[
\|E^k_*\boldsymbol u\|_{\mathbf H^1(\mathcal B^k)}\leq C_{\mathrm{geo}}\|\boldsymbol u\|_{\mathbf H^1(\mathcal{C}^k)},
\]
by the Lipschitz extension theorem \cite[Chapter~VI, Section~3]{Stein1970}. The uniform Lipschitz character of the collars $\mathcal C^k$ ensures that the extension constant depends only on $d,r_*,L_*,\tau$, independently of $k$ and the realisation, as discussed  in \cite[proof of Theorem~3.8]{cherdantsev2024}. 
\item For every $\boldsymbol u\in\mathbf H^1(\mathcal{C}^k)$ there is a rigid motion $\boldsymbol r$ such that
\[
\|\boldsymbol u-\boldsymbol r\|_{\mathbf H^1(\mathcal{C}^k)}\leq C_{\mathrm{geo}}\|e_x(\boldsymbol u)\|_{[\mathbf L^2(\mathcal{C}^k)]^d},
\]
which follows from the uniform Korn and Poincar\'e inequalities \cite[Theorems~5.8 and~5.10]{ContiZwicknagl2023}.
\end{enumerate}
\end{remark}

\begin{remark}[The role of the assumptions]\label{rem:assumptionsroadmap}
	For the reader's convenience, we outline here which assumptions are required in the various parts of the paper, and briefly why.
	\begin{enumerate}[label=(\alph*)]
		\item \emph{Geometry of the inclusions}: Assumption~\ref{assumption1} and Proposition~\ref{prop:collar}   are in force throughout the paper. Together they guarantee existence of an extension operator in Proposition~\ref{extensionoperator}, which provides the uniform a priori  estimates used in Sections~\ref{Homogenisation and limiting operator} and~\ref{Convergence of spectra}. Lipschitz regularity in Assumption~\ref{assumption1}\textup{(a)} enables  construction of  measurable quantities in Appendix~\ref{AppendixF}.  Uniform separation ensures that every bounded subset of \(\mathbb R^d\) contains only finitely many inclusions, while the diameter bound provides inclusion-wise coercivity and bounded stationary auxiliary functions. Together these facts enter Theorem~\ref{theorem4.7} and the subsequent spectral analysis. Note that these inclusion-wise arguments do not require common Lipschitz character. 
        Proposition~\ref{prop:collar}, together with
Assumption~\ref{assumption1}, yields
Proposition~\ref{extensionoperator}, with constants independent
of the inclusion (index $k$) and the realisation (choice of $\tilde\omega$).
\item \emph{Uniform $C^{1,\alpha_0}$ reference maps}: Hypothesis~\ref{hypG:charts} of Assumption~\ref{ass:appG- } is \emph{not} an assumption needed throughout the paper, and for that reason we state it where it is used. It ensures the verification of the compactness property in Assumption~\ref{ass:H}: sequences of inclusions are pulled back to finitely many reference shapes, and charts converge in $C^{1}$ (Proposition~\ref{prop:AA-diffeomorphisms}). Clearly, Hypothesis~\ref{hypG:charts} of Assumption~\ref{ass:appG- } is stronger than Proposition~\ref{prop:collar}.  Also note that the H\"older bound may be relaxed to any common modulus of continuity for the differentials, see~Remark~\ref{rem:2prime-sharp}. 
		
\item \emph{Structural conditions on the tensors}: Conditions~\eqref{simmetry}--\eqref{nonnegative} appearing in Subsection~\ref{mathematicalmodel} are assumed to hold  throughout
the paper. Symmetry and uniform ellipticity of the sum $\mathsf{C}_0+\mathsf{C}_1$ make the operators $\mathcal{A}^\epsilon$ well defined and self-adjoint. Since $\mathsf{C}_0$ vanishes in the matrix, $\mathsf{C}_1$ is elliptic there, whereas on the inclusions it may have a nontrivial kernel (the partial degeneracy). The coercivity of the bilinear form in the inclusions then survives only in the space $\mathbf{V}(\Omega)$ defined in~\eqref{vspace}, on which the spectral analysis of Section~\ref{sec:spectral} and Appendix~\ref{AppendixC} is performed. 
		
		\item \emph{Uniform spectral gap and growth of the Ehrling constants}: Assumptions~\ref{ass:spectral-gap} and~\ref{ass:H} in Section~\ref{Convergence of spectra} are required only for the convergence of spectra. The spectral gap makes $\mathsf{C}_1$ uniformly coercive in the orthogonal complement of its kernel, whereas Assumption~\ref{ass:H} quantifies the constants of our inclusion-wise Ehrling-type inequality (Lemma~\ref{lem:ehrling-single}). The latter is verified in Appendix~\ref{sec:appG} under hypothesis~\ref{hypG:tensors} (inclusion-wise constant degeneracy kernels and equicontinuous tensor values), when one has finitely many degeneracy types, on uniformly star-shaped inclusions, and for the degeneracy types of the examples without star-shapedness.
        
        Neither of the two assumptions is needed for the homogenisation result in Section~\ref{Homogenisation and limiting operator} nor for the spectral analysis in Section~\ref{sec:spectral} (cf.\ Appendix~\ref{AppendixF}).
	\end{enumerate}
\end{remark}

The next result is the extension theorem that will be routinely used in our setting.  It has been previously established in \cite[Theorem~2.7, Proposition~2.8]{capoferri2025high} under somewhat stronger geometric assumptions.

\begin{proposition}\label{extensionoperator}
Under Assumption~\ref{assumption1}, for every $\tilde\omega\in \tilde{\Omega}$ and every $k\in \mathbb{N}$ there exists a bounded linear extension operator $E^k:\mathbf{H}^1(\mathcal{C}^k)\to \mathbf{H}^1(\mathcal{B}^k)$ such that, for every $\boldsymbol{u}\in \mathbf{H}^1(\mathcal{C}^k)$, the extension $\hat{\boldsymbol{u}}=E^k \boldsymbol{u}$ satisfies
\begin{align}
   \hat{\boldsymbol{u}}=\boldsymbol{u}\;\;\;&\text{in}\;\;\;\mathcal{C}^k,\label{extensionbound1}\\
    \|\hat{\boldsymbol{u}} \|_{\mathbf{H}^1(\mathcal{B}^k)}&\leq C  \left(\| \boldsymbol{u} \|_{\mathbf{L}^2(\mathcal{C}^k)}+\|e_x(\boldsymbol{u})\|_{{[\mathbf{L}^2(\mathcal{C}^k)]^d}}\right) \label{extensionbound2},\\
    \|e_x(\hat{\boldsymbol{u}})\|_{{[\mathbf{L}^2(\mathcal{B}^k)]^d}}&\leq C \| e_x(\boldsymbol{u})\|_{{[\mathbf{L}^2(\mathcal{C}^k)]^d}}\label{extensionbound3}\,,
\end{align}
where $e_x(\boldsymbol{u})$ is the symmetric gradient of $\boldsymbol{u}$ and the constant $C$ depends neither on $\boldsymbol{u}$, nor on $\tilde\omega\in \tilde{\Omega}$, nor on $k\in \mathbb{N}$, but only on $d,r_*,L_*,\tau$, and $\mathcal{C}^k$ is the open set defined by Proposition \ref{prop:collar}.
\end{proposition}

The proof is provided in Appendix~\ref{app:extension-korn}.

\subsection{Probabilistic and geometric setting}\label{Probabilistic and geometric setting}
Given $\tilde{\omega}\in\tilde{\Omega}$, we define
\begin{equation}\label{probspace}
    \omega\coloneqq \bigsqcup_{k\in \mathbb{N}} \omega^k\times {\{m_k\}},
\end{equation}
where ${(m_k)_{k\in \mathbb{N}}}$ is a sequence of marks. We shall denote by ${\boldsymbol{m}\subset \mathbb{R}^{n_m}}$ {a Borel set of admissible marks} {for some $n_m\in\mathbb N$}, and each $m_k \in \boldsymbol{m}$ describes a material property relative to the inclusion $\omega^k$. We denote by $\Omega$ the set of all admissible $\omega$. Let
\begin{equation}\label{markpisystem}
    \mathcal{B}_0\coloneqq \bigl\{\,\boldsymbol{m}\cap B(c,r)\,:\,{c\in\mathbb{Q}^{n_m}},\,r\in\mathbb{Q}_{>0}\,\bigr\}
\end{equation}
be the countable system of open balls with rational centres and radii in the mark space; $\mathcal{B}_0$ generates the Borel $\sigma$-algebra $\mathcal{B}(\boldsymbol{m})$. We define $\mathcal{F}$ to be the $\sigma$-algebra on $\Omega$ generated by the mappings $\pi_{q,B}:\Omega\to \{0,1\}$, where $q\in \mathbb{Q}^d$, $B\in \mathcal{B}_0$, and
\begin{equation}\label{sigmalgebraeq}
	\pi_{q,B}(\omega)\coloneqq \begin{cases} 1\,\,\text{if}\,\,q\in \omega^k \,\,\text{for some}\,\,k\in\mathbb{N} \,\,\text{with}\,\,m_k\in B,\\
    0\,\,\text{otherwise}.
	    \end{cases}
\end{equation}
We define a natural group action of $\mathbb{R}^d$ on $\Omega$, and hence on $\mathcal{F}$, given by translations. For every $y\in \mathbb{R}^d$ the translation map $T_y:\Omega \to \Omega$ acts on $\omega \in \Omega$ as
\begin{equation}\label{translation semigroup}
	\omega \mapsto T_y\omega= \bigsqcup_{k\in \mathbb{N}} T_y\omega^k\times {\{m_k\}},
\end{equation}
where
\begin{equation}
   T_y\omega^k \coloneqq \{z-y \mid z\in \omega^k\} \subset \mathbb{R}^d.
\end{equation}
The probability space $\Omega$ is chosen to be invariant with respect to all translations in $\mathbb{R}^d$, so that the above map is well-defined. Let $P$ be a probability measure on $(\Omega, \mathcal{F})$ invariant under translation, \textit{i.e.}, we assume that $P(T_yF)=P(F)$ for every $F\in \mathcal{F}$ and $y\in \mathbb{R}^d$, where $T_yF \coloneqq \bigcup_{\omega \in F} T_y\omega$.

The map~\eqref{translation semigroup} satisfies
\(T_{y_1}T_{y_2}=T_{y_1+y_2}\) and defines a jointly measurable action.
%Indeed, for \(B\in\mathcal B_0\), let \(O_B(\omega)\) be the union of inclusions
%whose marks lie in \(B\), and set
%\begin{newtext}
%
%d_B(x,\omega):=\inf_{\substack{q\in\mathbb Q^d\\\pi_{q,B}(\omega)=0}}|x-q|.
%\]
%Separation and inclusion-wise Lipschitz regularity imply that the complement
%of \(O_B(\omega)\) is the closure of its interior. Its rational points are
%dense, so \(d_B\) is the distance to such complement. The countable infimum
%is jointly measurable, and
%\(\pi_{q,B}(T_y\omega)=\mathds{1}_{\{d_B(q+y,\omega)>0\}}\), which proves the claim.
%\end{newtext}

\begin{assumption}\label{ergodicabstractdef}
    We assume the translation group action $(T_y)_{y\in \mathbb{R}^d}$ to be ergodic. That is, if an element $F\in \mathcal{F}$ satisfies 
\begin{equation}\label{ergodicabstractdefeq}
	P((T_yF \cup F)\setminus(T_yF \cap F))=0\,\,\,\text{for all}\;\;\;y\in \mathbb{R}^d,
\end{equation}
then $P(F)\in \{0,1\}$.
\end{assumption}

\subsection{Expectation, Lebesgue spaces and stationary extensions}\label{subsec:markedLebesgue}

Given $\bar{\mathbf{f}}: \Omega \to \mathbb{R}^d$, we write
\begin{equation}\label{markedexpectation}
	\mathbb{E}[\bar{\mathbf{f}}] \coloneqq \int_{\Omega} \bar{\mathbf{f}}(\omega) \, \mathrm{d}P(\omega).
\end{equation}
We denote by $\mathbf{L}^p(\Omega) = [L^p(\Omega)]^d$ the space of vector-valued $p$-integrable functions on $(\Omega, \mathcal{F}, P)$. Since $\mathcal{F}$ is countably generated, the space $\mathbf{L}^p(\Omega)$ is separable for all $1 \leq p < \infty$. As a matter of fact, the generators $\pi_{q,B}$ with $q \in \mathbb{Q}^d$ and $B\in \mathcal{B}_0$ range over a countable family, cf.~\eqref{markpisystem}.\\

The \emph{stationary extension} of $\bar{\mathbf{f}} \in \mathbf{L}^p(\Omega)$ is defined in accordance with
\begin{equation}\label{markedstationaryextension}
	\mathbf{f}(y, \omega) \coloneqq \bar{\mathbf{f}}(T_y \omega), \qquad y \in \mathbb{R}^d,\; \omega \in \Omega.
\end{equation}
We denote with an overline functions on $\Omega$ and drop the overline for the corresponding stationary extensions:
\begin{equation}\label{markednotation}
	\bar{\mathbf{f}} = \bar{\mathbf{f}}(\omega), \qquad \mathbf{f} = \mathbf{f}(y, \omega) \coloneqq \bar{\mathbf{f}}(T_y \omega), \qquad \mathbb{E}[\mathbf{f}] \coloneqq \mathbb{E}[\bar{\mathbf{f}}].
\end{equation}

The following is a classical result, see \cite[Section 7.1]{Zhikov1994}.
\begin{proposition}\label{markedLloc}
Let $p \in [1, \infty)$, then the following results hold true.
\begin{itemize}
    \item Given $\bar{\mathbf{f}} \in \mathbf{L}^p(\Omega)$, for $P$-almost every $\omega \in \Omega$ we have that $\mathbf{f}(\cdot, \omega) \in \mathbf{L}^p_{\mathrm{loc}}(\mathbb{R}^d)$.
    \item  Consider a sequence $(\bar{\mathbf{f}}_n)_{n \in \mathbb{N}} \subset \mathbf{L}^p(\Omega)$ such that $\bar{\mathbf{f}}_n \to \bar{\mathbf{f}} \in \mathbf{L}^p(\Omega)$. Then there exists a subsequence $(\bar{\mathbf{f}}_{n_k})_{k \in \mathbb{N}}$ such that, for $P$-almost every $\omega \in \Omega$, $\mathbf{f}_{n_k}(\cdot, \omega) \to \mathbf{f}(\cdot, \omega)$ in $\mathbf{L}^p_{\mathrm{loc}}(\mathbb{R}^d)$.
    \item Translations define a strongly continuous group of isometries $\mathbf{T}: \mathbb{R}^d \times \mathbf{L}^p(\Omega) \to \mathbf{L}^p(\Omega)$, unitary for $p=2$, given by $(x, \bar{\mathbf{f}}) \mapsto \mathbf{T}_x \bar{\mathbf{f}}(\omega) \coloneqq \bar{\mathbf{f}}(T_x \omega)$.
\end{itemize}
\end{proposition}

\subsection{Stochastic derivatives}\label{subsec:markedstochasticderivatives}

{Let $\{e_j\}_{j=1}^d$ be the standard basis of $\mathbb{R}^d$. The one-parameter unitary groups $\mathbf{T}_{te_j}$ have as skew-adjoint infinitesimal generator the operator $\partial_j^\omega: D(\partial_j^\omega) \to \mathbf{L}^2(\Omega)$ defined by}
\begin{equation}\label{markedstochasticderivative}
	\partial_j^\omega \bar{\mathbf{f}} \coloneqq \lim_{t \to 0} \frac{\mathbf{T}_{te_j} \bar{\mathbf{f}} - \bar{\mathbf{f}}}{t} \qquad \text{in } \mathbf{L}^2(\Omega),
\end{equation}
where $D(\partial_j^\omega)$ is the set of functions in $\mathbf{L}^2(\Omega)$ for which the above limit exists in the norm topology.

The following results are also standard.

\begin{lemma}[Integration by parts]\label{markedintegrationbyparts}
	Let $\bar{\mathbf{f}}, \bar{\mathbf{g}} \in D(\partial_j^\omega)$. Then
	\begin{equation}\label{markedIBP}
		\mathbb{E}\left[\partial_j^\omega \bar{\mathbf{f}} \cdot \bar{\mathbf{g}}\right] = -\mathbb{E}\left[\bar{\mathbf{f}} \cdot \partial_j^\omega \bar{\mathbf{g}}\right].
	\end{equation}
\end{lemma}

\begin{proposition}\label{markedstochasticderivativeprop}
	{For $\bar{\mathbf f}\in D(\partial_j^\omega)$, stochastic differentiation commutes with stationary extension:
\[
 (\partial_j^\omega\bar{\mathbf f})(T_y\omega)
 =\partial_{y_j}\mathbf f(y,\omega).
\]
The spatial derivative is understood distributionally.}
\end{proposition}

\begin{remark}\label{markedderivativenotation}
We denote differentiation along the translation in the $j$-th direction by $\partial_j^\omega$, with corresponding gradient $\nabla_\omega$, divergence $\operatorname{div}_\omega$, and symmetric gradient $e_\omega:=\operatorname{sym}\nabla_\omega$. Thus $(\nabla_\omega\overline{\mathbf f})_{ij}=\partial_j^\omega\overline f_i$. Spatial derivatives carry the physical variable, such as $x$, $y$ or $z$: $\partial_{x_j}$, $\nabla_x$, $\operatorname{div}_x$, $e_x=\operatorname{sym}\nabla_x$, and similarly for the other spatial variables. Matrix divergence acts row-wise. For a multi-index $\alpha$, we write $\partial_\alpha^\omega:=\prod_j(\partial_j^\omega)^{\alpha_j}$.
\end{remark}

\subsection{Sobolev spaces}\label{subsec:markedsobolev}

We define the stochastic Sobolev spaces $\mathbf{W}^{s,p}(\Omega)$, $s \in \mathbb{N}$, as
\begin{equation}\label{markedsobolev}
	\mathbf{W}^{s,p}(\Omega) \coloneqq \left\{\bar{\mathbf{f}} \in \mathbf{L}^p(\Omega) \mid \mathbf{f} \in W^{s,p}_{\mathrm{loc}}(\mathbb{R}^d; {\mathbf{L}^p(\Omega)})\right\},
\end{equation}
The above space can be equivalently written in terms of stationary extensions as
\begin{equation}\label{markedsobolevequiv}
	{\bigl\{\mathbf f:\bar{\mathbf f}\in\mathbf W^{s,p}(\Omega)\bigr\} =} \left\{\mathbf{f} \in {W^{s,p}_{\mathrm{loc}}}(\mathbb{R}^d, \mathbf{L}^p(\Omega)) \mid \mathbf{f}(x+y, \omega) = \mathbf{f}(x, T_y \omega) \;\; \forall\, x, y \in \mathbb{R}^d\right\}.
\end{equation}
We set $\mathbf{H}^s(\Omega) \coloneqq \mathbf{W}^{s,2}(\Omega)$, and we equip $\mathbf{W}^{s,p}(\Omega)$ with the norm
\begin{equation}\label{markedsobolevnorm}
	\left\|\bar{\mathbf{f}}\right\|_{\mathbf{W}^{s,p}(\Omega)} \coloneqq \sum_{|\alpha| \leq s} \left\|\partial_\alpha^\omega \bar{\mathbf{f}}\right\|_{\mathbf{L}^p(\Omega)}.
\end{equation}
Furthermore, we define
\begin{equation}\label{markedspaces0}
	\mathbf{H}^s_0(\Omega) \coloneqq \left\{\bar{\mathbf{f}} \in \mathbf{H}^s(\Omega) \mid \mathbf{f}(\cdot, \omega)\big|_{{\mathbb{R}^d \setminus \tilde\omega}} = 0 \;\; \text{for } P\text{-a.e. } \omega \in \Omega\right\},
\end{equation}
where $\tilde\omega$ is the ``spatial component'' (collection of inclusions) of $\omega$. We also define 

\begin{equation}\label{L^2_0}
\mathbf L^2_0(\Omega):=\{\bar{\mathbf f}\in\mathbf L^2(\Omega):\bar{\mathbf f}=0\text{ on }\mathcal O^c\},
\end{equation}
with $\mathcal O=\{\omega:0\in\tilde\omega\}$. Scalar Sobolev spaces are defined analogously and denoted without boldface.

\begin{remark}[inclusion-wise Dirichlet conditions]\label{rem:component-dirichlet}
The restriction in~\eqref{markedspaces0} is understood almost everywhere.
Observe that, given \(\overline{\mathbf u}\in\mathbf H^1_0(\Omega)\), its stationary extension
satisfies \(\mathbf u|_{\omega^k}\in\mathbf H^1_0(\omega^k)\) for every \(k\),
almost surely. 
%To see this, isolate a component with a smooth cutoff, using separation. The resulting \(H^1\) field vanishes on its exterior. In each Lipschitz boundary chart, its vertical slices are one-dimensional \(H^1\) functions vanishing on the exterior side, hence have zero boundary value. Local inward translations followed by mollification, combined with a partition of unity, approximate its restriction by \(C_c^\infty(\omega^k)\). Conversely, zero extensions of inclusion-wise \(H^1_0\) fields glue locally in \(H^1\), since separation makes the family locally finite. This identification uses no uniform boundary-chart estimates.
\end{remark}

Let us also define
\begin{equation}\label{markedHinfty}
	\mathbf{H}^\infty(\Omega) \coloneqq \bigcap_{s \in \mathbb{N}} \mathbf{H}^s(\Omega)\,,
\end{equation}
\begin{equation}\label{markedCinfty}
    \mathsf C^\infty(\Omega)\coloneqq\{\bar f\in H^\infty(\Omega):\partial_\alpha^\omega\bar f\in L^\infty(\Omega)\text{ for every }\alpha\in\mathbb N_0^d\}\,,
\end{equation}
\begin{equation}\label{markedCinfty0}
	\mathbf{C}^\infty_0(\Omega) \coloneqq \left\{\bar{\mathbf{f}} \in {\mathbf C^\infty(\Omega)} \mid \mathbf{f}(\cdot, \omega)\big|_{{\mathbb{R}^d \setminus \tilde\omega}} = 0 \;\; \text{for } P\text{-a.e. } \omega \in \Omega\right\},
\end{equation}
and put $\mathbf C^\infty(\Omega)\coloneqq[\mathsf C^\infty(\Omega)]^d$.

\subsection{Solenoidal and potential fields}\label{subsec:markedsolpot}

We define the solenoidal and potential subspaces of $\mathbf{L}^2(\Omega)$ as
\begin{equation}\label{markedsolspaces}
	\begin{split}
		& \mathbf{L}^2_{\mathrm{sol}}(\Omega) \coloneqq \left\{\bar{\boldsymbol{f}} \in \mathbf{L}^2(\Omega) \mid \boldsymbol{f} \;\;\text{is solenoidal}\right\}, \\
		& \bm{\mathcal{V}}_{\mathrm{sol}}(\Omega) \coloneqq \left\{\bar{\boldsymbol{f}} \in \mathbf{L}^2(\Omega) \mid \boldsymbol{f} \;\;\text{is solenoidal and } \mathbb{E}[\bar{\boldsymbol{f}}] = 0\right\}, \\
		& \mathbf{L}^2_{\mathrm{pot}}(\Omega) \coloneqq \left\{\bar{\boldsymbol{f}} \in \mathbf{L}^2(\Omega) \mid \boldsymbol{f} \;\;\text{is potential}\right\}, \\
		& \bm{\mathcal{V}}_{\mathrm{pot}}(\Omega) \coloneqq \left\{\bar{\boldsymbol{f}} \in \mathbf{L}^2(\Omega) \mid \boldsymbol{f} \;\;\text{is potential and } \mathbb{E}[\bar{\boldsymbol{f}}] = 0\right\},
	\end{split}
\end{equation}
where the realisation $\boldsymbol f(\cdot,\omega)\in\mathbf L^2_{\mathrm{loc}}(\mathbb R^d)$ is said to be solenoidal or potential if, for $P$-almost every $\omega$, we have
\begin{equation}
        \int_{\mathbb R^d}\boldsymbol f(x,\omega)\cdot\nabla_x\varphi(x)\,dx=0 \qquad\forall\varphi\in C_c^\infty(\mathbb R^d),
        \end{equation}
       or
       \begin{equation}
        \int_{\mathbb R^d}\boldsymbol f(x,\omega)\cdot\boldsymbol\psi(x)\,dx =0 \qquad\forall\boldsymbol\psi\in\mathbf C_c^\infty(\mathbb R^d),\quad\mathrm{div}_x\,\boldsymbol\psi=0\,,
\end{equation}
respectively.

\

The next proposition is a standard result in ergodic processes. For a proof, we refer the interested reader to~\cite[Lemma 7.3]{Zhikov1994}.
\begin{proposition}[Weyl decomposition]\label{markedweyldecomposition}
	Let $(\Omega, \mathcal{F}, P)$ be a complete probability space endowed with the ergodic translation group $(T_y)_{y \in \mathbb{R}^d}$. Then we have
	\begin{equation}\label{markedweyl}
		\mathbf{L}^2(\Omega) = \bm{\mathcal{V}}_{\mathrm{pot}}(\Omega) \oplus \bm{\mathcal{V}}_{\mathrm{sol}}(\Omega) \oplus \mathbb{R}^d = \bm{\mathcal{V}}_{\mathrm{pot}}(\Omega) \oplus \mathbf{L}^2_{\mathrm{sol}}(\Omega) = \mathbf{L}^2_{\mathrm{pot}}(\Omega) \oplus \bm{\mathcal{V}}_{\mathrm{sol}}(\Omega).
	\end{equation}
\end{proposition}

\begin{remark}\label{markedweylmatrix}
	The decomposition \eqref{markedweyl} extends component-wise to matrix-valued fields. Define
	\[
		\left[\bm{\mathcal{V}}_{\mathrm{sol}}(\Omega)\right]^d \coloneqq \left\{\bar{\boldsymbol{F}} \in \left[\mathbf{L}^2(\Omega)\right]^d \mid \bar{\boldsymbol{F}}_{i\,\cdot} \in \bm{\mathcal{V}}_{\mathrm{sol}}(\Omega),\; i=1,\dots,d\right\},
	\]
 where $\bar{\boldsymbol{F}}_{i\,\cdot}$ denotes the $i$-th row of $\bar{\boldsymbol{F}}$, and analogously $\left[\bm{\mathcal{V}}_{\mathrm{pot}}(\Omega)\right]^d$. Applying Proposition~\ref{markedweyldecomposition} to each row separately yields
	\[
		\left[\mathbf{L}^2(\Omega)\right]^d = \left[\bm{\mathcal{V}}_{\mathrm{pot}}(\Omega)\right]^d \oplus \left[\bm{\mathcal{V}}_{\mathrm{sol}}(\Omega)\right]^d \oplus \mathbb{R}^{d\times d}\,;
	\]
	the remaining identities in \eqref{markedweyl} carry over in the same fashion, together with the property $\left[\bm{\mathcal{V}}_{\mathrm{pot}}(\Omega)\right]^d\perp \left[\bm{\mathcal{V}}_{\mathrm{sol}}(\Omega)\right]^d$.
\end{remark}

\subsection{Ergodic theorem}\label{subsec:markedergodictheorem}

\begin{theorem}[Birkhoff's Ergodic Theorem]\label{ergodictheorem}
		Let $(\Omega, \mathcal{F}, P)$ be a complete probability space equipped with an ergodic dynamical system $(T_y)_{y\in \mathbb{R}^d}$. Let $\bar{f} \in L^p(\Omega), 1 \leq p < \infty$. Writing $\Box^R:=(-R/2,R/2)^d$, we have
 \begin{equation}\label{concreteergodiceq}
			\lim_{R\to +\infty} \frac{1}{R^d} \int_{\Box^R} f(y,\omega) \,\mathrm{d}y= \mathbb{E}[\bar{f}]
		\end{equation}
		for almost every $\omega\in \Omega$.
        Furthermore, given a bounded Lipschitz domain $U\subset \mathbb{R}^d$, a sequence of measurable sets $(V_R)$, and a constant $\delta>0$ such that $(R-\delta)U\subset V_R \subset (R+\delta)U$ for all $R>0$, for almost every $\omega \in \Omega$ we have
\begin{equation}\label{concreteergodiceq1} 
			\lim_{R\to +\infty} \frac{1}{\lvert RU \rvert} \int_{V_R} f(y,\omega) \,\mathrm{d}y= \mathbb{E}[\bar{f}].
\end{equation}
	\end{theorem}

\begin{remark}\label{rem:setdependsonf}
	The full-measure set on which~\eqref{concreteergodiceq}
holds may depend on $\bar f$. To obtain simultaneous
convergence for the observables used in the quenched
arguments, we shall choose a countable test family and an associated family of
pairwise products. Our choice of a common set of elements of the probability space $\Omega$ is
specified in Remark~\ref{rem:omega0convention}.
\end{remark}
	
	Given $\bar{f}\in L^p(\Omega)$, we denote by $\Omega_{\bar{f}}$ the set of full measure consisting of those $\omega\in\Omega$ for which~\eqref{concreteergodiceq} and~\eqref{concreteergodiceq1} hold; we emphasise that $\Omega_{\bar{f}}$ depends on $\bar{f}$, which motivates the construction in Subsection~\ref{subsec:admissiblefamily} below.
	The following result implies that, up to a set of zero measure, the action of the dynamical system maps a set of full measure into itself.
	\begin{lemma}\label{ergodicset}
		Let $\Omega_0$ be a set of full measure in $\Omega$. Then there exists a set of full measure $\Omega_1$ such that $\Omega_1\subset \Omega_0$ and, for a given $\omega \in \Omega_1$, we have $T_x\omega\in \Omega_0$ for almost all $x\in \mathbb{R}^d$.
	\end{lemma}

\subsection{Mathematical model and two-scale convergence}\label{mathematicalmodel}
Given an element $\tilde{\omega} \in \tilde{\Omega}$ and $\epsilon\in(0,1]$, let us define
\begin{equation}\label{Keps}
	K^\epsilon_\omega \coloneqq \left\{ k\in\mathbb{N} \;:\; \overline{\epsilon\omega^k}\subset S \right\}
\end{equation}
and consider the following subsets of $S$: the \textit{inclusions}
\begin{equation}\label{I}
	\mathcal{I}^\epsilon(\omega) \coloneqq \bigcup_{k\in K^\epsilon_\omega} \epsilon\omega^k\,,
\end{equation}
the \textit{boundary layer}
\begin{equation}\label{Beps}
	\mathcal{B}^\epsilon(\omega) \coloneqq \left(\epsilon\tilde{\omega}\cap S\right) \setminus \mathcal{I}^\epsilon(\omega)\,,
\end{equation}
and the \textit{matrix}
\begin{equation}\label{M}
	\mathcal{M}^\epsilon(\omega) \coloneqq S \setminus \overline{\mathcal{I}^\epsilon(\omega)}.
\end{equation}

Thus $\mathcal{I}^\epsilon(\omega)$ is the disjoint union of the rescaled inclusions entirely contained in $S$, $\mathcal{B}^\epsilon(\omega)$ is the collection of inclusion material intersecting $\partial S$ (note $\mathcal{B}^\epsilon(\omega)\subset \mathcal{M}^\epsilon(\omega)$), which, by the separation and diameter bounds of Assumption~\ref{assumption1}, satisfies
\begin{equation}\label{Bepsvol}
	\left|\mathcal{B}^\epsilon(\omega)\right| \leq C\epsilon,
\end{equation}
where $C$ depends only on $d$, $\partial S$ and the constants from Assumption~\ref{assumption1}.
We shall denote by $\mathds{1}_{\mathcal{I}^\epsilon(\omega)}$ and $\mathds{1}_{\mathcal{M}^\epsilon(\omega)}$ the indicator functions of the sets $\mathcal{I}^\epsilon(\omega)$ and $\mathcal{M}^\epsilon(\omega)$, respectively.
Additionally, we shall consider the set
\begin{equation}\label{Im}
	\mathcal{I}^\epsilon_m(\omega) \coloneqq \bigcup_{k\in K^\epsilon_\omega:\, m_k=m} \epsilon\omega^k,
\end{equation}
\emph{i.e.}, the $\epsilon$-scaled inclusions in $S$ having mark $m$. We shall denote by $\mathds{1}_{\mathcal{I}^\epsilon_m(\omega)}$ the corresponding indicator function.

Let $\overline{\mathsf{C}}_1, \overline{\mathsf{C}}_0 \in L^{\infty}(\Omega, \mathbb{R}^{d^4})$ be fourth order tensors satisfying the symmetry condition
\begin{equation}\label{simmetry}
	\overline{\mathsf{C}}_{i,\,\alpha\beta\mu\nu} = \overline{\mathsf{C}}_{i,\,\mu\nu\alpha\beta} = \overline{\mathsf{C}}_{i,\,\alpha\beta\nu\mu}, \qquad i = 0,1.
\end{equation}
We impose the following structural assumptions.
\begin{enumerate}
	\item \textit{Vanishing of $\mathsf{C}_0$ in the matrix}: 
	\begin{equation}\label{C0_vanishing}
		{\mathds{1}_{\mathbb R^d\setminus\tilde\omega}(x)}\,\mathsf{C}_{0,\alpha\beta\mu\nu}(x,\omega) = 0.
	\end{equation}
	\item \textit{Ellipticity of $\mathsf{C}_0 + \mathsf{C}_1$} on symmetric matrices: there exists $\alpha > 0$ such that
	\begin{equation}\label{ellipticity_inclusion}
		(\mathsf{C}_{0} + \mathsf{C}_{1})_{\alpha\beta\mu\nu}(x,\omega)\, \xi_{\alpha\beta}\xi_{\mu\nu} \geq \alpha|\xi|^2, \qquad \forall \xi \in \mathbb{R}^{d^2},\quad \xi_{\alpha\beta} = \xi_{\beta\alpha},\quad\forall x\in S.
	\end{equation}
	\item \textit{Positive semi-definiteness of $\mathsf{C}_i$}:
	\begin{equation}\label{nonnegative}
		\mathsf{C}_{i,\,\alpha\beta\mu\nu}(x,\omega)\,\xi_{\alpha\beta}\xi_{\mu\nu} \geq 0, \qquad \forall \xi \in \mathbb{R}^{d^2},\quad \xi_{\alpha\beta} = \xi_{\beta\alpha},  \quad i=0,1,\quad\forall x\in S.
	\end{equation}
\end{enumerate}

\noindent Since $\overline{\mathsf{C}}_{0},\overline{\mathsf{C}}_{1}\in L^{\infty}(\Omega,\mathbb{R}^{d^4})$, their sum is bounded almost everywhere; we denote by $\beta<\infty$ a constant such that $(\mathsf{C}_{0}+\mathsf{C}_{1})(x,\omega)\,\xi:\xi\le\beta\,|\xi|^{2}$ for every symmetric $\xi$ and a.e.\ $(x,\omega)$, so that by~\eqref{nonnegative} $0\le\mathsf{C}_{i}(x,\omega)\le\beta\,\mathrm{Id}$ on $\mathrm{Sym}_{d}$ for $i=0,1$. The ellipticity constant $\alpha$ of~\eqref{ellipticity_inclusion} and such $\beta$ are tacitly used throughout the paper.

\begin{definition}[Physical constrained space]\label{def:constrained-spaces}
Let $O\subset\mathbb R^d$ be a bounded open set. For a fixed element
$\omega$, let us define
\begin{equation}\label{eq:V}
  \mathbf V(O)\coloneqq
  \{\boldsymbol u\in\mathbf H^1_0(O):
    \mathsf C_1(\cdot,\omega)e_x(\boldsymbol u)=0
    \ \text{a.e. on }O\},
\end{equation}
where $e_x(\boldsymbol u)=\operatorname{sym}\nabla_x\boldsymbol u$ and
$\mathbf H^1_0(O)$ is the usual Dirichlet Sobolev space. We endow
$\mathbf V(O)$ with the norm inherited from $\mathbf H^1(O)$.
When there is no risk of confusion, the element $\omega$ is suppressed in the notation.
\end{definition}

\begin{definition}[Stochastic constrained space]\label{def:stochastic-constrained-spaces}
We define
\begin{equation}\label{vspace}
  \mathbf V(\Omega)\coloneqq
  \{\overline{\boldsymbol u}\in\mathbf H^1_0(\Omega):
    \overline{\mathsf C}_1e_\omega(\overline{\boldsymbol u})=0
    \ \text{$P$-a.e.}\},
\end{equation}
where $e_\omega(\overline{\boldsymbol u})=
\operatorname{sym}\nabla_\omega\overline{\boldsymbol u}$.
We equip $\mathbf V(\Omega)$ with the norm inherited from $\mathbf H^1(\Omega)$.
Here $\mathbf H^1_0(\Omega)$ is the space~\eqref{markedspaces0}.
\end{definition}

%\begin{remark}[Closures and projections]\label{rem:V-closures}
The spaces $\mathbf V(O)$ and $\mathbf V(\Omega)$ are closed in
$\mathbf H^1(O)$ and $\mathbf H^1(\Omega)$, respectively: the maps
$\boldsymbol u\mapsto\mathsf C_1(\cdot,\omega)e_x(\boldsymbol u)$ and
$\overline{\boldsymbol u}\mapsto
\overline{\mathsf C}_1e_\omega(\overline{\boldsymbol u})$ are bounded,
and $\mathbf H^1_0(O)$ and $\mathbf H^1_0(\Omega)$ are closed.
Their $\mathbf L^2$ closures are denoted by
\begin{equation}\label{eq:V-closure}
  \mathbf H(O)\coloneqq\overline{\mathbf V(O)}^{\mathbf L^2(O)},
  \qquad
  \mathbf H(\Omega)\coloneqq
  \overline{\mathbf V(\Omega)}^{\mathbf L^2(\Omega)}.
\end{equation}
The constrained spaces need not be closed in the corresponding
$\mathbf L^2$ spaces; throughout, $P_{\mathbf H(\Omega)}$ denotes the
$\mathbf L^2(\Omega)$-orthogonal projection onto $\mathbf H(\Omega)$.
Orthogonal complements taken in $\mathbf H^1_0(O)$ instead refer to the
energy inner product specified where they are used.
%\end{remark}

\begin{definition}\label{def:W}
Finally, we define
\begin{equation}\label{wspace}
  \mathbf W\coloneqq\left\{\overline{\boldsymbol\psi}\in[\mathbf L^2(\Omega)]^d:
  \overline{\mathsf C}_1^{1/2}\overline{\boldsymbol\psi}
  \in[\mathbf L^2_{\mathrm{sol}}(\Omega)]^d\right\}.
\end{equation}
\end{definition}

\subsubsection*{The admissible family and the set of admissible elements}
\label{subsec:admissiblefamily}

The full-measure set supplied by Theorem~\ref{ergodictheorem}
may depend on the observable. We therefore choose a countable
family of stochastic test coordinates and apply the theorem
simultaneously to these coordinates and their pairwise products.
The latter are needed for pairings and squared norms of
sampled test functions.

For $B\in\mathcal B_0$ (recall~\eqref{markpisystem}), put
\begin{equation}\label{eq:Ocal_B}
    \mathcal O_B
    \coloneqq
    \{\omega:0\in\omega^k\text{ for some }k
      \text{ with }m_k\in B\},
    \qquad
    \mathcal O=\{\omega:0\in\tilde\omega\}
\end{equation}
and $\overline\chi_1:=\mathds1_{\mathcal O^c}$.

\begin{lemma}[Admissible test family]\label{lem:admissible}
There exist countable sets
\[
    \mathcal D_\infty\subset\mathsf C^\infty(\Omega),
    \qquad
    \mathcal D_{\mathbf V}\subset\mathbf V(\Omega),
    \qquad
    \mathcal D_{\mathbf W}\subset\mathbf W,
\]
such that:
\begin{itemize}
    \item $\mathcal D_\infty$ contains $0$ and $1$ and is dense
    in $H^1(\Omega)$;
    \item $\mathcal D_{\mathbf V}$ is dense in $\mathbf V(\Omega)$
    in the $\mathbf H^1(\Omega)$ norm;
    \item $\mathcal D_{\mathbf W}$ is dense in $\mathbf W$
    in the $[\mathbf L^2(\Omega)]^d$ norm.
\end{itemize}
Let $\mathcal D\subset L^2(\Omega)$ be the countable family
consisting of $\mathcal D_\infty$ and all scalar components
of fields in $\mathcal D_{\mathbf V}$ and
$\mathcal D_{\mathbf W}$, and set
\begin{equation}\label{eq:birkhofffamily}
    \mathcal G
    \coloneqq\mathcal D
    \cup\{\bar g\bar h:\bar g,\bar h\in\mathcal D\}
    \subset L^1(\Omega).
\end{equation}
Then $\mathcal D$ is dense in $L^2(\Omega)$ and
$\mathcal G$ is countable. For $r,s\in\mathbb N$,
$\mathcal D^r$ and $\mathcal D^{r\times s}$ denote
vector and matrix fields whose entries belong to $\mathcal D$.
\end{lemma}

\begin{proof}
Since $\mathcal F$ is countably generated, $L^2(\Omega)$
is separable. The embedding
$f\mapsto(f,\nabla_\omega f)$ shows that $H^1(\Omega)$
is separable as well. Smooth approximation under the
translation group provides a countable $H^1(\Omega)$-dense
subset of $\mathsf C^\infty(\Omega)$; adjoining $0$ and $1$
gives $\mathcal D_\infty$. Choose
$\mathcal D_{\mathbf V}$ and $\mathcal D_{\mathbf W}$ by
separability in their respective norms. Their scalar
components form a countable $L^2(\Omega)$ family, and
$\mathcal D_\infty\subset\mathcal D$ ensures density.
Finally, the pairwise products are integrable by
Cauchy--Schwarz and form a countable family.
\end{proof}

\begin{remark}[Test families and admissible elements of $\Omega$]\label{rem:omega0convention}
Whenever needed, we add to $\mathcal D$ the scalar
components of coefficients, stochastic derivatives and other
$L^2(\Omega)$ fields, and add their pairwise products to
$\mathcal G$. All additions used in the paper are countable
and chosen before fixing the element $\omega_0$.

Choose measurable representatives. Let $\Omega_{\mathrm{reg}}$
be a full-measure set where the geometric assumptions and
the required derivative, support, constraint and solenoidality
properties hold. Identities between the representatives hold
along the orbit almost everywhere.
Let $\Omega_{\mathrm{sp}}$ be the full-measure set for the
spectral identity of Theorem~\ref{theorem4.7}, proved in
Appendix~\ref{AppendixF}. Set
\begin{equation}\label{eq:Omega0}
    \Omega_0
    :=\Omega_{\mathrm{reg}}\cap\Omega_{\mathrm{sp}}
    \cap\bigcap_{\bar g\in\mathcal G}\Omega_{\bar g}.
\end{equation}
Then $P(\Omega_0)=1$, and Lemma~\ref{ergodicset} gives
a full-measure subset $\Omega_1\subset\Omega_0$.

Further countable additions and almost-sure assumptions
restrict these sets but preserve probability one.
We keep the same notation throughout and fix $\Omega_1$
in advance for all main theorems in Section~\ref{main_results},
under their respective assumptions.
All quenched arguments use a fixed $\omega_0\in\Omega_1$,
also denoted by $\omega$.
\end{remark}

We adopt the following definition of stochastic two-scale convergence.

\begin{definition}[Stochastic two-scale convergence]\label{twoscaleconvergence}
Let $\{\mathbf u^\epsilon\}$ be a bounded sequence in $\mathbf L^2(S)$.
Fix $\omega_0\in\Omega_1$ and let $\mathcal D$ be the test family
of Lemma~\ref{lem:admissible}, with the enrichment convention
of Remark~\ref{rem:omega0convention}.
We say that $\{\mathbf{u}^\epsilon\}$ weakly stochastically two-scale converges to $\overline{\mathbf{u}}\in\mathbf L^2(S\times\Omega)$, and write $\mathbf{u}^\epsilon \overset{2}{\rightharpoonup} \overline{\mathbf{u}}$, if
	\begin{equation}\label{2scaleeq}
		\lim_{\epsilon\to 0} \int_S \mathbf{u}^\epsilon(x) \cdot \varphi(x) \,\mathbf{f}(x/\epsilon,\omega_0)\, \,\mathrm{d}x=\mathbb{E}\left[\int_S \overline{\mathbf{u}}(x,\omega)\cdot \varphi(x)\,\overline{\mathbf{f}}(\omega)\,\mathrm{d}x \right ]\;\;\forall \varphi \in C^\infty_0(S),\;\;\forall \overline{\mathbf{f}}\in \mathcal D^d.
	\end{equation}
    We say that $\{\mathbf{u}^\epsilon\}$ strongly stochastically two-scale converges to $\overline{\mathbf{u}}\in \mathbf{L}^2(S\times \Omega)$ and write $\mathbf u^\epsilon\xrightarrow{2}\overline{\mathbf u}$ if it satisfies \eqref{2scaleeq} and
	\begin{equation}
		\lim_{\epsilon\to 0} \|\mathbf{u}^\epsilon\|_{\mathbf{L}^2(S)}=\|\overline{\mathbf{u}}\|_{\mathbf{L}^2(S\times \Omega)}.
	\end{equation}

\end{definition}

\

Note that the macroscopic test function $\varphi$ ranges over all of $C^\infty_0(S)$: the countability restriction concerns only the variable $\omega$, because Theorem~\ref{ergodictheorem} asserts convergence in the weak topology of $L^p_{\mathrm{loc}}(\mathbb{R}^d)$, hence already tests a single $\overline{\mathbf{f}}$ against every compactly supported bounded function of $x$ simultaneously.

The scalar and matrix versions of Definition~\ref{twoscaleconvergence} are defined componentwise, using $\mathcal D$ and $\mathcal D^{d\times d}$ as test families and the scalar product or Frobenius contraction, respectively.

\begin{remark}\label{density of testfunctions}
	For the sake of clarity, let us briefly elaborate further on the role played by density.

	\emph{(i) The limit is uniquely determined.} Although $\mathcal D^d$ is countable, the linear span of
   \begin{equation}
   \label{eq:span_temp1}
              \left\{\varphi\otimes\overline{\mathbf{f}}\;:\;\varphi\in C^\infty_0(S),\;\overline{\mathbf{f}}\in\mathcal D^d\right\}
   \end{equation}
    is dense in $\mathbf{L}^2(S\times\Omega)$, by Lemma~\ref{lem:admissible} and the identification $\mathbf{L}^2(S\times\Omega)\cong L^2(S)\,\hat{\otimes}\,\mathbf{L}^2(\Omega)$. Hence two given limits of the LHS of~\eqref{2scaleeq} necessarily coincide, and the notation $\mathbf{u}^\epsilon \overset{2}{\rightharpoonup} \overline{\mathbf{u}}$ is unambiguous. Countability of the test family and uniqueness of the limit are therefore not in conflict.
    
	\emph{(ii) Strongly two-scale convergent sequences may nevertheless be used as test functions.} If $\boldsymbol{\varphi}^\epsilon\in \mathbf{L}^2(S)$ converges strongly in the two-scale sense to $\overline{\boldsymbol{\varphi}}\in \mathbf{L}^2(S\times \Omega)$ and $\mathbf{u}^\epsilon \overset{2}{\rightharpoonup} \overline{\mathbf{u}}$, then
	\begin{equation}\label{eq:strongtestpairing}
		\lim_{\epsilon\to 0} \int_S \mathbf{u}^\epsilon(x) \cdot \boldsymbol{\varphi}^\epsilon(x)\, dx=\mathbb{E}\left[\int_S \overline{\mathbf{u}}(x,\omega)\cdot \overline{\boldsymbol{\varphi}}(x,\omega)\,dx \right ].
	\end{equation}
	Indeed, given $\eta>0$ choose $\overline{\boldsymbol{\psi}}$ in the span of~\eqref{eq:span_temp1} with $\|\overline{\boldsymbol{\varphi}}-\overline{\boldsymbol{\psi}}\|_{\mathbf{L}^2(S\times\Omega)}<\eta$ and let $\boldsymbol{\psi}^\epsilon$ be its sampling along the orbit, which is admissible since $\overline{\boldsymbol{\psi}}$ is built from $\mathcal D^d$. Expanding $\|\boldsymbol{\varphi}^\epsilon-\boldsymbol{\psi}^\epsilon\|^2_{\mathbf{L}^2(S)}$ and using the norm convergence contained in the definition of strong two-scale convergence, together with $\boldsymbol{\varphi}^\epsilon\overset{2}{\rightharpoonup}\overline{\boldsymbol{\varphi}}$ tested against $\boldsymbol{\psi}^\epsilon$, gives $\limsup_\epsilon\|\boldsymbol{\varphi}^\epsilon-\boldsymbol{\psi}^\epsilon\|_{\mathbf{L}^2(S)}=\|\overline{\boldsymbol{\varphi}}-\overline{\boldsymbol{\psi}}\|_{\mathbf{L}^2(S\times\Omega)}<\eta$, and the claim follows from the uniform bound on $\{\mathbf{u}^\epsilon\}$.
\end{remark}

\begin{remark}[Independence of the choice of family]\label{rem:robustness}
Let $\mathcal D\subset\mathcal D'$ be two families satisfying Lemma~\ref{lem:admissible} and the convention of Remark~\ref{rem:omega0convention}, with associated full-measure sets $\Omega_1'\subset\Omega_1$, and fix $\omega_0\in\Omega_1'$. A bounded sequence converging two-scale with respect to $\mathcal D^d$ converges to the same limit with respect to $(\mathcal D')^d$. Indeed, by Proposition~\ref{propertiestwoscaleconvergence}\textup{(a)}, from each subsequence one can extract a further subsequence converging within to the larger family, and testing with the smaller family identifies its limit uniquely. Observe that the enlargement must be made before fixing $\omega_0$.
\end{remark}

\begin{proposition}\label{propertiestwoscaleconvergence}
	With the above choices, the following properties of stochastic two-scale convergence hold.
	\begin{enumerate}[label=(\alph*)]
		\item If $\{\mathbf{u}^\epsilon\}$ is a bounded sequence in $\mathbf{L}^2(S)$, then there exists a subsequence and $\overline{\mathbf{u}}\in \mathbf{L}^2(S\times \Omega)$ such that $\mathbf{u}^\epsilon\overset{2}{\rightharpoonup} \overline{\mathbf{u}}$.
		\item If $\{\mathbf{u}^\epsilon\}$ is a bounded sequence with $\mathbf{u}^\epsilon \to \mathbf{v}$ in $\mathbf{L}^2(S)$ for some $\mathbf{v}\in \mathbf{L}^2(S)$, then $\mathbf{u}^\epsilon\overset{2}{\rightharpoonup} \mathbf{v}$, where $\mathbf{v}$ does not depend on $\omega$.
		\item Let $\{\mathbf u^\epsilon\}$ be bounded in
$\mathbf H^1_0(S)$. Then, along a subsequence, there exist
$\mathbf u\in\mathbf H^1_0(S)$ and
\[
    \overline{\boldsymbol\eta}
    \in L^2\bigl(S;
       [\bm{\mathcal V}_{\mathrm{pot}}(\Omega)]^d\bigr)
\]
such that
\[
    \mathbf u^\epsilon\to\mathbf u
        \quad\text{in }\mathbf L^2(S),
    \qquad
    \mathbf u^\epsilon\overset{2}{\rightharpoonup}\mathbf u,
    \qquad
    \nabla_x\mathbf u^\epsilon
        \overset{2}{\rightharpoonup}
        \nabla_x\mathbf u+\overline{\boldsymbol\eta}.
\]
        \item Let $\{\mathbf{u}^\epsilon\}$ be a bounded sequence in $\mathbf{L}^{2}(S)$ such that $\{\epsilon\nabla_x\mathbf{u}^\epsilon\}$ is bounded in $L^{2}(S;\mathbb R^{d\times d})$. Then there exists $\overline{\mathbf u}\in L^{2}(S;\mathbf{H}^1(\Omega))$ such that, along a subsequence,
		\begin{equation}
			\begin{split}
				\mathbf{u}^\epsilon\overset{2}{\rightharpoonup} \overline{\mathbf{u}},\;\;\epsilon\nabla_x\mathbf{u}^\epsilon\overset{2}{\rightharpoonup} \nabla_\omega\overline{\mathbf{u}}.
			\end{split}
		\end{equation}
        \item Let $\boldsymbol{\overline{\psi}} \in\operatorname{span}(C_c^\infty(S)\otimes\mathcal D^d)$, that is, a finite sum $\boldsymbol{\overline{\psi}}(x,\omega)=\sum_i\varphi_i(x)\overline{\mathbf{f}}_i(\omega)$ with $\varphi_i\in C_c^\infty(S)$ and $\overline{\mathbf{f}}_i\in\mathcal D^d$, and put
\begin{equation}
\boldsymbol\psi^\varepsilon(x) := \boldsymbol{\overline{\psi}}(x, T_{x/\varepsilon}\,\omega_0).
\end{equation}
Then $\boldsymbol\psi^\varepsilon$ converges strongly in the stochastic two-scale sense to $\boldsymbol{\overline{\psi}}(x, \omega)$, i.e.,
\begin{equation}
\boldsymbol\psi^\varepsilon \xrightarrow{2}\boldsymbol{\overline{\psi}}.
\end{equation}
In particular, this means that
\begin{equation}
\lim_{\varepsilon \to 0} \int_S |\boldsymbol{\overline{\psi}}(x, T_{x/\varepsilon}\,\omega_0)|^2\, dx = \int_S \!\!\mathbb{E}\left[\, |\boldsymbol{\overline{\psi}}(x,\omega)|^2 \right]\, dx.
\end{equation}	
\end{enumerate}
\end{proposition}

\begin{remark}[On the order of the quantifiers in \textup{(e)}]\label{rem:propE_quantifiers}
Item~\textup{(e)} applies to finite sums of smooth compactly supported ``macroscopic'' functions and stochastic fields in $\mathcal D^d$. Additional fields are admitted according to Remark~\ref{rem:omega0convention}, before fixing the element $\omega_0$.
\end{remark}

\subsection{The differential problem}
\label{subsec:differential_problem}

\begin{definition}\label{operator}
    Fix $\omega \in \Omega$, $\epsilon \in (0,1]$, and $\lambda < 0$. Define the rescaled coefficient fields as
    \begin{equation}\label{rescaledtensors}
        \mathsf{C}_1^\epsilon(x) \coloneqq
        \begin{cases}
            \mathsf{C}_1(x/\epsilon,\omega), & x\in S\setminus\mathcal{B}^\epsilon(\omega),\\[2pt]
            \alpha\,\mathbb{I}_{\mathrm{sym}}, & x\in \mathcal{B}^\epsilon(\omega),
        \end{cases}
        \qquad\quad
        \mathsf{C}_0^\epsilon(x) \coloneqq \mathds{1}_{\mathcal{I}^\epsilon(\omega)}(x)\,\mathsf{C}_0(x/\epsilon,\omega),
    \end{equation}
    where $\alpha$ is the ellipticity constant from~\eqref{ellipticity_inclusion} and $\mathbb{I}_{\mathrm{sym}}$ denotes the identity tensor on symmetric matrices. We define the symmetric bilinear form $B^\epsilon : \mathbf{H}^1_0(S) \times \mathbf{H}^1_0(S) \to \mathbb{R}$ as
    \begin{equation}\label{differential problem}
        B^\epsilon(\mathbf{u}, \boldsymbol{\varphi}) := \int_{S} \left( \mathsf{C}_1^\epsilon + \epsilon^2\mathsf{C}_0^\epsilon \right)\!(x)\, \nabla_x \mathbf{u}(x) : \nabla_x \boldsymbol{\varphi}(x) \, \mathrm{d}x.
    \end{equation}
    Because the tensor $\mathsf{C}_1^\epsilon + \epsilon^2\mathsf{C}_0^\epsilon$ is elliptic on symmetric matrices, Korn's inequality guarantees that $B^\epsilon$ is closed, bounded from below, and densely defined in $\mathbf{L}^2(S)$. Consequently, it uniquely defines a self-adjoint operator $\mathcal{A}^\epsilon(\omega) = -\mathrm{div}_x\,((\mathsf{C}_1^\epsilon + \epsilon^2\mathsf{C}_0^\epsilon)\nabla_x)$ on $\mathbf{L}^2(S)$ with domain $D(\mathcal{A}^\epsilon) \subset \mathbf{H}^1_0(S)$.
    
    For $\mathbf{f} \in \mathbf{L}^2(S)$, we define $\mathbf{u}^\epsilon \in D(\mathcal{A}^\epsilon)$ to be the unique solution to the resolvent problem
    \begin{equation}\label{eq:resolvent_problem}
        \mathcal{A}^\epsilon (\omega) \mathbf{u}^\epsilon - \lambda \mathbf{u}^\epsilon = \mathbf{f} \quad \text{in } \mathbf{L}^{2}(S),
    \end{equation}
    which is guaranteed to exist by the Lax--Milgram Lemma in the weak sense, namely
    \begin{equation}\label{eq:weak_formulation}
        B^\epsilon(\mathbf{u}^\epsilon, \boldsymbol{\varphi}) - \lambda (\mathbf{u}^\epsilon, \boldsymbol{\varphi})_{\mathbf{L}^2(S)} = (\mathbf{f}, \boldsymbol{\varphi})_{\mathbf{L}^2(S)} \qquad \forall \boldsymbol{\varphi} \in \mathbf{H}^1_0(S).
    \end{equation}
\end{definition}

\begin{notation}[Rescaled  spaces]\label{not:V-scaled}
For $D=\varepsilon\omega^k$, $k\in K^\varepsilon_\omega$, or
$D=\mathcal I^\varepsilon(\omega)$, we apply Definition~\ref{def:constrained-spaces}
with the use of the rescaled coefficient tensor, i.e.,
\begin{equation}\label{eq:V-scaled}
  \begin{aligned}
    \mathbf V(D)&\coloneqq
    \{\boldsymbol u\in\mathbf H^1_0(D):
      \mathsf C_1^\varepsilon e_x(\boldsymbol u)=0
      \ \text{a.e. on }D\},\\
    \mathbf H(D)&\coloneqq\overline{\mathbf V(D)}^{\mathbf L^2(D)}.
  \end{aligned}
\end{equation}
Here $\mathsf C_1^\varepsilon(x)=\mathsf C_1(x/\varepsilon,\omega)$ on $D$
by~\eqref{rescaledtensors}, and fields on $D$ are extended by zero to $S$
when needed. The chain rule implies that
$\boldsymbol v\in\mathbf V(\varepsilon\omega^k)$ if and only if
$y\mapsto\boldsymbol v(\varepsilon y)$ belongs to $\mathbf V(\omega^k)$.
\end{notation}

\begin{remark}\label{rem:boundarylayer}
	The modification of the coefficients in the boundary layer $\mathcal{B}^\epsilon(\omega)$ affects a set of measure $O(\epsilon)$, see~\eqref{Bepsvol}, and makes $\mathsf{C}_1^\epsilon$ elliptic on symmetric matrices in $\mathcal{M}^\epsilon(\omega)=S\setminus\overline{\mathcal{I}^\epsilon(\omega)}$: in the matrix $S\setminus \epsilon\tilde{\omega}$ this holds by~\eqref{C0_vanishing} and~\eqref{ellipticity_inclusion}, since $\mathsf{C}_0$ vanishes there and hence $\mathsf{C}_1=\mathsf{C}_0+\mathsf{C}_1\geq \alpha$ on symmetric matrices, whereas in $\mathcal{B}^\epsilon(\omega)$ this holds by construction. All statements and proofs in this paper concern the operator $\mathcal{A}^\epsilon(\omega)$ built from the form $B^\epsilon$ above. {The tensors in~\eqref{rescaledtensors} differ from their stationary counterparts only on the inclusions close to the boundary. By the diameter bound in Assumption~\ref{assumption1} one has $\mathcal B^\epsilon(\omega)\subset\{x\in S:\operatorname{dist}(x,\partial S)\leq\epsilon/2\}$. Thus, on any fixed $K\Subset S$, $\mathsf C_i^\epsilon(x)=\mathsf C_i(x/\epsilon,\omega)$ for $i=0,1$ whenever $\epsilon<2\operatorname{dist}(K,\partial S)$, using~\eqref{C0_vanishing} for $i=0$.}
\end{remark}

\section*{Table of notation}

\begingroup
\small
\renewcommand{\arraystretch}{1.12}
\begin{longtable}{@{}p{0.20\textwidth}p{0.45\textwidth}p{0.28\textwidth}@{}}
\toprule
\textbf{Symbol} & \textbf{Meaning} & \textbf{Definition} \\
\midrule
\endfirsthead
\toprule
\textbf{Symbol} & \textbf{Meaning} & \textbf{Definition} \\
\midrule
\endhead
\midrule
\multicolumn{3}{r}{\textit{Continued on the next page}} \\
\endfoot
\bottomrule
\endlastfoot
\raggedright $A:B$ & \raggedright Frobenius contraction $\sum_{i,j}A_{ij}B_{ij}$. & \raggedright Section~\ref{Assumptions} \tabularnewline
\raggedright $\mathcal A_0$, $\mathcal A_0^{\omega^k}$ & \raggedright Microscopic operators. & \raggedright Before~\eqref{limitdiffprob}; Theorem~\ref{theorem4.7} \tabularnewline
\raggedright $\mathcal A_1$ & \raggedright Macroscopic homogenised Dirichlet operator. & \raggedright Before~\eqref{limitdiffprob} \tabularnewline
\raggedright $\mathcal A^\varepsilon(\omega)$ & \raggedright Physical high-contrast Dirichlet operator. & \raggedright Definition~\ref{operator} \tabularnewline
\raggedright $\mathcal A^{\mathrm{hom}}$ & \raggedright Two-scale limit operator. & \raggedright After~\eqref{combined} \tabularnewline
\raggedright $B^\varepsilon$ & \raggedright Unshifted energy form associated with $\mathcal A^\varepsilon$. & \raggedright \eqref{differential problem} \tabularnewline
\raggedright $\mathcal B^\varepsilon(\omega)$ & \raggedright Inclusions intersecting the boundary of $S$. & \raggedright \eqref{Beps} \tabularnewline
\raggedright $\overline{\mathbf b}_\lambda$, $\mathbf b_\lambda$ & \raggedright Microscopic resolvent matrix and its stationary extension. & \raggedright \eqref{blambdamatrix}--\eqref{blambdamatrixequation}; \eqref{markedstationaryextension} \tabularnewline
\raggedright $\overline{\mathsf C}_i$, $\mathsf C_i$, $i=0,1$ & \raggedright Stochastic material tensors and stationary realisations, $\mathsf C_i(y,\omega)=\overline{\mathsf C}_i(T_y\omega)$. & \raggedright \eqref{simmetry}--\eqref{nonnegative} \tabularnewline
\raggedright $\mathsf C_i^\varepsilon$, $\mathsf C^\varepsilon$ & \raggedright Rescaled coefficients and high-contrast tensor $\mathsf C^\varepsilon=\mathsf C_1^\varepsilon+\varepsilon^2\mathsf C_0^\varepsilon$. & \raggedright \eqref{rescaledtensors}--\eqref{differential problem} \tabularnewline
\raggedright $\mathsf C^{\mathrm{hom}}$ & \raggedright Homogenised tensor. & \raggedright \eqref{hom}; Theorem~\ref{thm:homtensor_projection} \tabularnewline
\raggedright $C_\eta^k(\omega)$ & \raggedright Optimal Ehrling constant on the inclusion $\omega^k$. & \raggedright Definition~\ref{def:ehrling-constant}; \eqref{eq:ehrling-single} \tabularnewline
\raggedright $\mathcal D_{\mathbf V}$, $\mathcal D_{\mathbf W}$ & \raggedright Countable test sets dense in $\mathbf V(\Omega)$ in $H^1$, and in $\mathbf W$ in $L^2$, respectively. & \raggedright Lemma~\ref{lem:admissible} \tabularnewline
\raggedright $e_x$, $e_\omega$ & \raggedright Physical and stochastic symmetric gradients. & \raggedright Section~\ref{Assumptions}; \eqref{eq:V}--\eqref{vspace}; Remark~\ref{markedderivativenotation} \tabularnewline
\raggedright $\mathbf H$ & \raggedright Coupled two-scale limit Hilbert space. & \raggedright After~\eqref{combined} \tabularnewline
\raggedright $\mathbf H(O)$, $\mathbf H(\Omega)$ & \raggedright $L^2$-closures of $\mathbf V(O)$, $\mathbf V(\Omega)$. & \raggedright \eqref{eq:V-closure} \tabularnewline
\raggedright $\mathbf H^1_0(\Omega)$ & \raggedright Stochastic Sobolev fields whose stationary extensions vanish outside the inclusions. & \raggedright \eqref{markedspaces0} \tabularnewline
\raggedright $\mathcal I^\varepsilon(\omega)$ & \raggedright Union of complete rescaled inclusions contained in $S$. & \raggedright \eqref{I} \tabularnewline
\raggedright $\mathcal K(y,\omega)$ & \raggedright Pointwise degeneracy kernel $\ker\mathsf C_1(y,\omega)$ on symmetric matrices. & \raggedright Assumption~\ref{ass:spectral-gap} \tabularnewline
\raggedright $\mathbf L^2_0(\Omega)$ & \raggedright Stochastic $L^2$ fields vanishing on $\mathcal O^c$. & \raggedright After~\eqref{markedspaces0} \tabularnewline
\raggedright $\mathcal M^\varepsilon(\omega)$ & \raggedright Matrix $S\setminus\overline{\mathcal I^\varepsilon(\omega)}$. & \raggedright \eqref{M} \tabularnewline
\raggedright $\mathcal O$ & \raggedright Event $\{\omega:0\in\widetilde\omega\}$. & \raggedright \eqref{eq:Ocal_B} \tabularnewline
\raggedright $P_{\mathbf H}$, $P_{\mathbf H(\Omega)}$, $P_{\mathbf H(\omega^k)}$, $P_{\mathbf W}$ & \raggedright $L^2$-orthogonal projections onto the spaces indicated by their subscripts. & \raggedright After~\eqref{eq:V-closure}; after~\eqref{combined}; Section~\ref{sec:spectral}; Corollary~\ref{corollaryonfluxes}(i) \tabularnewline
\raggedright $T_y$ & \raggedright Ergodic translation action on configurations. & \raggedright \eqref{translation semigroup}; Assumption~\ref{ergodicabstractdef} \tabularnewline
\raggedright $\mathbf V(O)$, $\mathbf V(\Omega)$, $\mathbf V(\mathcal I^\varepsilon)$ & \raggedright Physical, stochastic and rescaled constrained Sobolev spaces defined by $\mathsf C_1e=0$. & \raggedright \eqref{eq:V}--\eqref{vspace}; \eqref{eq:V-scaled} \tabularnewline
\raggedright $\bm{\mathcal V}_{\mathrm{pot}}$, $[\bm{\mathcal V}_{\mathrm{pot}}]^d_{\perp\mathbf V}$ & \raggedright Mean-zero potential vector fields; potential matrix fields orthogonal to $\nabla_\omega\mathbf V(\Omega)$. & \raggedright \eqref{markedsolspaces}; \eqref{eq:gradient-image-V}--\eqref{essentialspaces} \tabularnewline
\raggedright $\mathbf W$ & \raggedright Matrix fields $\overline{\boldsymbol\psi}$ such that $\overline{\mathsf C}_1^{1/2}\overline{\boldsymbol\psi}$ has solenoidal rows. & \raggedright \eqref{wspace} \tabularnewline
\raggedright $\boldsymbol\beta(\lambda)$ & \raggedright Zhikov matrix $\lambda I+\lambda^2\mathbb E[\overline{\mathbf b}_\lambda]$, for $\lambda\notin\sigma(\mathcal A_0)$. & \raggedright Definition~\ref{definition4.9}; \eqref{betamatrixdefinition} \tabularnewline
\raggedright $\Pi_{\mathcal K^\perp}$ & \raggedright Pointwise orthogonal projection onto the complement of $\mathcal K$ in symmetric matrices. & \raggedright Assumption~\ref{ass:spectral-gap} \tabularnewline
\raggedright $\Omega$ & \raggedright Space of marked inclusion configurations, equipped with $\sigma$-algebra $\mathcal F$ and probability measure $P$. & \raggedright Section~\ref{Probabilistic and geometric setting} \tabularnewline
\raggedright $\partial_j^\omega$, $\nabla_\omega$; $\partial_{x_j}$, $\nabla_x$ & \raggedright Stochastic and spatial derivatives. & \raggedright \eqref{markedstochasticderivative}; Proposition~\ref{markedstochasticderivativeprop}; Remark~\ref{markedderivativenotation} \tabularnewline
\raggedright $\overset2\rightharpoonup$, $\xrightarrow2$ & \raggedright Weak and strong stochastic two-scale convergence. & \raggedright Definition~\ref{twoscaleconvergence} \tabularnewline
\end{longtable}
\endgroup

\section{Main results}
\label{main_results}
In this section, we summarise our main results.

\begin{definition}\label{vperp1}
Let us denote the image of $\mathbf V(\Omega)$ (recall~\eqref{vspace}) under the stochastic gradient by
\begin{equation}\label{eq:gradient-image-V}
    \nabla_\omega\mathbf V(\Omega)
    :=\{\nabla_\omega\overline{\boldsymbol\phi}\ :\ \overline{\boldsymbol\phi}\in\mathbf V(\Omega)\}
    \subset[\mathbf L^2(\Omega)]^d.
\end{equation}
Closures and orthogonal complements of \eqref{eq:gradient-image-V} are taken in $[\mathbf L^2(\Omega)]^d$.
 Furthermore, we define
    \begin{equation}\label{essentialspaces}
    \begin{split}
\left[\bm{\mathcal{V}}_{\mathrm{pot}}\right]^d_{\perp\mathbf{V}}(\Omega):=\left\{\overline{\mathbf{f}}\in \left[\bm{\mathcal{V}}_{\mathrm{pot}}(\Omega)\right]^d\ :\ \mathbb{E}\left[  \overline{\mathbf{f}} : \nabla_\omega \boldsymbol{\overline{\phi}}\right]=0,\quad \forall \boldsymbol{\overline{\phi}}\in \mathbf{V}(\Omega)\right\}\,.
    \end{split}
    \end{equation}
\end{definition}

Our first main result concerns the stochastic two-scale resolvent convergence of our system of PDEs with oscillating high-contrast random coefficients.

\begin{theorem}\label{MainTheoremHomogenisation}
Let $\lambda<0$ and let $\{\mathbf{f}^\epsilon\}_{\epsilon\in(0,1)}\subset \mathbf{L}^2(S)$ be a bounded sequence. Suppose that $\mathbf{f}^\epsilon$ converges weakly (resp.\ strongly) stochastically two-scale to $\overline{\mathbf{f}}$. We denote by $\mathbf{u}^\epsilon$ the solution to the resolvent problem
	\begin{equation}\label{epsresolvent problems}
		\mathcal{A}^\epsilon (\omega)\mathbf{u}^\epsilon-\lambda\mathbf{u}^\epsilon=\mathbf{f}^\epsilon,
	\end{equation}
	where $\mathcal{A}^\epsilon$ is defined as in section~\ref{subsec:differential_problem}. Then $\mathbf{u}^\epsilon$ converges weakly (resp.\ strongly) stochastically two-scale to $\overline{\mathbf{u}}^0$, where $\overline{\mathbf{u}}^0(x,\omega)=\mathbf{u}(x)+\overline{\mathbf{v}}(x,\omega)$, and ${\mathbf{u}\in \mathbf{H}^1_0(S)}$ and $\overline{\mathbf{v}}\in {L^2(S;\mathbf{V}(\Omega))}$ are solutions of the coupled problem
\begin{align}
     - \nabla_x \cdot\left( \mathsf{C}^{\mathrm{hom}} \nabla_x \mathbf{u}(x)\right)-\lambda \left(\mathbf{u}+\mathbb{E}\left[\overline{\mathbf{v}}\right]\right)(x)=\mathbb{E}\left[\overline{\mathbf{f}}(x,\omega)\right]\;\;\;&\text{in}\,\, S\,, \label{firstlimiteq}\\
    \begin{aligned}[b]
      &\mathbb E\!\left[\overline{\mathsf C}_0e_\omega(\overline{\mathbf v}):e_\omega(\overline{\mathbf w})\right]\\
      &\quad-\lambda\mathbb E\!\left[(\mathbf u+\overline{\mathbf v})\cdot\overline{\mathbf w}\right]
       =\mathbb E\!\left[\overline{\mathbf f}\cdot\overline{\mathbf w}\right]
    \end{aligned}
    &\qquad\forall\,\overline{\mathbf w}\in\mathbf V(\Omega),\label{homogequation2}\\
    \overline{\mathsf C}_1e_\omega(\overline{\mathbf v})=0
    &\qquad\text{a.s.\ in }\Omega.\label{homogequation3}
\end{align}
The microscopic equation and constraint hold for almost every $x\in S$.
Furthermore $\mathsf{C}^{\mathrm{hom}}$ is the homogenised tensor, defined in accordance with
     \begin{equation}\label{hom}
\mathsf{C}^{\mathrm{hom}}\xi:\xi := \inf_{\overline{\boldsymbol{\eta}}\,\in\,[\bm{\mathcal{V}}_{\mathrm{pot}}]^d_{\perp\mathbf{V}}(\Omega)} \mathbb{E}\left[\overline{\mathsf{C}}_1(\overline{\boldsymbol{\eta}}+\xi):(\overline{\boldsymbol{\eta}}+\xi)\right], \qquad \forall\xi \in \mathbb{R}^{d \times d},\quad\xi_{\alpha\beta} = \xi_{\beta\alpha}.
\end{equation}
When the infimum in \eqref{hom} is attained, the minimiser $\overline{\mathbf{N}}^{0\,rs} \in \left[\bm{\mathcal{V}}_{\mathrm{pot}}\right]^d_{\perp\mathbf{V}}(\Omega)$ satisfies the equation
    \begin{equation}\label{corrector problem}
\mathbb{E}\left[\overline{\mathsf{C}}_{1,ijpq} \left(\overline{\mathbf{N}}^{0\;rs}_{pq} +\delta_{pr}\delta_{qs}\right) \overline{\boldsymbol{\eta}}_{ij}  \right]=0\qquad\forall\; \overline{\boldsymbol{\eta}}\in \left[\bm{\mathcal{V}}_{\mathrm{pot}}\right]^d_{\perp\mathbf{V}}(\Omega)
    \end{equation}
and the homogenised tensor admits the explicit representation
\begin{equation}\label{hom_corrector}
\mathsf{C}_{ijrs}^{\mathrm{hom}} = \mathbb{E}\left[\overline{\mathsf{C}}_{1,ijpq} \left(\overline{\mathbf{N}}^{0\;rs}_{pq}  +\delta_{pr}\delta_{qs}\right) \right].
\end{equation}
\end{theorem}

\begin{remark}\label{essentialass}
Imposing a \emph{coercivity condition} on $\overline{\mathsf{C}}_1$ amounts to requiring that there exists a constant $C>0$ such that
\begin{equation}\label{essentialeq}
\mathbb{E}\left[ \left|\boldsymbol{\overline{f}}\right|^2  \right]\leq C\,\mathbb{E}\left[ \left| \overline{\mathsf{C}}_1\boldsymbol{\overline{f}}  \right|^2  \right]\qquad \forall \boldsymbol{\overline{f}}\in [ \bm{\mathcal{V}}_{\mathrm{pot}}]^d_{\perp \mathbf{V}}(\Omega),
\end{equation}
see \cite[Assumption~4.1, equation~(4.2)]{Kamotski25012019}.
When this holds, the infimum in~\eqref{hom} is attained, as the symmetric bilinear form associated with \eqref{corrector problem} satisfies the hypothesis of Lax-Milgram lemma, and thus the variational characterisation of the solution to \eqref{corrector problem} is valid. The corrector $\overline{\mathbf{N}}^{0\,rs}$ exists as an element of $\left[\bm{\mathcal{V}}_{\mathrm{pot}}\right]^d_{\perp\mathbf{V}}(\Omega)$, and the corrector formula~\eqref{hom_corrector} and the variational formula~\eqref{hom} are equivalent. When the coercivity condition fails, the homogenised tensor $\mathsf{C}^{\mathrm{hom}}$ is still well-defined and positive definite by Theorem~\ref{thm:homtensor_projection} and Proposition~\ref{prop:Chomposdef}. When $\mathsf C_1$ vanishes on every inclusion, Definition~\ref{def:stochastic-constrained-spaces} gives $\mathbf V(\Omega)=\mathbf H^1_0(\Omega)$, and the coercivity condition is guaranteed by Korn's inequality and Proposition~\ref{extensionoperator}. See also Corollary~\ref{corollaryonfluxes}\textup{(i)}.
\end{remark}
Let $\mathcal A_1$ acting in $\mathbf L^2(S)$ and $\mathcal A_0$ acting in $\mathbf H(\Omega)$ be the self-adjoint operators associated with the energy forms
$\int_S\mathsf C^{\mathrm{hom}}\nabla_x\mathbf u:\nabla_x\boldsymbol\varphi\,dx$ on $\mathbf H^1_0(S)$ and
$\mathbb E[\overline{\mathsf C}_0 e_\omega(\overline{\mathbf v}):e_\omega(\overline{\mathbf w})]$ on $\mathbf V(\Omega)$, respectively.
Their operator domains are denoted by $D(\mathcal A_1)$ and $D(\mathcal A_0)$.
The limiting system of equations reads
\begin{equation}\label{limitdiffprob}
    \begin{split}
        \mathcal{A}_1(\mathbf{u}(x))-\lambda \left(\mathbf{u}+\mathbb{E}\left[\overline{\mathbf{v}}\right]\right)(x)=\mathbb{E}\left[\overline{\mathbf{f}}(x,\omega)\right]\;\;\;&\text{in}\,\, S \\
        {\mathcal{A}_0(\overline{\mathbf{v}})(x,\omega)-\lambda \overline{\mathbf{v}}(x,\omega)=P_{\mathbf H(\Omega)}\bigl(\overline{\mathbf{f}}(x,\omega)+\lambda\mathbf u(x)\bigr)}\;\;\;&\text{in}\,\, \Omega.
    \end{split}
\end{equation}
Here $P_{\mathbf H(\Omega)}$ is the $\mathbf L^2(\Omega)$-orthogonal projection onto $\mathbf H(\Omega)$.
Equivalently, the coupled system \eqref{limitdiffprob} can be written as a single equation in the form 
\begin{multline}\label{combined}
\int_{S}\mathsf{C}^{\mathrm{hom}}\nabla_x\mathbf{u}{:}\nabla_x\boldsymbol{\varphi}\,\mathrm{d}x
	+\int_{S}\mathbb{E}\left[{\overline{\mathsf{C}}_0}\nabla_\omega\overline{\mathbf{v}}{:}\nabla_\omega\overline{\mathbf{w}}\right]\mathrm{d}x
	-\lambda\!\int_{S}\mathbb{E}\left[(\mathbf{u}+\overline{\mathbf{v}})\cdot(\boldsymbol{\varphi}+\overline{\mathbf{w}})\right]\mathrm{d}x\\
=\int_{S}\mathbb{E}\!\left[\overline{\mathbf{f}}\cdot(\boldsymbol{\varphi}+\overline{\mathbf{w}})\right]\mathrm{d}x,\qquad\forall (\boldsymbol{\varphi},\overline{\mathbf{w}})\in\mathbf{H}^1_0(S)\times L^2(S,\mathbf{V}(\Omega)).
\end{multline}
The limiting operator operator $\mathcal A^{\mathrm{hom}}$, with domain $D(\mathcal A^{\mathrm{hom}})\subset\mathbf H$, is the self-adjoint operator associated  with the energy form given by the first two terms in the left hand side of~\eqref{combined}.
Here $\mathbf H$ denotes the $\mathbf L^2(S\times\Omega)$-closure of the sums $\mathbf u+\overline{\mathbf v}$ with $(\mathbf u,\overline{\mathbf v})\in\mathbf H^1_0(S)\times L^2(S;\mathbf V(\Omega))$.
{For $\lambda<0$ and $\overline{\mathbf f}\in\mathbf L^2(S\times\Omega)$, the solution of~\eqref{combined} is
$\mathbf u+\overline{\mathbf v}=(\mathcal A^{\mathrm{hom}}-\lambda)^{-1}P_{\mathbf H}\overline{\mathbf f}$,
where $P_{\mathbf H}$ is the orthogonal projection onto $\mathbf H$.}

\

Our second main result characterises the spectrum of the limit operator $\mathcal{A}^{\mathrm{hom}}$.

\begin{theorem}\label{spectrumlimit}
	The spectrum of $\mathcal{A}^{\mathrm{hom}}$ admits the representation
	\begin{equation}\label{spectrumdetermination}
		\sigma(\mathcal{A}^{\mathrm{hom}}) = \sigma(\mathcal{A}_0) \cup \bigl\{\lambda \notin \sigma(\mathcal{A}_0) \bigm| 0 \in \sigma(\mathcal{A}_1 - \boldsymbol{\beta}(\lambda))\bigr\},
	\end{equation}
where $\boldsymbol{\beta}$ is the nonlinear symmetric matrix function defined in \ref{definition4.9} and, for almost every $\omega \in \Omega$, we have
	\begin{equation}
		\sigma(\mathcal{A}_0) = \overline{\bigcup_{k \in \mathbb{N}} \sigma(\mathcal{A}^{\omega^k}_0)}.
	\end{equation}
	Here, for each $k\in \mathbb{N}$, $\mathcal{A}^{\omega^k}_0$ is the operator associated with the bilinear form $\int_{\omega^k} \mathsf{C}_0\, \nabla_x\mathbf{u} : \nabla_x\mathbf{v}\, \mathrm{d}x$ with form domain $\mathbf V(\omega^k)$.
\end{theorem}

\noindent The third (and most delicate) main result establishes spectral convergence.

\begin{theorem}\label{thm:hausdorff}
Suppose that, in addition to the assumptions of Section~\ref{sec:statement},
Assumptions~\ref{ass:spectral-gap} (uniform spectral gap for $\mathsf{C}_1$)
and~\ref{ass:H} (growth condition on the Ehrling constants) of
Section~\ref{Convergence of spectra} hold. Then, for almost every
$\omega\in\Omega$, the spectrum $\sigma(\mathcal A^\varepsilon(\omega))$
converges to $\sigma(\mathcal A^{\mathrm{hom}})$ in the local Hausdorff
sense as $\varepsilon\to0$. More precisely,
\begin{enumerate}[label=(\alph*)]
  \item for every $\lambda\in\sigma(\mathcal A^{\mathrm{hom}})$, there exist
        $\lambda_\varepsilon\in\sigma(\mathcal A^\varepsilon(\omega))$
        such that $\lambda_\varepsilon\to\lambda$ as $\varepsilon\to0$;
  \item for every sequence $\varepsilon_n\downarrow0$, if
        $\lambda_n\in\sigma(\mathcal A^{\varepsilon_n}(\omega))$ and
        $\lambda_n\to\lambda\in\mathbb R$, then
        $\lambda\in\sigma(\mathcal A^{\mathrm{hom}})$.
\end{enumerate}
\end{theorem}

In particular, Theorem~\ref{thm:hausdorff} is illustrated and illuminated by a number of explicit examples showcased in Section~\ref{examples}. We demonstrate how the stochastic setting brings about novel phenomena when compared to the periodic case, ones which deserve further investigation.  Let us point out that we are able to treat rigorously a stochastic composite with anisotropic partially degenerate inclusions, inspired by the emergence of directional-localisation discussed in~\cite[Section 5]{Smyshlyaev2009} --- see Example~\ref{example8.3}. In the latter example, the coercivity condition does not hold, and thus one has to resort to the full machinery developed in the current paper (cf. the discussion from Section~\ref{Introduction}), whereby the homogenised tensor is defined by~\eqref{hom}.

\section{Homogenisation and limiting operator}
\label{Homogenisation and limiting operator}
The goal of this section is to prove the stochastic two-scale resolvent convergence, namely, Theorem~\ref{MainTheoremHomogenisation}. 

\

For starters, we have the following characterisation of the kernel of the constraint $\overline{\mathsf{C}}_1 e_\omega$ on $\mathbf{H}^1(\Omega)$.

\begin{proposition}\label{characterisationofVproposition}
	Every $\overline{\mathbf{f}}\in \mathbf{H}^1(\Omega)$ such that $\overline{\mathsf{C}}_1 e_\omega(\overline{\mathbf{f}})=0$ a.s.\ in $\Omega$ decomposes uniquely as $\overline{\mathbf{f}}=c+\overline{\mathbf{w}}$ with $c\in\mathbb{R}^d$ and $\overline{\mathbf{w}}\in\mathbf{V}(\Omega)$. Equivalently,
	\begin{equation}\label{charcterizationofV}
	\left\{ \overline{\mathbf{f}}\in \mathbf{H}^1(\Omega) \mid \overline{\mathsf{C}}_1 e_\omega(\overline{\mathbf{f}})=0 \;\;\text{a.s.\ in}\;\Omega \right\}= \mathbb{R}^d\oplus\mathbf{V}(\Omega)\,.
	\end{equation}
\end{proposition}
\begin{proof}
	Let $\overline{\mathbf{f}}\in \mathbf{H}^1(\Omega)$ satisfy $\overline{\mathsf{C}}_1 e_\omega(\overline{\mathbf{f}})=0$ a.s.\ in $\Omega$. By the ellipticity of $\mathsf{C}_1$, the stationary extension $\mathbf{f}$ satisfies
	\begin{equation}\label{charcterizationofVeq}
		e_x(\mathbf{f})(x,\omega)=0\quad \text{in}\quad[\mathbf{L}^2_{\mathrm{loc}}(\mathbb R^d\setminus\widetilde\omega)]^d,\qquad\mathsf{C}_1 e_x(\mathbf{f})(x,\omega)=0\quad \text{in}\quad[\mathbf{L}^2_{\mathrm{loc}}(\widetilde\omega)]^d.
	\end{equation}
	The interior of $\mathbb R^d\setminus\widetilde\omega$ is open and connected by Assumption~\ref{assumption1}, so the first relation and Theorem~\ref{Korn1} entail that for $P$-almost every $\omega \in \Omega$ there exist a constant $c_\omega\in\mathbb{R}^d$ and an antisymmetric matrix $A_\omega$ such that
    \begin{equation}
        \mathbf{f}(x,\omega)=A_\omega x+c_\omega\qquad\text{for almost every }x\in\mathbb R^d\setminus\widetilde\omega\,.
    \end{equation}
    By ergodicity and stationarity, we necessarily have $A_\omega=0$ and $
c_\omega=\frac{\mathbb E[\mathbf1_{\mathcal O^c}\overline{\mathbf f}]}{P(\mathcal O^c)}$.
  Thus the constant $c_\omega$ does not depend on $\omega$ almost surely, and we can write
  \begin{equation}\label{characterisationVequation4.5}
       \mathbf{f}(x,\omega)=c\qquad\text{for almost every }x\in\mathbb R^d\setminus\widetilde\omega,
  \end{equation}
  where $c\in \mathbb{R}^d$.
 Equations \eqref{charcterizationofVeq} and \eqref{characterisationVequation4.5} imply that
    \begin{equation}
		\mathbf{f}(x,\omega)-c=\mathds{1}_{\widetilde\omega}(x)(\mathbf{f}(x,\omega)-c)\qquad\text{for almost every }x\in\mathbb R^d\,.
	\end{equation}
	 As a consequence, $\overline{\mathbf{w}}\coloneqq \overline{\mathbf{f}} -c$ is a function in $\mathbf{H}^1_{0}(\Omega)$ (recall~\eqref{markedspaces0}) and the second identity in \eqref{charcterizationofVeq} implies that $\mathsf{C}_1 e_x(\mathbf{w})(x,\omega)=0$ for almost every $x\in\widetilde\omega$, so that $\overline{\mathbf{w}}$ lies in the kernel of $\overline{\mathsf{C}}_1 e_\omega$. Moreover, since $\overline{\mathbf{f}}\in\mathbf{H}^1(\Omega)$ and $\mathbf{w}(x,\omega)=0$ for almost every $x\in\mathbb R^d\setminus\widetilde\omega$, we have that $\overline{\mathbf{w}}\in \mathbf{H}^1_0(\Omega)$, and we can write $\overline{\mathbf{f}}=c+\overline{\mathbf{w}}$, with $c\in \mathbb{R}^d$,
    and hence $\overline{\mathbf{w}}\in \mathbf{V}(\Omega)$.
\end{proof}

\begin{proposition}\label{homogenisationproposition}
	Let us fix $\omega_0 \in \Omega$, $\lambda<0$, and let $\{\mathbf{f}^\epsilon\}\subset \mathbf{L}^2(S)$ be a bounded sequence. Suppose $\mathbf{f}^\epsilon \overset{2}{\rightharpoonup} \overline{\mathbf{f}}$. Let $\mathbf{u}^\epsilon$ bee the solution to the resolvent problem
	\begin{equation}\label{epsresolvent problems2}
		\mathcal{A}^\epsilon (\omega_0)\mathbf{u}^\epsilon-\lambda\mathbf{u}^\epsilon=\mathbf{f}^\epsilon\,.
	\end{equation}
Then there exist  $\mathbf{u}\in\mathbf{L}^2(S)$, $\overline{\mathbf{v}}\in L^2(S;\mathbf{V}(\Omega))$ and $\overline{\boldsymbol p}\in L^2(S;\mathbf W)$ such that
	\begin{equation}
		\mathbf{u}^\epsilon \overset{2}{\rightharpoonup} \mathbf{u}(x)+\overline{\mathbf{v}}(x,\omega)\label{convergenceofu},
        	\end{equation}
            	\begin{equation}
		(\mathsf{C}_1^\epsilon)^{1/2}\nabla_x \mathbf{u}^\epsilon \overset{2}{\rightharpoonup} \boldsymbol{\overline{p}}\label{convergenceofCgradient},
        	\end{equation}
            	\begin{equation}
		\epsilon \nabla_x \mathbf{u}^\epsilon \overset{2}{\rightharpoonup} \nabla_\omega\overline{\mathbf{v}}\label{convergenceofgradientepsilon}.
	\end{equation}
\end{proposition}
\begin{proof}
	Since $\{\mathbf{f}^\epsilon\}$ is bounded, it follows from~\eqref{differential problem} that
	\begin{equation}\label{homogenisationbound}
		\lvert \lvert\mathbf{u}^\epsilon \rvert\rvert_{\mathbf{L}^2(S)} +\lvert \lvert\left (\mathsf{C}_1^{\epsilon}\right)^{1/2}\nabla_x \mathbf{u}^\epsilon \rvert\rvert_{\left[\mathbf{L}^2(S)\right]^d} +\epsilon\lvert \lvert \left(\mathsf{C}_0^\epsilon\right)^{1/2} \nabla_x \mathbf{u}^\epsilon\rvert\rvert_{\left[\mathbf{L}^2(S)\right]^d} \leq C\,.
	\end{equation}
	{By~\eqref{rescaledtensors} and~\eqref{ellipticity_inclusion}, we have that $\mathsf C_1^\epsilon+\epsilon^2\mathsf C_0^\epsilon\geq\alpha\epsilon^2\mathbb I_{\mathrm{sym}}$ in $S$. Since $\mathbf u^\epsilon\in\mathbf H^1_0(S)$, Korn's inequality (Theorem~\ref{Korn}) and~\eqref{homogenisationbound} give}
	\begin{equation}\label{gradientbound}
		{\epsilon\|\nabla_x\mathbf u^\epsilon\|_{[\mathbf L^2(S)]^d}\leq\sqrt{2}\,\epsilon\|e_x(\mathbf u^\epsilon)\|_{[\mathbf L^2(S)]^d}\leq\sqrt{\frac{2}{\alpha}}\,B^\epsilon(\mathbf u^\epsilon,\mathbf u^\epsilon)^{1/2}\leq C,}
	\end{equation}
    where $\alpha$ is the ellipticity constant of $\mathsf{C}_0+\mathsf{C}_1 $, and therefore $\alpha$ and $C$ do not depend on $\epsilon$. Equation \eqref{homogenisationbound} and the bound \eqref{gradientbound} enable us to apply Proposition \ref{propertiestwoscaleconvergence}, which entails that there exist $\overline{\mathbf{u}}^0\in L^2(S;\mathbf H^1(\Omega))$ and $\overline{\boldsymbol p}\in L^2(S;[\mathbf L^2(\Omega)]^d)$ such that one has $\mathbf{u}^\epsilon \overset{2}{\rightharpoonup} \overline{\boldsymbol{u}}^0$, $(\mathsf{C}_1^\epsilon)^{1/2}\nabla_x \mathbf{u}^\epsilon \overset{2}{\rightharpoonup} \boldsymbol{\overline{p}}$, and $\epsilon \nabla_x \mathbf{u}^\epsilon \overset{2}{\rightharpoonup} \nabla_\omega\overline{\boldsymbol{u}}^0$. Let us show that $\overline{\mathbf{p}} \in L^2(S;\mathbf W)$. We test \eqref{differential problem} with $\epsilon\varphi(x)\boldsymbol{\psi}(x/\epsilon,\omega_0)$, where $\varphi \in C^\infty_0(S), \boldsymbol{\overline{\psi}}\in\mathcal D_\infty^d$, $\omega_0\in \Omega_1$ (recall Lemma~\ref{ergodicset}) to obtain
	\begin{equation}\label{homoenizatontesting1}
		\begin{split}
			&\int_{S} \left (\mathsf{C}_1(x/\epsilon,\omega_0)+\epsilon^2\mathsf{C}_0(x/\epsilon,\omega_0)\right) \nabla_x \mathbf{u}^\epsilon(x): \nabla_x\left(\epsilon\varphi(x)\boldsymbol{\psi}(x/\epsilon,\omega_0)\right)\,\mathrm{d}x\\
			&-\lambda  \int_{S}\mathbf{u}^\epsilon(x)\cdot\epsilon\varphi(x)\boldsymbol{\psi}(x/\epsilon,\omega_0)\,\mathrm{d}x=\int_{S} \mathbf{f}^\epsilon(x)\cdot \epsilon\varphi(x)\boldsymbol{\psi}(x/\epsilon,\omega_0)\,\mathrm{d}x.
		\end{split}
	\end{equation}
	Equation \eqref{homogenisationbound}, together with Hölder's inequality and the fact that $\overline{\mathsf{C}_0}\in L^\infty(\Omega,\mathbb{R}^{d^4})$, then implies
	\begin{multline}\label{2termtesting}
			 \int_{S} \epsilon^2 \left\lvert \mathsf{C}_0(x/\epsilon,\omega_0) \nabla_x \mathbf{u}^\epsilon(x): \nabla_x\left(\epsilon\varphi(x)\boldsymbol{\psi}(x/\epsilon,\omega_0)\right)\right\rvert\,\mathrm{d}x\\
			{\leq \epsilon C\left\|\nabla_x\left(\epsilon\varphi(x)\boldsymbol\psi(x/\epsilon,\omega_0)\right)\right\|_{[\mathbf L^2(S)]^d}\leq\epsilon C'}
	\end{multline}
	for some positive constant $C'$. Since $\{\mathbf{f}^\epsilon\}$ and $\{\mathbf{u}^\epsilon\}$ are bounded sequences, we have
	\begin{equation}\label{3termtesting}
		\begin{split}
			&\int_{S}\left \lvert \lambda \mathbf{u}^\epsilon(x)\cdot\epsilon\varphi(x)\boldsymbol{\psi}(x/\epsilon,\omega_0)\right \rvert\,\mathrm{d}x \leq \, \epsilon C\\
			&\int_{S}\left \lvert\mathbf{f}^\epsilon(x)\cdot\epsilon\varphi(x)\boldsymbol{\psi}(x/\epsilon,\omega_0)\right \rvert\,\mathrm{d}x\leq \epsilon\, C.
		\end{split}
	\end{equation}
	Furthermore, by \eqref{homogenisationbound} one has $\|\left (\mathsf{C}_1^{\epsilon}\right)^{1/2}\nabla_x \mathbf{u}^\epsilon \|_{[\mathbf{L}^2(S)]^d}\leq C$, and therefore
	\begin{equation}\label{1termtesting}
		\begin{split}
			&\int_{S} \left \rvert\mathsf{C}_1(x/\epsilon,\omega_0) \nabla_x \mathbf{u}^\epsilon(x):\epsilon\bigl(\boldsymbol{\psi}(x/\epsilon,\omega_0)\otimes\nabla_x\varphi(x)\bigr)\right \rvert\,\mathrm{d}x\\
			&\leq \epsilon \,C  \|\boldsymbol{\psi}(x/\epsilon,\omega_0)\otimes\nabla_x\varphi(x) \|_{[\mathbf{L}^2(S)]^d} \leq \epsilon C.
		\end{split}
	\end{equation}
Hence, on account of \eqref{2termtesting}--\eqref{1termtesting}, letting $\epsilon \to 0$, the only non-vanishing term in \eqref{homoenizatontesting1} is
	\begin{multline}
			\int_{S} \left (\mathsf{C}_1(x/\epsilon,\omega_0)\right) \nabla_x \mathbf{u}^\epsilon(x)\cdot \epsilon\varphi(x)\nabla_x \left(\boldsymbol{\psi}(x/\epsilon,\omega_0)\right)\,\mathrm{d}x=\\
			\int_{S} \left (\mathsf{C}_1(x/\epsilon,\omega_0)\right) \nabla_x \mathbf{u}^\epsilon(x): \varphi(x) \left(\nabla_y\boldsymbol{\psi}\right)(x/\epsilon,\omega_0)\,\mathrm{d}x,
	\end{multline}
	and using Proposition \ref{propertiestwoscaleconvergence} and the definition of two-scale convergence we obtain
\begin{multline}
			\lim_{\epsilon\to 0}\int_{S} \left (\mathsf{C}_1(x/\epsilon,\omega_0)\right) \nabla_x \mathbf{u}^\epsilon(x): \varphi(x) \left(\nabla_y\boldsymbol{\psi}\right)(x/\epsilon,\omega_0)\,\mathrm{d}x=\\
			\mathbb{E}\left [\int_{S} \overline{\boldsymbol{p}}(x,\omega) : \overline{\mathsf{C}}_1^{1/2} (\omega) \varphi(x) \nabla_\omega\overline{\boldsymbol{\psi}}(\omega)\,\mathrm{d}x\right ]=0,
	\end{multline}
	where the last equality is obtained by passing to the limit in~\eqref{homoenizatontesting1}. Using the $\mathbf H^1(\Omega)$-density of $\mathcal D_\infty^d$ from Lemma~\ref{lem:admissible} and Fubini\textquotesingle s theorem, we obtain that $\overline{\boldsymbol{p}}(x,\cdot)\in \mathbf{W}$, for almost every $x\in S$.
    
    Next, we prove that $\overline{\mathbf u}^0\in L^2(S;\mathbb R^d\oplus\mathbf V(\Omega))$ by identifying the kernel of the stochastic constraint. For $\varphi\in C^\infty_0(S)$ and $\overline{\boldsymbol\Xi}\in\mathcal D_\infty^{d\times d}$, we have
\begin{multline}\label{uinV}
			\int_{S} \mathbb{E}\left [\varphi (x)\overline{\boldsymbol{\Xi}}(\omega) :\overline{\mathsf{C}}_1^{1/2}(\omega)\nabla_\omega \overline{\mathbf{u}}^0(x,\omega) \right]\,\mathrm{d}x=\\
			\lim_{\epsilon\to 0} \int_{S} \varphi(x) \boldsymbol{\Xi}(x/\epsilon,\omega_0) : (\mathsf{C}_1^{\epsilon})^{1/2} (x,\omega_0) \epsilon \nabla_x\mathbf{u}^\epsilon(x)  \,\mathrm{d}x.
	\end{multline}
	This follows from
Proposition~\ref{propertiestwoscaleconvergence}
\textup{(d)} and \textup{(e)}, since the coordinates of
$\overline{\mathsf C}_1^{1/2}\overline{\boldsymbol\Xi}$
belong to $\mathcal D$ by the convention of
Remark~\ref{rem:omega0convention}.
Remark~\ref{rem:boundarylayer} identifies the coefficients
with their stationary expressions on
$\operatorname{supp}\varphi$ for sufficiently small
$\epsilon$. The estimate~\eqref{homogenisationbound} and Hölder's inequality imply
	\begin{equation}
			\int_{S} \left \lvert \varphi(x) \boldsymbol{\Xi}(x/\epsilon,\omega_0) : \left (\mathsf{C}_1^{\epsilon }\right)^{1/2}(x,\omega_0) \epsilon \nabla_x\mathbf{u}^\epsilon(x)  \right \rvert\,\mathrm{d}x
			\leq \epsilon\, C \| \varphi(x) \boldsymbol{\Xi}(x/\epsilon,\omega_0)\|_{[\mathbf{L}^2(S)]^d}\leq \epsilon\, C.     
	\end{equation}
	Therefore, 
	\begin{equation}
		\lim_{\epsilon\to 0} \int_{S} \varphi(x) \boldsymbol{\Xi}(x/\epsilon,\omega_0) : (\mathsf{C}_1^{\epsilon})^{1/2} \epsilon \nabla_x\mathbf{u}^\epsilon(x)  \,\mathrm{d}x=0,
	\end{equation}
	Together with~\eqref{uinV}, this proves the vanishing
of the limiting pairing for every
$\varphi\in C_c^\infty(S)$ and
$\overline{\boldsymbol\Xi}
 \in\mathcal D_\infty^{d\times d}$.
Since $\mathcal D_\infty^{d\times d}$ is dense in
$[\mathbf L^2(\Omega)]^d$, continuity gives
$\overline{\mathsf C}_1^{1/2}
 \nabla_\omega\overline{\mathbf u}^0=0$
almost everywhere in $S\times\Omega$.
	Therefore,
	\begin{equation}
		\overline{\mathsf C}_1(\omega)\nabla_\omega \overline{\mathbf u}^0(x,\omega)=0\qquad\text{a.s. in}\ S\times\Omega.
	\end{equation}
Thus $\overline{\mathbf u}^0(x,\cdot)$ belongs to the kernel of $\overline{\mathsf C}_1 e_\omega$ in $\mathbf H^1(\Omega)$ for a.e.\ $x\in S$. By~\eqref{charcterizationofV} the latter decomposes as $\mathbb R^d\oplus\mathbf V(\Omega)$, so $\overline{\mathbf{u}}^0=\mathbf{u}+\overline{\mathbf{v}}$, with $\mathbf{u}\in \mathbf{L}^2(S)$ being the macroscopic ($\mathbb{R}^d$) part and $\overline{\mathbf{v}}\in L^2(S, \mathbf{V}(\Omega))$.\\

\noindent It remains to show that $\mathbf{u}\in \mathbf{H}^1_0(S)$. Extend $\mathbf{u}^\epsilon$ by zero outside $S$ and fill only the complete inclusions in $S$. Consider the functions $\widetilde{\mathbf{u}}^\epsilon \in\mathbf{H}^1_0(S)$ obtained by extending $ \mathbf{u}^\epsilon \mid_{	\mathcal{M}^\epsilon(\omega_0)}$ inside the inclusions via Proposition \ref{extensionoperator}. By the coercivity of the tensor $\mathsf{C}_1^{\epsilon}$ on $\mathcal{M}^\epsilon(\omega_0)$, we have
\begin{equation}
   \|e_x(\boldsymbol{u}^\epsilon)\|_{[\mathbf{L}^2(\mathcal{M}^\epsilon(\omega_0))]^d}\leq \frac{1}{\sqrt\alpha} \lvert\lvert\left (\mathsf{C}_1^{\epsilon}\right)^{1/2}\nabla_x \mathbf{u}^\epsilon \rvert\rvert_{\left[\mathbf{L}^2(\mathcal{M}^\epsilon(\omega_0))\right]^d} \leq \frac{C}{\sqrt\alpha} ,
   \end{equation}
where the second bound in the RHS comes from \eqref{homogenisationbound}. The symmetric-gradient bound~\eqref{extensionbound3} is invariant under the rescaling $x\mapsto\epsilon x$ (Remark~\ref{rem:extensionscaling}); summing over the rescaled inclusions contained in $S$, whose collars are disjoint by~\eqref{collar}, gives $\|e_x(\widetilde{\mathbf{u}}^\epsilon)\|_{[\mathbf{L}^2(S)]^d}\leq C\|e_x(\mathbf{u}^\epsilon)\|_{[\mathbf{L}^2(\mathcal{M}^\epsilon(\omega_0))]^d}\leq C$. Since $\widetilde{\mathbf{u}}^\epsilon\in\mathbf{H}^1_0(S)$, Korn's inequality (Theorem~\ref{Korn}, with constant $2$) followed by the Poincar\'e inequality on the fixed domain $S$ yields the bound
\begin{equation}
    \lvert \lvert\widetilde{\mathbf{u}}^\epsilon \rvert\rvert_{\mathbf{H}^1_0(S)}  \leq C.
\end{equation}
In view of Proposition~\ref{propertiestwoscaleconvergence}, there exists a function $\tilde{\mathbf{u}}\in \mathbf{H}^1_0(S)$ such that $\widetilde{\mathbf{u}}^\epsilon \overset{2}{\rightharpoonup} \tilde{\mathbf{u}}$, up to a subsequence. Testing with $\overline{\psi}(\omega) = \overline{\mathds{1}}_{\mathcal{O}^c}(\omega)$, where $\mathcal{O}^c = \{\omega \in \Omega \mid 0 \notin \omega\}$, for every $\boldsymbol{\varphi} \in \boldsymbol{C}^\infty_0(S)$ we obtain
\begin{multline}
\lim_{\epsilon\to 0}\int_{S}\mathbf{u}^\epsilon(x) \cdot \boldsymbol{\varphi}(x)\mathds{1}_{\mathcal{O}^c}(x/\epsilon,\omega_0)=\mathbb{E}\left[ \int_{S} \overline{\mathbf{u}}^0(x,\omega)\cdot\boldsymbol{\varphi}(x)\overline{\mathds{1}}_{\mathcal{O}^c}(\omega)\,\mathrm{d}x \right]=\\
   \mathbb{E}\left[ \int_{S} \left(\mathbf{u}+\overline{\mathbf{v}}\right)\cdot\boldsymbol{\varphi} (x)\overline{\mathds{1}}_{\mathcal{O}^c}(\omega)\,dx \right]= \int_{S} \mathbf{u}(x)\cdot\boldsymbol{\varphi} (x)\mathbb{E}\left[\overline{\mathds{1}}_{\mathcal{O}^c}(\omega)\right]\,\mathrm{d}x ,
\end{multline}
where the last equality uses that $\overline{\mathbf{v}} \in L^2(S, \mathbf{H}^1_0(\Omega))$ vanishes in $\mathcal{O}^c$. Since $\widetilde{\mathbf{u}}^\epsilon$ coincides with $\mathbf{u}^\epsilon$ on the matrix $\mathcal{M}^\epsilon(\omega_0)$, the LHS equals 
\begin{equation}
    \lim_{\epsilon\to 0}\int_{S}\tilde{\mathbf{u}}^\epsilon \cdot \boldsymbol{\varphi}(x)\mathds{1}_{\mathcal{O}^c}(x/\epsilon,\omega_0)=\mathbb{E}[\overline{\mathds{1}}_{\mathcal{O}^c}]\int_S \tilde{\mathbf{u}}(x)\cdot\boldsymbol{\varphi}(x)\,\mathrm{d}x\,.
\end{equation}
As a consequence, it holds that
\begin{equation}
    \int_S (\tilde{\mathbf{u}}(x)-\mathbf{u}(x))\cdot\boldsymbol{\varphi}(x)\,\mathrm{d}x=0.
\end{equation}
As $\boldsymbol{\varphi}$ is an arbitrary function in $\boldsymbol{C}^\infty_0(S)$, which is a dense subspace in $\mathbf{H}^1_0(S)$, we conclude that $\widetilde{\mathbf{u}}(x)=\mathbf{u}(x)$ for almost every $x\in S$.
\end{proof}

Before addressing the proof of Theorem \ref{MainTheoremHomogenisation}, we need to derive a few auxiliary technical results.

\begin{lemma}\label{lem:4.2}
  Let $\mathbf{u}\in \mathbf{L}^2(S)$ and let $\overline{\mathbf{v}}\in \mathbf{L}^2(S\times\Omega)$, with $\overline{\mathbf v}(x,\omega)=0$ for almost every $(x,\omega)\in S\times\mathcal O^c$. Then there exists a constant $C>0$ such that
    \begin{equation}
        \|\mathbf{u} \|_{\mathbf{L}^2(S)} + \|\overline{\mathbf{v}}\|_{\mathbf{L}^2(S\times\Omega)} \leq C\|\mathbf{u}+\overline{\mathbf{v}}  \|_{\mathbf{L}^2(S\times \Omega)}.
    \end{equation}
\end{lemma}

\begin{proof}
By the Cauchy--Schwarz inequality we have
\begin{multline}
2 \int_{S} \mathbb{E}\left[|\mathbf{u}(x)| \, |\overline{\mathbf{v}}(x,\cdot)| \, \mathrm{d}x \right] = 2 \int_S |\mathbf{u}(x)| \;\mathbb{E}\left[\overline{\mathds{1}}_{\mathcal{O}} |\overline{\mathbf{v}}(x,\cdot)| \, \right]\, \mathrm{d}x \notag \\
\leq \|\mathbf{u}\|_{\mathbf{L}^2(S)}^2 + \left\| \mathbb{E}\left[\overline{\mathds{1}}_{\mathcal{O}} |\overline{\mathbf{v}}(\cdot,\omega)| \,\right] \right\|_{L^2(S)}^2 \leq \|\mathbf{u}\|_{\mathbf{L}^2(S)}^2 + P(\mathcal{O}) \|\overline{\mathbf{v}}\|_{\mathbf{L}^2(S \times \Omega)}^2,
\end{multline}
where $|\cdot|$ denotes the Euclidean norm in $\mathbb{R}^d$. Since $\mathbf{u}(x) \cdot \overline{\mathbf{v}}(x,\omega) \leq |\mathbf{u}(x)|\,|\overline{\mathbf{v}}(x,\omega)|$, we obtain
\begin{equation}\label{eq:17}
\|\mathbf{u} + \overline{\mathbf{v}}\|_{\mathbf{L}^2(S \times \Omega)}^2 \geq \|\mathbf{u}\|_{\mathbf{L}^2(S \times \Omega)}^2 - 2 \int_{S} \mathbb{E}\left[  |\mathbf{u}|\,|\overline{\mathbf{v}}| \right]\, \mathrm{d}x  + \|\overline{\mathbf{v}}\|_{\mathbf{L}^2(S \times \Omega)}^2 \notag 
\geq (1 - P(\mathcal{O})) \|\overline{\mathbf{v}}\|_{\mathbf{L}^2(S \times \Omega)}^2.
\end{equation}
It remains to bound $\|\mathbf{u}\|_{\mathbf{L}^2(S \times \Omega)}$ by $\|\mathbf{u} + \overline{\mathbf{v}}\|_{\mathbf{L}^2(S \times \Omega)}$, which is done by the triangle inequality:
\begin{equation}
\|\mathbf{u}\|_{\mathbf{L}^2(S)}^2 \leq 2\bigl(\|\mathbf{u} + \overline{\mathbf{v}}\|_{\mathbf{L}^2(S\times\Omega)}^2 + \|\overline{\mathbf{v}}\|_{\mathbf{L}^2(S \times \Omega)}^2\bigr) \leq \frac{4}{1 - P(\mathcal{O})} \|\mathbf{u} + \overline{\mathbf{v}}\|_{\mathbf{L}^2(S \times \Omega)}^2. \qedhere
\end{equation}
\end{proof}

\begin{lemma}\label{vanishingcondition}
    Let $\boldsymbol{\overline{\Psi}}(x,\omega)\coloneqq g(x)\overline{\boldsymbol{\psi}}(\omega)$, $g\in C^\infty_0(S)$, $\overline{\boldsymbol{\psi}}\in \mathbf W$ and $\overline{\mathbf{v}}\in L^2(S;\mathbf{V}(\Omega))$. Then we have
    \begin{equation}\label{v sortogonal to W}
        \int_{S}\mathbb{E}\left[ \overline{\mathbf{v}}_\nu (x,\omega) \overline{\mathsf{C}_1}^{1/2}_{\alpha\beta \mu \nu}\partial_{x_\mu}     g\,\overline{\boldsymbol{\psi}}_{\alpha\beta}(\omega)\right]\,\mathrm{d}x=0\,.
    \end{equation}
\end{lemma}

\begin{proof}
It suffices to show that, for almost every $x\in S$ and every $s\in\{1,\ldots,d\}$,
\begin{equation}\label{vanishingpointwise}
	\mathbb{E}\!\left[
		\left(\overline{\mathsf{C}}_1^{1/2}\overline{\boldsymbol{\psi}}\right)_{s\nu}\!(\omega)\,
		\overline{\mathbf{v}}_\nu(x,\omega)
	\right] = 0,
\end{equation}
since $\partial_{x_\mu} g$ comes out of the expectation.

\smallskip
\noindent\textit{Auxiliary function.}
For $\omega\in\mathcal{O}$ let $\omega^{k_0}$ be the unique inclusion containing the origin, and define
\begin{equation}\label{auxfunctionN}
	\overline{N}_s(\omega) \coloneqq
	\overline{\mathds{1}}_{\mathcal{O}}(\omega)\,\bar{F}_s(\omega),
	\qquad
	\bar{F}_s(\omega) \coloneqq
	-\!\inf\!\bigl\{y_s : y\in\omega^{k_0}\bigr\}.
\end{equation}
Since $\omega^k\subset \mathbb{R}^d$ is open, the function $\bar F_s$ coincides, by density of $\mathbb{Q}$ in $\mathbb{R}$, with $-\!\inf\!\bigl\{q_s \in \mathbb{Q} : q\in\omega^{k_0}\bigr\}$ which is a measurable function, as shown in \cite[Section 5]{Cherdantsev25012019}. Assumption~\ref{assumption1} guarantees that $\mathrm{diam}(\omega^k)<\tfrac{1}{2}$, and thus we have $\overline{N}_s\in L^\infty(\Omega)$.
For $h$ sufficiently small that $he_j\in\omega^{k_0}$, the inclusion containing the origin in $T_{he_j}\omega$ is $\omega^{k_0}-he_j$. Hence $\overline N_s(T_{he_j}\omega)=\overline N_s(\omega)+h\delta_{js}$ and
\begin{equation}\label{stochderivN}
  \left.\frac{d}{dh}\overline N_s(T_{he_j}\omega)\right|_{h=0}=\delta_{js},
  \qquad \omega\in\mathcal O.
\end{equation}

\smallskip
\noindent\textit{Test function.}
Since $\overline{\mathbf{v}}\in L^2(S;\mathbf{V}(\Omega))$, Definition~\ref{def:stochastic-constrained-spaces} gives $\overline{\mathbf{v}}(x,\cdot)\in \mathbf{H}^1_0(\Omega)\cap\mathrm{Ker}\,(\overline{\mathsf{C}}_1 e_\omega)$ for a.e.\ $x$.
Fix $x\in S$ such that $\overline{\mathbf v}(x,\cdot)\in\mathbf V(\Omega)$, choose $s\in\{1,\ldots,d\}$, and define
\begin{equation}\label{testfunctionGamma}
	\overline{\Gamma}^{(s)}_\nu(x,\omega) \coloneqq
	\overline{\mathbf{v}}_\nu(x,\omega)\,\overline{N}_s(\omega).
\end{equation}
On each inclusion $\omega^k$, the stationary extension of $\overline N_s$ is the uniformly bounded affine multiplier $y\mapsto y_s-\inf_{z\in\omega^k}z_s$. Multiplication preserves the zero trace of the stationary extension of $\overline{\mathbf v}(x,\cdot)$ on each inclusion (Remark~\ref{rem:component-dirichlet}). The products extend by zero, with their first derivatives locally square integrable in $y$ and $\omega$ by the uniform multiplier bound. Thus $\overline{\Gamma}^{(s)}(x,\cdot)\in\mathbf H^1_0(\Omega)$ by~\eqref{markedsobolev}--\eqref{markedspaces0}. In $\mathcal O$, the product rule and~\eqref{stochderivN} yield
\begin{equation}\label{gradGamma}
	(\nabla_\omega\overline{\Gamma}^{(s)})_{\nu\alpha}
	= (\partial_\alpha^\omega\overline{\mathbf{v}}_\nu)\,\overline{N}_s
	  + \overline{\mathbf{v}}_\nu\,\delta_{\alpha s},
\end{equation}
whereas in $\mathcal{O}^c$ both sides vanish.
Acting with $\overline{\mathsf{C}}_1^{1/2}$ we get
\begin{equation}\label{C12gradGamma}
	\left(\overline{\mathsf{C}}_1^{1/2}\nabla_\omega\overline{\Gamma}^{(s)}\right)_{\mu\nu}
	= \underbrace{
		(\overline{\mathsf{C}}_1^{1/2})_{\mu\nu\alpha\beta}\,
		(\partial_\beta^\omega\overline{\mathbf{v}}_\alpha)\,\overline{N}_s
	}_{=\,0}
	+ (\overline{\mathsf{C}}_1^{1/2})_{\mu\nu\alpha s}\,
	  \overline{\mathbf{v}}_\alpha.
\end{equation}
The first term vanishes because $\overline{\mathbf{v}}(x,\cdot)\in\mathrm{Ker}\,(\overline{\mathsf{C}}_1 e_\omega)$
implies $\overline{\mathsf{C}}_1^{1/2}\nabla_\omega\overline{\mathbf{v}}=0$
(as $\overline{\mathsf{C}}_1 e_\omega(\overline{\mathbf{v}})=0$ and $\overline{\mathsf{C}}_1^{1/2}$ is positive semi-definite, $|\overline{\mathsf{C}}_1^{1/2} e_\omega(\overline{\mathbf{v}})|^2 = \overline{\mathsf{C}}_1 e_\omega(\overline{\mathbf{v}}):e_\omega(\overline{\mathbf{v}})=0$).

\smallskip
\noindent\textit{Conclusion.}
Since $\overline{\boldsymbol{\psi}}\in\mathbf{W}$ and $\overline{\Gamma}^{(s)}\in\mathbf{H}^1(\Omega)$, 
\eqref{wspace} gives
\begin{equation}\label{Wcondapplied}
	0 = \mathbb{E}\!\left[
		\overline{\mathsf{C}}_1^{1/2}\overline{\boldsymbol{\psi}}
		: \nabla_\omega\overline{\Gamma}^{(s)}
	\right]
	= \mathbb{E}\!\left[
		\overline{\boldsymbol{\psi}}
		: \overline{\mathsf{C}}_1^{1/2}\nabla_\omega\overline{\Gamma}^{(s)}
	\right]
	= \mathbb{E}\!\left[
		(\overline{\mathsf{C}}_1^{1/2}\overline{\boldsymbol{\psi}})_{s\nu}\,
		\overline{\mathbf{v}}_\nu(x,\omega)
	\right],
\end{equation}
where the second equality relies on the symmetry of $\overline{\mathsf{C}}^{1/2}_{1\;\mu\nu\alpha\beta}$ and the third follows from~\eqref{C12gradGamma}. Since $x$ and $s$ are arbitrary, we arrive at \eqref{vanishingpointwise}.
\end{proof}

\begin{proposition}\label{Relationflowsfunctions}
	Let $\mathbf{u}$ and $\boldsymbol{\overline{p}}$ be as in \eqref{convergenceofu}, \eqref{convergenceofCgradient}. Then, for all $\boldsymbol{\overline{\Psi}}(x,\omega):= g(x)\boldsymbol{\overline{\psi}}(\omega)$, with $g\in C^\infty_0(S)$ and $\boldsymbol{\overline{\psi}}\in \mathbf{W}$, we have
	\begin{equation}\label{characterisation of xi0}
		\mathbb{E}\left [\int_{S}\boldsymbol{u}_\nu (x) \left(\overline{\mathsf{C}}_1\right)^{1/2}_{\alpha\beta\mu\nu} (\partial_{x_\mu} g)\overline{\boldsymbol{\psi}}_{\alpha\beta}(\omega) \,\mathrm{d}x\right ]= -\mathbb{E}\left [\int_{S}\overline{\boldsymbol{p}} :\overline{\boldsymbol{\Psi}}\,\mathrm{d}x \right ].
	\end{equation}
\end{proposition}
\begin{proof}
	 First take
$\overline{\boldsymbol\psi}\in\mathcal D_{\mathbf W}$,
the countable $[\mathbf L^2(\Omega)]^d$-dense subset
of $\mathbf W$ from Lemma~\ref{lem:admissible}.
Both $\overline{\boldsymbol\psi}$ and
$\overline{\mathsf C}_1^{1/2}\overline{\boldsymbol\psi}$
have coordinates in $\mathcal D$ by
Remark~\ref{rem:omega0convention}, and the latter has
a row-wise solenoidal realisation at $\omega_0$.
Proposition~\ref{homogenisationproposition} and the
definition of stochastic two-scale convergence entail that
	\begin{equation}\label{characterisation of xi1}
		\mathbb{E}\left [\int_{S}\overline{\boldsymbol{p}}(x,\omega) : \overline{\boldsymbol{\Psi}}(x,\omega)\,\mathrm{d}x \right ]= \lim_{\epsilon \to 0} \int_{S}\left(\mathsf{C}_1^{\epsilon\; 1/2}(x,\omega_0)\nabla_x \mathbf{u}^\epsilon (x) \right) : \overline{\boldsymbol{\Psi}}(x,T_{x/\epsilon}\omega_0)\,\mathrm{d}x,
	\end{equation}
	where $\omega_0\in \Omega_1$ is as in Proposition \ref{homogenisationproposition}, see also Lemma \ref{ergodicset}. {Remark~\ref{rem:boundarylayer} identifies $(\mathsf C_1^\epsilon)^{1/2}$ with $\mathsf C_1^{1/2}(\cdot/\epsilon,\omega_0)$ on $\operatorname{supp}g$ for small $\epsilon$. Integration by parts therefore gives}
	\begin{multline}\label{characterisation of xi2}
			\lim_{\epsilon \to 0} \int_{S}\left (\mathsf{C}_1^{1/2}(x/\epsilon,\omega_0)\nabla_x \mathbf{u}^\epsilon (x)\right)\:\overline{\boldsymbol{\Psi}}(x, T_{x/\epsilon}\omega_0) \\= \lim_{\epsilon \to 0} \;\;\underbrace{\int_{S}\nabla_x  \left(g \mathbf{u}^\epsilon\right)(x) :\left(\mathsf{C}_1^{1/2}(x/\epsilon,\omega_0) \overline{\boldsymbol{\psi}}(T_{x/\epsilon}\omega_0)\right)\,dx}_{A}\\
			-\lim_{\epsilon\to0}\int_{S}\left(\mathsf{C}_1^{\epsilon}\right)^{1/2}_{\alpha\beta\mu\nu}(x,\omega_0)(\partial_{x_\mu} g) (x)\mathbf{u}_{\nu}^\epsilon(x) \overline{\boldsymbol{\psi}}_{\alpha\beta}(T_{x/\epsilon}\omega_0)\,dx\\
			=- \mathbb{E}\left [\int_{S}\boldsymbol{u}_\nu (x) \left(\overline{\mathsf{C}}_1\right)^{1/2}_{\alpha\beta\mu\nu} (\partial_{x_\mu} g)(x)\overline{\boldsymbol{\psi}}_{\alpha\beta}(\omega) \,dx\right ],
	\end{multline}
    where the term $A$ vanishes, since \eqref{wspace} implies that $\overline{\mathsf{C}}_1^{1/2}\overline{\boldsymbol{\psi}}\in [\mathbf L^2_{\mathrm{sol}}(\Omega)]^d$, while in the last equality we exploited the convergence of $\mathbf{u}^\epsilon \overset{2}{\rightharpoonup} \mathbf{u}+\overline{\mathbf{v}}$, together with Lemma \ref{vanishingcondition}. Combining \eqref{characterisation of xi1} and \eqref{characterisation of xi2}, we arrive at \eqref{characterisation of xi0} for our family of test functions; by continuity the result extents to all $\overline{\boldsymbol\psi}\in\mathbf W$.
\end{proof}

\begin{corollary}\label{corollaryonfluxes}
	Let $\boldsymbol{\overline{p}} \in L^2(S, \mathbf{W})$ and $\mathbf{u} \in \mathbf{H}^1_0(S)$ be the two-scale limits from Proposition~\ref{homogenisationproposition}. Then the following holds.
	\begin{enumerate}[label=(\roman*)]
		\item For almost every $(x,\omega) \in S\times \Omega$,
		\begin{equation}\label{ansatz}
			\boldsymbol{\overline{p}}(x,\omega) = P_{\mathbf{W}}\!\left(\overline{\mathsf{C}}_1^{1/2}(\omega)\,\nabla_x\mathbf{u}(x)\right),
		\end{equation}
		where $P_{\mathbf{W}}$ denotes the orthogonal projection onto $\mathbf{W}$ in $\left[\mathbf{L}^2(\Omega)\right]^d$.
		\item For all $\boldsymbol{\varphi} \in \mathbf{H}^1_0(S)$,
		\begin{equation}\label{ansatzdetail}
			\int_S \mathbb{E}\!\left[\boldsymbol{\overline{p}} : \overline{\mathsf{C}}_1^{1/2}\nabla_x\boldsymbol{\varphi}\right]\mathrm{d}x = \int_S \mathsf{C}^{\mathrm{hom}}\nabla_x\mathbf{u}: \nabla_x\boldsymbol{\varphi}\,\mathrm{d}x\,,
		\end{equation}
        where $\mathsf{C}^{\mathrm{hom}}$ is given by~\eqref{hom}.
	\end{enumerate}
\end{corollary}

\begin{proof}
	\emph{(i).}\;
	We apply Fubini's theorem to~\eqref{characterisation of xi0} exchanging the order of integration in the LHS:
\begin{equation}\label{compatibility_proof1}
		\int_S \mathbb{E}\!\left[\boldsymbol{u}_\nu (x) \overline{\mathsf{C}}^{1/2}_{1\;\alpha\beta\mu\nu} (\partial_{x_\mu} g)(x)\overline{\boldsymbol{\psi}}_{\alpha\beta}(\omega)\right]\,\mathrm{d}x = \int_S \boldsymbol{u}_\nu (x) (\partial_{x_\mu} g)\;\mathbb{E}\!\left[\overline{\mathsf{C}}^{1/2}_{1\;\alpha\beta\mu\nu} (\omega)\overline{\boldsymbol{\psi}}_{\alpha\beta}(\omega)\right]\,\mathrm{d}x.
	\end{equation}
        Since $\mathbf{u}\in \mathbf{H}^1_0(S)$ and $g\in C^\infty_0(S)$, we can integrate by parts in the LHS with respect to $x$, obtaining
        \begin{equation}\label{compatibility_proof2}
		\mathbb{E}\!\left[\int_S\left( \overline{\mathsf{C}}_1^{1/2}(\omega) \nabla_x\mathbf{u}(x)-\boldsymbol{\overline{p}}\right):\boldsymbol{\overline{\Psi}}(x,\omega)\,\mathrm{d}x\right] =0\,.
	\end{equation}
    Since $g \in C^\infty_0(S)$ and $\boldsymbol{\overline{\psi}} \in \mathbf{W}$ are arbitrary, their tensor products span a dense subspace of $L^2(S,\mathbf{W})$. Together with $\boldsymbol{\overline{p}}\in L^2(S,\mathbf{W})$, \eqref{compatibility_proof2} therefore gives~\eqref{ansatz}.

	\smallskip
	\emph{(ii).}\;
 By Theorem~\ref{thm:homtensor_projection} and polarisation,
   \begin{equation}\label{projformula}
		\mathsf{C}^{\mathrm{hom}}\xi:\zeta =\mathbb{E}\!\left[P_{\mathbf{W}}\!\left(\overline{\mathsf{C}}_1^{1/2}\xi\right) : P_{\mathbf{W}}\!\left(\overline{\mathsf{C}}_1^{1/2}\zeta\right)\right]
	\end{equation}
    for every $\xi,\zeta\in \mathbb{R}^{d^2}$.

	Since $P_{\mathbf{W}}$ is an orthogonal projection, by~\eqref{ansatz} and~\eqref{projformula} it follows that
	\begin{equation}
    \mathbb{E}\!\left[\boldsymbol{\overline{p}} : \overline{\mathsf{C}}_1^{1/2}\nabla_x\boldsymbol{\varphi}\right] = \mathbb{E}\!\left[P_{\mathbf{W}}\!\left(\overline{\mathsf{C}}_1^{1/2}\nabla_x \mathbf{u}\right) : P_{\mathbf{W}}\!\left(\overline{\mathsf{C}}_1^{1/2}\nabla_x\boldsymbol{\varphi}\right)\right] = \mathsf{C}^{\mathrm{hom}}\nabla_x\mathbf{u} : \nabla_x\boldsymbol{\varphi}.
	\end{equation}
	Integration over $S$ gives~\eqref{ansatzdetail}.
\end{proof}

We are now in a position to prove our main theorem.

\begin{proof}[Proof of Theorem \ref{MainTheoremHomogenisation}]
Corollary~\ref{corollaryonfluxes} characterises the flux as $\boldsymbol{\overline{p}} = P_{\mathbf{W}}(\overline{\mathsf{C}}_1^{1/2}\nabla_x\mathbf{u})$.
We derive the homogenised system by passing to the limit in the weak formulation~\eqref{differential problem} with two classes of test functions: a macroscopic test function (Step~1) and a two-scale oscillating test function (Step~2). Uniqueness will then be established in Step~3.

\noindent\textbf{Step 1: Macroscopic equation.}
Let us test~\eqref{eq:resolvent_problem} with $\boldsymbol\varphi\in\mathbf C_c^\infty(S)$ and pass to the limit term by term.

\emph{$\mathsf{C}_1$-term.}
By the symmetry of $\mathsf{C}_1$, we have
\begin{equation}\label{macro:C1split}
	\int_{S}\mathsf{C}_1^\epsilon\nabla_x\mathbf{u}^\epsilon:\nabla_x\boldsymbol{\varphi}\,\mathrm{d}x
=\int_{S}\left(\mathsf{C}_1^\epsilon\right)^{1/2}\nabla_x\mathbf{u}^\epsilon:\left(\mathsf{C}_1^\epsilon\right)^{1/2}\nabla_x\boldsymbol{\varphi}\,\mathrm{d}x
\end{equation}
and, in view of~\eqref{convergenceofCgradient}, $(\mathsf{C}_1^\epsilon)^{1/2}\nabla_x\mathbf{u}^\epsilon\overset{2}{\rightharpoonup}\boldsymbol{\overline{p}}$. The tensor $(\mathsf C_1^\epsilon)^{1/2}$ differs from the stationary field $\mathsf C_1^{1/2}(x/\epsilon,\omega_0)$ on the inclusions close to the boundary. By Remark~\ref{rem:boundarylayer}, the products of the two with $\nabla_x\boldsymbol\varphi$ coincide for sufficiently small $\epsilon$. Proposition~\ref{propertiestwoscaleconvergence}\textup{(e)} then gives strong two-scale convergence to $\overline{\mathsf C}_1^{1/2}\nabla_x\boldsymbol\varphi$. Thus, passing to the two-scale limit in~\eqref{macro:C1split} and using Corollary~\ref{corollaryonfluxes} we obtain
\begin{equation}\label{macro:C1limit}
	\lim_{\epsilon\to 0}\int_{S}\mathsf{C}_1^\epsilon\nabla_x\mathbf{u}^\epsilon:\nabla_x\boldsymbol{\varphi}\,\mathrm{d}x
=\int_{S}\mathbb{E}\!\left[\boldsymbol{\overline{p}}:\overline{\mathsf{C}}_1^{1/2}\nabla_x\boldsymbol{\varphi}\right]\mathrm{d}x=\int_{S}\mathsf{C}^{\mathrm{hom}}\nabla_x\mathbf{u}:\nabla_x\boldsymbol{\varphi}\,\mathrm{d}x.
\end{equation}

\emph{$\epsilon^2\mathsf{C}_0$-term.}
By Cauchy--Schwarz and the energy bound~\eqref{homogenisationbound}, we get
\begin{equation}\label{macro:C0vanish}
	\left\lvert\epsilon^2\!\int_{S}\mathsf{C}_0^\epsilon\nabla_x\mathbf{u}^\epsilon:\nabla_x\boldsymbol{\varphi}\,\mathrm{d}x\right\rvert
\leq\left\lVert\epsilon\left(\mathsf{C}_0^\epsilon\right)^{1/2}\nabla_x\mathbf{u}^\epsilon\right\rVert_{[\mathbf{L}^2(S)]^d}
\cdot\epsilon\left\lVert\left(\mathsf{C}_0^\epsilon\right)^{1/2}\nabla_x\boldsymbol{\varphi}\right\rVert_{[\mathbf{L}^2(S)]^d}
	\leq C\epsilon\to 0.
\end{equation}

\emph{Mass and source terms.}
Since $\mathbf{u}^\epsilon\overset{2}{\rightharpoonup}\mathbf{u}+\overline{\mathbf{v}}$ and $\boldsymbol{\varphi}$ is deterministic, two-scale convergence gives $\int_{S}\mathbf{u}^\epsilon\cdot\boldsymbol{\varphi}\,\mathrm{d}x\to\int_{S}\mathbb{E}[(\mathbf{u}+\overline{\mathbf{v}})\cdot\boldsymbol{\varphi}]\,\mathrm{d}x=\int_{S}\left(\mathbf{u}+\mathbb{E}\left[\overline{\mathbf{v}}\right]\right)\cdot\boldsymbol{\varphi}\,\mathrm{d}x$. Similarly, $\mathbf{f}^\epsilon\overset{2}{\rightharpoonup}\overline{\mathbf{f}}$ yields $\int_{S}\mathbf{f}^\epsilon\cdot\boldsymbol{\varphi}\,\mathrm{d}x\to\int_{S}\mathbb{E}[\overline{\mathbf{f}}]\cdot\boldsymbol{\varphi}\,\mathrm{d}x$.

\emph{Conclusion of Step~1.}
Compounding \eqref{macro:C1limit}, \eqref{macro:C0vanish} and the mass/source limits, we obtain
\begin{equation}\label{macro:result}
	\int_{S}\mathsf{C}^{\mathrm{hom}}\nabla_x\mathbf{u}:\nabla_x\boldsymbol{\varphi}\,\mathrm{d}x
	-\lambda\!\int_{S}\left(\mathbf{u}+\mathbb{E}\left[\overline{\mathbf{v}}\right]\right)\cdot\boldsymbol{\varphi}\,\mathrm{d}x
	=\int_{S}\mathbb{E}\!\left[\overline{\mathbf{f}}\right]\cdot\boldsymbol{\varphi}\,\mathrm{d}x
	\qquad\forall\,\boldsymbol{\varphi}\in\mathbf{C}^\infty_0(S).
\end{equation}
By density and continuity, this identity extends to every $\boldsymbol\varphi\in\mathbf H^1_0(S)$ and gives the weak form of~\eqref{firstlimiteq}.  

\noindent\textbf{Step 2: Microscopic equation.}
Fix $\psi\in C^\infty_0(S)$ and $\overline{\mathbf{w}}\in\mathcal{D}_{\mathbf{V}}$. Let us test~\eqref{differential problem} with
\begin{equation}\label{micro:testfunction}
	\boldsymbol{\Psi}^\epsilon(x)\coloneqq\psi(x)\,\mathbf{w}(x/\epsilon,\omega_0),
\end{equation}
where $\mathbf{w}$ denotes the stationary extension of~$\overline{\mathbf{w}}$. Its gradient decomposes as
\begin{equation}\label{micro:gradient}
	\nabla_x\boldsymbol{\Psi}^\epsilon=\mathbf{w}^\epsilon\otimes\nabla_x\psi+\frac{\psi}{\epsilon}\,(\nabla_y\mathbf{w})\mid_{y=x/\epsilon}.
\end{equation}
Substituting the latter into~\eqref{differential problem} gives
\begin{multline}\label{micro:weakform}
	\int_{S}\mathsf{C}_1^\epsilon\nabla_x\mathbf{u}^\epsilon:\left[\mathbf{w}^\epsilon\otimes\nabla_x\psi+\tfrac{\psi}{\epsilon}(\nabla_y\mathbf{w})\mid_{y=x/\epsilon}\right]\mathrm{d}x\\
+\epsilon^2\!\int_{S}\mathsf{C}_0^\epsilon\nabla_x\mathbf{u}^\epsilon:\left[\mathbf{w}^\epsilon\otimes\nabla_x\psi+\tfrac{\psi}{\epsilon}(\nabla_y\mathbf{w})\mid_{y=x/\epsilon}\right]\mathrm{d}x
	\\-\lambda\!\int_{S}\mathbf{u}^\epsilon\cdot\psi\mathbf{w}^\epsilon\,\mathrm{d}x
	=\int_{S}\mathbf{f}^\epsilon\cdot\psi\mathbf{w}^\epsilon\,\mathrm{d}x.
\end{multline}
Let us analyse each contribution as $\epsilon\to 0$.

\emph{$\mathsf{C}_1$-term.}
Since $\overline{\mathbf{w}}\in\mathbf{V}(\Omega)$, we have $\mathsf{C}_1\,e_y(\mathbf{w})=0$ for almost every element $\omega\in\Omega$ and almost every $y\in\mathbb{R}^d$, hence, by symmetry, $\mathsf{C}_1\nabla_y\mathbf{w}=0$. Consequently the singular part of~\eqref{micro:gradient} does not contribute to the $\mathsf{C}_1$-term: by symmetry,
\[
	\mathsf{C}_1^\epsilon\nabla_x\mathbf{u}^\epsilon:\tfrac{\psi}{\epsilon}(\nabla_y\mathbf{w})\mid_{y=x/\epsilon}
	=\tfrac{\psi}{\epsilon}\,\nabla_x\mathbf{u}^\epsilon:\mathsf{C}_1^\epsilon(\nabla_y\mathbf{w})\mid_{y=x/\epsilon}=0
\]
a.e.~in $S$ for all $\epsilon$ small enough.
{Indeed, Remark~\ref{rem:boundarylayer} gives $\mathsf C_1^\epsilon=\mathsf C_1(\cdot/\epsilon,\omega_0)$ on $\operatorname{supp}\psi$ for small $\epsilon$, and $\psi$ vanishes on the inclusions intersecting the boundary.} By the symmetry of $\mathsf{C}_1$, we write
\begin{equation}\label{micro:C1macro}
	\int_{S}\mathsf{C}_1^\epsilon\nabla_x\mathbf{u}^\epsilon:(\mathbf{w}^\epsilon\otimes\nabla_x\psi)\,\mathrm{d}x
	=\int_{S}(\mathsf{C}_1^\epsilon)^{1/2}\nabla_x\mathbf{u}^\epsilon:(\mathsf{C}_1^\epsilon)^{1/2}\!\left[\mathbf{w}^\epsilon\otimes\nabla_x\psi\right]\mathrm{d}x.
\end{equation}
Since $(\mathsf{C}_1^\epsilon)^{1/2}\nabla_x\mathbf{u}^\epsilon\overset{2}{\rightharpoonup}\boldsymbol{\overline{p}}\in L^2(S;\mathbf W)$ and, {by Remark~\ref{rem:boundarylayer} and Proposition~\ref{propertiestwoscaleconvergence}\textup{(e)}}, $(\mathsf{C}_1^\epsilon)^{1/2}[\mathbf{w}^\epsilon\otimes\nabla_x\psi]$ converges strongly in the two-scale sense to $\overline{\mathsf{C}}_1^{1/2}[\overline{\mathbf{w}}\otimes\nabla_x\psi]$, the two-scale limit of~\eqref{micro:C1macro} equals
\begin{equation}\label{micro:C1macro_limit}
	\int_{S}\mathbb{E}\!\left[\overline{\mathbf{w}}_\alpha\,(\partial_{x_\beta}\psi)\,(\overline{\mathsf{C}}_1^{1/2})_{\alpha\beta\mu\nu}\,\boldsymbol{\overline{p}}_{\mu\nu}\right]\mathrm{d}x.
\end{equation}
The latter vanishes by Lemma \ref{vanishingcondition}, since $\overline{\mathbf{w}}\in\mathbf{V}(\Omega)$ and $\boldsymbol{\overline{p}}(x,\cdot)\in \mathbf{W}$ for a.e.\ $x$.

\emph{$\epsilon^2\mathsf{C}_0$-term with $\mathbf{w}^\epsilon\otimes\nabla_x\psi$.}
By Cauchy--Schwartz and the energy bound~\eqref{homogenisationbound}, we get
\begin{multline}\label{micro:C0macro_vanish}
	\left\lvert\epsilon^2\!\int_{S}\mathsf{C}_0^\epsilon\nabla_x\mathbf{u}^\epsilon:(\mathbf{w}^\epsilon\otimes\nabla_x\psi)\,dx\right\rvert
\\
\leq\left\lVert\epsilon(\mathsf{C}_0^\epsilon)^{1/2}\nabla_x\mathbf{u}^\epsilon\right\rVert_{[\mathbf{L}^2(S)]^d}
	\epsilon\left\lVert(\mathsf{C}_0^\epsilon)^{1/2}[\mathbf{w}^\epsilon\otimes\nabla_x\psi]\right\rVert_{[\mathbf{L}^2(S)]^d}
	\leq C\epsilon\to 0.
\end{multline}

\emph{$\epsilon^2\mathsf{C}_0$-term with $\tfrac{\psi}{\epsilon}(\nabla_y\mathbf{w})\mid_{y=x/\epsilon}$.}
This is the only surviving contribution. Indeed, we have
\begin{multline}\label{micro:C0key}
\lim_{\epsilon\to 0}\epsilon^2\!\int_{S}\mathsf{C}_0^\epsilon\nabla_x\mathbf{u}^\epsilon:\frac{\psi}{\epsilon}(\nabla_y\mathbf{w})\mid_{y=x/\epsilon}\,\mathrm{d}x
	\\
    =\lim_{\epsilon\to 0}\int_{S}(\epsilon\nabla_x\mathbf{u}^\epsilon):\psi\,\mathsf{C}_0^\epsilon(\nabla_y\mathbf{w})\mid_{y=x/\epsilon}\,\mathrm{d}x =\int_{S}\psi(x)\,\mathbb{E}\!\left[\overline{\mathsf{C}}_0\nabla_\omega\overline{\mathbf{v}}:\nabla_\omega\overline{\mathbf{w}}\right]\mathrm{d}x.
\end{multline}
By~\eqref{convergenceofgradientepsilon}, we have $\epsilon\nabla_x\mathbf{u}^\epsilon\overset{2}{\rightharpoonup}\nabla_\omega\overline{\mathbf{v}}$, while $\psi(x)\,\mathsf{C}_0^\epsilon(\nabla_y\mathbf{w})\mid_{y=x/\epsilon}$ is the product of a smooth function of~$x$ with the stationary extension of $\overline{\mathsf C}_0\nabla_\omega\overline{\mathbf w}=\overline{\mathsf C}_0e_\omega(\overline{\mathbf w})\in[\mathbf L^2(\Omega)]^d$, whose scalar entries belong to $\mathcal D$ by Remark~\ref{rem:omega0convention}, hence converges strongly in the two-scale sense by Proposition~\ref{propertiestwoscaleconvergence}\,\emph{(e)}.
By two-scale convergence and Proposition~\ref{propertiestwoscaleconvergence}\,\emph{(e)}, using \eqref{micro:C0key} and the arbitrariness of $\psi\in C^\infty_0(S)$, we obtain, for a.e.\ $x\in S$,
\begin{equation}\label{micro:result}
\mathbb{E}\!\left[\overline{\mathsf{C}}_0\nabla_\omega\overline{\mathbf{v}}:\nabla_\omega\overline{\mathbf{w}}\right]
	-\lambda\,\mathbb{E}\!\left[(\mathbf{u}+\overline{\mathbf{v}})\cdot\overline{\mathbf{w}}\right]
	=\mathbb{E}\!\left[\overline{\mathbf{f}}\cdot\overline{\mathbf{w}}\right]
	\qquad\forall\,\overline{\mathbf{w}}\in\mathcal{D}_{\mathbf{V}},
\end{equation}
which extends to all $\overline{\mathbf{w}}\in\mathbf{V}(\Omega)$, and is then equivalent to \eqref{homogequation2}. The extension is legitimate because every term in~\eqref{micro:result} is continuous in $\overline{\mathbf{w}}$ for the norm of $\mathbf{H}^1(\Omega)$, the tensors being bounded, and $\mathcal{D}_{\mathbf{V}}$ is dense in $\mathbf{V}(\Omega)$ for that norm by Lemma~\ref{lem:admissible}. The restriction to $\mathcal{D}_{\mathbf{V}}$ was needed only at the level of $\epsilon$-dependent quantities, where $\overline{\mathbf{w}}$, $e_\omega(\overline{\mathbf{w}})$ and their products with the tensors are evaluated along the orbit of $\omega_0$; the limit identity~\eqref{micro:result} no longer involves $\omega_0$, so the full space is recovered by density.

\noindent\textbf{Step 3: Uniqueness.}
The pair $(\mathbf{u},\overline{\mathbf{v}})\in\mathbf{H}^1_0(S)\times L^2(S,\mathbf{V}(\Omega))$ satisfies the two-scale problem obtained by adding~\eqref{macro:result} and~\eqref{micro:result}:
\begin{multline}\label{combined1}
	\int_{S}\mathsf{C}^{\mathrm{hom}}\nabla_x\mathbf{u}:\nabla_x\boldsymbol{\varphi}\,\mathrm{d}x
	+\int_{S}\mathbb{E}\!\left[\overline{\mathsf{C}}_0\nabla_\omega\overline{\mathbf{v}}:\nabla_\omega\overline{\mathbf{w}}\right]\mathrm{d}x
	-\lambda\!\int_{S}\mathbb{E}\!\left[(\mathbf{u}+\overline{\mathbf{v}})\cdot(\boldsymbol{\varphi}+\overline{\mathbf{w}})\right]\mathrm{d}x\\
	\qquad=\int_{S}\mathbb{E}\!\left[\overline{\mathbf{f}}\cdot(\boldsymbol{\varphi}+\overline{\mathbf{w}})\right]\mathrm{d}x
\end{multline}
for all $(\boldsymbol{\varphi},\overline{\mathbf{w}})\in\mathbf{H}^1_0(S)\times L^2(S,\mathbf{V}(\Omega))$.
To show coercivity, we put $(\boldsymbol{\varphi},\overline{\mathbf{w}})=(\mathbf{u},\overline{\mathbf{v}})$ in~\eqref{combined1}. Since $\lambda<0$,
\begin{equation}\label{coercivity}
\begin{split}
	&\int_{S}\mathsf{C}^{\mathrm{hom}}\nabla_x\mathbf{u}:\nabla_x\mathbf{u}\,\mathrm{d}x
+\int_{S}\mathbb{E}\!\left[\overline{\mathsf{C}}_0\nabla_\omega\overline{\mathbf{v}}:\nabla_\omega\overline{\mathbf{v}}\right]\mathrm{d}x
	+|\lambda|\!\int_{S}\mathbb{E}\!\left[|\mathbf{u}+\overline{\mathbf{v}}|^2\right]\mathrm{d}x\\
	&\qquad\geq\alpha_{\mathrm{hom}}\left\lVert\nabla_x\mathbf{u}\right\rVert^2_{[\mathbf{L}^2(S)]^d}
	+\alpha_{0}\left\lVert\nabla_\omega\overline{\mathbf{v}}\right\rVert^2_{[\mathbf L^2(S\times\Omega)]^d}+\lvert\lambda\rvert\,C\,\left(\|\mathbf{u} \|^2_{\mathbf{L}^2(S)} + \|\overline{\mathbf{v}}\|^2_{\mathbf{L}^2(S\times\Omega)}\right) ,
\end{split}
\end{equation}
where $\alpha_{\mathrm{hom}}>0$ is supplied by the coercivity of $\mathsf{C}^{\mathrm{hom}}$ (Proposition~\ref{prop:Chomposdef}) whereas $\alpha_{0}>0$ follows from the coercivity of the form with $\mathsf{C}_0$ on $\mathbf{V}(\Omega)$, which, in turn, follows from extending the result of Lemma~\ref{lem:coercivity}  to the stochastic space $\mathbf{V}(\Omega)$ via the Ergodic Theorem. The remaining term follows from Lemma~\ref{lem:4.2}. Continuity of the bilinear form is immediate from the boundedness of the tensors. The Lax--Milgram theorem therefore ensures existence and uniqueness of $(\mathbf{u},\overline{\mathbf{v}})$.

\medskip
\noindent\textbf{Step 4: Strong two-scale convergence.}
It remains to establish the strong two-scale convergence $\mathbf{u}^\epsilon \xrightarrow{2} \overline{\mathbf{u}}^0$ under the assumption that $\mathbf{f}^\epsilon \xrightarrow{2} \overline{\mathbf{f}}$. In light of the weak convergence already established and Definition~\ref{twoscaleconvergence}, it suffices to show the norm identity $\lim_{\epsilon\to 0}\|\mathbf{u}^\epsilon\|^2_{\mathbf{L}^2(S)}=\|\overline{\mathbf{u}}^0\|^2_{\mathbf{L}^2(S\times\Omega)}=\mathbb{E}\!\left[\int_S|\mathbf{u}(x)+\overline{\mathbf{v}}(x,\omega)|^2\,\mathrm{d}x\right]$.

\emph{Auxiliary problem.} Let $\mathbf{z}^\epsilon\in\mathbf{H}^1_0(S)$ be the solution to
\begin{equation}\label{eq:aux-resolvent-strong}
    \mathcal{A}^\epsilon(\omega)\mathbf{z}^\epsilon-\lambda\mathbf{z}^\epsilon=\mathbf{u}^\epsilon.
\end{equation}
The RHS $\{\mathbf{u}^\epsilon\}$ is bounded in $\mathbf{L}^2(S)$ by the a priori estimate~\eqref{homogenisationbound} and, by the weak part of the theorem already established, $\mathbf{u}^\epsilon\overset{2}{\rightharpoonup}\overline{\mathbf{u}}^0$. Applying Theorem~\ref{MainTheoremHomogenisation} to~\eqref{eq:aux-resolvent-strong} (with $\mathbf{u}^\epsilon$ playing the role of the source) yields
\begin{equation*}
    \mathbf{z}^\epsilon\overset{2}{\rightharpoonup}\overline{\mathbf{z}}^0=\mathbf{z}(x)+\overline{\mathbf{w}}(x,\omega),
\end{equation*}
where $(\mathbf{z},\overline{\mathbf{w}})\in\mathbf{H}^1_0(S)\times L^2(S,\mathbf{V}(\Omega))$ is the unique solution of the combined problem~\eqref{combined1} with $\overline{\mathbf{f}}$ replaced by $\overline{\mathbf{u}}^0$.

\emph{Symmetry identity at fixed $\epsilon$.} Since the bilinear form $B^\epsilon$ from Definition~\ref{operator} is symmetric, testing~\eqref{epsresolvent problems} with $\mathbf{z}^\epsilon$ and~\eqref{eq:aux-resolvent-strong} with $\mathbf{u}^\epsilon$ gives
\begin{equation*}
    B^\epsilon(\mathbf{u}^\epsilon,\mathbf{z}^\epsilon)-\lambda(\mathbf{u}^\epsilon,\mathbf{z}^\epsilon)_{\mathbf{L}^2(S)}=(\mathbf{f}^\epsilon,\mathbf{z}^\epsilon)_{\mathbf{L}^2(S)}
    \quad\text{and}\quad
    B^\epsilon(\mathbf{z}^\epsilon,\mathbf{u}^\epsilon)-\lambda(\mathbf{z}^\epsilon,\mathbf{u}^\epsilon)_{\mathbf{L}^2(S)}=(\mathbf{u}^\epsilon,\mathbf{u}^\epsilon)_{\mathbf{L}^2(S)},
\end{equation*}
respectively.
By symmetry the two left-hand sides coincide, so we must have
\begin{equation}\label{eq:symm-identity-eps}
    \|\mathbf{u}^\epsilon\|^2_{\mathbf{L}^2(S)}=(\mathbf{f}^\epsilon,\mathbf{z}^\epsilon)_{\mathbf{L}^2(S)}.
\end{equation}
 Since $\mathbf{f}^\epsilon\xrightarrow{2}\overline{\mathbf{f}}$ strongly and $\mathbf{z}^\epsilon\overset{2}{\rightharpoonup}\overline{\mathbf{z}}^0$ weakly, it ensues that
\begin{equation}\label{eq:strongweak-pairing-limit}
    \lim_{\epsilon\to 0}(\mathbf{f}^\epsilon,\mathbf{z}^\epsilon)_{\mathbf{L}^2(S)}=\mathbb{E}\!\left[\int_S\overline{\mathbf{f}}(x,\omega)\cdot\overline{\mathbf{z}}^0(x,\omega)\,\mathrm{d}x\right].
\end{equation}

\emph{Symmetry of the limiting form.} The combined variational problem~\eqref{combined1} is governed by a symmetric bilinear form on $\mathbf{H}^1_0(S)\times L^2(S,\mathbf{V}(\Omega))$. Testing the system of equations for $(\mathbf{u},\overline{\mathbf{v}})$ against $(\mathbf{z},\overline{\mathbf{w}})$ and the system of equations for $(\mathbf{z},\overline{\mathbf{w}})$ against $(\mathbf{u},\overline{\mathbf{v}})$, and using symmetry, one obtains
\begin{equation}\label{eq:symm-identity-hom}
\mathbb{E}\!\left[\int_S\overline{\mathbf{f}}\cdot\overline{\mathbf{z}}^0\,dx\right]=\mathbb{E}\!\left[\int_S\overline{\mathbf{u}}^0\cdot\overline{\mathbf{u}}^0\,dx\right]=\|\overline{\mathbf{u}}^0\|^2_{\mathbf{L}^2(S\times\Omega)}.
\end{equation}

\emph{Conclusion.} Combining~\eqref{eq:symm-identity-eps}---\eqref{eq:symm-identity-hom}, we obtain the identity
\begin{equation*}
    \lim_{\epsilon\to 0}\|\mathbf{u}^\epsilon\|^2_{\mathbf{L}^2(S)}=\lim_{\epsilon\to 0}(\mathbf{f}^\epsilon,\mathbf{z}^\epsilon)_{\mathbf{L}^2(S)}=\mathbb{E}\!\left[\int_S\overline{\mathbf{f}}\cdot\overline{\mathbf{z}}^0\,dx\right]=\|\overline{\mathbf{u}}^0\|^2_{\mathbf{L}^2(S\times\Omega)}.
\end{equation*}
Thus, we conclude $\mathbf{u}^\epsilon\xrightarrow{2}\overline{\mathbf{u}}^0$.
\end{proof}

\section{Spectral analysis of the limit operator}\label{sec:spectral}

    We now turn to the spectral properties of $\mathcal{A}^{\mathrm{hom}}$. For $\omega\in\Omega$ and an inclusion $\omega^k$ we take $\mathbf H(\omega^k)$ as in~\eqref{eq:V-closure}, and denote by $P_{\mathbf H(\omega^k)}$ the orthogonal projection of $\mathbf{L}^2(\omega^k)$ onto $\mathbf H(\omega^k)$.

    Recall that, under {the structural conditions~\eqref{simmetry}, \eqref{ellipticity_inclusion} and~\eqref{nonnegative}}, the tensor $\mathsf C_0$ is non-negative but may fail to be elliptic, with coercivity holding on the stochastic  space $\mathbf V(\Omega)$ of Definition~\ref{def:stochastic-constrained-spaces}, see~\eqref{vspace}.

Before analysing the structure of $\sigma(\mathcal{A}^{\mathrm{hom}})$, we establish one direction of the Hausdorff convergence $\sigma(\mathcal{A}^\epsilon)\to\sigma(\mathcal{A}^{\mathrm{hom}})$, using the strong two-scale resolvent convergence provided by Theorem~\ref{MainTheoremHomogenisation}.
Corollary~\ref{lem:uniformKornEllipticity} (Appendix~\ref{AppendixC}) gives uniform control of the ellipticity and Korn constants for every $\omega\in\Omega$ and every inclusion $\omega^k$, and is used repeatedly below.

Every $\overline{\mathbf v}\in\mathbf V(\Omega)$ has restrictions $\mathbf v|_{\omega^k}\in\mathbf V(\omega^k)$ on each inclusion $\omega^k$, almost surely. Combining this with the uniform constants of Corollary~\ref{lem:uniformKornEllipticity}, Lemma~\ref{lem:coercivity}, and the Ergodic Theorem~\ref{ergodictheorem}, one can check that the {shifted bilinear form}
\begin{equation}
	a_{0,\lambda}(\overline{\mathbf{u}}, \overline{\mathbf{v}}) \coloneqq \mathbb{E}\bigl[\overline{\mathsf{C}}_0\, e_\omega(\overline{\mathbf{u}}) : e_\omega(\overline{\mathbf{v}})\bigr]-\lambda \,\mathbb{E}\!\left[\overline{\mathbf{u}} \cdot \overline{\mathbf{v}}\right]
\end{equation}
is coercive on $\mathbf{V}(\Omega)$ whenever $\lambda\leq 0$. {When $\lambda=0$ this is the form corresponding to $\mathcal A_0$ acting in $\mathbf H(\Omega)$ introduced in~\eqref{limitdiffprob}. The individual inclusion operators have compact resolvent by Theorem~\ref{thm:spectral}.}

For $\lambda \not\in \sigma(\mathcal{A}_0)$ and $i \in\{ 1, \ldots, d\}$, let $\overline{\mathbf{b}}^{(i)}_\lambda \in \mathbf{V}(\Omega)$ be the unique solution of
\begin{equation}\label{blambdaequation}
	a_{0,\lambda}\!\left(\overline{\mathbf{b}}^{(i)}_\lambda, \overline{\mathbf{v}}\right) =  \mathbb{E}\!\left[\mathbf{e}_i \cdot \overline{\mathbf{v}}\right] \quad \text{for all } \overline{\mathbf{v}} \in \mathbf{V}(\Omega),
\end{equation}
where $(\mathbf{e}_i)_j = \delta_{ij}$, and thus the right-hand side equals $(\mathbf{e}_i, \overline{\mathbf{v}})_{\mathbf L^2(\Omega)}$. Since $\lambda\notin\sigma(\mathcal{A}_0)$, {unique solvability of~\eqref{blambdaequation} follows by applying the resolvent of $\mathcal A_0$ to the orthogonal projection of $\mathbf e_i$ onto $\overline{\mathbf V(\Omega)}^{\mathbf L^2(\Omega)}$.}

Unlike in the periodic setting, $\sigma(\mathcal{A}_0)$ need not be discrete: when inclusions vary continuously in size (e.g.\ homothetic copies of a fixed shape with a random scaling factor {bounded away from zero}), the spectrum may be the union of intervals. Nevertheless, the next result shows that for $P$-almost every $\omega\in\Omega$, the full spectrum is determined by the spectra of individual inclusions $\omega^k$.

\begin{theorem}\label{theorem4.7}
{Under our assumptions,} for almost every $\omega \in \Omega$ we have
	\begin{equation}
		\sigma(\mathcal{A}_0) = \overline{\bigcup_{k \in \mathbb{N}} \sigma(\mathcal{A}^{\omega^k}_0)}
	\end{equation}
	{where $\mathcal A_0^{\omega^k}$ is the operator in $\overline{\mathbf V(\omega^k)}^{\mathbf L^2(\omega^k)}$ corresponding to the bilinear form $\int_{\omega^k}\mathsf C_0e_x(u):e_x(v)\,\mathrm dx$ acting in $\mathbf V(\omega^k)$.}
\end{theorem}

\begin{proof}
By the direct-integral representation of Proposition~\ref{prop:AppF_direct_integral}
and the spectral criterion~\eqref{eq:AppF_essential_spectrum}, an open interval
$I$ has nonempty intersection with $\sigma(\mathcal A_0)$ if and only if the origin lies with positive
probability in an inclusion whose spectrum meets $I$.
By stationarity and ergodicity, this occurs if and only if, for $P$-almost every
element $\omega\in\Omega$, there exists an inclusion $\omega^k$ such that \[
\sigma\!\left(\mathcal A_0^{\omega^k}\right)\cap I\neq\varnothing.
\]
Applying this equivalence to the countable family of intervals with rational
endpoints gives the stated equality, as detailed in Appendix~\ref{AppendixF}.
\end{proof}

The next lemma upgrades the variational identity~\eqref{blambdaequation}, in which only \emph{stochastic} test fields appear, to a resolvent equation holding on every single inclusion. Its proof relies on Theorem~\ref{theorem4.7} --- whose proof in Appendix~\ref{AppendixF} is independent of the present lemma, so that there is no issue of circular arguments --- {and uses the property of the geometry and stationary jointly measurable tensor fields satisfying~\eqref{simmetry}, \eqref{ellipticity_inclusion} and~\eqref{nonnegative}.}

\begin{lemma}\label{lemma4.6}
	Let $\lambda \geq 0$ with $\lambda \not\in \sigma(\mathcal{A}_0)$. Then the stationary extension $\mathbf{b}^{(i)}_\lambda$ of the function $\overline{\mathbf{b}}^{(i)}_\lambda$ solves
	\begin{equation}\label{stationaryextensionblambda}
		{-\mathrm{div}_y\bigl(\mathsf{C}_0(y,\omega)\, \nabla_y \mathbf{b}^{(i)}_\lambda(y,\omega)\bigr) = \lambda\, \mathbf{b}^{(i)}_\lambda(y,\omega) + P_{\mathbf H(\omega^k)}\boldsymbol{e}_i \qquad \text{in } \omega^k,\ k\in\mathbb N.}
	\end{equation}
	{For $P$-almost every $\omega$, the equation is understood variationally on each $\omega^k$, tested against functions in $\mathbf V(\omega^k)$, with spatial derivatives in $y$. Here $P_{\mathbf H(\omega^k)}$ is the orthogonal projection in $\mathbf L^2(\omega^k)$ onto $\mathbf H(\omega^k)$.}
\end{lemma}

\begin{proof}
By Theorem~\ref{theorem4.7}, for almost every $\omega$ we have
$\lambda\notin\sigma(\mathcal A_0^{\omega^k})$ for every $k$.
On each such inclusion, let
\[
  \mathbf c^k
  :=(\mathcal A_0^{\omega^k}-\lambda)^{-1}
    P_{\mathbf H(\omega^k)}\mathbf e_i .
\]
The function
$\mathbf c^k$ is the unique element of $\mathbf V(\omega^k)$ satisfying
\begin{equation}\label{eq:cellproblem}
  \int_{\omega^k}\mathsf C_0 e_y(\mathbf c^k):e_y(\mathbf v)\,dy
  -\lambda\int_{\omega^k}\mathbf c^k\cdot\mathbf v\,dy
  =\int_{\omega^k}\mathbf e_i\cdot\mathbf v\,dy
  \qquad\text{for every }\mathbf v\in\mathbf V(\omega^k).
\end{equation}

It remains to identify $\mathbf c^k$ with the restriction of
$\mathbf b^{(i)}_\lambda$ to the inclusion $\omega^k$. By~\eqref{blambdaequation},
$\overline{\mathbf b}^{(i)}_\lambda
=(\mathcal A_0-\lambda)^{-1}P_{\mathbf H(\Omega)}\mathbf e_i$.
By Proposition~\ref{prop:AppF_direct_integral},
$(\mathcal A_0-\lambda)^{-1}$ acts on $\omega^k$ as
$(\mathcal A_0^{\omega^k}-\lambda)^{-1}$.
Under the same decomposition, $P_{\mathbf H(\Omega)}$ acts on
$\omega^k$ as $P_{\mathbf H(\omega^k)}$. Hence, almost surely on
the event $0\in\omega^k$,
\[
  \left.\mathbf b^{(i)}_\lambda(\cdot,\omega)\right|_{\omega^k}
  =(\mathcal A_0^{\omega^k}-\lambda)^{-1}
    P_{\mathbf H(\omega^k)}\mathbf e_i
  =\mathbf c^k .
\]

By stationarity, the same conclusion holds with the origin replaced
by any fixed $q\in\mathbb Q^d$. Since $\mathbb Q^d$ is countable and
every open inclusion contains a rational point, the identity holds on
every $\omega^k$ for almost every $\omega$. Equation~\eqref{eq:cellproblem}
now gives~\eqref{stationaryextensionblambda}.
\end{proof}

Collecting the functions $\overline{\mathbf{b}}_\lambda$ into the matrix-valued random variable
\begin{equation}\label{blambdamatrix}
	\overline{\mathbf{b}}_\lambda := \left(\overline{\mathbf{b}}^{(1)}_\lambda \mid \overline{\mathbf{b}}^{(2)}_\lambda \mid \ldots \mid \overline{\mathbf{b}}^{(d)}_\lambda\right) \in [\mathbf{V}(\Omega)]^d,
\end{equation}
equation~\eqref{blambdaequation} gives the matrix resolvent equation
\begin{equation}\label{blambdamatrixequation}
	{\mathcal{A}_0 \overline{\mathbf{b}}_\lambda = \lambda\, \overline{\mathbf{b}}_\lambda + P_{\mathbf H(\Omega)}I,}
\end{equation}
{where $\mathcal A_0$ and the orthogonal projection $P_{\mathbf H(\Omega)}$ act column-wise, see Definition \ref{def:stochastic-constrained-spaces}. The identity holds in $[\mathbf H(\Omega)]^d$ and is equivalent to~\eqref{blambdaequation}.}

In view of~\eqref{blambdamatrix}, we introduce a matrix-valued generalisation of the Zhikov $\beta$-function \cite{Zhikov2004gaps} adapted to the stochastic partially degenerate setting.

\begin{definition}\label{definition4.9}
	We call \emph{Zhikov $\beta$-matrix} the matrix-valued function
	\begin{equation*}
		\boldsymbol{\beta} : \mathbb R \setminus \sigma(\mathcal{A}_0) \to \mathrm{Mat}(d; \mathbb{R}) \simeq \mathbb{R}^{d^2}
	\end{equation*}
	defined by
	\begin{equation}\label{betamatrixdefinition}
		\boldsymbol{\beta}(\lambda) := \lambda\, I + \lambda^2\, \mathbb{E}\!\left[\overline{\mathbf{b}}_\lambda\right],
	\end{equation}
\end{definition}

Symmetry of $\boldsymbol{\beta}(\lambda)$ follows directly from the self-adjointness of $\mathcal{A}_0$ on $\overline{\mathbf{V}(\Omega)}^{\mathbf{L}^2(\Omega)}$ together with the resolvent identity~\eqref{blambdamatrixequation}. Indeed, we have $\mathbb{E}[\overline{\mathbf{b}}^{(i)}_\lambda\cdot\boldsymbol{e}_j]=\mathbb{E}[\overline{\mathbf{b}}^{(i)}_\lambda\cdot(\mathcal{A}_0-\lambda)\overline{\mathbf{b}}^{(j)}_\lambda]=\mathbb{E}[\boldsymbol{e}_i\cdot\overline{\mathbf{b}}^{(j)}_\lambda]$.

As in the scalar theory \cite{Zhikov2004gaps}, the $\boldsymbol{\beta}$-matrix completely characterises the spectrum of the homogenised operator.

\begin{theorem}\label{theorem4.11}
	The spectrum of $\mathcal{A}^{\mathrm{hom}}$ admits the representation
	\begin{equation}\label{spectrumdetermination1}
		\sigma(\mathcal{A}^{\mathrm{hom}}) = \sigma(\mathcal{A}_0) \cup \bigl\{\lambda \notin \sigma(\mathcal{A}_0) \bigm| 0 \in \sigma(\mathcal{A}_1 - \boldsymbol{\beta}(\lambda))\bigr\}.
	\end{equation}
\end{theorem}

\begin{proof}
	Write the two-scale field as $\overline{\mathbf u}=\mathbf u_1+\overline{\mathbf u}_0$, where $\mathbf u_1$ is the macroscopic component and $\overline{\mathbf u}_0\in L^2(S;\mathbf V(\Omega))$ is microscopic one. The resolvent equation for $\mathcal{A}^{\mathrm{hom}}$ yields, for $\overline{\mathbf{f}}\in\mathbf{L}^2(S\times\Omega)$, the coupled system
	\begin{equation}
	 \int_S \mathsf{C}^{\mathrm{hom}} e_x(\mathbf{u}_1) : e_x(\boldsymbol{\varphi}_1) - \lambda \int_S (\mathbf{u}_1 + \mathbb{E}[\overline{\mathbf{u}}_0]) \cdot \boldsymbol{\varphi}_1 = \int_S \mathbb{E}[\overline{\mathbf{f}}] \cdot \boldsymbol{\varphi}_1, \label{coupledsystem1}   
	\end{equation}
		\begin{multline}
\mathbb{E}\left[\overline{\mathsf{C}}_0\, e_\omega(\overline{\mathbf{u}}_0(x, \cdot)) : e_\omega(\overline{\boldsymbol{\varphi}}_0(x, \cdot)) - \lambda (\mathbf{u}_1(x) + \overline{\mathbf{u}}_0(x, \cdot)) \cdot \overline{\boldsymbol{\varphi}}_0(x, \cdot)\right] \\= \mathbb{E}\left[\overline{\mathbf{f}}(x, \cdot) \cdot \overline{\boldsymbol{\varphi}}_0(x, \cdot)\right], \qquad \text{for a.e. } x\in S, \label{coupledsystem2}
\end{multline}
{for every $(\boldsymbol{\varphi}_1,\overline{\boldsymbol{\varphi}}_0)\in\mathbf H^1_0(S)\times L^2(S;\mathbf V(\Omega))$.}

\

To begin with, let us assume $\lambda \notin \sigma(\mathcal{A}_0)$ and $0 \notin \sigma(\mathcal{A}_1 - \boldsymbol{\beta}(\lambda))$. Since $\lambda\notin\sigma(\mathcal{A}_0)$, {$\mathcal A_0-\lambda$ is invertible from $D(\mathcal A_0)$ onto $\mathbf H(\Omega)$}, giving
\begin{equation}\label{u0solution}
		\overline{\mathbf{u}}_0 = (\mathcal{A}_0 - \lambda\, \mathrm{Id})^{-1} P_{\mathbf H(\Omega)}\overline{\mathbf f} + \lambda\, \overline{\mathbf{b}}_\lambda\, \mathbf{u}_1,
	\end{equation}
	with $\overline{\mathbf{b}}_\lambda$ as in \eqref{blambdamatrix} and $P_{\mathbf H(\Omega)}\overline{\mathbf f}$ being the projection of $\overline{\mathbf f}(x,\cdot)$ onto $\overline{\mathbf{V}(\Omega)}^{\mathbf{L}^2(\Omega)}$ for a.e.\ $x$. Substituting \eqref{u0solution} into \eqref{coupledsystem1} and using \eqref{betamatrixdefinition} reduces the system to the macroscopic Schur-complement problem
\begin{equation}\label{reducedsystem}
		(\mathcal{A}_1 - \boldsymbol{\beta}(\lambda)) \mathbf{u}_1 = \mathbb{E}[\overline{\mathbf f}] + \lambda \,\mathbb{E}\!\left[(\mathcal{A}_0 - \lambda\, \mathrm{Id})^{-1} P_{\mathbf H(\Omega)}\overline{\mathbf f}\right],
	\end{equation}
	As $0 \notin \sigma(\mathcal{A}_1 - \boldsymbol{\beta}(\lambda))$, equation \eqref{reducedsystem} is uniquely solvable, hence $\lambda\in\rho(\mathcal{A}^{\mathrm{hom}})$.

\

Next, let us assume $\lambda \notin \sigma(\mathcal{A}_0)$ and $0 \in \sigma(\mathcal{A}_1 - \boldsymbol{\beta}(\lambda))$. As $S$ is bounded, $\mathcal{A}_1 - \boldsymbol{\beta}(\lambda)$ has compact resolvent. Thus $0$ is an eigenvalue, and there is a normalised $\mathbf{u}_1 \in \mathbf{H}^1_0(S)$ with $(\mathcal{A}_1 - \boldsymbol{\beta}(\lambda)) \mathbf{u}_1 = 0$. Setting $\overline{\mathbf{u}}_0 := \lambda\, \overline{\mathbf{b}}_\lambda\, \mathbf{u}_1 \in L^2(S; \mathbf{V}(\Omega))$, the pair $(\mathbf{u}_1, \overline{\mathbf{u}}_0)$ solves \eqref{coupledsystem1}--\eqref{coupledsystem2} with $\overline{\mathbf{f}}=0$, so $\overline{\mathbf{u}} := \mathbf{u}_1 + \overline{\mathbf{u}}_0$ is a non-trivial eigenfunction of $\mathcal{A}^{\mathrm{hom}}$ at $\lambda$.

\

Lastly, let $\lambda\in\sigma(\mathcal A_0)$. By Weyl's criterion, there exist $\overline{\mathbf v}_n\in D(\mathcal A_0)$ such that
\begin{equation}\label{eq:micro-weyl-sequence}
 \|\overline{\mathbf v}_n\|_{\mathbf H(\Omega)}=1,
 \qquad
 \overline{\mathbf r}_n\coloneqq(\mathcal A_0-\lambda)\overline{\mathbf v}_n\longrightarrow0
 \quad\text{in }\mathbf H(\Omega).
\end{equation}
Take an orthonormal sequence $(\phi_n)\subset L^2(S)$. Compactness of $L^2(S)\hookrightarrow H^{-1}(S)$ gives $\phi_n\to0$ in $H^{-1}(S)$.
Then $\overline{\mathbf U}_n(x,\omega)\coloneqq\phi_n(x)\overline{\mathbf v}_n(\omega)$ belongs to the form domain of $\mathcal A^{\mathrm{hom}}$, with zero macroscopic component and $\|\overline{\mathbf U}_n\|_{\mathbf H}=1$. Denote by $a^{\mathrm{hom}}$ the unshifted form from~\eqref{combined}, with form norm
\[
 \|\overline{\mathbf Z}\|_{\mathrm{form}}^2\coloneqq a^{\mathrm{hom}}(\overline{\mathbf Z},\overline{\mathbf Z})+\|\overline{\mathbf Z}\|_{\mathbf H}^2.
\]
For $\overline{\mathbf Z}=\boldsymbol\psi+\overline{\mathbf w}$ in its form domain, set $R_n(\overline{\mathbf Z})\coloneqq a^{\mathrm{hom}}(\overline{\mathbf U}_n,\overline{\mathbf Z})-\lambda(\overline{\mathbf U}_n,\overline{\mathbf Z})_{\mathbf H}$. By~\eqref{combined}, Lemma~\ref{lem:4.2}, Proposition~\ref{prop:Chomposdef}, and Korn's inequality,
\begin{equation}\label{eq:micro-form-residual}
\begin{aligned}
 R_n(\overline{\mathbf Z})
 &=\int_S\phi_n\,\mathbb E[\overline{\mathbf r}_n\cdot\overline{\mathbf w}]\,\mathrm{d}x
   -\lambda\int_S\phi_n\,\mathbb E[\overline{\mathbf v}_n]\cdot\boldsymbol\psi\,\mathrm{d}x,\\
 |R_n(\overline{\mathbf Z})|
 &\le C\bigl(\|\overline{\mathbf r}_n\|_{\mathbf H(\Omega)}
       +|\lambda|\|\phi_n\|_{H^{-1}(S)}\bigr)\|\overline{\mathbf Z}\|_{\mathrm{form}},
\end{aligned}
\end{equation}
where $C$ is independent of $n$ and $\overline{\mathbf Z}$, and $|\mathbb E[\overline{\mathbf v}_n]|\le1$.
If $\lambda\in\rho(\mathcal A^{\mathrm{hom}})$, the fields $\overline{\mathbf Z}_n\coloneqq(\mathcal A^{\mathrm{hom}}-\lambda)^{-1}\overline{\mathbf U}_n$ have uniformly bounded form norm by the spectral theorem. Symmetry and the representation of $a^{\mathrm{hom}}$ by $\mathcal A^{\mathrm{hom}}$ give $R_n(\overline{\mathbf Z}_n)=\|\overline{\mathbf U}_n\|_{\mathbf H}^2=1$, contradicting~\eqref{eq:micro-form-residual}. Thus $\lambda\in\sigma(\mathcal A^{\mathrm{hom}})$, which completes the proof of~\eqref{spectrumdetermination1}.
\end{proof}

In summary, Theorem~\ref{theorem4.11} splits $\sigma(\mathcal{A}^{\mathrm{hom}})$ into the microscopic resonances $\sigma(\mathcal{A}_0)$ and the eigenvalues of $\mathcal{A}^{\mathrm{hom}}$. {The part of $\sigma(\mathcal{A}^{\mathrm{hom}})$ lying in a gap of $\sigma(\mathcal{A}_0)$ consists of
eigenvalues of finite multiplicity, which can accumulate only at the upper edge of the gap. For a gap $J$ with upper edge $c_J$, accumulation occurs precisely when $\lambda_{\max}(\boldsymbol\beta(\lambda))\to+\infty$ as $\lambda\uparrow c_J$, where $\lambda_{\max}$ denotes the largest matrix eigenvalue, see
Proposition~\ref{prop:gap-accumulation}.}

\begin{definition}\label{def:limitingspectrum}
    We define the \emph{limiting spectrum} of the family $\{\mathcal{A}^\epsilon(\omega)\}_{\epsilon\in(0,1)}$ to be the set
\begin{equation}\label{eq:limitingspectrum}
	\lim_{\epsilon\to 0}\sigma(\mathcal{A}^\epsilon) \coloneqq \bigl\{\lambda\in\mathbb{R}\;:\;\exists\,\lambda_\epsilon\in\sigma(\mathcal{A}^\epsilon(\omega))\text{ such that }\lambda_\epsilon\to\lambda\text{ as }\epsilon\to 0\bigr\}.
\end{equation}
\end{definition}

\begin{proposition}\label{prop:halfHausdorff}
Suppose we have established that
\begin{equation}\label{eq:strongtwoscaleresolvent}
\mathbf{f}^\epsilon\xrightarrow{2}\overline{\mathbf{f}}\;\Longrightarrow\;(\mathcal{A}^\epsilon(\omega)+I)^{-1}\mathbf{f}^\epsilon\xrightarrow{2}(\mathcal{A}^{\mathrm{hom}}+I)^{-1}{P_{\mathbf H}}\overline{\mathbf{f}}\qquad\text{for a.e.\ }\omega\in\Omega.
\end{equation}
Then, for a.e.\ $\omega\in\Omega$ and every $\lambda\in\sigma(\mathcal{A}^{\mathrm{hom}})$, there exist $\lambda_\epsilon\in\sigma(\mathcal{A}^\epsilon(\omega))$ with $\lambda_\epsilon\to\lambda$ as $\epsilon\to 0$. Equivalently,
\begin{equation*}
	\sigma(\mathcal{A}^{\mathrm{hom}})\subset\lim_{\epsilon\to 0}\sigma(\mathcal{A}^\epsilon).
\end{equation*}
\end{proposition}

\begin{remark}\label{re:halfHausdorff}
The assumption~\eqref{eq:strongtwoscaleresolvent} is also known as strong two-scale resolvent convergence. In our setting, it is guaranteed by the strong convergence part of Theorem~\ref{MainTheoremHomogenisation}, so Proposition~\ref{prop:halfHausdorff} holds unconditionally and Corollary~\ref{corollary4.13} below is an immediate consequence.
\end{remark}

\begin{proof}
Fix $\omega_0\in\Omega_1$ as in Remark~\ref{rem:omega0convention}, so that in particular~\eqref{eq:strongtwoscaleresolvent} holds, and let
\begin{equation*}
T^\epsilon\coloneqq(\mathcal{A}^\epsilon(\omega_0)+I)^{-1}\in\mathcal{B}(\mathbf{L}^2(S)),\qquad {T^{\mathrm{hom}}\coloneqq(\mathcal{A}^{\mathrm{hom}}+I)^{-1}P_{\mathbf H}\in\mathcal{B}(\mathbf L^2(S\times\Omega))},
\end{equation*}
{where $T^{\mathrm{hom}}$ is the resolvent on $\mathbf H$ extended by zero on $\mathbf H^\perp$. Both operators are bounded and self-adjoint.} Fix $\lambda\in\sigma(\mathcal{A}^{\mathrm{hom}})$, so that $\mu:=(1+\lambda)^{-1}\in\sigma(T^{\mathrm{hom}})$, and let $\delta>0$.

Weyl's criterion for $T^{\mathrm{hom}}|_{\mathbf H}$ \cite[Theorem~VII.12]{reed1980methods} gives a unit vector $\overline{\mathbf f}\in\mathbf H$ with $\|T^{\mathrm{hom}}\overline{\mathbf f}-\mu\overline{\mathbf f}\|_{\mathbf L^2(S\times\Omega)}\leq\delta/8$. Approximation in the dense span of $C_c^\infty(S)\otimes\mathcal D^d$ (Remark~\ref{density of testfunctions}\textup{(i)}) and normalisation give a unit vector in the latter, still denoted by $\overline{\mathbf f}$, satisfying
\[
 \|T^{\mathrm{hom}}\overline{\mathbf f}-\mu\overline{\mathbf f}\|_{\mathbf L^2(S\times\Omega)}\leq\delta/4.
\]
This approximant need not lie in $\mathbf H$; the zero extension of $T^{\mathrm{hom}}$ makes the estimate meaningful, and its admissible factors permit sampling at $\omega_0$.

 Define
\begin{equation*}
	\mathbf{f}^\epsilon(x)\coloneqq\overline{\mathbf{f}}(x,T_{x/\epsilon}\omega_0),\qquad x\in S.
\end{equation*}
By Proposition~\ref{propertiestwoscaleconvergence}(e), $\mathbf{f}^\epsilon\xrightarrow{2}\overline{\mathbf{f}}$ in the strong two-scale sense. In particular, the norm identity from Definition~\ref{twoscaleconvergence} yields
\begin{equation*}
	\lim_{\epsilon\to 0}\|\mathbf{f}^\epsilon\|_{\mathbf{L}^2(S)}=\|\overline{\mathbf{f}}\|_{\mathbf{L}^2(S\times\Omega)}=1.
\end{equation*}

By~\eqref{eq:strongtwoscaleresolvent}, $T^\epsilon\mathbf{f}^\epsilon\xrightarrow{2}T^{\mathrm{hom}}\overline{\mathbf{f}}$; since also $\mu\mathbf{f}^\epsilon\xrightarrow{2}\mu\overline{\mathbf{f}}$, linearity and the norm identity of Definition~\ref{twoscaleconvergence} give us
\begin{equation*}
	\lim_{\epsilon\to 0}\|(T^\epsilon-\mu I)\mathbf{f}^\epsilon\|_{\mathbf{L}^2(S)}=\|T^{\mathrm{hom}}\overline{\mathbf{f}}-\mu\overline{\mathbf{f}}\|_{\mathbf{L}^2(S\times\Omega)}\le\delta/4.
\end{equation*}
Hence, for all $\epsilon$ small enough, $\|(T^\epsilon-\mu I)\mathbf{f}^\epsilon\|_{\mathbf{L}^2(S)}\le\delta/2$ and $\|\mathbf{f}^\epsilon\|_{\mathbf{L}^2(S)}\ge 1/2$, so that $\|(T^\epsilon-\mu I)\mathbf{f}^\epsilon\|_{\mathbf{L}^2(S)}\le\delta\,\|\mathbf{f}^\epsilon\|_{\mathbf{L}^2(S)}$. By Weyl's criterion, there is $\mu_\epsilon\in\sigma(T^\epsilon)$ with $|\mu_\epsilon-\mu|\le\delta$. Setting $\lambda_\epsilon\coloneqq\mu_\epsilon^{-1}-1\in\sigma(\mathcal{A}^\epsilon(\omega))$ and letting $\delta=\delta_n\downarrow 0$, a diagonal extraction in $(\epsilon,\delta)$ yields $\lambda_\epsilon\to\lambda$.
\end{proof}

As a direct consequence of Proposition~\ref{prop:halfHausdorff}, whose hypothesis is the strong two-scale resolvent convergence of Theorem~\ref{MainTheoremHomogenisation}, one has the following spectral convergence result.
\begin{corollary}\label{corollary4.13}
	For almost every $\omega\in\Omega$, the spectrum of the homogenised operator is contained in the limiting spectrum of $\mathcal{A}^\epsilon$:
	\begin{equation}\label{spectralconvergence}
		\sigma(\mathcal{A}^{\mathrm{hom}}) \subset \lim_{\epsilon \to 0} \sigma(\mathcal{A}^\epsilon).
	\end{equation}
\end{corollary}

% ============================================================
%  Sections 6 and 7  –  extracted from the uploaded PDF
% ============================================================

% ------------------------------------------------------------------
\section{Convergence of spectra}
\label{Convergence of spectra}
% ------------------------------------------------------------------

In the following section we shall prove the convergence of the spectra under two additional hypotheses on the tensor $\mathsf{C}_1$: a uniform spectral gap, and a growth condition on the constants of an inclusion-wise Ehrling-type inequality, which we now introduce.

\begin{assumption}[Uniform spectral gap for $\mathsf{C}_1$]\label{ass:spectral-gap}
Let $\mathcal{K}(y,\omega)\coloneqq\ker\mathsf{C}_1(y,\omega)\subset\mathrm{Sym}_{d}$ be the pointwise degeneracy kernel of the tensor $\mathsf{C}_1$, and let $\Pi_{\mathcal{K}^{\perp}}(y,\omega)$ be the orthogonal projection onto its complement $\mathcal{K}^{\perp}$ in $\mathrm{Sym}_{d}$. The tensor $\mathsf{C}_1$ is uniformly coercive transverse to its kernel, namely
\begin{equation}\label{eq:SG}
  \mathsf{C}_1(y,\omega)\,\xi:\xi\;\ge\;c_{*}\,|\Pi_{\mathcal{K}^{\perp}}(y,\omega)\,\xi|^{2}
  \qquad\forall\,\xi\in\mathbb{R}^{d\times d}_{\mathrm{sym}},
\end{equation}
for some constant $c_{*}>0$ independent of $y\in \mathbb{R}^d$ and $\omega$. Equivalently, the smallest nonzero eigenvalue of $\mathsf{C}_1(y,\omega)$ is bounded below by $c_{*}$, uniformly in $(y,\omega)$.
\end{assumption}

\noindent For a bounded open set $O\subset\mathbb{R}^{d}$ we write
\[
  \|\boldsymbol{w}\|_{\mathsf{C}_0+\mathsf{C}_1,O}^{2}\coloneqq\int_{O}(\mathsf{C}_0+\mathsf{C}_1)\,\nabla_y\boldsymbol{w}:\nabla_y\boldsymbol{w}\,\mathrm{d}y,\qquad\boldsymbol{w}\in\mathbf{H}^{1}_{0}(O),
\]
for the weighted Dirichlet energy, which is norm equivalent to $\|\cdot\|_{\mathbf{H}^{1}_{0}(O)}$. As a matter of fact, by symmetry, \eqref{ellipticity_inclusion} and the essential boundedness of the tensors, $\alpha|e_y(\boldsymbol{w})|^{2}\leq(\mathsf{C}_0+\mathsf{C}_1)\nabla_y\boldsymbol{w}:\nabla_y\boldsymbol{w}\leq\beta|e_y(\boldsymbol{w})|^{2}$ pointwise, while $\|e_y(\boldsymbol{w})\|^{2}\leq\|\nabla_y\boldsymbol{w}\|^{2}\leq 2\|e_y(\boldsymbol{w})\|^{2}$ for $\boldsymbol{w}\in\mathbf{H}^{1}_{0}(O)$ (Theorem~\ref{Korn}, valid on any open set) and $\|\boldsymbol{w}\|_{\mathbf{L}^{2}(O)}\leq C(\operatorname{diam}O)\,\|\nabla_y\boldsymbol{w}\|_{[\mathbf{L}^{2}(O)]^d}$ by the Poincar\'e inequality. Observe that in the special case $O=\omega^{k}$ all the constants of this equivalence are universal, since $\operatorname{diam}\omega^{k}<1/2$ by Assumption~\ref{assumption1}. We write $(\,\cdot\,)^{\perp_{(\mathsf{C}_0+\mathsf{C}_1)}}$ for the orthogonal complement in $\mathbf{H}^{1}_{0}(O)$ with respect to the inner product induced by this norm, and we use the  space $\mathbf{V}(O)$ of~\eqref{eq:V} together with the pointwise degeneracy kernel $\mathcal{K}(y,\omega)$ and the projector $\Pi_{\mathcal{K}^{\perp}}$ introduced in Assumption~\ref{ass:spectral-gap}.

The following lemma shows that an Ehrling-type inequality on $\mathbf{V}^{\perp}$ always holds on a single inclusion, for an arbitrary essentially bounded tensor field.

\begin{lemma}[Ehrling-type inequality on a single inclusion]\label{lem:ehrling-single}
Let $O\subset\mathbb{R}^{d}$ be a bounded open set, and let $\mathsf{C}_0,\mathsf{C}_1\in L^{\infty}(O;\mathbb{R}^{d^{4}})$ satisfy on $O$ the structural conditions~\eqref{simmetry}--\eqref{nonnegative}. Then for every $\eta>0$ there exists a constant $C_{\eta}=C_{\eta}(O,\mathsf{C}_0,\mathsf{C}_1,\eta)>0$ such that
\begin{equation}\label{eq:ehrling-single}
\|\boldsymbol{w}\|_{\mathbf{L}^{2}(O)}\;\le\;\eta\,\|\boldsymbol{w}\|_{\mathsf{C}_0+\mathsf{C}_1,O}\;+\;C_{\eta}\,\|\Pi_{\mathcal{K}^{\perp}}\,e_y(\boldsymbol{w})\|_{[\mathbf{L}^{2}(O)]^d}
\qquad\forall\,\boldsymbol{w}\in\mathbf{V}(O)^{\perp_{(\mathsf{C}_0+\mathsf{C}_1)}}.
\end{equation}
\end{lemma}

\begin{proof}
Fix $\eta>0$ and suppose, by contradiction, that no constant satisfies the bound. Then, for every $n\in\mathbb{N}$ there exists $\boldsymbol{w}_{n}\in\mathbf{V}(O)^{\perp_{(\mathsf{C}_0+\mathsf{C}_1)}}$ such that $\|\boldsymbol{w}_{n}\|_{\mathbf{L}^{2}(O)}=1$ and $\eta\,\|\boldsymbol{w}_{n}\|_{\mathsf{C}_0+\mathsf{C}_1,O}+n\,\|\Pi_{\mathcal{K}^{\perp}}e_y(\boldsymbol{w}_{n})\|_{[\mathbf{L}^{2}(O)]^d}<1$. The sequence $\{\boldsymbol{w}_{n}\}$ is bounded in $\mathbf{H}^{1}_{0}(O)$ by the norm equivalence above, so along a subsequence $\boldsymbol{w}_{n}\rightharpoonup\boldsymbol{w}$ weakly in $\mathbf{H}^{1}_{0}(O)$ and, by the Rellich--Kondrachov theorem (applied after extension by zero to a ball containing $O$, so that no regularity of $\partial O$ is needed), $\boldsymbol{w}_{n}\to\boldsymbol{w}$ strongly in $\mathbf{L}^{2}(O)$; in particular $\|\boldsymbol{w}\|_{\mathbf{L}^{2}(O)}=1$. We have that $\mathsf{C}_1\,e_y(\boldsymbol{w}_{n}):e_y(\boldsymbol{w}_{n})=\mathsf{C}_1\,\Pi_{\mathcal{K}^{\perp}}e_y(\boldsymbol{w}_{n}):\Pi_{\mathcal{K}^{\perp}}e_y(\boldsymbol{w}_{n})\le\beta\,|\Pi_{\mathcal{K}^{\perp}}e_y(\boldsymbol{w}_{n})|^{2}$ pointwise, whence $\int_{O}\mathsf{C}_1\,e_y(\boldsymbol{w}_{n}):e_y(\boldsymbol{w}_{n})<\beta/n^{2}\to0$. By weak lower semicontinuity of the convex functional $\boldsymbol{u}\mapsto\int_{O}\mathsf{C}_1\,e_y(\boldsymbol{u}):e_y(\boldsymbol{u})$ on $\mathbf{H}^{1}_{0}(O)$ it follows that $\mathsf{C}_1\,e_y(\boldsymbol{w})=0$ a.e., i.e.\ $\boldsymbol{w}\in\mathbf{V}(O)$. But $\mathbf{V}(O)^{\perp_{(\mathsf{C}_0+\mathsf{C}_1)}}$ is a closed subspace of $\mathbf{H}^{1}_{0}(O)$, hence weakly closed, so $\boldsymbol{w}\in\mathbf{V}(O)\cap\mathbf{V}(O)^{\perp_{(\mathsf{C}_0+\mathsf{C}_1)}}=\{0\}$, contradicting $\|\boldsymbol{w}\|_{\mathbf{L}^{2}(O)}=1$.
\end{proof}

\begin{definition}[Inclusion-wise Ehrling constants]\label{def:ehrling-constant}
For $\omega\in\Omega$, $k\in\mathbb{N}$ and $\eta>0$, we denote by $C^{k}_{\eta}(\omega)\in[0,\infty)$ the smallest constant for which~\eqref{eq:ehrling-single} holds on $O=\omega^{k}$ with the tensors $\mathsf{C}_0(\cdot,\omega)$ and $\mathsf{C}_1(\cdot,\omega)$.
\end{definition}

\begin{remark}[From one inclusion to all inclusions]\label{rem:uniformity-issue}
For a fixed bounded open set $O$ and a fixed tensor field in $L^{\infty}(O;\mathbb{R}^{d^{4}})$, the inequality in the above lemma follows from compactness alone. The genuine difficulty in the convergence of spectra lies elsewhere: the proof of Lemma~\ref{lem:Vperp-vanishing} below applies~\eqref{eq:ehrling-single} simultaneously on all the inclusions $\omega^{k}$, $k\in K^{\varepsilon}_{\omega}$, whose shapes and tensors vary across the ensemble, and the compactness argument gives no control on the dependence of $C^{k}_{\eta}(\omega)$ on $(\omega,k)$. What that proof really needs, however, is not uniform boundedness of the constants, but only that the latter grow sublinearly with respect to the number $\sim1/\varepsilon$ of inclusions per unit length. This is the content of the following assumption.
\end{remark}

\begin{assumption}[Subcritical growth of the Ehrling constants]\label{ass:H}
For a.e.\ $\omega\in\Omega$ and every $\eta>0$
\begin{equation}\label{eq:H}
\lim_{\varepsilon\to0}\;\varepsilon\,\max_{k\in K^{\varepsilon}_{\omega}}C^{k}_{\eta}(\omega)\;=\;0,
\end{equation}
where $K^{\varepsilon}_{\omega}$ is the (finite) index set defined in~\eqref{Keps} and the $C^{k}_{\eta}(\omega)$ are the inclusion-wise Ehrling constants of Definition~\ref{def:ehrling-constant}.
\end{assumption}

\begin{remark}[Sufficient conditions for Assumption~\ref{ass:H}]\label{rem:H-sufficient}
Observe that Assumption~\ref{ass:H} holds, in particular, whenever the constants are uniformly bounded, i.e.\ $\sup_{\omega,k}C^{k}_{\eta}(\omega)<\infty$ for every $\eta>0$. Appendix~\ref{sec:appG} is devoted to verifying this uniform bound in two regimes: (i) for tensors whose degeneracy kernel is constant on each inclusion and whose values are equicontinuous with a common modulus --- in particular, for tensors constant on each inclusion --- with finitely many degeneracy types, on uniformly star-shaped inclusions (Lemma~\ref{lem:ehrling-Vperp} and Corollary~\ref{cor:H-star}); (ii) for the trivial, full, deviatoric and laminar degeneracy types of the examples of Section~\ref{examples}. For the latter star-shapedness is not needed and, except for the laminar type, and the tensors may be arbitrary elements of $L^{\infty}$ (Propositions~\ref{prop:ehrling-direct} and~\ref{prop:ehrling-no-star}, Corollary~\ref{cor:H-examples}). The rank-one-complement (pentamode) type of tensors of Example~\ref{example8.7} is covered by the first regime, its inclusions being balls.
\end{remark}

Recall that the sets $\mathcal{I}^\varepsilon(\omega)$ (inclusions) and $\mathcal{M}^\varepsilon(\omega)$ (matrix) are defined by~\eqref{I} and~\eqref{M}, respectively. In the remaining of this section we prove Theorem~\ref{thm:hausdorff}, the Hausdorff convergence $\sigma(\mathcal{A}^\epsilon(\omega))\to\sigma(\mathcal{A}^{\mathrm{hom}})$ for a.e.\ $\omega\in\Omega$.

Property~(a) of Theorem~\ref{thm:hausdorff} is the content of Proposition~\ref{prop:halfHausdorff}, which relies only on the strong two-scale resolvent convergence established by Theorem~\ref{MainTheoremHomogenisation}.

In order to prove~(b), we start from the eigenvalue problem 
\begin{equation}\label{eq:eigenvalue-Aeps}
\mathcal{A}^\epsilon(\omega)\mathbf{u}^{\varepsilon}=s^{\varepsilon}\mathbf{u}^{\varepsilon},
  \qquad
  \int_{S}|\mathbf{u}^{\varepsilon}|^{2}=1.
\end{equation}
Note that $\mathcal{A}^\epsilon(\omega)\geq 0$ by~\eqref{nonnegative}, so $s^{\varepsilon}\geq 0$. Testing~\eqref{eq:eigenvalue-Aeps} against $\mathbf{u}^{\varepsilon}$ shows moreover that each of the two energy terms in the form $B^\epsilon$, see \eqref{differential problem}, is bounded by $s^{\varepsilon}$.
If $s^{\varepsilon}\to s$ and $\mathbf{u}^{\varepsilon}\xrightharpoonup{2}{\boldsymbol{u}+\overline{\boldsymbol{v}}}$, with the latter pair defined as in Theorem~\ref{MainTheoremHomogenisation}, then {$\boldsymbol u+\overline{\boldsymbol v}\in D(\mathcal A^{\mathrm{hom}})$ and $\mathcal{A}^{\mathrm{hom}}(\boldsymbol{u}+\overline{\boldsymbol{v}})=s(\boldsymbol{u}+\overline{\boldsymbol{v}})$}. It therefore remains to prove that the limiting pair is nonzero.

\

We will prove the strong two-scale convergence of $\mathbf{u}^{\varepsilon}$ under the hypothesis that $s^\epsilon \to s\notin \sigma(\mathcal{A}_0)$. Let us explain the strategy. In the classical, fully degenerate high-contrast setting, one extends the restriction $\mathbf{u}^{\varepsilon}|_{\mathcal{M}^{\varepsilon}(\omega)}$ to a field $\hat{\mathbf{u}}^{\varepsilon}\in\mathbf{H}^1_0(S)$ and observes that the remainder $\mathbf{z}^\varepsilon = \mathbf{u}^{\varepsilon}-\hat{\mathbf{u}}^{\varepsilon}$, supported on the inclusions, is itself an admissible test field for the inclusion problem. Zhikov's symmetry trick \cite[Lemma 8.2]{ZhikovExtension2000} then upgrades weak to strong two-scale convergence. Under partial degeneracy the admissible test fields on the inclusions form the space $\mathbf{V}(\mathcal{I}^{\varepsilon}(\omega))$, and without the coercivity condition (Remark~\ref{essentialass}; cf.\ the inclusion-wise analogue of \cite[Assumption 4.1]{Kamotski25012019}) no extension $\hat{\mathbf{u}}^{\varepsilon}$ can be arranged so that $\mathbf{z}^\varepsilon\in\mathbf{V}(\mathcal{I}^{\varepsilon}(\omega))$: the remainder has, in general, a non-trivial component orthogonal to the  space. Our replacement for the symmetry trick therefore is comprised of two steps. First, Lemma~\ref{lem:Vperp-vanishing} shows, by means of the inclusion-wise Ehrling-type inequality~\eqref{eq:ehrling-single} together with the growth condition of Assumption~\ref{ass:H}, that the orthogonal component $\mathbf{z}^{\varepsilon\,\perp}_{\mathbf{V}}$ vanishes strongly in $\mathbf{L}^2$ as $\varepsilon\to 0$, so that only the $\mathbf{V}$-part of the error term survives in the limit. Secondly, in the proof of Lemma~\ref{thm:compactness-eigenvalues} the surviving part is handled by a duality (cross-testing) argument against an auxiliary resolvent problem, which restores the symmetry mechanism on the  space and yields the desired strong convergence.

Assumption~\ref{ass:spectral-gap} enters the proof of Lemma~\ref{lem:Vperp-vanishing} below through the bound~\eqref{eq:B2-bound}, which converts the $\mathsf{C}_1$-energy of the eigenfunctions into a bound on the $\mathcal{K}^{\perp}$-component of their strains. It plays no role in the verification of Assumption~\ref{ass:H} carried out in Appendix~\ref{sec:appG}.

\begin{lemma}[$\mathbf{V}_\perp$ component of $\mathbf{z}^{\varepsilon}\to 0$ in $\mathbf{L}^{2}(\mathcal{I}^{\varepsilon}(\omega))$]\label{lem:Vperp-vanishing}
Assume the uniform spectral gap of $\mathsf{C}_1$ from Assumption~\ref{ass:spectral-gap}, and the growth condition on the inclusion-wise Ehrling constants of Assumption~\ref{ass:H}. Then, denoting by $\mathbf{z}^{\varepsilon\;\perp}_{\mathbf{V}}$ the $(\mathsf{C}_0^{\varepsilon}+\mathsf{C}_1^{\varepsilon})$-orthogonal projection of $\mathbf{z}^{\varepsilon}$ onto $\mathbf V(\mathcal I^\varepsilon(\omega))^{\perp_{(\mathsf C_0+\mathsf C_1)^\varepsilon}}$ (with the space understood as in~\eqref{eq:V-scaled}), it holds that
  \begin{equation}\label{eq:phiVperp-vanish}
    \|\mathbf{z}^{\varepsilon\;\perp}_{\mathbf{V}}\|_{\mathbf{L}^{2}(\mathcal{I}^{\varepsilon}(\omega))}\;\longrightarrow\;0
    \qquad\text{as}\qquad\varepsilon\to 0.
  \end{equation}
\end{lemma}

\begin{proof}
Throughout, $\|\boldsymbol{w}\|_{\mathsf{C}_0+\mathsf{C}_1,\omega^{k}}$ denotes the unit-scale weighted Dirichlet energy introduced at the beginning of this section, equivalent to $\|\boldsymbol{w}\|_{\mathbf{H}^{1}_{0}(\omega^{k})}$ uniformly in $k$ and $\omega$.

\smallskip
Consider $k\in K^\varepsilon_\omega$, see~\eqref{Keps}, such that $\mathsf{C}_1$ vanishes identically in $\omega^{k}$. It holds that $\mathcal{K}^{\perp}(y)=\{0\}$ for a.e.\ $y\in\omega^{k}$, so~\eqref{eq:SG} holds trivially and Definition~\ref{def:constrained-spaces} gives $\mathbf{V}(\omega^{k})=\mathbf{H}^{1}_{0}(\omega^{k})$. The orthogonal complement $\mathbf{V}(\omega^{k})^{\perp_{(\mathsf{C}_0+\mathsf{C}_1)}}$ reduces to $\{0\}$, whence $\mathbf{z}^{\varepsilon\;\perp}_{\mathbf{V}}= 0$ and thus there is no contribution from such sets $\omega^k$ to~\eqref{eq:phiVperp-vanish}. In what follows we may therefore assume $\mathsf{C}_1\not\equiv 0$ in the inclusions at hand. The uniform ellipticity of $\mathsf{C}_0+\mathsf{C}_1$ supplied by~\eqref{ellipticity_inclusion} then ensures that the Ehrling step below produces a genuine constraint.

\smallskip

\noindent\emph{Step 1 (Rescaled decomposition).} Set $\Pi_{\mathcal K^\perp}^{\varepsilon}(x,\omega)\coloneqq\Pi_{\mathcal K^\perp}(x/\varepsilon,\omega)$ on $\mathcal I^\varepsilon(\omega)$. For $\epsilon\in (0,1)$ and $k\in K^\epsilon_\omega$, we set $\boldsymbol{w}^{k,\epsilon}(y)\coloneqq\mathbf{z}^{\varepsilon}|_{\epsilon\omega^k}(\varepsilon y)\in \mathbf{H}^1_0(\omega^k)$ and decompose $\boldsymbol{w}^{k,\epsilon}=\boldsymbol{v}^{k}+\boldsymbol{\phi}^{k}$, where $\boldsymbol{v}^{k}$ is the $(\mathsf{C}_0+\mathsf{C}_1)$-orthogonal projection onto $\mathbf{V}(\omega^{k})$. Since $\boldsymbol{v}^{k}\in\mathbf{V}(\omega^{k})$, we have $e_y(\boldsymbol{v}^{k})\in\mathcal{K}$ pointwise, by definition of the kernel, hence $\Pi_{\mathcal{K}^{\perp}}\,e_y(\boldsymbol{v}^{k})=0$ pointwise. As a consequence, we have $\Pi_{\mathcal{K}^{\perp}}\,e_y(\boldsymbol{\phi}^{k})=\Pi_{\mathcal{K}^{\perp}}\,e_y(\boldsymbol{w}^{k,\epsilon})$ and $\|\boldsymbol{\phi}^{k}\|_{\mathsf{C}_0+\mathsf{C}_1,\omega^{k}}\le\|\boldsymbol{w}^{k,\epsilon}\|_{\mathsf{C}_0+\mathsf{C}_1,\omega^{k}}$. Squaring~\eqref{eq:ehrling-single} applied to $\boldsymbol{\phi}^{k}$ yields
\begin{equation}\label{eq:unit-scale-estimate}
  \|\boldsymbol{\phi}^{k}\|_{\mathbf{L}^{2}(\omega^{k})}^{2}\;\le\;2\eta^{2}\,\|\boldsymbol{w}^{k,\epsilon}\|_{\mathsf{C}_0+\mathsf{C}_1,\omega^{k}}^{2}\;+\;2\,C^{k}_{\eta}(\omega)^{2}\,\|\Pi_{\mathcal{K}^{\perp}}\,e_{y}(\boldsymbol{w}^{k,\epsilon})\|_{[\mathbf{L}^{2}(\omega^{k})]^d}^{2}.
\end{equation}

\smallskip
\noindent\emph{Step 2 (Rescaling to the physical scale).} The chain rule $e_{y}(\boldsymbol{w}^{k,\epsilon})(y)=e_{y}(\boldsymbol{z}^{\epsilon}(\epsilon y))=\varepsilon\,(e_{x}\mathbf{z}^{\varepsilon})(\epsilon y)$ and the Jacobian factor given by the change of variable $y\mapsto x/\epsilon$ yield, with {$(\mathsf{C}_0^{\varepsilon}+\mathsf{C}_1^{\varepsilon})(x)=(\mathsf{C}_0+\mathsf{C}_1)(x/\varepsilon,\omega)$ on each complete inclusion $\varepsilon\omega^k$, $k\in K^\varepsilon_\omega$, by~\eqref{rescaledtensors}},
\[
\begin{aligned}
\|\boldsymbol{w}^{k,\epsilon}\|_{\mathsf{C}_0+\mathsf{C}_1,\omega^{k}}^{2}&=\varepsilon^{2-d}\,\|\mathbf{z}^{\varepsilon}\|_{(\mathsf{C}_0+\mathsf{C}_1)^{\varepsilon},\varepsilon\omega^{k}}^{2},\\
\|\Pi_{\mathcal{K}^{\perp}}e_{y}(\boldsymbol{w}^{k,\epsilon})\|_{[\mathbf{L}^{2}(\omega^{k})]^d}^{2}&=\varepsilon^{2-d}\,\|\Pi_{\mathcal{K}^{\perp}}^{\varepsilon}e_{x}(\mathbf{z}^{\varepsilon})\|_{[\mathbf{L}^{2}(\varepsilon\omega^{k})]^d}^{2},
\end{aligned}
\]
and $\|\boldsymbol{\phi}^{k}\|_{\mathbf{L}^{2}(\omega^{k})}^{2}=\varepsilon^{-d}\,\|\mathbf{z}^{\varepsilon\;\perp}_{\mathbf{V}}\|_{\mathbf{L}^{2}(\varepsilon\omega^{k})}^{2}$. Substituting the latter identities into~\eqref{eq:unit-scale-estimate}, the common factor $\varepsilon^{-d}$ cancels. Estimating each $C^{k}_{\eta}(\omega)$ by the corresponding maximum over $k\in K^{\varepsilon}_{\omega}$ and summing over all $k\in K^\varepsilon_\omega$, one obtains
\begin{equation}\label{eq:physical-scale-estimate}
  \|\mathbf{z}^{\varepsilon\;\perp}_{\mathbf{V}}\|_{\mathbf{L}^{2}(\mathcal{I}^{\varepsilon}(\omega))}^{2}\;\le\;2\eta^{2}\,\varepsilon^{2}\,\|\mathbf{z}^{\varepsilon}\|_{(\mathsf{C}_0+\mathsf{C}_1)^{\varepsilon},\mathcal{I}^{\varepsilon}(\omega)}^{2}\;+\;2\,\Bigl(\varepsilon\,\max_{k\in K^{\varepsilon}_{\omega}}C^{k}_{\eta}(\omega)\Bigr)^{2}\,\|\Pi_{\mathcal{K}^{\perp}}^{\varepsilon}e_{x}(\mathbf{z}^{\varepsilon})\|_{[\mathbf{L}^{2}(\mathcal{I}^{\varepsilon}(\omega))]^d}^{2}.
\end{equation}

\smallskip
\noindent\emph{Step 3 (Estimating the RHS).} Split the weighted energy as
\[
  \varepsilon^{2}\,\|\mathbf{z}^{\varepsilon}\|_{(\mathsf{C}_0+\mathsf{C}_1)^{\varepsilon},\mathcal{I}^{\varepsilon}(\omega)}^{2}=\varepsilon^{2}\!\int_{\mathcal{I}^{\varepsilon}(\omega)}\!\mathsf{C}_0^{\varepsilon}\,\nabla_x\mathbf{z}^{\varepsilon}:\nabla_x\mathbf{z}^{\varepsilon}\,\mathrm{d}x+\varepsilon^{2}\!\int_{\mathcal{I}^{\varepsilon}(\omega)}\!\mathsf{C}_1^{\varepsilon}\,\nabla_x\mathbf{z}^{\varepsilon}:\nabla_x\mathbf{z}^{\varepsilon}\,\mathrm{d}x.
\]

For the first integral, by symmetry and the triangle inequality, we have
\[
  \int_{\mathcal{I}^{\varepsilon}(\omega)}\mathsf{C}_0^{\varepsilon}\,\nabla_x\mathbf{z}^{\varepsilon}:\nabla_x\mathbf{z}^{\varepsilon}\,\mathrm{d}x\;\le\;2\!\int_{S}\mathsf{C}_0^{\varepsilon}\,e_x(\mathbf{u}^{\varepsilon}):e_x(\mathbf{u}^{\varepsilon})\,\mathrm{d}x+2\!\int_{S}\mathsf{C}_0^{\varepsilon}\,e_x(\hat{\mathbf{u}}^{\varepsilon}):e_x(\hat{\mathbf{u}}^{\varepsilon})\,\mathrm{d}x.
\]
Upon multiplying by $\varepsilon^{2}$, the first term is bounded by testing the eigenvalue equation~\eqref{eq:eigenvalue-Aeps} against $\mathbf{u}^{\varepsilon}$ itself and using $\|\mathbf{u}^{\varepsilon}\|_{\mathbf{L}^{2}(S)}^{2}=1$, which yields $\varepsilon^{2}\int_{S}\mathsf{C}_0^{\varepsilon}\,e_x(\mathbf{u}^{\varepsilon}):e_x(\mathbf{u}^{\varepsilon})\le|s^{\varepsilon}|\le C$. The second term is estimated by means of $\mathsf{C}_0\le\beta\,\mathrm{Id}$ together with $\|\hat{\mathbf{u}}^{\varepsilon}\|_{\mathbf{H}^{1}(S)}\le C$, thus producing an overall contribution of order $\varepsilon^{2}$. Combining the two, we get $\varepsilon^{2}\int_{\mathcal{I}^{\varepsilon}(\omega)}\mathsf{C}_0^{\varepsilon}\,\nabla_x\mathbf{z}^{\varepsilon}:\nabla_x\mathbf{z}^{\varepsilon}\le C$. 

For the second integral, by symmetry $\mathsf{C}_1^{\varepsilon}\,\nabla_x\mathbf{z}^{\varepsilon}:\nabla_x\mathbf{z}^{\varepsilon}=\mathsf{C}_1^{\varepsilon}\,e_x(\mathbf{z}^{\varepsilon}):e_x(\mathbf{z}^{\varepsilon})$, so that the triangle inequality gives us
\[
  \int_{\mathcal{I}^{\varepsilon}(\omega)}\mathsf{C}_1^{\varepsilon}\,e_x(\mathbf{z}^{\varepsilon}):e_x(\mathbf{z}^{\varepsilon})\,\mathrm{d}x\;\le\;2\!\int_{S}\mathsf{C}_1^{\varepsilon}\,e_x(\mathbf{u}^{\varepsilon}):e_x(\mathbf{u}^{\varepsilon})\,\mathrm{d}x+2\!\int_{S}\mathsf{C}_1^{\varepsilon}\,e_x(\hat{\mathbf{u}}^{\varepsilon}):e_x(\hat{\mathbf{u}}^{\varepsilon})\,\mathrm{d}x.
\]
The first term is bounded by testing the eigenvalue equation~\eqref{eq:eigenvalue-Aeps} against $\mathbf{u}^{\varepsilon}$ itself, yielding $\int_{S}\mathsf{C}_1^{\varepsilon}e_x(\mathbf{u}^{\varepsilon}):e_x(\mathbf{u}^{\varepsilon})\le|s^{\varepsilon}|\le C$. The second term is estimated by means of $\mathsf{C}_1\le\beta\,\mathrm{Id}$ together with $\|\hat{\mathbf{u}}^{\varepsilon}\|_{\mathbf{H}^{1}(S)}\le C$. Multiplication by $\varepsilon^{2}$ preserves the $O(1)$ bound. Putting the contributions together, one obtains
\begin{equation}\label{eq:B1-bound}
  \varepsilon^{2}\,\|\mathbf{z}^{\varepsilon}\|_{(\mathsf{C}_0+\mathsf{C}_1)^{\varepsilon},\mathcal{I}^{\varepsilon}(\omega)}^{2}\;\le\;C.
\end{equation}

We are left with estimating the $\mathcal{K}^{\perp}$-strain term. The spectral gap~\eqref{eq:SG} and the energy bound $\int_{S}\mathsf{C}_1^{\varepsilon}e_x(\mathbf{u}^{\varepsilon}):e_x(\mathbf{u}^{\varepsilon})\le C$ yield $\|\Pi_{\mathcal{K}^{\perp}}^{\varepsilon}e_{x}(\mathbf{u}^{\varepsilon})\|_{[\mathbf{L}^{2}(\mathcal{I}^{\varepsilon}(\omega))]^d}^{2}\le C/c_{*}$, and similarly for $\hat{\mathbf{u}}^{\varepsilon}$ via $\|\hat{\mathbf{u}}^{\varepsilon}\|_{\mathbf{H}^{1}(S)}\le C$. Hence,
\begin{equation}\label{eq:B2-bound}
  \|\Pi_{\mathcal{K}^{\perp}}^{\varepsilon}e_{x}(\mathbf{z}^{\varepsilon})\|_{[\mathbf{L}^{2}(\mathcal{I}^{\varepsilon}(\omega))]^d}^{2}\;\le\;\frac{C}{c_{*}}.
\end{equation}

\smallskip
\noindent\emph{Step 4 (Conclusion).} Substituting~\eqref{eq:B1-bound} and \eqref{eq:B2-bound} into~\eqref{eq:physical-scale-estimate}, one gets
\[
  \|\mathbf{z}^{\varepsilon\;\perp}_{\mathbf{V}}\|_{\mathbf{L}^{2}(\mathcal{I}^{\varepsilon}(\omega))}^{2}\;\le\;2C\,\eta^{2}\;+\;\frac{2C}{c_{*}}\,\Bigl(\varepsilon\,\max_{k\in K^{\varepsilon}_{\omega}}C^{k}_{\eta}(\omega)\Bigr)^{2}\,.
\]
Now, the second term on the right-hand side vanishes as $\varepsilon\to0$ by Assumption~\ref{ass:H}. Therefore, one arrives at
\[
  \limsup_{\varepsilon\to 0}\,\|\mathbf{z}^{\varepsilon\;\perp}_{\mathbf{V}}\|_{\mathbf{L}^{2}(\mathcal{I}^{\varepsilon}(\omega))}^{2}\;\le\;2C\,\eta^{2}\,.
\]
Since $\eta>0$ is arbitrary, the latter implies~\eqref{eq:phiVperp-vanish}.
\end{proof}

\

Before proceeding, we show a uniform lower bound on the spectra of the operators $\mathcal{A}^{\varepsilon}(\omega)$, which will allow us to divide by the eigenvalues $s^{\varepsilon}$ in the proof of Lemma~\ref{thm:compactness-eigenvalues} below (note that $0\notin\sigma(\mathcal{A}_0)$, so the hypothesis $s\notin\sigma(\mathcal{A}_0)$ alone does not exclude the possibility of having $s=0$).

\begin{lemma}
\label{lem:spectral-floor}
Under the assumptions of Lemma~\ref{lem:Vperp-vanishing}, there exist $c_{0}>0$ and $\varepsilon_{0}\in(0,1)$ such that, for every $\varepsilon<\varepsilon_{0}$ and a.e.\ $\omega\in\Omega$, one has
\begin{equation}\label{eq:spectralfloor}
  \inf\sigma\left(\mathcal{A}^{\varepsilon}(\omega)\right)\;\geq\;c_{0}.
\end{equation}
\end{lemma}
 \begin{proof}
Both coefficient tensors are non-negative by~\eqref{nonnegative}, so $\mathcal{A}^{\varepsilon}(\omega)\geq 0$ and any eigenpair $(s^{\varepsilon},\mathbf{u}^{\varepsilon})$ with $\|\mathbf{u}^{\varepsilon}\|_{\mathbf{L}^{2}(S)}=1$ satisfies $s^{\varepsilon}\geq 0$. Let $\hat{\mathbf{u}}^{\varepsilon}$ and $\mathbf{z}^{\varepsilon}=\mathbf{u}^{\varepsilon}-\hat{\mathbf{u}}^{\varepsilon}\in\mathbf{H}^{1}_{0}(\mathcal{I}^{\varepsilon}(\omega))$ be as in Lemma~\ref{lem:Vperp-vanishing} (the construction uses only the eigenvalue equation and Proposition~\ref{extensionoperator}). Then
\begin{equation}\label{eq:floor-split}
  1=\|\mathbf{u}^{\varepsilon}\|_{\mathbf{L}^{2}(S)}^{2}\;\leq\;2\,\|\hat{\mathbf{u}}^{\varepsilon}\|_{\mathbf{L}^{2}(S)}^{2}+2\,\|\mathbf{z}^{\varepsilon}\|_{\mathbf{L}^{2}(\mathcal{I}^{\varepsilon}(\omega))}^{2}.
\end{equation}

Let us start by examining the first term on the RHS. By Remark~\ref{rem:boundarylayer} we know that $\mathsf{C}_1^{\varepsilon}\geq\alpha$ on symmetric matrices from $\mathcal{M}^{\varepsilon}(\omega)$, so testing the eigenvalue equation against $\mathbf{u}^{\varepsilon}$ gives $\|e_x(\mathbf{u}^{\varepsilon})\|_{[\mathbf{L}^{2}(\mathcal{M}^{\varepsilon}(\omega))]^d}^{2}\leq\alpha^{-1}s^{\varepsilon}$. Moreover, the scale-invariant bound~\eqref{extensionbound3}, summed over $k\in K^\varepsilon_\omega$, yields
\begin{equation}\label{eq:floor-uhat}
  \|e_x(\hat{\mathbf{u}}^{\varepsilon})\|_{[\mathbf{L}^{2}(S)]^d}^{2}\;\leq\;C\,s^{\varepsilon}.
\end{equation}
Since $\hat{\mathbf{u}}^{\varepsilon}\in\mathbf{H}^{1}_{0}(S)$, Korn's inequality (Theorem~\ref{Korn}) and Poincar\'e's inequality on $S$ then give us $\|\hat{\mathbf{u}}^{\varepsilon}\|_{\mathbf{L}^{2}(S)}^{2}\leq C\,s^{\varepsilon}$.

As for the second term on the RHS, write $\mathsf{C}^{\varepsilon}\coloneqq\mathsf{C}_1^{\varepsilon}+\varepsilon^{2}\mathsf{C}_0^{\varepsilon}$ for the tensor of the form $B^{\varepsilon}$, see~\eqref{differential problem}. By symmetry, the triangle inequality in the $\mathsf{C}^{\varepsilon}$-seminorm and the non-negativity of the integrand (which allows the domain of integration to be enlarged to $S$), together with $B^{\varepsilon}(\mathbf{u}^{\varepsilon},\mathbf{u}^{\varepsilon})=s^{\varepsilon}$, the upper bound $\mathsf{C}^{\varepsilon}\leq\mathsf{C}_0+\mathsf{C}_1\leq\beta\,\mathrm{Id}$ and~\eqref{eq:floor-uhat}, give us
\begin{equation}\label{eq:floor-energy}
  \int_{\mathcal{I}^{\varepsilon}(\omega)}\mathsf{C}^{\varepsilon}e_x(\mathbf{z}^{\varepsilon}):e_x(\mathbf{z}^{\varepsilon})\,\mathrm{d}x\;\leq\;2\,B^{\varepsilon}(\mathbf{u}^{\varepsilon},\mathbf{u}^{\varepsilon})+2\,B^{\varepsilon}(\hat{\mathbf{u}}^{\varepsilon},\hat{\mathbf{u}}^{\varepsilon})\;\leq\;2\,s^{\varepsilon}+2\beta\,\|e_x(\hat{\mathbf{u}}^{\varepsilon})\|^{2}_{[\mathbf{L}^{2}(S)]^d}\;\leq\;C\,s^{\varepsilon}.
\end{equation}
As $\mathsf{C}_1\geq 0$ and $\varepsilon<1$, we have {$\varepsilon^{2}(\mathsf{C}_0+\mathsf{C}_1)(x/\varepsilon,\omega)\leq\mathsf{C}^{\varepsilon}(x)$ on $\mathrm{Sym}_{d}$ for $x\in\mathcal I^\varepsilon(\omega)$}, so~\eqref{ellipticity_inclusion} and~\eqref{eq:floor-energy} give $\alpha\,\varepsilon^{2}\|e_x(\mathbf{z}^{\varepsilon})\|^{2}_{[\mathbf{L}^{2}(\mathcal{I}^{\varepsilon}(\omega))]^d}\leq C\,s^{\varepsilon}$. At the same time, $\mathbf{z}^{\varepsilon}|_{\varepsilon\omega^k}\in\mathbf{H}^{1}_{0}(\varepsilon\omega^{k})$ for every $k\in K^{\varepsilon}_{\omega}$, so Korn's inequality (Theorem~\ref{Korn}, valid on any open set with the absolute constant $2$) followed by the Poincar\'e inequality on a set of diameter $\operatorname{diam}\varepsilon\omega^{k}\leq\varepsilon/2$ (Assumption~\ref{assumption1}), gives us $\|\mathbf{z}^{\varepsilon}\|^{2}_{\mathbf{L}^{2}(\varepsilon\omega^{k})}\leq\tfrac{\varepsilon^{2}}{2}\|e_x(\mathbf{z}^{\varepsilon})\|^{2}_{[\mathbf{L}^{2}(\varepsilon\omega^{k})]^d}$. The zero boundary values dispense with any regularity of $\partial\omega^{k}$, so both constants are independent of $k$ and $\omega$. Summing over $k\in K^{\varepsilon}_{\omega}$, one obtains
\begin{equation}\label{eq:floor-z}
  \|\mathbf{z}^{\varepsilon}\|_{\mathbf{L}^{2}(\mathcal{I}^{\varepsilon}(\omega))}^{2}\;\leq\;\tfrac{\varepsilon^{2}}{2}\,\|e_x(\mathbf{z}^{\varepsilon})\|^{2}_{[\mathbf{L}^{2}(\mathcal{I}^{\varepsilon}(\omega))]^d}\;\leq\;C\,s^{\varepsilon},
\end{equation}
the factor $\varepsilon^{2}$ cancelling the $\varepsilon^{-2}$ carried by $e_x(\mathbf{z}^{\varepsilon})^2$. Combining~\eqref{eq:floor-split}--\eqref{eq:floor-z} gives $1\leq C\,s^{\varepsilon}$, i.e.\ $s^{\varepsilon}\geq 1/C\eqqcolon c_{0}$, uniformly in $\varepsilon<\varepsilon_{0}$ and $\omega$. Since the spectrum of $\mathcal{A}^{\varepsilon}(\omega)$ is discrete, \eqref{eq:spectralfloor} follows.
\end{proof}

Lemma~\ref{lem:Vperp-vanishing} controls the component of the residual $\mathbf{z}^{\varepsilon}=\mathbf{u}^{\varepsilon}-\hat{\mathbf{u}}^{\varepsilon}$ orthogonal to the  space $\mathbf{V}(\mathcal{I}^{\varepsilon}(\omega))$. In other words, writing $\mathbf{z}^{\varepsilon}_{\mathbf{V}}$ for the projection of $\mathbf{z}^{\varepsilon}$ onto $\mathbf{V}(\mathcal{I}^{\varepsilon}(\omega))$, it shows that $\|\mathbf{z}^{\varepsilon}-\mathbf{z}^{\varepsilon}_{\mathbf{V}}\|_{\mathbf{L}^{2}(S)}\to 0$ (recall that $\mathbf{z}^{\varepsilon}$ vanishes on $\mathcal{M}^{\varepsilon}(\omega)$, where $\mathbf{u}^{\varepsilon}=\hat{\mathbf{u}}^{\varepsilon}$). The next result furthers the argument in three moves: \textup{(i)} testing the eigenvalue equation against fields in $\mathbf{V}(\mathcal{I}^{\varepsilon}(\omega))$, we derive a problem solved by $\mathbf{z}^{\varepsilon}_{\mathbf{V}}$ alone, up to defect contributions that vanish by Lemma~\ref{lem:Vperp-vanishing}; \textup{(ii)} we upgrade the weak two-scale convergence of $\mathbf{z}^{\varepsilon}_{\mathbf{V}}$ to strong two-scale convergence, by cross-testing against an auxiliary resolvent problem and exploiting the symmetry of the underlying bilinear form; \textup{(iii)} combining the latter with the strong $\mathbf{L}^{2}$-convergence of the extensions $\hat{\mathbf{u}}^{\varepsilon}$ and the normalisation $\|\mathbf{u}^{\varepsilon}\|_{\mathbf{L}^{2}(S)}=1$, we conclude that the two-scale limit of $\mathbf{u}^{\varepsilon}$ is a non-trivial eigenfunction pair of $\mathcal{A}^{\mathrm{hom}}$, whence $s\in\sigma(\mathcal{A}^{\mathrm{hom}})$.

\begin{lemma}\label{thm:compactness-eigenvalues}
  Under the assumptions of Lemma~\ref{lem:Vperp-vanishing} (namely, the uniform spectral gap of Assumption~\ref{ass:spectral-gap}, and the growth condition of Assumption~\ref{ass:H}), suppose that, for each $\varepsilon>0$, the pair $(s^{\varepsilon},\mathbf{u}^{\varepsilon})$
  satisfies~\eqref{eq:eigenvalue-Aeps}, and that $s^{\varepsilon}\to s\notin\sigma(\mathcal{A}_0)$.
  Then, for a.e.\ $\omega\in\Omega$, there exists a bounded extension
  $\hat{\mathbf{u}}^{\varepsilon}\in\mathbf{H}^{1}_{0}(S)$ of
  $\mathbf{u}^{\varepsilon}|_{\mathcal{M}^{\varepsilon}(\omega)}$ such that, defining 
  $\mathbf{z}^{\varepsilon}_{\mathbf{V}}\in\mathbf{V}(\mathcal{I}^{\varepsilon}(\omega))$ as the $(\mathsf{C}_0+\mathsf{C}_1)^{\varepsilon}$-orthogonal projection of $\mathbf{u}^{\varepsilon}-\hat{\mathbf{u}}^{\varepsilon}$ onto $\mathbf{V}(\mathcal{I}^{\varepsilon}(\omega))$, up to a subsequence, one has
  \begin{equation}\label{eq:zV-strong-twoscale}
    \lim_{\varepsilon\to 0}\int_{\mathcal{I}^{\varepsilon}(\omega)}|\mathbf{z}^{\varepsilon}_{\mathbf{V}}|^{2}
    =\int_{S}\mathbb{E}\!\left[|\overline{\mathbf{z}}_{\mathbf{V}}(x,\cdot)|^{2}\right]\mathrm{d}x, \qquad \overline{\mathbf{z}}_{\mathbf{V}} \in L^2(S;\mathbf V(\Omega)).
  \end{equation}

\end{lemma}

\begin{proof}
Let us begin by recalling that $\mathbf{u}^{\varepsilon}\in\mathbf{H}^{1}_{0}(S)$ satisfies
\[
\int_{S}\mathsf{C}_1^{\varepsilon}\,e_x(\mathbf{u}^{\varepsilon}):e_x(\mathbf{v})
+\varepsilon^{2}\!\int_{S}\mathsf{C}_0^{\varepsilon}\,e_x(\mathbf{u}^{\varepsilon}):e_x(\mathbf{v})  =s^{\varepsilon}\!\int_{S}\mathbf{u}^{\varepsilon}\cdot\mathbf{v}
  \qquad\forall\,\mathbf{v}\in \mathbf{H}^{1}_{0}(S).
\]
{After extending $\mathbf u^\varepsilon$ by zero outside $S$, we apply} Proposition~\ref{extensionoperator} to $\mathbf{u}^{\varepsilon}|_{\mathcal{M}^{\varepsilon}(\omega)}$ on each rescaled inclusion $\varepsilon\omega^{k}$, $k\in K^\varepsilon_\omega$, and glue the extensions to obtain $\hat{\mathbf{u}}^{\varepsilon}\in\mathbf{H}^{1}_{0}(S)$. By Remark~\ref{rem:boundarylayer}, $\mathsf{C}_1^{\varepsilon}\geq\alpha$ on symmetric matrices in $\mathcal{M}^{\varepsilon}(\omega)$; hence, testing the eigenvalue equation against $\mathbf{u}^{\varepsilon}$ and using the boundedness of $\{s^{\varepsilon}\}$ we obtain
\[
  \|e_x(\mathbf{u}^{\varepsilon})\|^{2}_{[\mathbf{L}^{2}(\mathcal{M}^{\varepsilon}(\omega))]^d}\;\le\;\alpha^{-1}\!\int_{S}\mathsf{C}_1^{\varepsilon}\,e_x(\mathbf{u}^{\varepsilon}):e_x(\mathbf{u}^{\varepsilon})\;\le\;\alpha^{-1}s^{\varepsilon}\;\le\;C.
\]
The symmetric-gradient bound~\eqref{extensionbound3} is scale-invariant; summing it over $k\in K^\varepsilon_\omega$ gives $$\|e_x(\hat{\mathbf{u}}^{\varepsilon})\|_{[\mathbf{L}^{2}(S)]^d}\le C\,\|e_x(\mathbf{u}^{\varepsilon})\|_{[\mathbf{L}^{2}(\mathcal{M}^{\varepsilon}(\omega))]^d}\le C\,.$$ Since $\hat{\mathbf{u}}^{\varepsilon}\in\mathbf{H}^1_0(S)$, Korn's inequality (Theorem~\ref{Korn}) and Poincar\'e's inequality on $S$ yield a constant $C>0$, independent of $\varepsilon$ and $\omega$, such that
\begin{equation}\label{eq:uhat-bound}
  \|\hat{\mathbf{u}}^{\varepsilon}\|_{\mathbf{H}^{1}(S)}\leq C.
\end{equation}
Recall from Definition~\ref{operator} that $\mathsf{C}_0^{\varepsilon}=\mathds{1}_{\mathcal{I}^{\varepsilon}(\omega)}\mathsf{C}_0(\cdot/\varepsilon,\omega)$ vanishes on $\mathcal{M}^{\varepsilon}(\omega)$ by construction. Under partial degeneracy of $\mathsf{C}_1$, however, the stiff tensor $\mathsf{C}_1^{\varepsilon}$ does \emph{not} vanish on $\mathcal{I}^{\varepsilon}(\omega)$: its defining property is only that $\mathsf{C}_1$ has a non-trivial kernel under the action $\mathbf{u}\mapsto\mathsf{C}_1\,e_x(\mathbf{u})$, captured by the constraint space $\mathbf{V}(\cdot)$ from~\eqref{eq:V}. This partial degeneracy means that the reduction of the eigenvalue equation cannot be obtained by killing the $\mathsf{C}_1^{\varepsilon}$-integrals via support properties of the test field; the reduction must instead proceed by restricting the test space to $\mathbf{V}(\mathcal{I}^{\varepsilon}(\omega))$, as we now explain.

Since $\hat{\mathbf{u}}^{\varepsilon}=\mathbf{u}^{\varepsilon}$ on $\mathcal{M}^{\varepsilon}(\omega)$, $\mathbf{z}^{\varepsilon}:=\mathbf{u}^{\varepsilon}-\hat{\mathbf{u}}^{\varepsilon}\in\mathbf{H}^{1}_{0}(\mathcal{I}^{\varepsilon}(\omega))$. Substituting $\mathbf{u}^{\varepsilon}=\hat{\mathbf{u}}^{\varepsilon}+\mathbf{z}^{\varepsilon}$ into the eigenvalue equation and rearranging the $\hat{\mathbf{u}}^{\varepsilon}$-contributions to the right-hand side yields the identity
\begin{equation}\label{eq:zeps-problem}
\begin{split}
  &\int_{S}\mathsf{C}_1^{\varepsilon}\,e_x(\mathbf{z}^{\varepsilon}):e_x(\mathbf{v})
  +\varepsilon^{2}\!\int_{\mathcal{I}^{\varepsilon}(\omega)}\mathsf{C}_0^{\varepsilon}\,e_x(\mathbf{z}^{\varepsilon}):e_x(\mathbf{v})
  -s^{\varepsilon}\!\int_{S}\mathbf{z}^{\varepsilon}\cdot\mathbf{v}\\
  &\qquad=s^{\varepsilon}\!\int_{S}\hat{\mathbf{u}}^{\varepsilon}\cdot\mathbf{v}
  -\int_{S}\mathsf{C}_1^{\varepsilon}\,e_x(\hat{\mathbf{u}}^{\varepsilon}):e_x(\mathbf{v})
  -\varepsilon^{2}\!\int_{\mathcal{I}^{\varepsilon}(\omega)}\mathsf{C}_0^{\varepsilon}\,e_x(\hat{\mathbf{u}}^{\varepsilon}):e_x(\mathbf{v})
  \qquad\forall\,\mathbf{v}\in \mathbf{H}^{1}_{0}(S),
\end{split}
\end{equation}
where the $\mathsf{C}_0^{\varepsilon}$-integrals have been restricted to $\mathcal{I}^{\varepsilon}(\omega)$ using $\mathsf{C}_0^{\varepsilon}=\mathds{1}_{\mathcal{I}^{\varepsilon}(\omega)}\mathsf{C}_0(x/\epsilon,\omega)$.

\smallskip
\noindent\emph{Restriction of the test space to $\mathbf{V}$.}
We now restrict to test functions $\mathbf{v}\in\mathbf{V}(\mathcal{I}^{\varepsilon}(\omega))$, extended by zero to $S$. Such $\mathbf{v}$ vanish on $\mathcal{M}^{\varepsilon}(\omega)$ and satisfy $\mathsf C_1^\varepsilon e_x(\mathbf v)=0$ on $\mathcal I^\varepsilon(\omega)$ by~\eqref{eq:V-scaled}. By the symmetry of the fourth-order tensor $\mathsf{C}_1$, for any $w\in\mathbf{H}^{1}(S)$ we have
\[
  \int_{S}\mathsf{C}_1^{\varepsilon}\,e_x(w):e_x(\mathbf{v})
  =\int_{\mathcal{I}^{\varepsilon}(\omega)}\mathsf{C}_1^{\varepsilon}\,e_x(w):e_x(\mathbf{v})
  =\int_{\mathcal{I}^{\varepsilon}(\omega)}e_x(w):\mathsf{C}_1^{\varepsilon}\,e_x(\mathbf{v})
  =0,
\]
where the first equality uses $\mathbf{v}=0$ on $\mathcal{M}^{\varepsilon}(\omega)$ and the third one uses $\mathsf C_1^\varepsilon(x)=\mathsf C_1(x/\varepsilon,\omega)$ on $\mathcal I^\varepsilon(\omega)$ together with the constraint $\mathsf C_1^\varepsilon e_x(\mathbf v)=0$. The $\mathsf{C}_1^{\varepsilon}$-integrals in~\eqref{eq:zeps-problem} thus vanish identically for V-valued test fields, and the mass integrals reduce to integrals over $\mathcal{I}^{\varepsilon}(\omega)$. Hence~\eqref{eq:zeps-problem} becomes
\begin{equation}\label{eq:zeps-reduced}
  \varepsilon^{2}\!\int_{\mathcal{I}^{\varepsilon}(\omega)}\mathsf{C}_0^{\varepsilon}\,e_x(\mathbf{z}^{\varepsilon}):e_x(\mathbf{v})
  -s^{\varepsilon}\!\int_{\mathcal{I}^{\varepsilon}(\omega)}\mathbf{z}^{\varepsilon}\cdot\mathbf{v}
  =s^{\varepsilon}\!\int_{\mathcal{I}^{\varepsilon}(\omega)}\hat{\mathbf{u}}^{\varepsilon}\cdot\mathbf{v}
  -\varepsilon^{2}\!\int_{\mathcal{I}^{\varepsilon}(\omega)}\mathsf{C}_0^{\varepsilon}\,e_x(\hat{\mathbf{u}}^{\varepsilon}):e_x(\mathbf{v})
\end{equation}
for all $\mathbf{v}\in\mathbf{V}(\mathcal{I}^{\varepsilon}(\omega))$. {For these test fields, extended by zero to $S$, the constraint kills the $\mathsf C_1^\varepsilon$-pairing, so the left-hand side of~\eqref{eq:zeps-reduced} is
\[
 B^\varepsilon(\mathbf z^\varepsilon,\mathbf v)
 -s^\varepsilon(\mathbf z^\varepsilon,\mathbf v)_{\mathbf L^2(S)}.
\]
This identity requires the constraint only on the test field $\mathbf v$ and constrains $\mathbf z^\varepsilon$ only through its action on such fields.} Under partial degeneracy, no uniform $\mathbf{H}^{1}$-bound on $\mathbf{z}^{\varepsilon}$ itself is available from~\eqref{eq:zeps-reduced}, and the appropriate object to control is the restriction of $\mathbf{z}^{\varepsilon}$ on the space $\mathbf{V}$.

\smallskip
\noindent\emph{The function $\mathbf{z}^{\varepsilon}_{\mathbf{V}}$.}
In view of~\eqref{eq:uhat-bound}, the sequence $(\hat{\mathbf{u}}^{\varepsilon})$ is weakly compact in $\mathbf{H}^{1}_{0}(S)$. Up to a subsequence, one has $\hat{\mathbf{u}}^{\varepsilon}\rightharpoonup\hat{\mathbf{u}}$ in $\mathbf{H}^{1}_{0}(S)$ for some $\hat{\mathbf{u}}\in\mathbf{H}^{1}_{0}(S)$, and hence $\hat{\mathbf{u}}^{\varepsilon}\to\hat{\mathbf{u}}$ strongly in $\mathbf{L}^{2}(S)$ by the Rellich--Kondrachov theorem. By Proposition~\ref{propertiestwoscaleconvergence}(b), $\hat{\mathbf{u}}^{\varepsilon}$ converges strongly in the two-scale sense to the $\omega$-independent limit $\hat{\mathbf{u}}$. Consequently,
\[
  s^{\varepsilon}\,\mathds{1}_{\mathcal{I}^{\varepsilon}(\omega)}\,\hat{\mathbf{u}}^{\varepsilon}\;\xrightharpoonup{2}\;s\,\hat{\mathbf{u}}(x)\,\overline{\mathds{1}}_{\mathcal{O}}(\omega)\qquad\text{in }\mathbf{L}^{2}(S\times\Omega),
\]
where $\mathcal{O}=\{\omega\in\Omega:0\in\widetilde\omega\}$ is defined by~\eqref{eq:Ocal_B}. Note that every $\overline{\mathbf{v}}\in\mathbf{V}(\Omega)$ satisfies $\overline{\mathbf{v}}=\overline{\mathds{1}}_{\mathcal{O}}\overline{\mathbf{v}}$ a.s.\ (elements of $\mathbf{V}(\Omega)$ vanish outside the inclusion phase), so $\mathbb{E}[\hat{\mathbf{u}}\,\overline{\mathds{1}}_{\mathcal{O}}\cdot\overline{\mathbf{v}}]=\mathbb{E}[\hat{\mathbf{u}}\cdot\overline{\mathbf{v}}]$; this is the only way the limit density enters below.

Let $\mathbf{z}^{\varepsilon\;\perp}_{\mathbf{V}}$ denote the inclusion-wise $(\mathsf{C}_0+\mathsf{C}_1)^{\varepsilon}$-orthogonal projection of $\mathbf{z}^{\varepsilon}$ onto $\mathbf{V}(\varepsilon\omega^{k})^{\perp_{(\mathsf{C}_0+\mathsf{C}_1)^{\varepsilon}}}$, as introduced in Lemma~\ref{lem:Vperp-vanishing}. Define
\begin{equation}\label{eq:zepsV-def}
\mathbf{z}^{\varepsilon}_{\mathbf{V}}\;\coloneqq\;\mathbf{z}^{\varepsilon}-\mathbf{z}^{\varepsilon\;\perp}_{\mathbf{V}}\;\in\;\mathbf{V}(\mathcal{I}^{\varepsilon}(\omega)).
\end{equation}
By construction, $\mathbf{z}^{\varepsilon}_{\mathbf{V}}$ is the $(\mathsf{C}_0+\mathsf{C}_1)^{\varepsilon}$-orthogonal projection of $\mathbf{z}^{\varepsilon}$ onto $\mathbf{V}(\mathcal{I}^{\varepsilon}(\omega))$.

\smallskip
\noindent\emph{Orthogonality of $\mathbf{z}^{\varepsilon\;\perp}_{\mathbf{V}}$.} For every $\mathbf{v}\in\mathbf{V}(\mathcal{I}^{\varepsilon}(\omega))$, the $(\mathsf{C}_0+\mathsf{C}_1)^{\varepsilon}$-orthogonality of $\mathbf{z}^{\varepsilon\;\perp}_{\mathbf{V}}$ yields
\[
  \int_{\mathcal{I}^{\varepsilon}(\omega)}(\mathsf{C}_0+\mathsf{C}_1)^{\varepsilon}\,\nabla_x\mathbf{z}^{\varepsilon\;\perp}_{\mathbf{V}}:\nabla_x\mathbf{v}\,\mathrm{d}x\;=\;0.
\]
By symmetry of $\mathsf{C}_1$ and the constraint $\mathsf C_1^\varepsilon e_x(\mathbf v)=0$ on $\mathcal I^\varepsilon(\omega)$, the $\mathsf{C}_1^{\varepsilon}$-contribution vanishes. The symmetry of $\mathsf{C}_0$ then allows to switch from gradients to symmetric gradients, therefore giving
\begin{equation}\label{eq:phi-C0-orthog}
  \int_{\mathcal{I}^{\varepsilon}(\omega)}\mathsf{C}_0^{\varepsilon}\,e_x(\mathbf{z}^{\varepsilon\;\perp}_{\mathbf{V}}):e_x(\mathbf{v})\,\mathrm{d}x\;=\;0
  \qquad\forall\,\mathbf{v}\in\mathbf{V}(\mathcal{I}^{\varepsilon}(\omega)).
\end{equation}

\smallskip
\noindent\emph{Vanishing of the remainder.} Substituting $\mathbf{z}^{\varepsilon}=\mathbf{z}^{\varepsilon}_{\mathbf{V}}+\mathbf{z}^{\varepsilon\;\perp}_{\mathbf{V}}$ into~\eqref{eq:zeps-reduced} and using~\eqref{eq:phi-C0-orthog}, we obtain
\begin{equation}\label{eq:zepsV-problem}
  B^{\varepsilon}(\mathbf{z}^{\varepsilon}_{\mathbf{V}},\mathbf{v})-s^{\varepsilon}(\mathbf{z}^{\varepsilon}_{\mathbf{V}},\mathbf{v})_{\mathbf L^2(S)}
  \;=\;s^{\varepsilon}\!\int_{\mathcal{I}^{\varepsilon}(\omega)}\hat{\mathbf{u}}^{\varepsilon}\cdot\mathbf{v}
  -\varepsilon^{2}\!\int_{\mathcal{I}^{\varepsilon}(\omega)}\mathsf{C}_0^{\varepsilon}\,e_x(\hat{\mathbf{u}}^{\varepsilon}):e_x(\mathbf{v})
  +s^{\varepsilon}\!\int_{\mathcal{I}^{\varepsilon}(\omega)}\mathbf{z}^{\varepsilon\;\perp}_{\mathbf{V}}\cdot\mathbf{v}
\end{equation}
for all $\mathbf{v}\in\mathbf{V}(\mathcal{I}^{\varepsilon}(\omega))$.
The additional defect term $s^{\varepsilon}\!\int\mathbf{z}^{\varepsilon\;\perp}_{\mathbf{V}}\cdot\mathbf{v}$ is controlled by $|s^{\varepsilon}|\,\|\mathbf{z}^{\varepsilon\;\perp}_{\mathbf{V}}\|_{\mathbf{L}^{2}(\mathcal{I}^{\varepsilon}(\omega))}\|\mathbf{v}\|_{\mathbf{L}^{2}(\mathcal{I}^{\varepsilon}(\omega))}$ and vanishes as $\varepsilon\to 0$ by~\eqref{eq:phiVperp-vanish}.

\smallskip
\noindent\emph{Uniform bounds on $\mathbf{z}^{\varepsilon}_{\mathbf{V}}$.} By $(\mathsf{C}_0+\mathsf{C}_1)^{\varepsilon}$-Pythagoras, \eqref{ellipticity_inclusion} and~\eqref{eq:B1-bound}, we get
\[
  \varepsilon^{2}\|\nabla_x\mathbf{z}^{\varepsilon}_{\mathbf{V}}\|_{[\mathbf{L}^{2}(\mathcal{I}^{\varepsilon}(\omega))]^d}^{2}\;\le\;\tfrac{2}{\alpha}\,\varepsilon^{2}\,\|\mathbf{z}^{\varepsilon}_{\mathbf{V}}\|_{(\mathsf{C}_0+\mathsf{C}_1)^{\varepsilon},\mathcal{I}^{\varepsilon}(\omega)}^{2}\;\le\;\tfrac{2}{\alpha}\,\varepsilon^{2}\,\|\mathbf{z}^{\varepsilon}\|_{(\mathsf{C}_0+\mathsf{C}_1)^{\varepsilon},\mathcal{I}^{\varepsilon}(\omega)}^{2}\;\le\;C\,.
  \]
Here the factor $2$ comes from Korn's inequality (Theorem~\ref{Korn}). For the $\mathbf{L}^{2}$ norm, the a priori bound $\|\mathbf{u}^{\varepsilon}\|_{\mathbf{L}^{2}(S)}=1$, the extension bound~\eqref{eq:uhat-bound}, and~\eqref{eq:phiVperp-vanish} imply $\|\mathbf{z}^{\varepsilon}_{\mathbf{V}}\|_{\mathbf{L}^{2}(\mathcal{I}^{\varepsilon}(\omega))}\le\|\mathbf{z}^{\varepsilon}\|_{\mathbf{L}^{2}(\mathcal{I}^{\varepsilon}(\omega))}+\|\mathbf{z}^{\varepsilon\;\perp}_{\mathbf{V}}\|_{\mathbf{L}^{2}(\mathcal{I}^{\varepsilon}(\omega))}\le C$. Combining the various contributions, we obtain
\begin{equation}\label{eq:zepsV-uniform}
\varepsilon\|\nabla_x\mathbf{z}^{\varepsilon}_{\mathbf{V}}\|_{[\mathbf{L}^{2}(\mathcal{I}^{\varepsilon}(\omega))]^d}
  +\|\mathbf{z}^{\varepsilon}_{\mathbf{V}}\|_{\mathbf{L}^{2}(\mathcal{I}^{\varepsilon}(\omega))}\le C,
\end{equation}
uniformly in $\varepsilon>0$. Since $s^{\varepsilon}\to s\notin\sigma(\mathcal{A}_0)$,~\eqref{eq:Tespec} together with the closedness of $\sigma(\mathcal{A}_0)$ yield $c_{0}>0$ and $\varepsilon_{0}>0$ such that $\mathrm{dist}(s^{\varepsilon},\sigma\,\mathcal{T}^{\varepsilon})\ge c_{0}$ for all $\varepsilon<\varepsilon_{0}$; this spectral gap will be exploited below in the analysis of the auxiliary problem~\eqref{eq:meps-problem}.

\smallskip
\noindent\emph{Weak two-scale limit of $\mathbf{z}^{\varepsilon}_{\mathbf{V}}$.}
Fix $\psi\in C_c^\infty(S)$ and
$\overline{\mathbf w}\in\mathcal D_{\mathbf V}$,
with stationary realisation $\mathbf w(\cdot,\omega_0)$.
The coordinates of $\overline{\mathbf w}$,
$\nabla_\omega\overline{\mathbf w}$,
$e_\omega(\overline{\mathbf w})$ and
$\overline{\mathsf C}_0e_\omega(\overline{\mathbf w})$
belong to $\mathcal D$ by
Remark~\ref{rem:omega0convention}. The ``obvious'' field $\psi(x)\,\mathbf{w}(x/\varepsilon,\omega)$ does not, in general, lie in $\mathbf{V}(\mathcal{I}^{\varepsilon}(\omega))$: the constraint $\mathsf{C}_1\,e_x(\cdot)=0$ is not stable under multiplication by $x$-dependent scalars, since $\mathsf{C}_1\,e_x\bigl(\psi\,\mathbf{w}(\cdot/\varepsilon)\bigr)=\mathsf{C}_1\bigl(\nabla_x\psi\odot\mathbf{w}(\cdot/\varepsilon)\bigr)\neq 0$. We therefore test our equation with
\begin{equation}\label{eq:modulatedtest}
  \widetilde{\boldsymbol{\Psi}}^{\varepsilon}(x)\coloneqq\sum_{k\in K^{\varepsilon}_{\omega}}\psi(x^{\varepsilon}_{k})\,\mathbf{w}(x/\varepsilon,\omega)\,\mathds{1}_{\varepsilon\omega^{k}}(x),
\end{equation}
where $x^{\varepsilon}_{k}\coloneqq\varepsilon\,x_{0}^{k}(\omega)$. For a.e.\ $\omega$, the restriction of $\mathbf{w}(\cdot/\varepsilon,\omega)$ to each $\varepsilon\omega^{k}$ belongs to $\mathbf{H}^{1}_{0}(\varepsilon\omega^{k})$ and satisfies the constraint (this is the fibrewise restriction property used in the proof of Lemma~\ref{lemma4.6}); each summand of~\eqref{eq:modulatedtest} is a scalar multiple of such a field, and the constraint is linear on each inclusion, so $\widetilde{\boldsymbol{\Psi}}^{\varepsilon}\in\mathbf{V}(\mathcal{I}^{\varepsilon}(\omega))$.

{By Remark~\ref{rem:boundarylayer}, $\psi$ vanishes on $\mathcal B^\varepsilon$ for small $\varepsilon$. Both $\widetilde{\boldsymbol\Psi}^\varepsilon$ and $\psi\mathbf w(\cdot/\varepsilon,\omega)$ therefore vanish on $S\setminus\mathcal I^\varepsilon$, so their $\mathbf L^2(S)$ difference equals their $\mathbf L^2(\mathcal I^\varepsilon)$ difference.} Since $\operatorname{diam}(\varepsilon\omega^{k})\leq\varepsilon/2$ and $x^{\varepsilon}_{k}$ lies within distance $C\varepsilon$ of $\varepsilon\omega^{k}$ (Assumption~\ref{assumption1}), we have $|\psi(x)-\psi(x^{\varepsilon}_{k})|\leq C\varepsilon\,\|\nabla_x\psi\|_{\infty}$ on $\varepsilon\omega^{k}$, and hence
\[
  \bigl\|\widetilde{\boldsymbol{\Psi}}^{\varepsilon}-\psi(\cdot)\,\mathbf{w}(\cdot/\varepsilon,\omega)\bigr\|_{\mathbf{L}^{2}(\mathcal{I}^{\varepsilon}(\omega))}\;\leq\;C\varepsilon\,\|\nabla_x\psi\|_{\infty}\,\|\mathbf{w}(\cdot/\varepsilon,\omega)\|_{\mathbf{L}^{2}(\mathcal{I}^{\varepsilon}(\omega))}\;\leq\;C\varepsilon\;\longrightarrow\;0.
\]
As $\psi(\cdot)\,\mathbf{w}(\cdot/\varepsilon,\omega)$ converges strongly in the two-scale sense to $\psi\,\overline{\mathbf{w}}$ (Proposition~\ref{propertiestwoscaleconvergence}(e)), so does $\widetilde{\boldsymbol{\Psi}}^{\varepsilon}$. Moreover, on each inclusion $\widetilde{\boldsymbol{\Psi}}^{\varepsilon}$ is an $x$-constant multiple of $\mathbf{w}(x/\varepsilon)$, so
\[
  \varepsilon\, e_x\bigl(\widetilde{\boldsymbol{\Psi}}^{\varepsilon}\bigr)(x)=\psi(x^{\varepsilon}_{k})\,(e_{y}\mathbf{w})(x/\varepsilon,\omega)\quad\text{on }\varepsilon\omega^{k},
\]
with no $\nabla_x\psi$-contribution at all, and $\varepsilon\,e_x(\widetilde{\boldsymbol{\Psi}}^{\varepsilon})$ converges strongly in the two-scale sense to $\psi(x)\,e_{\omega}(\overline{\mathbf{w}})$ by the same $O(\varepsilon)$ comparison. The same comparison also gives the
convergence
\[
    \varepsilon\mathsf C_0^\varepsilon
       e_x(\widetilde{\boldsymbol\Psi}^{\varepsilon})
    \xrightarrow{2}
    \psi\,\overline{\mathsf C}_0
       e_\omega(\overline{\mathbf w}).
\]
Indeed, boundedness of $\mathsf C_0^\varepsilon$
preserves the $O(\varepsilon)$ comparison error.
On the compact support of the comparison fields,
Remark~\ref{rem:boundarylayer} identifies
$\mathsf C_0^\varepsilon$ with its stationary expression
for small $\varepsilon$.
The remaining sampled field converges strongly by
Proposition~\ref{propertiestwoscaleconvergence}\textup{(e)},
since the coordinates of
$\overline{\mathsf C}_0e_\omega(\overline{\mathbf w})$
belong to $\mathcal D$.

Let us now test~\eqref{eq:zepsV-problem} with $\mathbf{v}=\widetilde{\boldsymbol{\Psi}}^{\varepsilon}$. The additional defect term in \eqref{eq:zepsV-problem} is controlled by
\[
  \Bigl|s^{\varepsilon}\!\int_{\mathcal{I}^{\varepsilon}(\omega)}\mathbf{z}^{\varepsilon\;\perp}_{\mathbf{V}}\cdot\widetilde{\boldsymbol{\Psi}}^{\varepsilon}\Bigr|\;\le\;|s^{\varepsilon}|\,\|\mathbf{z}^{\varepsilon\;\perp}_{\mathbf{V}}\|_{\mathbf{L}^{2}(\mathcal{I}^{\varepsilon}(\omega))}\,\|\widetilde{\boldsymbol{\Psi}}^{\varepsilon}\|_{\mathbf{L}^{2}(S)}\;\longrightarrow\;0
\]
by~\eqref{eq:phiVperp-vanish} and the uniform $\mathbf{L}^{2}$-boundedness of $\widetilde{\boldsymbol{\Psi}}^{\varepsilon}$ established above.
Using the uniform bound \eqref{eq:zepsV-uniform} on $(\mathbf{z}^\varepsilon_{\mathbf{V}})$ and Proposition~\ref{propertiestwoscaleconvergence}(d), up to a subsequence we have that $\varepsilon\nabla_x\mathbf{z}^{\varepsilon}_{\mathbf{V}}\xrightharpoonup{2}\nabla_{\!\omega}\overline{\mathbf{z}}_{\mathbf{V}}$
  and $\mathbf{z}^{\varepsilon}_{\mathbf{V}}\xrightharpoonup{2}\overline{\mathbf{z}}_{\mathbf{V}}$ with
  $\overline{\mathbf{z}}_{\mathbf{V}}\in L^2(S;\mathbf H^1(\Omega))$. The limit belongs to $L^2(S;\mathbf V(\Omega))$.
To identify its support, test the two-scale convergence
against $\varphi(x)\overline\chi_1\overline{\mathbf f}$,
where $\varphi\in C_c^\infty(S)$ and
$\overline{\mathbf f}\in\mathcal D_\infty^d$.
These tests have coordinates in $\mathcal D$.
The corresponding pairings vanish because
$\mathbf z_{\mathbf V}^\varepsilon$ is supported on
the inclusions. Density therefore yields
$\overline\chi_1\overline{\mathbf z}_{\mathbf V}=0$.

For the constraint, use the tests
$\varphi(x)\overline{\mathsf C}_1^{1/2}
 \overline{\boldsymbol\Xi}$ with
$\overline{\boldsymbol\Xi}
 \in\mathcal D_\infty^{d\times d}$.
Their coordinates also belong to $\mathcal D$.
The identity
$(\mathsf C_1^\varepsilon)^{1/2}
 e_x(\mathbf z_{\mathbf V}^\varepsilon)=0$
is then preserved in the limit as in~\eqref{uinV}.
Density gives
$\overline{\mathsf C}_1^{1/2}
 e_\omega(\overline{\mathbf z}_{\mathbf V})=0$,
and hence
$\overline{\mathbf z}_{\mathbf V}
 \in L^2(S;\mathbf V(\Omega))$. Taking
  the two-scale limit in \eqref{eq:zepsV-problem} using the strong two-scale convergence of
$\widetilde{\boldsymbol\Psi}^{\varepsilon}$ and of
$\varepsilon\mathsf C_0^\varepsilon
 e_x(\widetilde{\boldsymbol\Psi}^{\varepsilon})$
established above, we obtain
\begin{equation}\label{eq:z-limit}
\mathbb{E}\!\left[\overline{\mathsf{C}}_0\,e_\omega(\overline{\mathbf{z}}_{\mathbf{V}}(x,\cdot))
      :e_\omega(\overline{\mathbf{v}})\right]
  -s\,\mathbb{E}\!\left[\overline{\mathbf{z}}_{\mathbf{V}}(x,\cdot)\cdot\overline{\mathbf{v}}\right]
  =s\,\mathbb{E}\!\left[\hat{\mathbf{u}}(x)\cdot\overline{\mathbf{v}}\right]
  \qquad\forall\,\overline{\mathbf{v}}\in\mathbf{V}(\Omega).
\end{equation}
Taking the limit yields~\eqref{eq:z-limit} for $\overline{\mathbf{v}}\in\mathcal{D}_{\mathbf{V}}$ only, since these are the fields that were evaluated along the orbit. The identity extends to all $\overline{\mathbf{v}}\in\mathbf{V}(\Omega)$ as stated because both sides are continuous in $\overline{\mathbf{v}}$ for the norm of $\mathbf{H}^{1}(\Omega)$ --- the tensors being bounded --- and $\mathcal{D}_{\mathbf{V}}$ is $\mathbf{H}^{1}(\Omega)$-dense in $\mathbf{V}(\Omega)$ by Lemma~\ref{lem:admissible}.

\smallskip
\noindent\emph{Cross-testing with the auxiliary problem.}
We next consider an auxiliary problem: find
$\mathbf{m}^{\varepsilon}\in\mathbf{V}(\mathcal{I}^{\varepsilon}(\omega))$ such that
\begin{equation}\label{eq:meps-problem}
  B^{\varepsilon}(\mathbf{m}^{\varepsilon},\mathbf{v})-s^{\varepsilon}(\mathbf{m}^{\varepsilon},\mathbf{v})_{\mathbf L^2(S)}
  =s^{\varepsilon}\!\int_{\mathcal{I}^{\varepsilon}(\omega)}\mathbf{z}^{\varepsilon}_{\mathbf{V}}\cdot\mathbf{v}
  \qquad\forall\,\mathbf{v}\in\mathbf{V}(\mathcal{I}^{\varepsilon}(\omega)).
\end{equation}
Lemma~\ref{rem:softresolventbound}, applied with source
$\mathbf{f}^{\varepsilon}\coloneqq s^{\varepsilon}\mathbf{z}^{\varepsilon}_{\mathbf{V}}$ and spectral
parameter $\lambda\coloneqq s^{\varepsilon}$, together with~\eqref{eq:zepsV-uniform}, yields a
unique solution $\mathbf{m}^{\varepsilon}$ satisfying
\[
  \varepsilon\|\nabla_x\mathbf{m}^{\varepsilon}\|_{[\mathbf{L}^{2}(\mathcal{I}^{\varepsilon}(\omega))]^d}
  +\|\mathbf{m}^{\varepsilon}\|_{\mathbf{L}^{2}(\mathcal{I}^{\varepsilon}(\omega))}\le C,
\]
uniformly in $\varepsilon<\varepsilon_{0}$. Proposition~\ref{prop:softtwoscaleresolvent} (stated for a fixed spectral parameter, and applied here along the sequence $\lambda=s^{\varepsilon}\to s$ --- its proof uses only the uniform bound above and the convergence $s^{\varepsilon}\to s$) then
gives $\mathbf{m}^{\varepsilon}\xrightharpoonup{2}\overline{\mathbf{m}}\in
L^2(S;\mathbf V(\Omega))$ with
\begin{equation}\label{eq:m-limit}
  \mathbb{E}\!\left[\overline{\mathsf{C}}_0\,e_\omega(\overline{\mathbf{m}}(x,\cdot))
      :e_\omega(\overline{\mathbf{v}})\right]
  -s\,\mathbb{E}\!\left[\overline{\mathbf{m}}(x,\cdot)\cdot\overline{\mathbf{v}}\right]
  =s\,\mathbb{E}\!\left[\overline{\mathbf{z}}_{\mathbf{V}}(x,\cdot)\cdot\overline{\mathbf{v}}\right]
  \qquad\forall\,\overline{\mathbf{v}}\in\mathbf{V}(\Omega),
\end{equation}
for a.e.\ $x\in S$.

We now close the argument. Testing~\eqref{eq:zepsV-problem} against
$\mathbf{v}=\mathbf{m}^{\varepsilon}\in\mathbf{V}(\mathcal{I}^{\varepsilon}(\omega))$
gives
\[
  B^{\varepsilon}(\mathbf{z}^{\varepsilon}_{\mathbf{V}},\mathbf{m}^{\varepsilon})-s^{\varepsilon}(\mathbf{z}^{\varepsilon}_{\mathbf{V}},\mathbf{m}^{\varepsilon})_{\mathbf L^2(S)}
  =s^{\varepsilon}\!\int_{\mathcal{I}^{\varepsilon}(\omega)}\hat{\mathbf{u}}^{\varepsilon}\cdot\mathbf{m}^{\varepsilon}
  -\varepsilon^{2}\!\int_{\mathcal{I}^{\varepsilon}(\omega)}\mathsf{C}_0^{\varepsilon}\,
    e_x(\hat{\mathbf{u}}^{\varepsilon}):e_x(\mathbf{m}^{\varepsilon})
  +s^{\varepsilon}\!\int_{\mathcal{I}^{\varepsilon}(\omega)}\mathbf{z}^{\varepsilon\;\perp}_{\mathbf{V}}\cdot\mathbf{m}^{\varepsilon}.
\]
Symmetrically, testing~\eqref{eq:meps-problem} with
$\mathbf{v}=\mathbf{z}^{\varepsilon}_{\mathbf{V}}\in\mathbf{V}(\mathcal{I}^{\varepsilon}(\omega))$
gives
\[
  B^{\varepsilon}(\mathbf{m}^{\varepsilon},\mathbf{z}^{\varepsilon}_{\mathbf{V}})-s^{\varepsilon}(\mathbf{m}^{\varepsilon},\mathbf{z}^{\varepsilon}_{\mathbf{V}})_{\mathbf L^2(S)}
  =s^{\varepsilon}\!\int_{\mathcal{I}^{\varepsilon}(\omega)}|\mathbf{z}^{\varepsilon}_{\mathbf{V}}|^{2}.
\]
By Lemma~\ref{lem:spectral-floor}, $s=\lim s^{\varepsilon}\geq c_{0}>0$. In particular $s\neq 0$ and $1/s^{\varepsilon}\leq 2/c_{0}$ for all $\varepsilon$ small enough, which we use freely below. {The two LHS agree}, so we arrive at the identity
\begin{equation}\label{eq:zepsV-identity}
  \int_{\mathcal{I}^{\varepsilon}(\omega)}|\mathbf{z}^{\varepsilon}_{\mathbf{V}}|^{2}
  =\int_{\mathcal{I}^{\varepsilon}(\omega)}\hat{\mathbf{u}}^{\varepsilon}\cdot\mathbf{m}^{\varepsilon}
  -\frac{\varepsilon^{2}}{s^{\varepsilon}}\!\int_{\mathcal{I}^{\varepsilon}(\omega)}\mathsf{C}_0^{\varepsilon}\,e_x(\hat{\mathbf{u}}^{\varepsilon}):e_x(\mathbf{m}^{\varepsilon})
  +\int_{\mathcal{I}^{\varepsilon}(\omega)}\mathbf{z}^{\varepsilon\;\perp}_{\mathbf{V}}\cdot\mathbf{m}^{\varepsilon}.
\end{equation}
By Cauchy--Schwarz, the boundedness of $\mathsf{C}_0^{\varepsilon}$ and of
$e_x(\hat{\mathbf{u}}^{\varepsilon})$ in $\mathbf{L}^{2}(S)$ from~\eqref{eq:uhat-bound}, together with the bound
\begin{equation}
\varepsilon\|\nabla_x\mathbf{m}^{\varepsilon}\|_{[\mathbf{L}^{2}(\mathcal{I}^{\varepsilon}(\omega))]^d}\le C,
\end{equation}
imply that the second term in the right-hand side of~\eqref{eq:zepsV-identity} is bounded by $C\varepsilon$ and hence vanishes as
$\varepsilon\to 0$. The third term in the RHS is estimated as
\[
  \Bigl|\int_{\mathcal{I}^{\varepsilon}(\omega)}\mathbf{z}^{\varepsilon\;\perp}_{\mathbf{V}}\cdot\mathbf{m}^{\varepsilon}\Bigr|\;\le\;\|\mathbf{z}^{\varepsilon\;\perp}_{\mathbf{V}}\|_{\mathbf{L}^{2}(\mathcal{I}^{\varepsilon}(\omega))}\,\|\mathbf{m}^{\varepsilon}\|_{\mathbf{L}^{2}(\mathcal{I}^{\varepsilon}(\omega))}\;\longrightarrow\;0
\]
by~\eqref{eq:phiVperp-vanish} and the uniform $\mathbf{L}^{2}$-bound on $\mathbf{m}^{\varepsilon}$. Therefore
\[
  \lim_{\varepsilon\to 0}\int_{\mathcal{I}^{\varepsilon}(\omega)}|\mathbf{z}^{\varepsilon}_{\mathbf{V}}|^{2}
  =\lim_{\varepsilon\to 0}\int_{\mathcal{I}^{\varepsilon}(\omega)}\hat{\mathbf{u}}^{\varepsilon}\cdot\mathbf{m}^{\varepsilon}
  =\int_{S}\mathbb{E}\!\left[\hat{\mathbf{u}}(x)\cdot\overline{\mathbf{m}}(x,\cdot)\right]\mathrm{d}x,
\]
where the last equality uses the strong two-scale convergence of the (deterministic)
$\hat{\mathbf{u}}^{\varepsilon}$ against the weak two-scale limit $\overline{\mathbf{m}}$ of
$\mathbf{m}^{\varepsilon}$. Upon testing~\eqref{eq:z-limit} with
$\overline{\mathbf{v}}=\overline{\mathbf{m}}(x,\cdot)\in\mathbf{V}(\Omega)$, \eqref{eq:m-limit} with $\overline{\mathbf{v}}=\overline{\mathbf{z}}_{\mathbf{V}}(x,\cdot)$,
and subtracting the former from the latter, the $\mathsf{C}_0$-symmetric terms cancel each other and we obtain, after integration over $S$,
\[
  \int_{S}\mathbb{E}\!\left[\hat{\mathbf{u}}(x)\cdot\overline{\mathbf{m}}(x,\cdot)\right]\mathrm{d}x
  =\int_{S}\mathbb{E}\!\left[|\overline{\mathbf{z}}_{\mathbf{V}}(x,\cdot)|^{2}\right]\mathrm{d}x.
\]
Combining the identities in the latter two displayed formulae yields~\eqref{eq:zV-strong-twoscale}, which upgrades the weak two-scale convergence of $(\mathbf{z}^{\varepsilon}_{\mathbf{V}})$ to strong two-scale convergence and concludes the proof.
\end{proof}

We are now in a position to complete the proof of the Hausdorff convergence of spectra stated in Section~\ref{main_results}.

\begin{proof}[Proof of Theorem~\ref{thm:hausdorff}]
Part~(a) is supplied by Proposition~\ref{prop:halfHausdorff}, whose hypothesis --- the strong two-scale resolvent convergence~\eqref{eq:strongtwoscaleresolvent} --- holds by Theorem~\ref{MainTheoremHomogenisation}, see Remark~\ref{re:halfHausdorff} and Corollary~\ref{corollary4.13}.

With regards to part~(b), let $\lambda_{\varepsilon}\in\sigma(\mathcal{A}^{\epsilon}(\omega))$ be such that $\lambda_{\varepsilon}\to\lambda$. If $\lambda\in\sigma(\mathcal{A}_0)$, then $\lambda\in\sigma(\mathcal{A}^{\mathrm{hom}})$ by Theorem~\ref{theorem4.11}, since $\sigma(\mathcal{A}_0)\subset\sigma(\mathcal{A}^{\mathrm{hom}})$. If $\lambda\notin\sigma(\mathcal{A}_0)$, then, since the spectrum of $\mathcal{A}^{\epsilon}(\omega)$ is discrete, we may choose normalised eigenfunctions $\mathbf{u}^{\varepsilon}$ corresponding to the eigenvalues $s^{\varepsilon}=\lambda_{\varepsilon}$. Lemmata~\ref{thm:compactness-eigenvalues} and~\ref{lem:Vperp-vanishing} (whose hypotheses hold by assumption) yield, along a subsequence, strong two-scale convergence of $\mathbf{z}^{\varepsilon}$, and hence strong two-scale convergence of $\mathbf{u}^{\varepsilon}$, to a limit with unitary $\mathbf{L}^{2}(S\times\Omega)$-norm. By the argument presented after~\eqref{eq:eigenvalue-Aeps}, the limit is an eigenfunction pair of $\mathcal{A}^{\mathrm{hom}}$ at $\lambda$, and therefore $\lambda\in\sigma(\mathcal{A}^{\mathrm{hom}})$.
\end{proof}

\begin{remark}[Approximation of homogenised eigenfunctions]\label{rem:eigenfunction-approximation}
Assume the hypotheses of Theorem~\ref{thm:hausdorff}. Then, for almost every element \(\omega_0\) and $\forall\lambda\in\sigma(\mathcal A^{\mathrm{hom}}) \setminus\sigma(\mathcal A_0)$ there exists $\varepsilon_n\downarrow0,\ \lambda_n\to\lambda $, and $
  \ \mathbf u_n,\ \overline{\mathbf U}_\lambda$ such that
\[
 \begin{gathered}
  \mathcal A^{\varepsilon_n}(\omega_0)\mathbf u_n
  =\lambda_n\mathbf u_n,
  \qquad
  \mathcal A^{\mathrm{hom}}\overline{\mathbf U}_\lambda
  =\lambda\overline{\mathbf U}_\lambda,\\
  \|\mathbf u_n\|_{\mathbf L^2(S)}
  =\|\overline{\mathbf U}_\lambda\|_{\mathbf L^2(S\times\Omega)}=1,
  \qquad
  \mathbf u_n\xrightarrow{2}\overline{\mathbf U}_\lambda.
 \end{gathered}
\]
This follows from Proposition~\ref{prop:halfHausdorff} and Lemma~\ref{thm:compactness-eigenvalues}, together with the preceding proof.
Strong two-scale convergence also gives
\[
  \|u_{n,i}\|_{L^2(S)}^2
  \longrightarrow
  \|\overline U_{\lambda,i}\|_{L^2(S\times\Omega)}^2, \qquad i=1,\dots,d.
\]
If one puts \(\overline{\mathbf U}_\lambda=\mathbf u_\lambda+\overline{\mathbf v}_\lambda\), the sequence may be chosen in such a way that\footnote{Every element of \(\mathbf L^2(S\times\Omega)\) admits a
\(\mathcal B(S)\otimes\mathcal F\)-measurable representative. We fix
such a representative of \(\overline{\mathbf v}_\lambda\). By joint
measurability of the translation action, the map
\(x\mapsto (x,T_{x/\varepsilon_n}\omega_0)\) is measurable for each
\(n\), and hence so is
\(x\mapsto\overline{\mathbf v}_\lambda(x,T_{x/\varepsilon_n}\omega_0)\)
on \(S\).}
\[
  \forall\delta>0\quad\exists N\in\mathbb N\quad\forall n\geq N:
  \left\|\mathbf u_n-\mathbf u_\lambda
       -\overline{\mathbf v}_\lambda
        \bigl(\cdot,T_{\cdot/\varepsilon_n}\omega_0\bigr)
   \right\|_{\mathbf L^2(S)}<\delta.
\]
\end{remark}

\section{Examples}\label{examples}

The following examples illustrate how the partial degeneracy of the stiff tensor affects the behaviour of the spectrum and hence the resonant response of the system. We consider solenoidal degeneracies, fixed or random degeneracy axes, random degeneracy planes, and mixtures of these types. Throughout, the
inclusions satisfy the usual geometric assumptions and the tensors are
constant on each inclusion. Assumptions~\ref{ass:spectral-gap} and~\ref{ass:H}
are satisfied as a consequence of Corollary~\ref{cor:H-examples}, or
Corollary~\ref{cor:H-star} for the pentamode case. In these examples the
coercivity condition~\eqref{essentialeq} is not needed. Theorem~\ref{spectrumlimit} characterises the spectrum of the limit operator. Henceforth, we call the set $\bigl\{\lambda \notin \sigma(\mathcal{A}_0) \bigm| 0 \in \sigma(\mathcal{A}_1 - \boldsymbol{\beta}(\lambda))\bigr\}$ the \emph{coupled spectrum}, see~\eqref{spectrumdetermination}.

\begin{example}[Solenoidal and unconstrained inclusions]\label{example8.1}
Let $m_k\in\{0,1\}$ be independent of the spatial configuration,
with $P(m_k=i)=p_i\in(0,1)$ and $p_0+p_1=1$, as in~\eqref{probspace}.
Let $\mathsf C_{\mathrm{m}},   \mathsf C_{\mathrm{s}}$ be constant fourth-order tensors satisfying~\eqref{simmetry} and~\eqref{ellipticity_inclusion}. In Equation~\eqref{rescaledtensors} take
\begin{equation}\label{highcontrasttensorexample}
  \mathsf C_1^\epsilon=\mathds1_{\mathcal{M}^\epsilon(\omega)}\mathsf C_{\mathrm{m}}
       +\mathds1_{\mathcal{I}^\epsilon_0(\omega)}\delta \otimes \delta,
  \qquad \mathsf C_0^\epsilon=\mathds1_{\mathcal{I}^\epsilon(\omega)}\mathsf C_{\mathrm{s}},
\end{equation}
where $\mathcal{M}^\epsilon(\omega)$, $\mathcal{I}^\epsilon(\omega)$ and $\mathcal{I}^\epsilon_0(\omega)$ are given by~\eqref{M},~\eqref{I} and~\eqref{Im}, and
\begin{equation}\label{degeneratetensorexample}
  (\delta \otimes \delta)_{\alpha\beta\mu\nu}=\delta_{\alpha\beta}\delta_{\mu\nu}.
\end{equation}
We use the boundary convention from~\eqref{rescaledtensors}.
Definition~\ref{def:constrained-spaces} gives
\[
  \mathbf V(\omega^k)=
  \begin{cases}
    \mathbf H^1_0(\omega^k)\cap\mathbf L^2_{\mathrm{sol}}(\omega^k),&m_k=0,\\
    \mathbf H^1_0(\omega^k),&m_k=1.
  \end{cases}
\]

For $\lambda\notin\sigma(\mathcal A_0)$, splitting~\eqref{betamatrixdefinition} by mark yields
\begin{equation}\label{betadecompositionexample}
  \boldsymbol\beta(\lambda)=\lambda I+\lambda^2
    \sum_{i=0}^1p_i\,\mathbb E[\overline{\mathbf b}_\lambda \,|\,m_{k_0}=i],
\end{equation}
where $\omega^{k_0}$ is the inclusion containing the origin. Clearly, $\overline{\mathbf b}_\lambda=0$ on $\mathcal O^c$.
For a solenoidal $\boldsymbol w\in\mathbf H^1_0(\omega^k)$ one has
$\int_{\omega^k}w_i=-\int_{\omega^k}x_i\operatorname{div}_x\boldsymbol w=0$.
Thus $P_{\mathbf H(\omega^k)}\mathbf e_i=0$ when $m_k=0$.
Equation~\eqref{stationaryextensionblambda} and
Theorem~\ref{theorem4.7} give
\begin{equation}\label{betadegenerate}
  \overline{\mathbf b}_\lambda=0\quad\text{on }\{0\in\widetilde\omega_0\},
  \qquad \mathbb E[\overline{\mathbf b}_\lambda \,|\, m_{k_0}=0]=0\,.
\end{equation}
For $m_k=1$, $P_{\mathbf H(\omega^k)}=\mathrm{Id}$, so
\begin{equation}\label{betafinal}
  \boldsymbol\beta(\lambda)=\lambda I+\lambda^2p_1\,
     \mathbb{E}[\overline{\mathbf b}_\lambda \,|\, m_{k_0}=1]\,.
\end{equation}
Only mark-$1$ inclusions contribute to the resonant term;
see~\cite[Section~6]{capoferri2025high} for the effects on the spectrum induced by the geometry of the inclusions.

Both marks contribute to the spectrum of $\mathcal{A}_0$:
Theorem~\ref{theorem4.7} gives, almost surely,
\[
 \sigma(\mathcal A_0)=
 \overline{\bigcup_{k\,:\,m_k=0}\sigma(\mathcal A^{\omega^k}_{0,\mathrm{Stokes}})}
 \;\cup\;
 \overline{\bigcup_{k\,:\,m_k=1}\sigma(\mathcal A^{\omega^k}_{0,\mathrm{Lam\acute{e}}})}\,.
\]
Theorem~\ref{theorem4.11} gives $\sigma(\mathcal A^{\mathrm{hom}})$.
This is a stochastic version of~\cite{Cooper03072014}; the argument of Lemma~4.3 therein can be extended to give the coercivity condition~\eqref{essentialeq} for these tensors in the stochastic setting of this paper.
\end{example}

\begin{example}[A fixed degeneracy axis]\label{example8.3}
Motivated by~\cite[Section~5]{Smyshlyaev2009}, we take $d=3$ and a
constant symmetric tensor $\mathsf C_2$ with
$(\mathsf C_2)_{\alpha\beta\mu\nu}=0$ whenever an index equals $3$,
and
\begin{equation}\label{anisotropictensor}
  \mathsf C_2\xi:\xi\geq\nu|\xi|^2
  \quad\text{for symmetric }\xi\text{ with }\xi_{i3}=\xi_{3i}=0,
  \qquad \nu>0.
\end{equation}

As in the previous example, consider two constant tensors $\mathsf C_{\mathrm{m}},   \mathsf C_{\mathrm{s}}\in \mathbb{R}^{d^4}$ satisfying~\eqref{simmetry} and~\eqref{ellipticity_inclusion}. In~\eqref{rescaledtensors} take
\begin{equation}\label{highcontrasttensorexample3}
  \mathsf C_1^\epsilon=\mathds1_{\mathcal{M}^\epsilon(\omega)}\mathsf C_{\mathrm{m}}
       +\mathds1_{\mathcal{I}^\epsilon(\omega)}\mathsf C_2,
  \qquad \mathsf C_0^\epsilon=\mathds1_{\mathcal{I}^\epsilon(\omega)}\mathsf C_{\mathrm{s}},
\end{equation}
with the convention for inclusions near the boundary as in~\eqref{rescaledtensors}.
Korn's inequality on each $x_3$-slice and the zero boundary condition give
\begin{equation}\label{constrainedspaceanisotropic}
  \mathbf V(\omega^k)
  =\{w_3\mathbf e_3:w_3\in H^1_0(\omega^k)\}.
\end{equation}

\paragraph{Failure of the coercivity condition.}
We now show that the coercivity bound~\eqref{essentialeq}, called the essential condition in~\cite[Assumption~4.1, equation~(4.2)]{Kamotski25012019}, does not hold. For the sake of clarity, we work on a fixed inclusion $\omega^k$. The construction is therefore valid in the periodic setting and can be extended from the periodic cell to the probability space.
 Fix $\omega^k$, choose $0\neq\eta\in C^\infty_0(\omega^k)$ and consider
\begin{equation}\label{counterexamplesequence}
  \boldsymbol\psi_n(x)=n^{-1}\sin(nx_3)\eta(x)\mathbf e_1.
\end{equation}
For every $\boldsymbol w\in\mathbf V(\omega^k)$, we have
\[
 \int_{\omega^k}\nabla_x\boldsymbol\psi_n:\nabla_x\boldsymbol w=0.
\]
Furthermore, one has
\[
 \begin{aligned}
  \int_{\omega^k}\mathsf C_2e_x(\boldsymbol\psi_n):e_x(\boldsymbol\psi_n)
  &=O(n^{-2}),\\
  \|\nabla_x\boldsymbol\psi_n\|_{[\mathbf L^2(\omega^k)]^d}^2
  &=\int_{\omega^k}\cos^2(nx_3)\eta^2\,dx+O(n^{-1})
  \longrightarrow\tfrac12\|\eta\|_{L^2(\omega^k)}^2>0.
 \end{aligned}
\]
\paragraph{Computation of the $\beta$-matrix.}
By \eqref{stationaryextensionblambda} and
\eqref{constrainedspaceanisotropic}, it follows that
\[
 P_{\mathbf H(\omega^k)}\mathbf e_1=P_{\mathbf H(\omega^k)}\mathbf e_2=0,
 \qquad P_{\mathbf H(\omega^k)}\mathbf e_3=\mathds1_{\omega^k}\mathbf e_3,
\]
\[
 \overline{\mathbf b}^{(1)}_\lambda
 =\overline{\mathbf b}^{(2)}_\lambda=0,
 \qquad \overline{\mathbf b}^{(3)}_\lambda
 =\overline b_\lambda\mathbf e_3.
\]
With $m_\lambda=\mathbb E[\overline b_\lambda]$, we obtain
\begin{equation}\label{betaanisotropic}
  \boldsymbol\beta(\lambda)=\operatorname{diag}(\lambda,\lambda,\beta_{33}(\lambda)),
  \qquad \beta_{33}(\lambda)=\lambda+\lambda^2m_\lambda.
\end{equation}
\paragraph{Schur reduction.}
Define the projections $P\boldsymbol u=(u_1,u_2,0)$ and $Q=I-P$, and write
\begin{equation}\label{eq:A1block}
  \mathcal A_1=\begin{pmatrix}\mathcal A'&B\\ B^*&\mathcal A_3\end{pmatrix}
  \qquad\text{on}\quad H^1_0(S;\mathbb R^2)\oplus H^1_0(S).
\end{equation}
For $\lambda\notin\sigma(\mathcal A')$, set
\[
 \mathcal S(\lambda)
 =\mathcal A_3-B^*(\mathcal A'-\lambda I)^{-1}B.
\]
By Lemma~\ref{lem:schur}, $\mathcal S(\lambda)$ has compact
resolvent, its ordered eigenvalues $\nu_j(\lambda)$ are
nonincreasing on each component of
$\mathbb R\setminus\sigma(\mathcal A')$, and
\begin{equation}\label{spectrumanisotropic}
  0\in\sigma(\mathcal A_1-\boldsymbol\beta(\lambda))
  \iff\beta_{33}(\lambda)\in\sigma(\mathcal S(\lambda)),
  \qquad\lambda\notin\sigma(\mathcal A_0)\cup\sigma(\mathcal A').
\end{equation}
The operator $\mathcal A'$ is the self-adjoint Dirichlet realisation
of the elliptic system acting on the first two components.
The coercivity of its form and the boundedness of $S$ imply that
$\mathcal A'$ is strictly positive and has compact resolvent.
Consequently, its spectrum consists of positive eigenvalues of finite
multiplicity, accumulating only at $+\infty$.
We use the notation for the spectral measure in~\eqref{eq:spectralmeasure-xi},
with $\varrho \coloneqq \rho_{\mathbf e_3}$ and $\varrho(\mathbb R)= \|P_{\mathbf H(\Omega)}\mathbf e_3\|^2_{\mathbf L^2(\Omega)}=P(\mathcal O)$.
Differentiating~\eqref{eq:beta-spectral} gives
\begin{equation}\label{eq:beta33prime}
  \partial_\lambda\beta_{33}(\lambda)
  =1-\varrho(\mathbb R)+\int_{\mathbb R}\frac{t^2}{(t-\lambda)^2}\,\mathrm d\varrho(t)
  \geq1-\varrho(\mathbb R)>0.
\end{equation}
The coupled eigenvalues satisfy $\beta_{33}(\lambda)=\nu_j(\lambda)$;
see Figure~\ref{fig:dispersion-example2}.
For a gap $J$ of $\sigma(\mathcal A_0)$ with upper edge $c_J$,
Proposition~\ref{prop:gap-accumulation} gives infinitely many
eigenvalues in $J$ if and only if
\[
  \beta_{33}(\lambda)\longrightarrow+\infty\quad(\lambda\uparrow c_J),
  \qquad\text{equivalently}\qquad
  \int_{[c_J,\infty)}\frac{\mathrm d\varrho(t)}{t-c_J}=+\infty.
\]
Their only accumulation point in $\overline J$ is then $c_J$. Otherwise, there are finitely many eigenvalues in $J$. In the periodic case, the atoms of $\varrho$ are the eigenvalues of $\sigma(\mathcal A_0)$ with nonzero axial mean, and hence are poles of $\beta_{33}$~\cite{ZhikovExtension2000,Zhikov2004gaps}.

\begin{figure}[!tp]
  \centering
  \includegraphics[width=\textwidth]{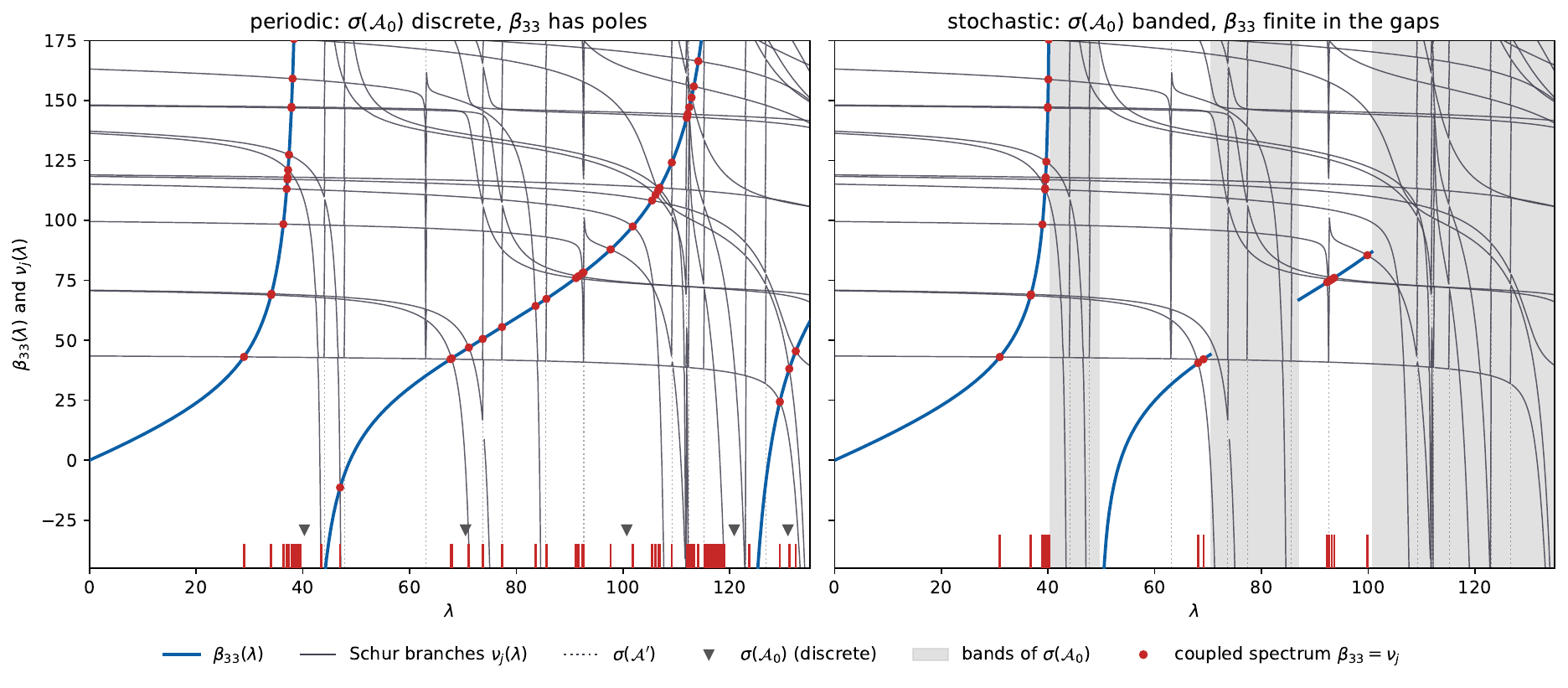}
  \caption{In Example~\ref{example8.3}, the blue and grey curves show
  $\beta_{33}$ and $\nu_j$, respectively, and the red dots mark their intersections.
  The left panel corresponds to periodic inclusions; triangles mark eigenvalues of $\mathcal A_0$.
  The right panel corresponds to uniform random homotheties of the same inclusion,
  with scales bounded away from zero;
  shaded bands mark the spectrum of $\mathcal A_0$. Vertical dotted lines mark $\sigma(\mathcal A')$.
  The data use separable modes on a box inclusion and a finite Galerkin
  approximation of the eigenvalue equation on the unit cube, with a
  representative positive-definite $\mathsf C^{\mathrm{hom}}$.}
  \label{fig:dispersion-example2}
\end{figure}
 
\paragraph{Polarisation.}
For \(\lambda\in\sigma(\mathcal A^{\mathrm{hom}})
\setminus\bigl(\sigma(\mathcal A_0)\cup\sigma(\mathcal A')\bigr)\),
let \(\boldsymbol u=\boldsymbol u_\perp+u_3\mathbf e_3\) be a nonzero
solution of \((\mathcal A_1-\boldsymbol\beta(\lambda))\boldsymbol u=0\),
where \(\boldsymbol u_\perp=P\boldsymbol u\).
By Theorem~\ref{theorem4.11}, we have
\[
 \overline{\mathbf u}
 =\boldsymbol u_\perp
  +(1+\lambda\overline b_\lambda)u_3\mathbf e_3.
\]

We denote by \(\overline u_3\)  the scalar third component of the full displacement\footnote{Remark~\ref{rem:eigenfunction-approximation} shows that,
for almost every \(\omega_0\), a sequence of normalised eigenfunctions
of \(\mathcal A^{\varepsilon_n}(\omega_0)\), with eigenvalues tending
to \(\lambda\), converges strongly in the two-scale sense to the
normalised homogenised eigenfunction at \(\lambda\).}, so
\[
\overline u_3(x,\omega)
=(1+\lambda\overline b_\lambda(\omega))\,u_3(x).
\]
Differentiating the resolvent gives
$\partial_\lambda m_\lambda=\mathbb E[\overline b_\lambda^2]$, hence
\begin{equation}\label{eq:beta-prime-mass}
  \mathbb E[(1+\lambda\overline b_\lambda)^2]=\partial_\lambda\beta_{33}(\lambda),
  \qquad
  \|\overline{\mathbf u}\|_{\mathbf L^2(S\times\Omega)}^2
  =\|\boldsymbol u_\perp\|_{\mathbf L^2(S)}^2+
       \partial_\lambda\beta_{33}(\lambda)\|u_3\|_{L^2(S)}^2.
\end{equation}
\noindent By Lemma~\ref{lem:schur}\textup{(ii)}, \(u_3\) is an eigenfunction of
\(\mathcal S(\lambda)\) at \(\beta_{33}(\lambda)\), and
\(\boldsymbol u_\perp=-(\mathcal A'-\lambda I)^{-1}Bu_3\).
In particular, \(u_3\neq0\). Set
\[
  q=\frac{\|\boldsymbol u_\perp\|_{\mathbf L^2(S)}^2}
          {\|u_3\|_{L^2(S)}^2}.
\]
It follows from~\eqref{eq:beta-prime-mass} that the fraction of the
squared displacement in the third direction is
\begin{equation}\label{eq:physical-polarisation}
  \frac{\|\overline u_3\|_{L^2(S\times\Omega)}^2}
       {\|\overline{\mathbf u}\|_{\mathbf L^2(S\times\Omega)}^2}
  =\frac{\beta_{33}'(\lambda)}{\beta_{33}'(\lambda)+q}.
\end{equation}
When \(u_3\) is chosen along an analytic eigenbranch \(\nu_j\),
Remark~\ref{rem:feynman-hellmann} gives \(q=-\nu_j'(\lambda)\).

Let \(t\neq0\) be an atom of \(\varrho\) with
\(t\notin\sigma(\mathcal A')\), and suppose that a sequence of coupled
eigenvalues \(\lambda_k\notin\sigma(\mathcal A_0)\) tends to \(t\).
Choose a compact interval \(K\subset\mathbb R\setminus\sigma(\mathcal A')\)
containing \(t\) in its interior. For all sufficiently large \(k\),
Lemma~\ref{lem:schur}\textup{(iii)}, applied at the Schur eigenvalue
\(\beta_{33}(\lambda_k)\), gives
\[
  q_k\leq C_K\bigl(1+|\beta_{33}(\lambda_k)|\bigr)
\]
for every corresponding mode, where \(q_k\) denotes its ratio \(q\).
By~\eqref{betaanisotropic}, \eqref{eq:beta-prime-mass} and
Cauchy--Schwarz,
\[
  |\beta_{33}(\lambda)|
  =|\lambda|\,\bigl|\mathbb E[1+\lambda\overline b_\lambda]\bigr|
  \leq |\lambda|\sqrt{\beta_{33}'(\lambda)}.
\]
Moreover, the atom at \(t\) contributes
\(t^2\varrho(\{t\})/(t-\lambda_k)^2\) to~\eqref{eq:beta33prime},
so \(\beta_{33}'(\lambda_k)\to\infty\). Hence
\[
  0\leq\frac{q_k}{\beta_{33}'(\lambda_k)}
  \leq C_K\left(
       \frac{1}{\beta_{33}'(\lambda_k)}
       +\frac{|\lambda_k|}{\sqrt{\beta_{33}'(\lambda_k)}}
       \right)\longrightarrow0.
\]
By~\eqref{eq:physical-polarisation}, the third-component fraction
therefore tends to one for every choice of homogenised modes at
these eigenvalues.

Finally, fix an element \(\omega_0\) for which
Remark~\ref{rem:eigenfunction-approximation} holds. For each \(k\),
choose normalised eigenfunctions \(\mathbf u_k^{\varepsilon_{n,k}}\)
of \(\mathcal A^{\varepsilon_{n,k}}(\omega_0)\) as in that remark,
with \(\varepsilon_{n,k}\downarrow0\) and corresponding eigenvalues
\(\lambda_{n,k}\to\lambda_k\) as \(n\to\infty\). For fixed \(k\),
their third-component fraction converges to that of their limiting
homogenised mode. Consequently,
\[
  \lim_{k\to\infty}\lim_{n\to\infty}
  \frac{\|u_{3,k}^{\varepsilon_{n,k}}\|_{L^2(S)}^2}
       {\|\mathbf u_k^{\varepsilon_{n,k}}\|_{\mathbf L^2(S)}^2}
  =1.
\]
Figure~\ref{fig:polarisation-example2} illustrates the polarisation phenomenology.

\begin{figure}[!tp]
  \centering
  \includegraphics[width=15 cm]{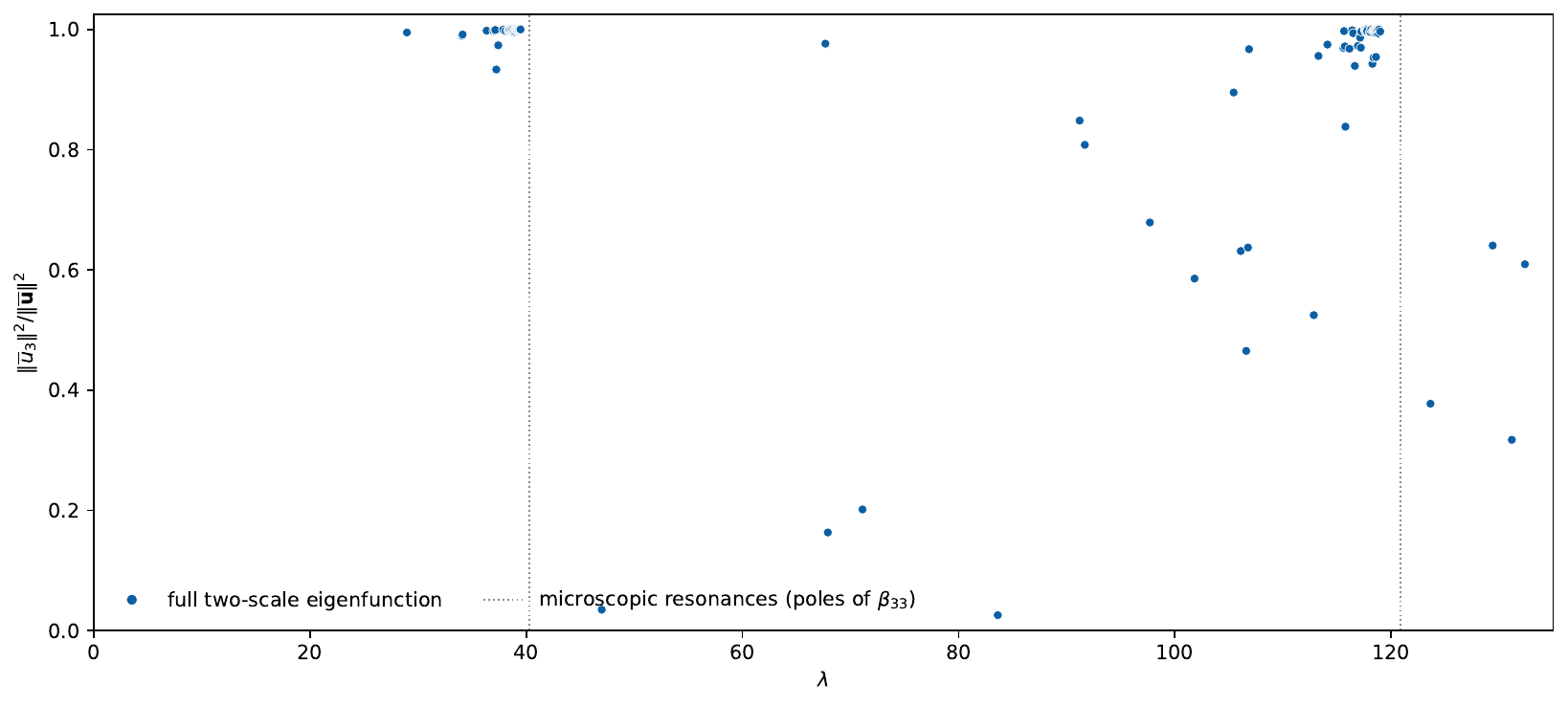}
  \caption{The plot shows the third-component fraction
  $\|\overline u_3\|^2/\|\overline{\mathbf u}\|^2$ of the
  eigenfunctions in the periodic setting of Figure~\ref{fig:dispersion-example2} (left).
  Dotted lines denote poles of $\beta_{33}$.}
  \label{fig:polarisation-example2}
\end{figure}
\end{example}

\begin{example}[Random degeneracy axes]\label{example8.5}

Let the inclusions be balls of fixed radius $r$. For each inclusion, choose a rotation $R_k$. These rotations are i.i.d.,
with Borel probability law $\mu_{\mathrm{rot}}$
on $SO(3)$. Set $
 \boldsymbol n_k=R_k\mathbf e_3$, $p(R)=R\mathbf e_3$,
and let $\mu_{\mathrm{ax}}$ be the induced probability distribution $
\mu_{\mathrm{ax}}=(R\mapsto R\mathbf e_3)_\#\mu_{\mathrm{rot}}$
of the degeneracy axes.

We rely on the construction from Example~\ref{example8.3}, with an isotropic
tensor $\mathsf C_0$. For $R\in SO(3)$, define the rotated tensor by
\[
 \mathsf C_2^{(R)}\xi
 =R\bigl[\mathsf C_2(R^\top\xi R)\bigr]R^\top,
 \qquad \xi\in\mathrm{Sym}_3,
\]
and assign $\mathsf C_2^{(R_k)}$ to the inclusion $\omega^k$.
Writing $\boldsymbol n=R\mathbf e_3$ and
$\Pi_{\boldsymbol n}=I-\boldsymbol n\otimes\boldsymbol n$, we have
\begin{equation}\label{rotated_ellipticity}
 \ker\mathsf C_2^{(R)}=\mathbb R^3\odot\boldsymbol n,
 \qquad
 \mathsf C_2^{(R)}\xi:\xi
 \geq\nu|\Pi_{\boldsymbol n}\xi\Pi_{\boldsymbol n}|^2,
 \qquad \xi\in\mathrm{Sym}_3,
\end{equation}
with $\nu>0$ independent of $R$.
Rotating the local characterisation~\eqref{constrainedspaceanisotropic}
gives
\begin{equation}\label{constrainedspacerotated}
 \mathbf V(\omega^k)
 =\{\alpha\boldsymbol n_k:\alpha\in H^1_0(\omega^k)\}.
\end{equation}
These spaces and the local microscopic operators depend on $R_k$
only through $\boldsymbol n_k$. The homogenised tensor
$\mathsf C^{\mathrm{hom}}$, however, may depend on the full rotation
law $\mu_{\mathrm{rot}}$.

\paragraph{The $\beta$-matrix.}
Since $P_{\mathbf H(\omega^k)}\mathbf e_i=(\boldsymbol n_k)_i\boldsymbol n_k$,
\eqref{stationaryextensionblambda} yields, in centred coordinates,
\begin{equation}\label{scalar_resolvent_rotated}
 (\boldsymbol b^{(i)}_\lambda)_j\big|_{\omega^k}
 =b^{(\boldsymbol n_k)}_\lambda(\boldsymbol n_k)_i(\boldsymbol n_k)_j,
\end{equation}
for a scalar function $b^{(\boldsymbol n)}_\lambda\in H^1_0(B(0,r))$ satisfying 
\begin{equation} 
 -\operatorname{div}_x(A_{\boldsymbol n}\nabla_x b^{(\boldsymbol n)}_\lambda)
 =\lambda b^{(\boldsymbol n)}_\lambda+1,
\end{equation}
where $A_{\boldsymbol n}=\mu I+(\mu+\lambda_{\mathrm{L}})\boldsymbol n\otimes\boldsymbol n$
for the Lam\'e constants $(\lambda_{\mathrm{L}},\mu)$ of $\mathsf C_0$.
Rotation invariance gives
$b^{(R\boldsymbol n)}_\lambda=b^{(\boldsymbol n)}_\lambda\circ R^\top$,
so $\int_{B(0,r)}b_\lambda^{(\boldsymbol n)}$ is independent of $\boldsymbol n$.
With $\iota:=P(0\in\tilde\omega)/|B(0,r)|$, taking the expectation yields
\begin{equation}\label{factorisation_mark}
 \mathbb E[\overline{\boldsymbol b}_\lambda]
 =\iota\int_{S^2}\!\left(\int_{B(0,r)}b^{(\boldsymbol n)}_\lambda\right)
       \boldsymbol n\otimes\boldsymbol n\,d\mu_{\mathrm{ax}}(\boldsymbol n)
 =m_\lambda\mathbf N,
 \qquad m_\lambda\coloneqq\iota\int_{B(0,r)}b^{(\mathbf e_3)}_\lambda.
\end{equation}
Consequently, one gets
\begin{equation}\label{betarotated}
 \boldsymbol\beta(\lambda)=\lambda I+\lambda^2m_\lambda\mathbf N,
 \qquad
 \mathbf N\coloneqq\int_{S^2}\boldsymbol n\otimes\boldsymbol n\,
                         d\mu_{\mathrm{ax}}(\boldsymbol n),
 \qquad \operatorname{tr}\mathbf N=1.
\end{equation}
Thus $\boldsymbol\beta$ depends on $\mu_{\mathrm{ax}}$ only through $\mathbf N$.
In an orthonormal eigenbasis of the matrix $\mathbf N$, $\boldsymbol\beta(\lambda)$ is represented as
\begin{equation}\label{betatriaxial}
 \operatorname{diag}(\beta_1,\beta_2,\beta_3),
 \qquad \beta_i(\lambda)=\lambda+\gamma_i\lambda^2m_\lambda,
\end{equation}
with $0\leq\gamma_1\leq\gamma_2\leq\gamma_3$.
For $\lambda>0$ outside $\sigma(\mathcal A_0)$, one has
\[
 (\operatorname{sgn}\beta_1,\operatorname{sgn}\beta_2,
   \operatorname{sgn}\beta_3)
 \in\{(+,+,+),(+,+,-),(+,-,-),(-,-,-)\}.
\]
By~\eqref{eq:beta33prime},
$\partial_\lambda\beta_i\geq1-\gamma_iP(0\in\tilde\omega)>0$.
Between consecutive poles of $m_\lambda$, each branch with
$\gamma_i>0$ has one zero; branches $\beta_i$ with smaller weights $\gamma_i$ cross first.
For $\gamma_i=0$, $\beta_i=\lambda$.

\paragraph{Rim and cap laws.} We consider two uniform axis distributions to illustrate how the signature of $\boldsymbol\beta$ depends on the distribution parameters. In the full-space ($S=\mathbb{R}^3$) heuristics, this signature governs propagating and localising directions.
Consider uniform laws on the rim
\begin{equation}\label{conecircle}
 \mathcal C_{\theta}:=\{\boldsymbol n\in S^2:n_3=\cos\theta\}
 \qquad 0\leq\theta\leq\pi/2,
\end{equation}
and on the spherical cap
\begin{equation}\label{cap_def}
 K_{\theta}:=\{\boldsymbol n\in S^2:n_3\geq\cos\theta\},
 \qquad 0\leq\theta\leq\pi.
\end{equation}
At $\theta=0$ both laws reduce to $\delta_{\mathbf e_3}$ and we recover Example~\ref{example8.3}. With
$Q=\mathbf e_3\otimes\mathbf e_3$ and $P=I-Q$, azimuthal averaging gives
$\mathbf N=\alpha P+\gamma Q$, where Table~\ref{tab:orientation-laws}
records the weights. Thus,
\begin{equation}\label{betacone}
 \boldsymbol\beta(\lambda)=\beta_\perp(\lambda)P+\beta_\parallel(\lambda)Q,
 \qquad
 \beta_\perp=\lambda+\alpha\lambda^2m_\lambda,
 \qquad \beta_\parallel=\lambda+\gamma\lambda^2m_\lambda.
\end{equation}
\begin{table}[!t]
\centering
 \begin{tabular}{@{}lccc@{}}
 \toprule
 Law & $\alpha$ & $\gamma$ & Apertures with $\mathbf N=I/3$\\
 \midrule
 Rim & $\tfrac12\sin^2\theta$ & $\cos^2\theta$
     & $\arccos(1/\sqrt3)$\\[2pt]
 Cap & $\tfrac16(1-c)(2+c)$ & $\tfrac13(1+c+c^2)$
     & $\pi/2,\ \pi$\\
 \bottomrule
 \end{tabular}
 \caption{{The table gives the orientation moments for~\eqref{conecircle} and~\eqref{cap_def},
 with $c=\cos\theta$ and $2\alpha+\gamma=1$.}}
 \label{tab:orientation-laws}
\end{table}
For $\alpha,\gamma>0$ and $\alpha\neq\gamma$,
Table~\ref{tab:phasediagram} summarises the alternation of regimes in a gap as $\lambda$ increases:
\[
 \alpha<\gamma:\ \mathrm{IV}\to\mathrm{II}\to\mathrm{I},
 \qquad
 \gamma<\alpha:\ \mathrm{IV}\to\mathrm{III}\to\mathrm{I}.
\]
We now identify the angles $\theta$ at which $\mathbf N$ is isotropic. For the rim, $\alpha=\gamma$ precisely when $\theta=\theta_0$, where
$\theta_0:=\arccos(1/\sqrt3)$, while for $\theta = \pi/2$, $\gamma=0$.
For the cap, $\gamma-\alpha=c(1+c)/2$ changes sign at $\theta=\pi/2$.
For the rim at $\theta=\theta_0$ and for the cap at
$\theta\in\{\pi/2,\pi\}$, we have
\begin{equation}\label{betaequipartition}
 \boldsymbol\beta(\lambda)
 =\bigl(\lambda+\tfrac13\lambda^2m_\lambda\bigr)I.
\end{equation}
Observe that the tensor $\mathsf C^{\mathrm{hom}}$ may still be anisotropic.

\paragraph{Spectrum of the homogenised operator.}
For $\lambda\notin\sigma(\mathcal A_0)$,
\[
 \boldsymbol\beta(\lambda)<0
 \quad\Longrightarrow\quad
 \mathcal A_1-\boldsymbol\beta(\lambda)>0
 \quad\Longrightarrow\quad
 \lambda\notin\sigma(\mathcal A^{\mathrm{hom}}).
\]
Use the blocks of~\eqref{eq:A1block} for the present
$\mathsf C^{\mathrm{hom}}$ and the Schur operator
$\mathcal S(t)=\mathcal A_3-B^*(\mathcal A'-tI)^{-1}B$.
If $\beta_\perp(\lambda)\notin\sigma(\mathcal A')$, then
\begin{equation}\label{spectrumrotated}
 0\in\sigma(\mathcal A_1-\boldsymbol\beta(\lambda))
 \iff
 \beta_\parallel(\lambda)\in\sigma\bigl(\mathcal S(\beta_\perp(\lambda))\bigr).
\end{equation}
Each function $\beta_\parallel-\nu_j\circ\beta_\perp$ is strictly increasing
on intervals where \(\lambda \notin \sigma(\mathcal A_0)\) and \(\beta_\perp(\lambda)\notin\sigma(\mathcal A')\),
so each Schur branch is crossed at most once there.
Figure~\ref{fig:dispersion-cap} shows different cap apertures with the remaining parameters fixed.
\begin{table}[!t]
 \centering
 \begin{tabular}{@{}cccc@{}}
 \toprule
 Regime & $\beta_\perp$ & $\beta_\parallel$ & Number of negative eigenvalues\\
 \midrule
 I & $>0$ & $>0$ & $0$\\
 II & $>0$ & $<0$ & $1$\\
 III & $<0$ & $>0$ & $2$\\
 IV & $<0$ & $<0$ & $3$\\
 \bottomrule
 \end{tabular}
 \caption{{The table classifies the signs in~\eqref{betacone}, away from its zeros
 and the spectrum of $\mathcal{A}_0$. The coupled spectrum is determined
 by~\eqref{spectrumrotated}, subject to its spectral exclusions.}}
 \label{tab:phasediagram}
\end{table}
\begin{figure}[!tp]
 \centering
 \includegraphics[width=\textwidth]{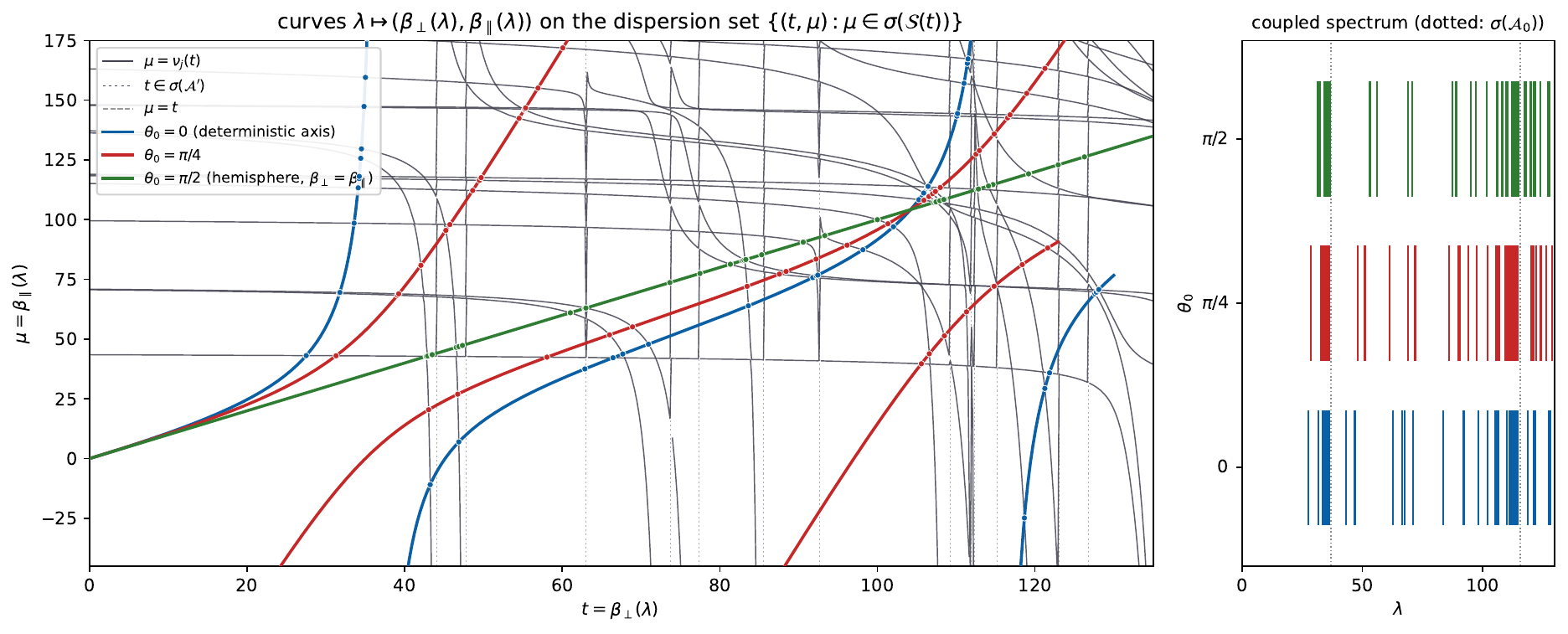}
 \caption{{For the cap laws, the left and right panels show the dispersion plane
 and spectral axis, respectively. Thin curves show $(t,\nu_j(t))$; coloured curves show
 $(\beta_\perp(\lambda),\beta_\parallel(\lambda))$ at three apertures;
 dots mark intersections in~\eqref{spectrumrotated}.
 Dotted sets mark Schur thresholds (left) and $\sigma(\mathcal A_0)$ (right).
 For the hemisphere, $\beta_\perp=\beta_\parallel$.
 The input data consists of balls of radius $0.42$ in the unit cell, effective spheroid
 Dirichlet eigenvalues computed by finite differences with two-grid Richardson
 extrapolation, and the macroscopic data from
 Figure~\ref{fig:dispersion-example2}.}}
 \label{fig:dispersion-cap}
\end{figure}

\paragraph{Third-component mass for the rim law.}
For $\omega\in\mathcal O$, let $\overline{\boldsymbol n}(\omega)$ and $x_c(\omega)$ be the axis and centre of the inclusion containing the origin, and put
$\overline b_\lambda(\omega)=b_\lambda^{(\overline{\boldsymbol n}(\omega))}(-x_c(\omega))$.
Set $\overline b_\lambda=0$ and $\overline{\boldsymbol n}=\mathbf e_3$ on $\mathcal O^c$. Define the matrix
$\overline T_\lambda\coloneqq I+\lambda\overline b_\lambda\overline{\boldsymbol n}\otimes\overline{\boldsymbol n}$
to obtain $\overline{\mathbf u}=\overline T_\lambda\mathbf u$.
Averaging as in~\eqref{factorisation_mark} and differentiating the resolvent with respect to $\lambda$ gives
$\mathbb E[\overline b_\lambda\overline{\boldsymbol n}\otimes\overline{\boldsymbol n}]
=m_\lambda\mathbf N$ and
$\mathbb E[\overline b_\lambda^2\overline{\boldsymbol n}\otimes\overline{\boldsymbol n}]
=\partial_\lambda m_\lambda\mathbf N$.
Since $\overline n_3^2=\gamma$ for the rim law, expansion yields
$\mathbb E[\overline T_\lambda^*\overline T_\lambda]=\partial_\lambda\beta_\perp P+\partial_\lambda\beta_\parallel Q$ and
\begin{equation}\label{eq:projected-mass-cone}
 \mathbb E[\overline T_\lambda^*Q\overline T_\lambda]
 =\alpha\gamma\lambda^2\partial_\lambda m_\lambda P
  +(1+2\gamma\lambda m_\lambda+\gamma^2\lambda^2\partial_\lambda m_\lambda)Q.
\end{equation}
For tilted axes, generally $Q\overline T_\lambda\ne\overline T_\lambda Q$:
an in-plane macroscopic field can contribute to $\overline u_3$.
At a coupled eigenvalue $\lambda$ satisfying~\eqref{spectrumrotated}, put
$q=\|\boldsymbol u_\perp\|^2/\|u_3\|^2$, where $\boldsymbol u_\perp=P\boldsymbol u$.
For a simple Schur eigenvalue,~\eqref{eq:feynman-hellmann} implies
$q=\left|\left.\partial_\lambda\nu_j(\lambda)\right|_{\lambda=\beta_\perp(\lambda)}\right|$; the mass formula then reads
\begin{equation}\label{eq:physical-polarisation-cone}
 \frac{\|\overline u_3\|^2_{L^2(S\times\Omega)}}
      {\|\overline{\mathbf u}\|^2_{\mathbf L^2(S\times\Omega)}}
 =\frac{1+2\gamma\lambda m_\lambda
       +\gamma^2\lambda^2\partial_\lambda m_\lambda
       +\alpha\gamma\lambda^2\partial_\lambda m_\lambda q}
       {\partial_\lambda\beta_\parallel(\lambda)+\partial_\lambda\beta_\perp(\lambda)q}.
\end{equation}
For $\theta=0$ this reduces to~\eqref{eq:physical-polarisation}.
If $\alpha,\gamma>0$ and coupled eigenvalues $\lambda_k$
approach a pole of $m_\lambda$, then
\[
 \left.\lambda^2\partial_\lambda m_\lambda\right|_{\lambda=\lambda_k}\to\infty,
 \qquad
 \lambda_km_{\lambda_k}=o\!\left(\left.\lambda^2\partial_\lambda m_\lambda\right|_{\lambda=\lambda_k}\right).
\]
Equation~\eqref{eq:physical-polarisation-cone} gives, uniformly in $q\geq0$,
\[
 \frac{\|\overline u_{3,k}\|^2}{\|\overline{\mathbf u}_k\|^2}
 \longrightarrow\gamma=\cos^2\theta.
\]
This uses $n_3^2=\gamma$ on the rim.
For the corresponding rim-law eigenfunctions \(\mathbf u_k^{\varepsilon_{n,k}}\), with \(\lambda_{n,k}\to\lambda_k\) and subsequences \(\varepsilon_{n,k}\downarrow0\) as in Remark~\ref{rem:eigenfunction-approximation}, the component-mass convergence gives
\[
  \lim_{k\to\infty}\lim_{n\to\infty}
  \frac{\|u_{3,k}^{\varepsilon_{n,k}}\|_{L^2(S)}^2}
       {\|\mathbf u_k^{\varepsilon_{n,k}}\|_{\mathbf L^2(S)}^2}
  =\gamma=\cos^2\theta.
\]
For a cap, the third-component mass also depends on fourth moments.
\end{example}

\begin{example}[Pentamode inclusions]\label{example8.7}
We consider the independently marked balls of radius $r$ and isotropic $\mathsf C_0$ as in Example~\ref{example8.5}, replacing the laminar tensor $\mathsf C_2^{(R_k)}$ by
\begin{equation}\label{pentamodetensor}
  \mathsf C_{\mathrm p}^{(\boldsymbol n)}
  \coloneqq\kappa(\boldsymbol n\otimes\boldsymbol n)\otimes(\boldsymbol n\otimes\boldsymbol n),
  \qquad \kappa>0.
\end{equation}
This tensor~\cite{miltoncherkaev1995,kadic2012pentamode} has
range $\operatorname{span}\{\boldsymbol n\otimes\boldsymbol n\}$ and kernel
\begin{equation}\label{pentamodekernel}
  \mathcal K^{(\boldsymbol n)}=(\boldsymbol n\otimes\boldsymbol n)^\perp
  =\{\xi\in\mathrm{Sym}_3:\boldsymbol n\cdot\xi\boldsymbol n=0\}.
\end{equation}
Clearly,
\[
 \mathsf C_{\mathrm p}^{(\boldsymbol n)}\xi:\xi
 =\kappa|\Pi_{(\mathcal K^{(\boldsymbol n)})^\perp}\xi|^2,
\]
thus Assumption~\ref{ass:spectral-gap} holds. The space $\mathbf V(\omega^k)$ then takes the form
\begin{equation}\label{constrainedspacepentamode}
 \mathbf V(\omega^k)=\{\boldsymbol u\in\mathbf H^1_0(\omega^k):\boldsymbol u\cdot\boldsymbol n_k=0\}.
\end{equation}

\paragraph{The $\beta$-matrix.}
Set $\Pi_{\boldsymbol n}=I-\boldsymbol n\otimes\boldsymbol n$.
For $\lambda\notin\sigma(\mathcal A_0)$, let column $i$ of
$\mathsf B_\lambda^{(\boldsymbol n)}$ be the solution to
\eqref{stationaryextensionblambda} on $B_r=B(0,r)$
with source $\Pi_{\boldsymbol n}\mathbf e_i$.
Self-adjointness, the constraint~\eqref{constrainedspacepentamode}, and axial symmetry give
\[
  \int_{B_r}\mathsf B_\lambda^{(\boldsymbol n)}\,\mathrm{d}x=s_\lambda\Pi_{\boldsymbol n},
  \qquad
  s_\lambda=\frac12\operatorname{tr}\int_{B_r}\mathsf B_\lambda^{(\boldsymbol n)}\,\mathrm{d}x,
\]
where $s_\lambda$ is independent of $\boldsymbol n$ by rotation invariance.
Set $a_\lambda=\iota s_\lambda$, with $\iota$ as in Example~\ref{example8.5}.
Taking the expectation as in~\eqref{factorisation_mark} gives
\begin{equation}\label{betapentamode}
  \boldsymbol\beta(\lambda)=\lambda I+\lambda^2a_\lambda(I-\mathbf N),
\end{equation}
with $\mathbf N$ as in~\eqref{betarotated}.

\paragraph{Signature.}
For distributions that are rotationally symmetric around $\mathbf e_3$, we have $$\mathbf N=\operatorname{diag}(\alpha,\alpha,\gamma),$$ and
\begin{equation}\label{betapentamodecone}
  \beta_\perp(\lambda)=\lambda+(1-\alpha)\lambda^2a_\lambda,
  \qquad
  \beta_\parallel(\lambda)=\lambda+(1-\gamma)\lambda^2a_\lambda.
\end{equation}
The sign ordering of Example~\ref{example8.5} applies with
weights $1-\alpha$ and $1-\gamma$.
For caps with $0<\theta<\pi/2$, between consecutive poles,
\[
 0<1-\gamma<1-\alpha,
 \qquad (-,-,-)\to(-,-,+)\to(+,+,+).
\]
The laminar case instead has the intermediate pattern $(+,+,-)$.
\end{example}

\begin{remark}[Mixtures of degeneracy types]\label{rem:mixtures}
Further to our previous examples, one can assign independently to each inclusion the laminar, pentamode, and fully degenerate tensors with probabilities $p_{\mathrm{lam}}$, $p_{\mathrm p}$, and $p_{\mathrm{nd}}$, respectively, and use the common axis law of Example~\ref{example8.5} for the first two. Splitting the marks as in~\eqref{betadecompositionexample} gives
\begin{equation}\label{betamixture}
  \boldsymbol\beta(\lambda)=\lambda I+\lambda^2
  \bigl(p_{\mathrm{lam}}m_\lambda\mathbf N
       +p_{\mathrm p}a_\lambda(I-\mathbf N)
       +p_{\mathrm{nd}}c_\lambda I\bigr).
\end{equation}
Here $m_\lambda,a_\lambda$ are the functions in~\eqref{factorisation_mark} and~\eqref{betapentamode}, and $c_\lambda I$ is given by integrating the function $\beta_\lambda$ associated with the standard fully degenerate microscopic operator over the ball. For each eigenvalue $\gamma_i$ of $\mathbf N$, one has
\[
 \beta_i(\lambda)=\lambda+\lambda^2(U_\lambda+V_\lambda\gamma_i),
 \quad U_\lambda=p_{\mathrm p}a_\lambda+p_{\mathrm{nd}}c_\lambda,
 \quad V_\lambda=p_{\mathrm{lam}}m_\lambda-p_{\mathrm p}a_\lambda.
\]
\end{remark}

\begin{example}[Spheroids with random degeneracy axes]\label{example8.8}
We keep the setting of Example~\ref{example8.5} and replace the spherical inclusions by translates of the prolate spheroid
\[
  D_0=\{x:(x_1^2+x_2^2)/a^2+x_3^2/c^2<1\},
  \qquad 0<a<c,\quad 2c<\tfrac12.
\]
On each inclusion $\omega^k$, we take the rotated laminar tensor
$\mathsf C_2^{(R_k)}$ of Example~\ref{example8.5} and an isotropic tensor
$\mathsf C_0$. The degeneracy axes $\boldsymbol n_k=R_k\mathbf e_3$
are i.i.d.~uniformly distributed on the cap $K_\Theta$,
$0<\Theta\leq\pi/2$, defined in~\eqref{cap_def}. Their angle law is
\[
 \mathrm{d}\mu_\Theta(\varphi)
 =\frac{\sin\varphi}{1-\cos\Theta}\,\mathrm{d}\varphi,
 \qquad 0\leq\varphi\leq\Theta.
\]

\paragraph{Spectrum of $\mathcal{A}_0$.}
By~\eqref{constrainedspacerotated}, the local scalar form on $H^1_0(D_0)$ is
\begin{equation}\label{eq:scalar-reduction-misalign}
  q_\varphi(\alpha)=\int_{D_0}A_{\boldsymbol n(\varphi)}\nabla_x\alpha\cdot\nabla_x\alpha\,\mathrm{d}x,
  \qquad \boldsymbol n(\varphi)=(\sin\varphi,0,\cos\varphi),
\end{equation}
where $A_{\boldsymbol n}=\mu I+(\mu+\lambda_{\mathrm{L}})\boldsymbol n\otimes\boldsymbol n$
for the Lam\'e constants $(\lambda_{\mathrm{L}},\mu)$ of $\mathsf C_0$. The affine change of variables $y=A_{\boldsymbol n}^{-1/2}x$ identifies the local spectrum with
\begin{equation}\label{eq:effective-ellipsoid}
  \sigma(\mathcal A_0^{\omega^k})=\{\lambda_j(\varphi_k)\}_{j\ge1},
  \qquad
  \lambda_j(\varphi)=\lambda_j^{\mathrm{Dir}}(E_\varphi),
  \qquad E_\varphi=A_{\boldsymbol n(\varphi)}^{-1/2}D_0,
\end{equation}
Here $\lambda_j^{\mathrm{Dir}}(D)$ denotes the $j$-th eigenvalue of the
Dirichlet Laplacian $-\Delta$ on $D$, ordered nondecreasingly and
with account of multiplicity.
Axial symmetry guarantees azimuthal independence. For $a=c$, the sets $E_\varphi$ are congruent and all $\lambda_j$ are constant.
Continuity with respect to $\varphi$ and uniform ellipticity of $A_{\boldsymbol n(\varphi)}$
give, by applying the Min--Max Theorem on $H^1_0(D_0)$,
\[
 \lambda_j\in C([0,\Theta]),
 \qquad
 \inf_{\varphi\in[0,\Theta]}\lambda_j(\varphi)
 \geq\mu\lambda_j^{\mathrm{Dir}}(D_0)\longrightarrow\infty,
\]
 as $j\to \infty$.
Almost surely, for every sample, the angles are dense in $[0,\Theta]$.
Theorem~\ref{theorem4.7} therefore gives
\begin{equation}\label{eq:band-structure}
  \sigma(\mathcal A_0)
  =\bigcup_{j\ge1}\lambda_j([0,\Theta])
  =\bigcup_{j\ge1}\left[\min_{[0,\Theta]}\lambda_j,\max_{[0,\Theta]}\lambda_j\right]
  \qquad\text{almost surely}.
\end{equation}
This union is locally finite. Its $j$-th interval has positive
width if and only if $\lambda_j$ is nonconstant.
For balls, every interval is in fact a singleton.

\paragraph{The $\beta$-matrix.}
For $\lambda\notin\sigma(\mathcal A_0)$, let
$b_\lambda^{(\boldsymbol n)}$ be the solution of the scalar Dirichlet
resolvent problem of Example~\ref{example8.5} on $D_0$, and set
\[
 m_\lambda(\varphi)
 =\iota\int_{D_0}b_\lambda^{(\boldsymbol n(\varphi))}\,\mathrm{d}x,
 \qquad \iota:=\frac{P(0\in\tilde\omega)}{|D_0|}.
\]
Azimuthal averaging of~\eqref{scalar_resolvent_rotated} gives
\begin{equation}\label{betamisalign}
 \begin{aligned}
  \boldsymbol\beta(\lambda)
  &=\operatorname{diag}
    (\beta_\perp,\beta_\perp,\beta_\parallel),\\
  \beta_\perp(\lambda)
  &=\lambda+\tfrac12\lambda^2
    \mathbb E_\varphi
    [m_\lambda(\varphi)\sin^2\varphi],\\
  \beta_\parallel(\lambda)
  &=\lambda+\lambda^2
    \mathbb E_\varphi
    [m_\lambda(\varphi)\cos^2\varphi],
 \end{aligned}
\end{equation}
where $\mathbb E_\varphi$ uses the law $\mu_\Theta$.
The scalar moment $m_\lambda(\varphi)$ is generally nonconstant
in $\varphi$, so the angular averages do not factorise as
in~\eqref{factorisation_mark}.

\paragraph{Spectrum of the limit operator.}
Together with~\eqref{eq:band-structure},
Theorem~\ref{theorem4.11} determines
$\sigma(\mathcal A^{\mathrm{hom}})$.
For $\lambda\notin\sigma(\mathcal A_0)$ and
$\beta_\perp(\lambda)\notin\sigma(\mathcal A')$,
the coupled spectrum is characterised by the Schur-complement
condition~\eqref{spectrumrotated} of Example~\ref{example8.5},
with the block operators having constant coefficients given by the components of
$\mathsf C^{\mathrm{hom}}$.

This example thus provides a mechanism for constructing continuous spectral
bands, and a possible band-gap structure governed by the 
spectral condition~\eqref{spectrumrotated}, through variations in the degeneracy alone:
the shapes, sizes and geometric orientations of the inclusions remain fixed.
\end{example}

\section*{Acknowledgements}
\addcontentsline{toc}{section}{Acknowledgements}
Matteo Capoferri was partially supported by EPSRC Fellowship EP/X01021X/1 and by a Simons Fellowship. Matteo Capoferri is a member of the GNAMPA research group of Indam, the Italian
National Institute for Higher Mathematics.  Igor Vel\v{c}i\'c was supported by the Croatian Science Foundation under the project number~HRZZ-IP-2022-10-5181 and by the NextGenerationEU framework through the project ``DEEPWAVE” at the University of Zagreb Faculty of Electrical Engineering and Computing. The views and opinions expressed are solely those of the author(s) and do not necessarily reflect those of the European Union or the European Commission. Neither the European Union nor the European Commission can be held responsible for them.

Matteo Capoferri, Mikhail Cherdantsev and Matteo Savasta would like to thank the Isaac Newton Institute for Mathematical Sciences, Cambridge, for support and hospitality during the programme \textit{Geometric spectral theory and applications}, where work on this paper was undertaken. This work was supported by EPSRC grant EP/Z000580/1.

\

\noindent\textbf{\textsc{AI Statement}}

\

The authors declare that they relied on AI tools for bibliographic searches and notational consistency checks. In particular, AI assistance was sought with regards to the proof of the uniform constant for the Ehrling inequality and some measurability statements. The authors take full responsibility for the content of the paper.

\appendix
% !TEX root = main.tex

\section{Extension and Korn estimates}\label{app:extension-korn}

\subsection{Korn inequality and rigid motions}

\noindent The following Korn inequality holds on arbitrary open sets; for its proof, we refer the reafer to \cite[Theorem 2, Remark 2]{difratta2024}.
\begin{theorem}\label{Korn}
	Let $O\subseteq \mathbb{R}^d$ be an open set. Then we have

	\begin{equation}\label{Kornequation}
		\int_O \lvert \nabla \mathbf{u}\rvert^2 \leq 2 \int_{O} \lvert {e(\mathbf{u})}\rvert^2\qquad\forall\mathbf{u}\in \mathbf{H}^{1}_0(O).
	\end{equation}
\end{theorem}
The following characterisation of rigid motions holds on every connected open set. Henceforth, a \emph{rigid motion} is a map $x\mapsto Ax+c$ with $A\in\mathbb{R}^{d\times d}$ antisymmetric and $c\in\mathbb{R}^d$.

\begin{theorem}\label{Korn1}
	Let $O\subseteq \mathbb{R}^d$ be open and connected and let $\boldsymbol{u}\in \mathbf{H}^1_{\mathrm{loc}}(O)$ be such that $e(\boldsymbol{u})=0$ almost everywhere in $O$. Then there exist $c\in \mathbb{R}^d$ and an antisymmetric $A\in \mathbb{R}^{d\times d}$ such that
	\begin{equation}\label{Kornequation1}
		\boldsymbol{u}(x)=Ax+c\qquad\text{for almost every }x\in O.
	\end{equation}
\end{theorem}
\begin{proof}
	In the sense of distributions on $O$, one has the identity $\partial_j\partial_k u_i=\partial_j e_{ki}(\boldsymbol{u})+\partial_k e_{ji}(\boldsymbol{u})-\partial_i e_{jk}(\boldsymbol{u})$ for all $i,j,k$. Since $e_x(\boldsymbol{u})=0$, the right-hand side vanishes. Hence all second distributional derivatives of $\boldsymbol{u}$ vanish on the connected open set $O$, so $\boldsymbol{u}$ equals almost everywhere an affine map $x\mapsto Ax+c$. The constraint $e(\boldsymbol{u})=0$ forces $A$ to be antisymmetric.
\end{proof}

\subsection{Extension operator}

\begin{proof}[Proof of Proposition~\ref{extensionoperator}]
	Write $\mathcal{R}\coloneqq\{x\mapsto Mx+\boldsymbol{b}:M=-M^{\top},\ \boldsymbol{b}\in\mathbb{R}^d\}$ for the space of rigid motions, on which $e(\cdot)$ vanishes identically, and let $\Pi^k\colon\mathbf{L}^2(\mathcal{C}^k)\to\mathcal{R}$ be the $\mathbf{L}^2(\mathcal{C}^k)$-orthogonal projection onto $\mathcal{R}$. With $E^k_\ast$ being the extension operator from Remark~\ref{rem:assumption2delivers}\textup{(a)}, define
	\begin{equation}\label{eq:extensiondef}
		E^k\boldsymbol{u}\;\coloneqq\;\Pi^k\boldsymbol{u}\;+\;\bigl(E^k_\ast(\boldsymbol{u}-\Pi^k\boldsymbol{u})\bigr)\big|_{\mathcal{B}^k}.
	\end{equation}
	Both $\Pi^k$ and $E^k_\ast$ are linear, hence so is $E^k$. Since $E^k_\ast$ restricts to the identity on $\mathcal{C}^k$, identity~\eqref{extensionbound1} is immediate.

	\smallskip
\noindent\emph{Step 1 (A uniform interior ball).} Choose $q^k$ such that $\operatorname{dist}(q^k,\omega^k)=3\sigma_1/4$. By~\eqref{collar},
\[
B(q^k,\sigma_1/4)\subset\{0<\operatorname{dist}(\cdot,\omega^k)<\sigma_1\}\subset\mathcal{C}^k,
\qquad
\mathcal B^k\subset B(q^k,R_{\sigma_2}),
\]
where $R_{\sigma_2}\coloneqq\tfrac12+2\sigma_2$. All constants below depend only on $d,r_*,L_*,\tau$.

\smallskip
\noindent\emph{Step 2 (Rigid motions are controlled on that ball).} Put ${\rho\coloneqq \sigma_1/4}$ and let $\boldsymbol{r}(x)=Mx+\boldsymbol{b}\in\mathcal{R}$. Expand $\boldsymbol{r}(x)$ about $q^k$. Since $\int_{B(q^k,\rho)}(x-q^k)\,\mathrm{d}x=0$, the cross term vanishes, giving
	\begin{equation}\label{eq:rigidnorms}
\|\boldsymbol{r}\|_{\mathbf{L}^2(B(q^k,\rho))}^2\;=\;|B_\rho|\,\bigl|Mq^k+\boldsymbol{b}\bigr|^2\;+\;c_d\,\rho^{d+2}\,|M|^2,
	\end{equation}
	with $c_d>0$ depending only on $d$. Since both summands are non-negative, each of $|M|$ and $|Mq^k+\boldsymbol{b}|$ is bounded by ${C}\|\boldsymbol{r}\|_{\mathbf{L}^2(B(q^k,\rho))}$. Since $|\boldsymbol{r}(x)|\leq R_{\sigma_2}|M|+|Mq^k+\boldsymbol{b}|$ and $|\nabla\boldsymbol{r}|=|M|$ on $\mathcal{B}^k\subseteq B(q^k,R_{\sigma_2})$, and since $B(q^k,\rho)\subseteq\mathcal{C}^k\subseteq\mathcal{B}^k$ by Step 1, one obtains
	\begin{equation}\label{eq:rigidtransfer}
\|\boldsymbol{r}\|_{\mathbf{H}^1(\mathcal{B}^k)}\;\leq\;{C}\,\|\boldsymbol{r}\|_{\mathbf{L}^2(B(q^k,\rho))}\;\leq\;{C}\,\|\boldsymbol{r}\|_{\mathbf{L}^2(\mathcal{C}^k)}\qquad\forall\,\boldsymbol{r}\in\mathcal{R}.
	\end{equation}

	\smallskip
	\noindent\emph{Step 3 (The projection is an admissible competitor in Korn's inequality).} Set $\boldsymbol{v}\coloneqq\boldsymbol{u}-\Pi^k\boldsymbol{u}$ and let $\boldsymbol{r}_0\in\mathcal{R}$ be as in Remark~\ref{rem:assumption2delivers}\textup{(b)}, so that $\|\boldsymbol{u}-\boldsymbol{r}_0\|_{\mathbf{H}^1(\mathcal{C}^k)}\leq C_{\mathrm{geo}}\|e(\boldsymbol{u})\|_{{[\mathbf{L}^2(\mathcal{C}^k)]^d}}$. By minimality of the orthogonal projection,
	\begin{equation}\label{eq:proj-min}
		\|\boldsymbol{v}\|_{\mathbf{L}^2(\mathcal{C}^k)}\;\leq\;\|\boldsymbol{u}-\boldsymbol{r}_0\|_{\mathbf{L}^2(\mathcal{C}^k)}.
	\end{equation}
	Writing $\boldsymbol{v}=(\boldsymbol{u}-\boldsymbol{r}_0)+(\boldsymbol{r}_0-\Pi^k\boldsymbol{u})$, applying~\eqref{eq:rigidtransfer} to the rigid motion $\boldsymbol{r}_0-\Pi^k\boldsymbol{u}$ and then~\eqref{eq:proj-min}, one obtains
\[
\begin{aligned}
\|\nabla\boldsymbol v\|_{[\mathbf L^2(\mathcal{C}^k)]^d}
&\leq\|\nabla(\boldsymbol u-\boldsymbol r_0)\|_{[\mathbf L^2(\mathcal{C}^k)]^d}
 +{C}\bigl(\|\boldsymbol r_0-\boldsymbol u\|_{\mathbf L^2(\mathcal{C}^k)}+\|\boldsymbol v\|_{\mathbf L^2(\mathcal{C}^k)}\bigr)\\
&\leq {C}\|\boldsymbol u-\boldsymbol r_0\|_{\mathbf H^1(\mathcal{C}^k)}.
\end{aligned}
\]
	Together with~\eqref{eq:proj-min} and Remark~\ref{rem:assumption2delivers}\textup{(b)} this gives
	\begin{equation}\label{eq:vbound}
		\|\boldsymbol{v}\|_{\mathbf{H}^1(\mathcal{C}^k)}\;\leq\;{C}\,\|\boldsymbol{u}-\boldsymbol{r}_0\|_{\mathbf{H}^1(\mathcal{C}^k)}\;\leq\;{C}\,C_{\mathrm{geo}}\,\|e(\boldsymbol{u})\|_{{[\mathbf{L}^2(\mathcal{C}^k)]^d}}.
	\end{equation}

	\smallskip
	\noindent\emph{Step 4 (Conclusion).} Since $\Pi^k\boldsymbol{u}\in\mathcal{R}$ we have $e(\Pi^k\boldsymbol{u})=0$, so $e(\hat{\boldsymbol{u}})=e(E^k_\ast\boldsymbol{v})$ on $\mathcal{B}^k$, whence by Remark~\ref{rem:assumption2delivers}\textup{(a)} and~\eqref{eq:vbound}
	\[
		\|e(\hat{\boldsymbol{u}})\|_{{[\mathbf{L}^2(\mathcal{B}^k)]^d}}\;\leq\;\|\nabla E^k_\ast(\boldsymbol{v})\|_{{[\mathbf{L}^2(\mathcal{B}^k)]^d}}\;\leq\;C_{\mathrm{geo}}\|\boldsymbol{v}\|_{\mathbf{H}^1(\mathcal{C}^k)}\;\leq\;{C}\,C_{\mathrm{geo}}^2\,\|e(\boldsymbol{u})\|_{{[\mathbf{L}^2(\mathcal{C}^k)]^d}},
	\]
	which is~\eqref{extensionbound3}. After subtracting the rigid motion, it suffices to control $E^k_\ast\boldsymbol{v}$ by the full $\mathbf{H}^1(\mathcal{C}^k)$ norm of $\boldsymbol{v}$, which is bounded by the preceding estimate. Finally, by~\eqref{eq:rigidtransfer}, the estimate $\|\Pi^k\boldsymbol{u}\|_{\mathbf{L}^2(\mathcal{C}^k)}\leq\|\boldsymbol{u}\|_{\mathbf{L}^2(\mathcal{C}^k)}$, and~\eqref{eq:vbound}, we arrive at
	\[
\|\hat{\boldsymbol{u}}\|_{\mathbf{H}^1(\mathcal{B}^k)}\leq\|\Pi^k\boldsymbol{u}\|_{\mathbf{H}^1(\mathcal{B}^k)}+\|E^k_\ast\boldsymbol{v}\|_{\mathbf{H}^1(\mathcal{B}^k)}\leq {C}\|\boldsymbol{u}\|_{\mathbf{L}^2(\mathcal{C}^k)}+{C}C_{\mathrm{geo}}^2\|e(\boldsymbol{u})\|_{{[\mathbf{L}^2(\mathcal{C}^k)]^d}},
	\]
	which is~\eqref{extensionbound2}. The constants are independent of $\tilde\omega$ and $k$.
\end{proof}

\begin{remark}[Scaling]\label{rem:extensionscaling}
	Only the symmetric-gradient bound~\eqref{extensionbound3} is invariant under the rescaling $x\mapsto\epsilon x$; it is therefore the only bound in the proposition that may be summed over the rescaled inclusions at fixed $\epsilon$. Indeed, setting $\boldsymbol{u}(y)\coloneqq\boldsymbol{u}^\epsilon(\epsilon y)$, inequality~\eqref{extensionbound2} becomes $\|\nabla\hat{\boldsymbol{u}}^\epsilon\|_{{[\mathbf{L}^2(\epsilon\mathcal{B}^k)]^d}}\leq C\bigl(\epsilon^{-1}\|\boldsymbol{u}^\epsilon\|_{\mathbf{L}^2(\epsilon\mathcal{C}^k)}+\|e(\boldsymbol{u}^\epsilon)\|_{{[\mathbf{L}^2(\epsilon\mathcal{C}^k)]^d}}\bigr)$, whose first term is not summable to an $\epsilon$-independent bound. Accordingly,~\eqref{extensionbound2} is used below only to guarantee that $E^k$ is a bounded operator, never in uniform-in-$\epsilon$ estimates. The a priori bounds of Sections~\ref{Homogenisation and limiting operator} and~\ref{Convergence of spectra} are obtained from~\eqref{extensionbound3} together with Korn's and Poincar\'e's inequalities on the fixed domain $S$.
\end{remark}

% !TEX root = main.tex
\section{A class of elliptic operators on degenerate spaces}\label{AppendixC}

Let \(O\subset\mathbb R^d\) be bounded and open; no regularity of \(\partial O\) is required.
The essentially bounded tensors \(\mathsf C_0,\mathsf C_1\) satisfy the structural
conditions~\eqref{simmetry}, \eqref{ellipticity_inclusion} and~\eqref{nonnegative} on \(O\).
Use \(\mathbf V(O)\) from Definition~\ref{def:constrained-spaces} and
\(\mathbf H(O)\) from~\eqref{eq:V-closure}. The space
\(\mathbf V(O)\) is closed in \(\mathbf H^1_0(O)\). Define
\begin{equation}\label{eq:bilinear}
  a(u,v):=\int_O\mathsf C_0e(u):e(v),
  \qquad u,v\in\mathbf V(O).
\end{equation}

\begin{lemma}[Coercivity]\label{lem:coercivity}
There is \(c_O>0\), depending only on \(\alpha\), \(d\) and the
Poincar\'e constant of \(O\), such that
\begin{equation}\label{eq:coercivity}
  a(u,u)\geq c_O\|u\|^2_{\mathbf H^1(O)}
  \qquad u\in\mathbf V(O).
\end{equation}
\end{lemma}

\begin{proof}
For \(u\in\mathbf V(O)\),
\[
  a(u,u)=\int_O(\mathsf C_0+\mathsf C_1)e(u):e(u)
  \geq\alpha\|e(u)\|^2_{[\mathbf L^2(O)]^d}.
\]
Korn's and Poincar\'e's inequalities on \(\mathbf H^1_0(O)\)
give~\eqref{eq:coercivity}.
\end{proof}

\begin{corollary}[Uniform ellipticity on inclusions]
\label{lem:uniformKornEllipticity}
There is \(\beta_\ast>0\), depending only on \(\alpha\), \(d\) and
the diameter bound in Assumption~\ref{assumption1}\textup{(b)}, such
that, for every element $\omega\in\Omega$ and every inclusion \(\omega^k\),
\begin{equation}\label{eq:uniformEllipticity}
  \int_{\omega^k}\mathsf C_0e(u):e(u)
  \geq\beta_\ast\|u\|^2_{\mathbf H^1_0(\omega^k)}
  \qquad u\in\mathbf V(\omega^k).
\end{equation}
\end{corollary}

\begin{proposition}[Self-adjoint realisation]\label{prop:selfadjoint}
The form \(a\), with domain \(\mathbf V(O)\subset\mathbf H(O)\), is
densely defined, closed, symmetric and positive. It gives rise to a
unique self-adjoint operator \(A\) in \(\mathbf H(O)\), with
\(D(A)\subset\mathbf V(O)\),
\begin{equation}\label{eq:form_rep}
  a(u,v)=(Au,v)_{\mathbf L^2(O)}
  \qquad u\in D(A),\ v\in\mathbf V(O),
\end{equation}
and \(A\geq c_O\,\mathrm{Id}\).
\end{proposition}

\begin{proof}
Completeness of \(\mathbf V(O)\) and Lemma~\ref{lem:coercivity}
give closedness; the representation and lower bound follow from the
first representation theorem
\cite[Theorem~VIII.15]{reed1980methods}.
\end{proof}

\begin{theorem}[Spectral decomposition]\label{thm:spectral}
The eigenproblem
\begin{equation}\label{eq:eigenvalue}
  a(u,v)=\lambda(u,v)_{\mathbf L^2(O)}
  \qquad v\in\mathbf V(O)
\end{equation}
has a finite or countable family of positive eigenvalues, whose eigenfunctions form an orthonormal basis of
\(\mathbf H(O)\). If \(\dim\mathbf H(O)=\infty\), they can be ordered as
\begin{equation}\label{eq:eigenvalues}
  0<\lambda_1\leq\lambda_2\leq\dotsb\longrightarrow+\infty
\end{equation}
with account of multiplicity.
For \(\mathbf H(O)=\{0\}\), the spectrum and the eigenfunction family are empty.
\end{theorem}

\begin{proof}
The inverse of \(A\) maps \(\mathbf H(O)\) boundedly into
\(\mathbf V(O)\subset\mathbf H^1_0(O)\). Zero extension to a ball
containing \(O\) and Rellich--Kondrachov show that
\(\mathbf H^1_0(O)\hookrightarrow\mathbf L^2(O)\) is compact. Thus
\(A^{-1}\) is positive, compact, self-adjoint and injective on
\(\mathbf H(O)\), and the compact self-adjoint spectral theorem gives
the conclusion.
\end{proof}

We next record the block-form result used in
Examples~\ref{example8.3} and~\ref{example8.5}.
All inner products and forms below are linear in their first argument;
\(\mathcal V_j'\) denotes the anti-dual.

\begin{lemma}[Form Schur complement]\label{lem:schur}
Let \(\mathcal V_j\) be Hilbert spaces densely and compactly embedded in
\(\mathcal H_j\), and set
\(\mathcal V=\mathcal V_1\oplus\mathcal V_2\),
\(\mathcal H=\mathcal H_1\oplus\mathcal H_2\).
Let \(\mathfrak a\) be a bounded Hermitian form on \(\mathcal V\) with
\(\mathfrak a[x]\geq c_0\|x\|_{\mathcal V}^2\).
Denote by \(\mathcal A\) the self-adjoint operator associated with $\mathfrak a$, by \(A,D\)  the operators associated with the
restrictions of \(\mathfrak a\) to \(\mathcal V_1,\mathcal V_2\), respectively, and by \(P_1,P_2\) the respective
projections. Define \(B:\mathcal V_2\to\mathcal V_1'\) by
\[
 \langle Bu,v\rangle=\mathfrak a((0,u),(v,0)).
\]
For \(\lambda\in\mathbb R\setminus\sigma(A)\), let
\(R_\lambda:\mathcal V_1'\to\mathcal V_1\) be the inverse of the form
extension of \(A-\lambda\), and set
\begin{equation}\label{eq:schurform}
 s_\lambda(u,v)=\mathfrak a((0,u),(0,v))
       -{\langle R_\lambda Bu,Bv\rangle}.
\end{equation}
Then:
\begin{enumerate}[label=\textup{(\roman*)}]
\item \(s_\lambda\) is closed and bounded below; the corresponding operator \(S(\lambda)\) is
self-adjoint with compact resolvent, and
\(\partial_\lambda s_\lambda[u]=-\|R_\lambda Bu\|_{\mathcal H_1}^2\), where we write $s_\lambda[u]:=s_\lambda(u,u)$ for $u\in\mathcal V_2$.
\item For \(\mu\in\mathbb R\), the map \(u\mapsto(-R_\lambda Bu,u)\) is a bijection of
\(\ker(S(\lambda)-\mu)\) onto \(\ker(\mathcal A-\lambda P_1-\mu P_2)\); in particular,
\(\mu\in\sigma(S(\lambda))\) if and only if
\(0\in\sigma(\mathcal A-\lambda P_1-\mu P_2)\), with equal multiplicities.
\item For every compact interval \(K\subset\mathbb R\setminus\sigma(A)\),
there exists \(C_K>0\) such that, for every \(\lambda\in K\),
every \(\mu\in\sigma(S(\lambda))\), and every
\(u\in\ker(S(\lambda)-\mu)\),
\begin{equation}\label{eq:schur-eigenvector-bound}
  \|R_\lambda Bu\|_{\mathcal H_1}^2
  \leq C_K(1+|\mu|)\|u\|_{\mathcal H_2}^2.
\end{equation}
\end{enumerate}
\end{lemma}

\begin{proof}
Write
\[
 a_1(\varphi,\psi):=\mathfrak a((\varphi,0),(\psi,0)),
 \qquad w_\lambda(u):=R_\lambda Bu.
\]
By definition of $R_\lambda$, the vector $w_\lambda(u)\in\mathcal V_1$
is the unique solution of
\begin{equation}\label{eq:schur-weak-first}
 a_1(w_\lambda(u),\psi)
 -\lambda(w_\lambda(u),\psi)_{\mathcal H_1}
 =\langle Bu,\psi\rangle,
 \qquad \psi\in\mathcal V_1.
\end{equation}
We use the reverse duality pairing
$\langle\varphi,f\rangle:=\overline{\langle f,\varphi\rangle}$
for $\varphi\in\mathcal V_1$ and $f\in\mathcal V_1'$.
Set $x_\lambda(u):=(-w_\lambda(u),u)$. Then
\eqref{eq:schur-weak-first} and the definition of $s_\lambda$ give
\begin{equation}\label{eq:s_lambda-relations}
 \mathfrak a(x_\lambda(u),(\psi,0))
 =-\lambda(w_\lambda(u),\psi)_{\mathcal H_1},
 \qquad
 \mathfrak a(x_\lambda(u),(0,v))=s_\lambda(u,v).
\end{equation}
Taking $\psi=-w_\lambda(v)$ yields
\begin{equation}\label{eq:schur-energy-identity}
 s_\lambda(u,v)
 =\mathfrak a(x_\lambda(u),x_\lambda(v))
 -\lambda(w_\lambda(u),w_\lambda(v))_{\mathcal H_1}.
\end{equation}
In particular, $s_\lambda$ is Hermitian.

\smallskip
\noindent\emph{Closedness and compact resolvent.}
The maps $B:\mathcal V_2\to\mathcal V_1'$ and
$R_\lambda:\mathcal V_1'\to\mathcal V_1$ are bounded. Thus $s_\lambda$
is bounded on $\mathcal V_2$, and the map
$u\mapsto w_\lambda(u)$ from $\mathcal V_2$ to $\mathcal H_1$ is compact,
since $\mathcal V_1\hookrightarrow\mathcal H_1$ is compact.
This compactness gives the following Ehrling inequality. For every $\delta>0$, there is $C_{\lambda,\delta}$ such that
\begin{equation}\label{eq:schur-compact-estimate}
 \|w_\lambda(u)\|_{\mathcal H_1}^2
 \leq\delta\|u\|_{\mathcal V_2}^2
      +C_{\lambda,\delta}\|u\|_{\mathcal H_2}^2.
\end{equation}
Indeed, if this estimate failed for some $\delta>0$, normalisation would
produce a sequence with $\|u_n\|_{\mathcal V_2}=1$,
$u_n\to0$ in $\mathcal H_2$, and
$\|w_\lambda(u_n)\|_{\mathcal H_1}^2>\delta$.
A subsequence converges weakly to zero in $\mathcal V_2$; compactness
then gives $w_\lambda(u_n)\to0$ in $\mathcal H_1$, a contradiction.

By coercivity of $\mathfrak a$ and~\eqref{eq:schur-energy-identity},
\[
 s_\lambda[u]
 \geq c_0\|u\|_{\mathcal V_2}^2
      -|\lambda|\|w_\lambda(u)\|_{\mathcal H_1}^2.
\]
Choosing $\delta$ sufficiently small in~\eqref{eq:schur-compact-estimate}
therefore gives a constant $C_\lambda\geq0$ such that
\[
 s_\lambda[u]\geq\frac{c_0}{2}\|u\|_{\mathcal V_2}^2
                    -C_\lambda\|u\|_{\mathcal H_2}^2.
\]
Together with boundedness of $s_\lambda$, this shows that
\[
 \bigl(s_\lambda[u]+(C_\lambda+1)\|u\|_{\mathcal H_2}^2\bigr)^{1/2}
\]
is a norm equivalent to the Hilbert norm of $\mathcal V_2$.
Hence $s_\lambda$ is closed and bounded below. Since $\mathcal V_2$
is dense in $\mathcal H_2$, the representation theorem gives a
self-adjoint operator $S(\lambda)$. Its shifted resolvent maps
$\mathcal H_2$ boundedly into $\mathcal V_2$ and is therefore compact
as an operator on $\mathcal H_2$.

\smallskip
\noindent\emph{Derivative with respect to $\lambda$.}
Fix $u\in\mathcal V_2$ and write $w=w_\lambda(u)$.
The inverse of the form operator $A-\lambda$ depends differentiably
on $\lambda$ away from $\sigma(A)$, so $\partial_\lambda w$
exists in $\mathcal V_1$. Differentiating~\eqref{eq:schur-weak-first} gives
\[
 a_1(\partial_\lambda w,\psi)-\lambda(\partial_\lambda w,\psi)_{\mathcal H_1}
 =(w,\psi)_{\mathcal H_1}.
\]
Take $\psi=w$ in the differentiated equation and $\psi=\partial_\lambda w$ in~\eqref{eq:schur-weak-first}.
Since \(s_\lambda[u] =\mathfrak a((0,u),(0,u))-\langle w,Bu\rangle\), we obtain
\[
 \partial_\lambda s_\lambda[u]
 =-\langle\partial_\lambda w,Bu\rangle
 =-\bigl(a_1(\partial_\lambda w,w)-\lambda(\partial_\lambda w,w)_{\mathcal H_1}\bigr)
 =-\|w\|_{\mathcal H_1}^2.
\]
This proves~\textup{(i)}.

\smallskip
\noindent\emph{Kernel correspondence.}
By the definition of the operator represented by a form,
$(\varphi,u)\in\ker(\mathcal A-\lambda P_1-\mu P_2)$ if and only if
$(\varphi,u)\in\mathcal V$ and
\begin{equation}\label{eq:schur-full-weak}
 \mathfrak a((\varphi,u),(\psi,v))
 =\lambda(\varphi,\psi)_{\mathcal H_1}
  +\mu(u,v)_{\mathcal H_2}
 \qquad\text{for all }(\psi,v)\in\mathcal V.
\end{equation}
Testing with $(\psi,0)$ gives
\[
 a_1(\varphi,\psi)-\lambda(\varphi,\psi)_{\mathcal H_1}
 =-\langle Bu,\psi\rangle,
\]
so uniqueness in~\eqref{eq:schur-weak-first} implies
$\varphi=-w_\lambda(u)$. Testing next with $(0,v)$ reduces
\eqref{eq:schur-full-weak} to
\[
 s_\lambda(u,v)=\mu(u,v)_{\mathcal H_2}
 \qquad\text{for all }v\in\mathcal V_2,
\]
which is equivalent to $u\in\ker(S(\lambda)-\mu)$.
Conversely, if $u$ satisfies this equation, setting
$\varphi=-w_\lambda(u)$ gives~\eqref{eq:schur-full-weak} for every
$(\psi,v)\in\mathcal V$. In particular, the representation theorem
ensures that $(\varphi,u)\in D(\mathcal A)$ and satisfies the required
operator equation. Thus the asserted map is a bijection, with inverse
$(\varphi,u)\mapsto u$.

Finally, coercivity of $\mathfrak a$ and the compact embedding
$\mathcal V\hookrightarrow\mathcal H$ give compact resolvent for
$\mathcal A$. Its bounded self-adjoint perturbation
$\mathcal A-\lambda P_1-\mu P_2$ also has compact resolvent.
Both operators in~\textup{(ii)} therefore have only eigenvalues in
their spectra. The kernel bijection proves the spectral equivalence
and equality of multiplicities.
To prove~\textup{(iii)}, write \(K=[a,b]\). By~\textup{(i)},
\(\partial_\lambda s_\lambda[u]\leq0\) for every fixed
\(u\in\mathcal V_2\). The lower bound proved above evaluated at \(b\) therefore gives
\[
  s_\lambda[u]\geq s_b[u]
  \geq \frac{c_0}{2}\|u\|_{\mathcal V_2}^2
       -C_b\|u\|_{\mathcal H_2}^2
  \qquad (\lambda\in K).
\]
Moreover, \(R_\lambda\) depends continuously on \(\lambda\) in operator
norm from \(\mathcal V_1'\) to \(\mathcal V_1\). Since \(K\) is compact
and \(B:\mathcal V_2\to\mathcal V_1'\) is bounded, there exists \(M_K\)
such that
\(\|R_\lambda Bu\|_{\mathcal H_1}\leq M_K\|u\|_{\mathcal V_2}\)
for all \(\lambda\in K\). For \(u\in\ker(S(\lambda)-\mu)\), we have
\(s_\lambda[u]=\mu\|u\|_{\mathcal H_2}^2\). Combining the two bounds
gives~\eqref{eq:schur-eigenvector-bound}.
\end{proof}

\begin{remark}[Feynman--Hellmann formula]\label{rem:feynman-hellmann}
Under the assumptions of Lemma~\ref{lem:schur}, on every open interval
$I\subset\mathbb R\setminus\sigma(A)$ the eigenvalues of $S(\lambda)$
admit real-analytic parametrisations, with corresponding eigenvectors
analytic in $\mathcal V_2$ and normalised in $\mathcal H_2$;
see \cite[Chapter~VII, \S~4, Remark~4.22]{kato1995perturbation}.
Fix any such eigenpair $(\nu,u)$. Then
\[
 s_\lambda(u(\lambda),\phi)
 =\nu(\lambda)(u(\lambda),\phi)_{\mathcal H_2}
 \qquad\text{for all }\phi\in\mathcal V_2.
\]
Writing $u=u(\lambda)$ and $u'=\partial_\lambda u$, differentiation of
$s_\lambda[u]=\nu(\lambda)\|u\|_{\mathcal H_2}^2$ gives
\[
 \partial_\lambda s_\lambda[u]
 +2\operatorname{Re}s_\lambda(u',u)
 =
 \nu'(\lambda)\|u\|_{\mathcal H_2}^2
 +2\nu(\lambda)\operatorname{Re}(u',u)_{\mathcal H_2},
\]
where $\partial_\lambda s_\lambda[u]$ differentiates the form with
$u$ held fixed. Testing the eigenvalue equation with $\phi=u'$ and
using Hermitian symmetry yields
$s_\lambda(u',u)=\nu(\lambda)(u',u)_{\mathcal H_2}$.
The terms involving $u'$ therefore cancel, and
Lemma~\ref{lem:schur}\textup{(i)} gives
\begin{equation}\label{eq:feynman-hellmann}
 \nu'(\lambda)
 =\frac{\partial_\lambda s_\lambda[u]}{\|u\|_{\mathcal H_2}^2}
 =-\frac{\|v\|_{\mathcal H_1}^2}{\|u\|_{\mathcal H_2}^2},
 \qquad v=-R_\lambda Bu.
\end{equation}
Combining~\eqref{eq:feynman-hellmann} with
Lemma~\ref{lem:schur}\textup{(iii)}, we obtain, on every compact
interval \(K\subset I\),
\[
  0\leq-\nu'(\lambda)\leq C_K\bigl(1+|\nu(\lambda)|\bigr)
  \qquad (\lambda\in K),
\]
with the same constant \(C_K\) for every analytic eigenbranch.
\end{remark}

\subsection{The \texorpdfstring{$\boldsymbol{\beta}$}{beta}-matrix on the gaps of $\sigma(\mathcal{A}_0)$}
\label{subsec:beta-gaps}

A \emph{gap} of $\sigma(\mathcal{A}_0)$ is a connected component $J$ of
$[0,\infty)\setminus\sigma(\mathcal{A}_0)$; we write $a_J\coloneqq\inf J$ and
$c_J\coloneqq\sup J\in\sigma(\mathcal{A}_0)\cup\{+\infty\}$ for its edges. We identify
$\xi\in\mathbb{R}^d$ with the constant random variable $\omega\mapsto\xi$. Denote by
$E_{\mathcal{A}_0}$ the spectral resolution of $\mathcal{A}_0$ in
$\mathbf H(\Omega)$ (see \eqref{eq:V-closure}), and set
\begin{equation}\label{eq:spectralmeasure-xi}
  \rho_\xi(\cdot)\coloneqq\bigl(E_{\mathcal{A}_0}(\cdot)P_{\mathbf H(\Omega)}\xi,\,P_{\mathbf H(\Omega)}\xi\bigr)_{\mathbf{L}^2(\Omega)},
  \qquad
  \varrho\coloneqq\sum_{i=1}^{d}\rho_{\mathbf{e}_i}.
\end{equation}
These are finite positive measures supported in
$\sigma(\mathcal A_0)\subset(0,\infty)$, the operator $\mathcal A_0$
being positive definite, and
$\rho_\xi(\mathbb R)=\|P_{\mathbf H(\Omega)}\xi\|^2_{\mathbf L^2(\Omega)}$.
For a self-adjoint operator with compact resolvent, $N_-(\cdot)$ denotes
the number of strictly negative eigenvalues, counted with multiplicity.
For $\lambda\in[0,\infty)\setminus\sigma(\mathcal A_0)$, let
$t_\lambda$ be the quadratic form associated to
$\mathcal A_1-\boldsymbol\beta(\lambda)$ on $\mathbf H^1_0(S)$, with
$\mathcal A_1$ being the macroscopic homogenised operator as in~\eqref{limitdiffprob}.
As shown in the proof of Theorem~\ref{theorem4.11}, this operator
is self-adjoint, bounded below and has compact resolvent.

\begin{lemma}[Glazman
{\cite[Lemma~4.1]{NursultanovEtAl2025}}]\label{lem:glazman}
Let $\lambda\in[0,\infty)\setminus\sigma(\mathcal A_0)$.
If $W\subset\mathbf H^1_0(S)$ is a finite-dimensional subspace such that
$t_\lambda[\mathbf u]<0$ for every $\mathbf u\in W\setminus\{0\}$, then
\[
  N_-\bigl(\mathcal A_1-\boldsymbol\beta(\lambda)\bigr)\geq\dim W.
\]
\end{lemma}

The next lemma is the integrated, matrix-valued counterpart of~\eqref{eq:beta33prime}; in the
periodic setting, the corresponding derivative bound for the  $\beta$-matrix is
\cite[Lemma~A.54]{BuzancicCherednichenkoVelcicZubrinic2022}.

\begin{lemma}[Monotonicity of the $\boldsymbol{\beta}$-matrix]\label{lem:beta-monotone}
For every $\lambda\in[0,\infty)\setminus\sigma(\mathcal{A}_0)$ and $\xi\in\mathbb{R}^d$,
\begin{equation}\label{eq:beta-spectral}
  \boldsymbol{\beta}(\lambda)\xi\cdot\xi
  =\lambda|\xi|^2+\lambda^2\int_{\sigma(\mathcal{A}_0)}\frac{\mathrm{d}\rho_\xi(t)}{t-\lambda}.
\end{equation}
If $\lambda<\lambda'$ belong to the same gap $J$ of $\sigma(\mathcal{A}_0)$, then
$\boldsymbol{\beta}(\lambda')-\boldsymbol{\beta}(\lambda)$ is positive definite. More precisely,
\begin{equation}\label{eq:beta-monotone}
  \bigl(\boldsymbol{\beta}(\lambda')-\boldsymbol{\beta}(\lambda)\bigr)\xi\cdot\xi
  =(\lambda'-\lambda)\Bigl[\,|\xi|^2-\rho_\xi(\mathbb{R})
     +\int_{\sigma(\mathcal{A}_0)}\frac{t^2\,\mathrm{d}\rho_\xi(t)}{(t-\lambda)(t-\lambda')}\Bigr]
  \geq(1-\theta)(\lambda'-\lambda)\,|\xi|^2,
\end{equation}
where $\theta\coloneqq P(\mathcal O)$, with $\mathcal O$ as in~\eqref{eq:Ocal_B}.
\end{lemma}

\begin{proof}
By~\eqref{blambdaequation},
$\overline{\mathbf{b}}_\lambda\xi=\sum_i\xi_i\overline{\mathbf{b}}^{(i)}_\lambda
=(\mathcal{A}_0-\lambda)^{-1}P_{\mathbf H(\Omega)}\xi$, whence
$\mathbb{E}[\overline{\mathbf{b}}_\lambda]\xi\cdot\xi
=\bigl((\mathcal{A}_0-\lambda)^{-1}P_{\mathbf H(\Omega)}\xi,P_{\mathbf H(\Omega)}\xi\bigr)_{\mathbf{L}^2(\Omega)}$,
and~\eqref{eq:beta-spectral} follows from Definition~\ref{definition4.9} and the spectral theorem.

Let $\lambda<\lambda'$ lie in $J$. For $t\in\sigma(\mathcal{A}_0)$,
\[
  \frac{\lambda'^2}{t-\lambda'}-\frac{\lambda^2}{t-\lambda}
  =(\lambda'-\lambda)\Bigl(-1+\frac{t^2}{(t-\lambda)(t-\lambda')}\Bigr),
\]
and $t\mapsto t^2/((t-\lambda)(t-\lambda'))$ is bounded on $\sigma(\mathcal{A}_0)$, since
$\operatorname{dist}([\lambda,\lambda'],\sigma(\mathcal{A}_0))>0$ and the function tends to $1$
as $t\to\infty$. Integrating against $\rho_\xi$ in~\eqref{eq:beta-spectral} gives the identity
in~\eqref{eq:beta-monotone}. As $J$ is connected, $[\lambda,\lambda']\cap\sigma(\mathcal{A}_0)=\emptyset$,
so $(t-\lambda)(t-\lambda')>0$ on $\sigma(\mathcal{A}_0)$ and the integral is non-negative.
By~\eqref{markedspaces0}, \eqref{vspace} and~\eqref{eq:V-closure},
elements of $\mathbf H(\Omega)$ vanish on $\mathcal O^c$; hence
$P_{\mathbf H(\Omega)}\xi=P_{\mathbf H(\Omega)}(\overline{\mathds{1}}_{\mathcal O}\xi)$ and
$\rho_\xi(\mathbb{R})\leq\|\overline{\mathds{1}}_{\mathcal O}\xi\|^2_{\mathbf{L}^2(\Omega)}=\theta|\xi|^2$,
which proves the inequality in~\eqref{eq:beta-monotone}. 
\end{proof}

\begin{proposition}[Eigenvalues of $\mathcal{A}^{\mathrm{hom}}$ in the gaps of $\sigma(\mathcal{A}_0)$]
\label{prop:gap-accumulation}
Let $J$ be a gap of $\sigma(\mathcal{A}_0)$ and
\[
  Z_J\coloneqq\sigma(\mathcal{A}^{\mathrm{hom}})\cap J
  =\bigl\{\lambda\in J\;:\;0\in\sigma\bigl(\mathcal{A}_1-\boldsymbol{\beta}(\lambda)\bigr)\bigr\}.
\]
Every $\lambda\in Z_J$ is an eigenvalue of $\mathcal{A}^{\mathrm{hom}}$ of finite multiplicity
$m(\lambda)=\dim\ker\bigl(\mathcal{A}_1-\boldsymbol{\beta}(\lambda)\bigr)$. Moreover:
\begin{enumerate}[label=\textup{(\roman*)}]
  \item for all $b<b'$ in $J$,
  \[
    \sum_{\lambda\in Z_J,\ \lambda\leq b}m(\lambda)\;\leq\;N_-\bigl(\mathcal{A}_1-\boldsymbol{\beta}(b')\bigr)<\infty;
  \]
  in particular, $Z_J$ has no accumulation point in $\overline{J}\setminus\{c_J\}$, that is,
  neither in the interior of $J$ nor at its lower edge;
  \item if $c_J<\infty$, the following are equivalent: \textup{(a)} $Z_J$ is infinite;
  \textup{(b)} $Z_J$ accumulates at $c_J$; \textup{(c)}
  $\lambda_{\max}\bigl(\boldsymbol{\beta}(\lambda)\bigr)\to+\infty$ as $\lambda\uparrow c_J$;
  \textup{(d)}
  \[
    \int_{[c_J,\infty)}\frac{\mathrm{d}\varrho(t)}{t-c_J}=+\infty,
  \]
  with the convention that the integral equals $+\infty$ if $\varrho(\{c_J\})>0$.
  If these conditions fail, then
  $\sum_{\lambda\in Z_J}m(\lambda)\leq N_-(\mathcal{A}_1-\Lambda_J)$, where
  $\Lambda_J\coloneqq\sup_{\lambda\in J}\lambda_{\max}\bigl(\boldsymbol{\beta}(\lambda)\bigr)<\infty$, with $\lambda_{\max}\bigl(\boldsymbol{\beta}(\lambda)\bigr)$ being the largest eigenvalue of $\boldsymbol{\beta}(\lambda)$.
\end{enumerate}
\end{proposition}

\begin{proof}
For $\lambda\in J$, set
\[
  n(\lambda)\coloneqq N_-\bigl(\mathcal A_1-\boldsymbol\beta(\lambda)\bigr).
\]
As shown in the proof of Theorem~\ref{theorem4.11},
$\mathcal A_1-\boldsymbol\beta(\lambda)$ is self-adjoint, bounded below and
has compact resolvent, so $n(\lambda)$ and $m(\lambda)$ are finite.
The equality $Z_J=\sigma(\mathcal A^{\mathrm{hom}})\cap J$ follows from
Theorem~\ref{theorem4.11}, since $J\cap\sigma(\mathcal A_0)=\emptyset$.
The map
$\mathbf u_1\mapsto\mathbf u_1+\lambda\overline{\mathbf b}_\lambda\mathbf u_1$
sends $\ker\bigl(\mathcal A_1-\boldsymbol\beta(\lambda)\bigr)$ into
$\ker(\mathcal A^{\mathrm{hom}}-\lambda)$ by the reconstruction in the proof of Theorem~\ref{theorem4.11}; conversely,
by~\eqref{u0solution} with $\overline{\mathbf f}=0$, every eigenfunction
has this form with $\mathbf u_1\neq0$. Hence $m(\lambda)$ is the
multiplicity of $\lambda$ as an eigenvalue of $\mathcal A^{\mathrm{hom}}$.

\emph{Step~1.} Let $\lambda<\lambda'$ in $J$, and let $W$ be the span of
the eigenfunctions of $\mathcal A_1-\boldsymbol\beta(\lambda)$ with
non-positive eigenvalues. Then $\dim W=n(\lambda)+m(\lambda)$ and
$W\subset\mathbf H^1_0(S)$. For $\mathbf u\in W\setminus\{0\}$ one has
$t_\lambda[\mathbf u]\leq0$, and Lemma~\ref{lem:beta-monotone} gives
\[
  t_{\lambda'}[\mathbf{u}]
  =t_\lambda[\mathbf{u}]-\int_S\bigl(\boldsymbol{\beta}(\lambda')-\boldsymbol{\beta}(\lambda)\bigr)\mathbf{u}\cdot\mathbf{u}\,\mathrm{d}x<0 .
\]
By Lemma~\ref{lem:glazman},
\begin{equation}\label{eq:jump}
  n(\lambda')\geq n(\lambda)+m(\lambda).
\end{equation}

\emph{Step~2 (proof of \textup{(i)}).} If $\lambda_1<\dots<\lambda_q$ are points of $Z_J$ with
$\lambda_q\leq b$, repeated use of~\eqref{eq:jump} gives
$n(b')\geq n(\lambda_q)+m(\lambda_q)\geq\dots\geq\sum_{k=1}^{q}m(\lambda_k)$. The bound does
not depend on the chosen points, so $Z_J\cap(-\infty,b]$ is finite and \textup{(i)} follows.

\emph{Step~3 (local constancy of $n$).}
Let $\lambda_\ast\in J\setminus Z_J$. Then
\[
  \delta\coloneqq\operatorname{dist}\bigl(
    0,\sigma(\mathcal A_1-\boldsymbol\beta(\lambda_\ast))\bigr)>0.
\]
The operators $\mathcal A_1-\boldsymbol\beta(\lambda)$ and
$\mathcal A_1-\boldsymbol\beta(\lambda_\ast)$ differ by the bounded
multiplication operator
$-\bigl(\boldsymbol\beta(\lambda)-\boldsymbol\beta(\lambda_\ast)\bigr)$.
By the min--max principle, their corresponding ordered eigenvalues
differ by at most
$|\boldsymbol\beta(\lambda)-\boldsymbol\beta(\lambda_\ast)|$.
Since $\boldsymbol\beta$ is continuous on $J$, this bound is less than
$\delta$ for $\lambda$ sufficiently close to $\lambda_\ast$.
Thus each eigenvalue has the same sign at $\lambda$ as at
$\lambda_\ast$, and $n(\lambda)=n(\lambda_\ast)$.

\emph{Step~4 (proof of \textup{(ii)}).} Fix $\lambda_0\in J$, so that
$\sigma(\mathcal{A}_0)\subset(0,a_J]\cup[c_J,\infty)$, the first set being empty if $a_J=0$. For
$\lambda\in[\lambda_0,c_J)$, split~\eqref{eq:beta-spectral} as
$\boldsymbol{\beta}(\lambda)=\boldsymbol{\beta}_-(\lambda)+\boldsymbol{\beta}_+(\lambda)$, with
\[
  \boldsymbol{\beta}_+(\lambda)\xi\cdot\xi\coloneqq\lambda^2\int_{[c_J,\infty)}\frac{\mathrm{d}\rho_\xi(t)}{t-\lambda},
  \qquad
  |\boldsymbol{\beta}_-(\lambda)\xi\cdot\xi|\leq c_J|\xi|^2+\frac{c_J^2\,\rho_\xi(\mathbb{R})}{\lambda_0-a_J}.
\]
Thus $\boldsymbol{\beta}_-$ is bounded on $[\lambda_0,c_J)$, while $\boldsymbol{\beta}_+(\lambda)$ is
positive semidefinite, with
$\operatorname{tr}\boldsymbol{\beta}_+(\lambda)=\lambda^2\int_{[c_J,\infty)}(t-\lambda)^{-1}\,\mathrm{d}\varrho(t)$
increasing, by monotone convergence, to $c_J^2\int_{[c_J,\infty)}(t-c_J)^{-1}\,\mathrm{d}\varrho(t)$
as $\lambda\uparrow c_J$. Since
$\lambda_{\max}(\boldsymbol{\beta}_+)\leq\operatorname{tr}\boldsymbol{\beta}_+\leq d\,\lambda_{\max}(\boldsymbol{\beta}_+)$,
and $\lambda\mapsto\lambda_{\max}(\boldsymbol{\beta}(\lambda))$ is non-decreasing on $J$ by
Lemma~\ref{lem:beta-monotone}, this proves
\textup{(c)}$\Leftrightarrow$\textup{(d)}.

Assume \textup{(d)}. Then $\int_{[c_J,\infty)}(t-c_J)^{-1}\,\mathrm{d}\rho_{\mathbf{e}_i}(t)=+\infty$ for
some $i$, so $\boldsymbol{\beta}(\lambda)\mathbf{e}_i\cdot\mathbf{e}_i\to+\infty$ as
$\lambda\uparrow c_J$. Given $k\in\mathbb{N}$, let $\varphi_1,\dots,\varphi_k$ be the first $k$
eigenfunctions of the Dirichlet Laplacian on $S$, with eigenvalues $\mu_1\leq\dots\leq\mu_k$, and
$W_k\coloneqq\operatorname{span}\{\varphi_l\mathbf{e}_i\}_{l\leq k}$. For
$\mathbf{u}=\varphi\,\mathbf{e}_i\in W_k$,
\[
  t_\lambda[\mathbf{u}]
  \leq\bigl(\|\mathsf{C}^{\mathrm{hom}}\|\,\mu_k-\boldsymbol{\beta}(\lambda)\mathbf{e}_i\cdot\mathbf{e}_i\bigr)\|\mathbf{u}\|^2_{\mathbf{L}^2(S)},
\]
which is negative for $\lambda$ close to $c_J$; by Lemma~\ref{lem:glazman}, $n(\lambda)\geq k$.
Hence $n(\lambda)\to\infty$ as $\lambda\uparrow c_J$. If $Z_J$ were finite, $n$ would be constant
on $(\max Z_J,c_J)$ by Step~3, a contradiction. So $Z_J$ is infinite, and by \textup{(i)} it
accumulates at $c_J$ and nowhere else. This gives \textup{(d)}$\Rightarrow$\textup{(b)}, and
\textup{(b)}$\Rightarrow$\textup{(a)} is trivial.

Assume that \textup{(d)} fails. Then $\Lambda_J<\infty$ by the equivalence \textup{(c)}$\Leftrightarrow$\textup{(d)}
proved above, and
$t_\lambda[\mathbf{u}]\geq\int_S\mathsf{C}^{\mathrm{hom}}\nabla\mathbf{u}:\nabla\mathbf{u}\,\mathrm{d}x-\Lambda_J\|\mathbf{u}\|^2_{\mathbf{L}^2(S)}$,
so that $n(\lambda)\leq N_-(\mathcal A_1-\Lambda_J)$
for every $\lambda\in J$ by the min--max principle.
\end{proof}

% !TEX root = main.tex

% ------------------------------------------------------------------
\section{Projection formula for the homogenised tensor}\label{sec:projection}
% ------------------------------------------------------------------

We express the homogenised tensor $\mathsf{C}^{\mathrm{hom}}$ defined in~\eqref{hom} in terms of the orthogonal projection $P_{\mathbf{W}}$ onto the space $\mathbf{W}$ defined in~\eqref{wspace}.

\begin{lemma}\label{lem:weylorthW}
With $\mathbf{W}$ as in~\eqref{wspace},
\begin{equation}\label{eq:weylorthW}
    \overline{\overline{\mathsf{C}}_1^{1/2}\!\left(\left[\bm{\mathcal{V}}_{\mathrm{pot}}(\Omega)\right]^d\right)}^{\,[\mathbf{L}^2(\Omega)]^d}
    = \mathbf{W}^{\perp}.
\end{equation}
\end{lemma}

\begin{proof}
For ${\overline{\mathbf{h}}}\in[\mathbf{L}^2(\Omega)]^d$ and ${\overline{\boldsymbol{\eta}}}\in[\bm{\mathcal{V}}_{\mathrm{pot}}(\Omega)]^d$, the symmetry of $\overline{\mathsf{C}}_1^{1/2}$ gives
\[
    \mathbb{E}\!\left[{\overline{\mathbf{h}}}:\overline{\mathsf{C}}_1^{1/2}{\overline{\boldsymbol{\eta}}}\right]
    =\mathbb{E}\!\left[\overline{\mathsf{C}}_1^{1/2}{\overline{\mathbf{h}}}:{\overline{\boldsymbol{\eta}}}\right].
\]
By the matrix Weyl decomposition from Remark~\ref{markedweylmatrix}, this expression vanishes for every ${\overline{\boldsymbol{\eta}}}$ if and only if
$\overline{\mathsf{C}}_1^{1/2}{\overline{\mathbf{h}}}\in[\mathbf{L}^2_{\mathrm{sol}}(\Omega)]^d$, that is, if and only if ${\overline{\mathbf{h}}}\in\mathbf{W}$. Hence
\[
    \left(\overline{\mathsf{C}}_1^{1/2}\!\left([\bm{\mathcal{V}}_{\mathrm{pot}}(\Omega)]^d\right)\right)^{\perp}
    =\mathbf{W}.
\]
Taking orthogonal complements yields~\eqref{eq:weylorthW}.
\end{proof}

\begin{theorem}\label{thm:homtensor_projection}
The homogenised tensor defined by~\eqref{hom} admits the representation
\begin{equation}\label{eq:Chom_energy1}
    \mathsf{C}^{\mathrm{hom}}\xi:\xi
    =\mathbb{E}\!\left[\left|P_{\mathbf{W}}\!\left(\overline{\mathsf{C}}_1^{1/2}\xi\right)\right|^2\right],
    \qquad \xi\in\mathbb{R}^{d\times d}.
\end{equation}
\end{theorem}

\begin{proof}
Using~\eqref{eq:gradient-image-V} and~\eqref{essentialspaces}, the orthogonal decomposition in $[\bm{\mathcal{V}}_{\mathrm{pot}}(\Omega)]^d$ gives, for $\overline{\boldsymbol{\eta}}\in [\bm{\mathcal{V}}_{\mathrm{pot}}(\Omega)]^d$,
\[
{\overline{\boldsymbol{\eta}}}={\overline{\boldsymbol{\eta}}}_{\perp}+{\overline{\boldsymbol{\eta}}}_{V},
    \qquad {\overline{\boldsymbol{\eta}}}_{\perp}\in[\bm{\mathcal{V}}_{\mathrm{pot}}]^d_{\perp\mathbf{V}}(\Omega),
    \quad {\overline{\boldsymbol{\eta}}}_{V}\in\overline{\nabla_\omega\mathbf{V}(\Omega)}^{\,[\mathbf{L}^2(\Omega)]^d}.
\]
By ~\eqref{eq:gradient-image-V} and ~\eqref{vspace} one has $\overline{\mathsf{C}}_1^{1/2}{\overline{\boldsymbol{\eta}}}=\overline{\mathsf{C}}_1^{1/2}{\overline{\boldsymbol{\eta}}}_{\perp}$. 

By~\eqref{eq:weylorthW}, $\overline{\mathsf C}_1^{1/2}{\overline{\boldsymbol\eta}}$ lies in $\mathbf W^\perp$. For every ${\overline{\boldsymbol\eta}}\in[\bm{\mathcal V}_{\mathrm{pot}}]^d_{\perp\mathbf V}(\Omega)$ the Pythagorean identity gives
\begin{equation}\label{eq:pythagoras}
 \mathbb E\!\left[\left|\overline{\mathsf C}_1^{1/2}
    ({\overline{\boldsymbol\eta}}+\xi)\right|^2\right]
 =
 \mathbb E\!\left[\left|P_{\mathbf W}(\overline{\mathsf C}_1^{1/2}\xi)\right|^2\right]
 +
 \mathbb E\!\left[\left|P_{\mathbf W^\perp}(\overline{\mathsf C}_1^{1/2}\xi)
    +\overline{\mathsf C}_1^{1/2}{\overline{\boldsymbol\eta}}\right|^2\right].
\end{equation}
The decomposition above shows that restricting ${\overline{\boldsymbol\eta}}$ to $[\bm{\mathcal V}_{\mathrm{pot}}]^d_{\perp\mathbf V}(\Omega)$ leaves its image under $\overline{\mathsf C}_1^{1/2}$ unchanged. These images are dense in $\mathbf W^\perp$ by~\eqref{eq:weylorthW}, so the infimum of the second term in the RHS is zero. Taking the infimum in~\eqref{eq:pythagoras} and using~\eqref{hom} proves~\eqref{eq:Chom_energy1}.
\end{proof}

\begin{proposition}\label{prop:Chomposdef}
	The tensor $\mathsf{C}^{\mathrm{hom}}$ is positive definite on symmetric matrices, namely, there exists $c > 0$, depending only on the ellipticity constant $\alpha$ in~\eqref{ellipticity_inclusion} and the uniform geometric constants in Proposition~\ref{extensionoperator}, such that
	\begin{equation}\label{eq:Chom_posdef}
		\mathsf{C}^{\mathrm{hom}}\xi:\xi \geq c\,|\xi|^2 \qquad \forall\;\xi \in \mathbb{R}^{d \times d},\;\; \xi_{\alpha\beta} = \xi_{\beta\alpha}.
	\end{equation}
\end{proposition}

\begin{proof}
Write $\overline\chi_1=\mathds1_{\mathcal O^c}$ and
fix the element $\omega=\omega_0$ from
Remark~\ref{rem:omega0convention}.
Fix $\xi=\xi^\top$ and first take
$\overline{\boldsymbol\eta}
 =\nabla_\omega\overline{\boldsymbol\phi}$
with $\overline{\boldsymbol\phi}\in\mathcal D_\infty^d$.
Consequently, the averages and quadratic expressions
used below are covered by~\eqref{eq:birkhofffamily}.
On the unit cube $Q$, set
\[
    \boldsymbol{u}_\varepsilon(x)=\xi x+\varepsilon{\overline{\boldsymbol{\phi}}}(T_{x/\varepsilon}\omega),
    \qquad e(\boldsymbol{u}_\varepsilon)=\xi+\operatorname{sym}{\overline{\boldsymbol{\eta}}}(T_{x/\varepsilon}\omega).
\]
On each inclusion whose rescaled collar is compactly contained in $Q$, apply the rescaled extension operator of Proposition~\ref{extensionoperator} to $\boldsymbol{u}_\varepsilon$. Denote by $\widehat{\boldsymbol{u}}_\varepsilon$ the resulting extension and set $\widehat{\boldsymbol{u}}_\varepsilon=\boldsymbol{u}_\varepsilon$ elsewhere. Clearly $\widehat{\boldsymbol{u}}_\varepsilon-\boldsymbol{u}_\varepsilon\in\mathbf{H}^1_0(Q)$, and the scale-invariant estimate~\eqref{extensionbound3} yields
\begin{equation}\label{eq:Chom_extension_bound}
    \int_Q|e(\widehat{\boldsymbol{u}}_\varepsilon)|^2
    \leq C_{\mathrm{ext}}\int_Q{\overline{\chi}_1}(T_{x/\varepsilon}\omega)|e(\boldsymbol{u}_\varepsilon)|^2+O(\varepsilon).
\end{equation}
Indeed, inclusions close to the boundary lie in a boundary strip of width $O(\varepsilon)$, whose contribution is $O(\varepsilon)$ because ${\overline{\boldsymbol{\eta}}}$ is bounded.

Since $\widehat{\boldsymbol u}_\varepsilon=\boldsymbol u_\varepsilon$ on a strip of width $\epsilon$ along the boundary, the divergence theorem gives
$\int_Q e(\widehat{\boldsymbol u}_\varepsilon-\boldsymbol u_\varepsilon)\,dx=0$. Since $\overline{\boldsymbol\eta}
 =\nabla_\omega\overline{\boldsymbol\phi}$, stochastic integration by parts gives $\mathbb{E}[{\overline{\boldsymbol{\eta}}}]=0$. By ergodicity,
\[
    \int_Q e(\widehat{\boldsymbol{u}}_\varepsilon)
    =\int_Q e(\boldsymbol{u}_\varepsilon)\longrightarrow\xi
\]
as $\epsilon\to 0$. Jensen's inequality and~\eqref{eq:Chom_extension_bound} give
\begin{equation}\label{eq:Chom_strain_coercivity}
    |\xi|^2\leq C_{\mathrm{ext}}\,\mathbb{E}\!\left[{\overline{\chi}_1}|\xi+\operatorname{sym}{\overline{\boldsymbol{\eta}}}|^2\right].
\end{equation}
 By the density of the functions of the form $\nabla_\omega{\overline{\boldsymbol{\phi}}}$,  ${\overline{\boldsymbol{\phi}}}\in{\mathbf C^\infty(\Omega)}$, in   $[\bm{\mathcal{V}}_{\mathrm{pot}}(\Omega)]^d$ \eqref{eq:Chom_strain_coercivity} holds for every potential field $\overline{\boldsymbol{\eta}}$. Finally, formulae~\eqref{C0_vanishing} and~\eqref{ellipticity_inclusion} imply
\[
    \mathsf{C}^{\mathrm{hom}}\xi:\xi
\geq\alpha\inf_{{\overline{\boldsymbol{\eta}}}\in[\bm{\mathcal{V}}_{\mathrm{pot}}]^d_{\perp\mathbf{V}}(\Omega)}
\mathbb{E}\!\left[{\overline{\chi}_1}|\xi+\operatorname{sym}{\overline{\boldsymbol{\eta}}}|^2\right]
    \geq\frac{\alpha}{C_{\mathrm{ext}}}|\xi|^2. \qedhere
\]
\end{proof}

% !TEX root = main.tex

% ------------------------------------------------------------------
\section{Verification of the growth condition on the Ehrling constants}\label{sec:appG}
% ------------------------------------------------------------------

In this appendix, we give sufficient conditions for the validity of Assumption~\ref{ass:H}, the quantitative input to the Hausdorff convergence of the spectrum. We prove the stronger bound
\[
  \sup_{\omega\in\Omega,\,k\in\mathbb N}C^k_\eta(\omega)<\infty
  \qquad(\eta>0),
\]
which immediately implies \(\varepsilon\max_{k\in K^\varepsilon_\omega}C^k_\eta(\omega)\to0\), in two different regimes.  The first result covers general inclusion-wise constant degeneracy kernels belonging to finitely many congruence orbits with uniformly controlled transformations, on uniformly star-shaped inclusions.  The second result provides sharper arguments for the case of trivial, full, deviatoric, and laminar kernels featuring in the examples.

\subsection{General kernels on uniformly star-shaped inclusions}\label{subsec:appG-star}

\begin{assumption}[Data and assumptions of the present appendix]\label{ass:appG- }
\begin{enumerate}[label=\textup{(\Roman*)}]
  \item\label{hypG:incl} For \(\omega\in\Omega\) and \(k\in\mathbb N\), the inclusion \(\omega^k\subset\mathbb R^d\) is open, bounded, connected and Lipschitz, with \(\operatorname{diam}\omega^k\leq\tfrac12\).

  \item\label{hypG:charts} There are finitely many bounded Lipschitz domains \(\mathcal P_j\), \(j=1,\dots,N\), an exponent \(\alpha_0\in(0,1]\), and constants \(c,C',M>0\), such that every inclusion admits an index \(j(k)\) and a map \(\varphi^k\in C^{1,\alpha_0}(\overline{\mathcal P_{j(k)}};\mathbb R^d)\) whose restriction is a diffeomorphism from \(\mathcal P_{j(k)}\) onto \(\omega^k\), satisfying
  \begin{equation}\label{eq:assum2-recall}
    \begin{gathered}
      c|x-y|\leq|\varphi^k(x)-\varphi^k(y)|\leq C'|x-y|
      \qquad\bigl(x,y\in\overline{\mathcal P_{j(k)}}\bigr),\\
      [D\varphi^k]_{C^{0,\alpha_0}(\overline{\mathcal P_{j(k)}})}\leq M .
    \end{gathered}
  \end{equation}

  \item\label{hypG:tensors} On each \(\omega^k\), the tensors \(\mathsf C_0\) and \(\mathsf C_1\) are non-negative, and the degeneracy kernel of \(\mathsf C_1\) is constant.
  \begin{equation}\label{eq:constant-kernel}
    \ker\mathsf C_1(y,\omega)=\mathcal K^k(\omega)\subseteq\mathrm{Sym}_d
    \qquad\text{for a.e. }y\in\omega^k.
  \end{equation}
  Moreover, the tensor $\mathsf C_0+\mathsf C_1$ has a  modulus of continuity $\varpi$:
  \begin{equation}\label{eq:common-modulus}
    |(\mathsf C_0+\mathsf C_1)(y,\omega)-(\mathsf C_0+\mathsf C_1)(y',\omega)|
    \leq\varpi(|y-y'|),
  \end{equation}
  where \(\varpi(0^+)=0\) and \(\varpi\) is independent of \((\omega,k)\). 

  \item\label{hypG:orbits} There are finitely many reference tensors \(\mathsf C_1^{(1)},\dots,\mathsf C_1^{(L)}\) and a constant \(M_B>0\) such that, for every \((\omega,k)\), there are \(\ell\in\{1,\dots,L\}\) and \(B^k(\omega)\in GL(d)\) satisfying
  \[
    \mathcal K^k(\omega)
    =B^k(\omega)(\ker\mathsf C_1^{(\ell)})B^k(\omega)^\top,
    \qquad
    \|B^k(\omega)\|+\|(B^k(\omega))^{-1}\|\leq M_B.
  \]
\end{enumerate}
\end{assumption}

\begin{remark}\label{rem:2prime-implies-2}
Hypothesis~\ref{hypG:charts} is used only in this appendix. The finite Lipschitz reference family, the two-sided bounds and the common modulus of continuity of $D\varphi^k$ up to the reference boundaries in~\eqref{eq:assum2-recall} give a common boundary-chart radius and Lipschitz constant for the inclusions. Locally, the maps are uniformly small $C^1$ perturbations of their invertible linearisations, so the reference boundary mappings have uniformly controlled images. Together with the separation and diameter bounds in Assumption~\ref{assumption1}, this gives the collar construction~\eqref{collar} and Remark~\ref{rem:assumption2delivers}.
\end{remark}

\begin{remark}[Compactness and the finite-orbit hypothesis]\label{rem:2prime-sharp}
The H\"older bound in~\eqref{eq:assum2-recall} is used only to make \(\{D\varphi^k\}\) precompact in \(C^0\) on each closed reference domain; any common modulus of continuity for these differentials suffices.  Hypothesis~\ref{hypG:orbits}, in turn, permits the differential constraints to be aligned by coupled linear changes of coordinates and displacement fields before passing to the limit.  The uniform bounds on the matrices and their inverses preserve the chart bounds and uniform star-shapedness.  Convergence of the finite-dimensional kernels alone does not imply convergence of the associated spaces \(\{u:e(u)\in\mathcal K\}\).
\end{remark}

We shall use the following standard compactness consequence of the Arzel\`a--Ascoli theorem.

\begin{proposition}[Compactness of uniformly controlled mappings]\label{prop:AA-diffeomorphisms}
Let \(\mathcal P\) be bounded and Lipschitz and let \(\varphi_n\in C^{1,\alpha_0}(\overline{\mathcal P};\mathbb R^d)\) be diffeomorphisms onto their images satisfying
\[
  \|\varphi_n\|_{C^{1,\alpha_0}(\overline{\mathcal P})}\leq\widetilde C,
  \qquad
  c|x-y|\leq|\varphi_n(x)-\varphi_n(y)|\leq C'|x-y|
\]
with constants independent of \(n\).
Then, along a subsequence, there exists a bi-Lipschitz \(\varphi_\infty\in C^1(\overline{\mathcal P};\mathbb R^d)\), with the same two-sided constants, such that
\begin{equation}\label{eq:phi-uniform-limits}
  \varphi_n\to\varphi_\infty,\qquad
  D\varphi_n\to D\varphi_\infty,\qquad
  (D\varphi_n)^{-1}\to(D\varphi_\infty)^{-1},\qquad
  \det D\varphi_n\to\det D\varphi_\infty
\end{equation}
uniformly on \(\overline{\mathcal P}\).
\end{proposition}

\begin{proof}
Apply Arzel\`a--Ascoli \cite[Theorem~4.25]{Brezis} to \(\{\varphi_n\}\) and \(\{D\varphi_n\}\).  Integrating \(D\varphi_n\) along segments in interior balls identifies the uniform differential limit as \(D\varphi_\infty\). The two-sided Lipschitz inequalities pass to the limit and imply that every singular value of \(D\varphi_\infty\) lies in \([c,C']\). The last two convergences follow from the continuity of matrix inversion and of the determinant on matrices whose least singular value is bounded below by \(c\).
\end{proof}

\begin{definition}[Constrained spaces with a prescribed kernel]
\label{def:kernel-constrained-spaces}
Let $O\subset\mathbb R^d$ be a bounded open set and let
$\mathcal K\subseteq\mathrm{Sym}_d$ be a linear subspace. Define
\begin{equation}\label{eq:V-kernel}
  \mathbf V(O,\mathcal K)\coloneqq
  \{\boldsymbol u\in\mathbf H^1_0(O):
    e_x(\boldsymbol u)\in\mathcal K
    \ \text{a.e. on }O\},
\end{equation}
where $e_x(\boldsymbol u)=\operatorname{sym}\nabla_x\boldsymbol u$.
We equip this space with the inherited $\mathbf H^1(O)$ norm.
For a fixed element $\omega$, if
$\ker\mathsf C_1(\cdot,\omega)=\mathcal K$ a.e. on $O$, then
\[
  \mathbf V(O,\mathcal K)=\mathbf V(O),
\]
where $\mathbf V(O)$ is the space of
Definition~\ref{def:constrained-spaces}.
\end{definition}

The next proposition approximates constrained fields on the limit domain by constrained fields on the varying domains.

\begin{proposition}[Constraint-preserving recovery]\label{prop:strong-recovery}
Let \(\mathcal P_\star\) be bounded and Lipschitz, let \(\mathcal K_\star\subseteq\mathrm{Sym}_d\) be a linear subspace, and let \(\chi_n,\chi_\infty\in C^1(\overline{\mathcal P_\star};\mathbb R^d)\) be bi-Lipschitz on \(\overline{\mathcal P_\star}\), with common constants, such that
\[
  \chi_n\longrightarrow\chi_\infty
  \qquad\text{in }C^1(\overline{\mathcal P_\star};\mathbb R^d).
\]
Put \(\mathcal Q_n=\chi_n(\mathcal P_\star)\) and \(\mathcal Q_\infty=\chi_\infty(\mathcal P_\star)\).  Suppose \(\mathcal Q_n\) is star-shaped with respect to \(B(z_n,\rho_\star)\), where \(\rho_\star>0\) is independent of \(n\) and \(z_n\to z_\infty\).  Then, for every
$
  u\in\mathbf V(\mathcal Q_\infty,\mathcal K_\star),
$
with the notation~\eqref{eq:V-kernel}, there are \(u_n\in\mathbf V(\mathcal Q_n,\mathcal K_\star)\) such that
\begin{equation}\label{eq:appG-recovery}
  u_n\circ\chi_n\longrightarrow u\circ\chi_\infty
  \qquad\text{strongly in }\mathbf H^1_0(\mathcal P_\star).
\end{equation}
\end{proposition}

\begin{proof}
Uniform convergence of the charts gives Hausdorff convergence of
\(\overline{\mathcal Q_n}\) and \(\partial\mathcal Q_n\) to their
limiting counterparts. To verify the eventual inclusion of a compact set
\(K\Subset\mathcal Q_\infty\), put
\(\delta=\operatorname{dist}(K,\partial\mathcal Q_\infty)>0\).
The points
\(x_n=\chi_n(\chi_\infty^{-1}(x))\in\mathcal Q_n\)
converge to \(x\) uniformly for \(x\in K\). Boundary convergence
therefore gives
\[
  |x_n-x|<\delta/2
  <\operatorname{dist}(x_n,\partial\mathcal Q_n)
\]
for all sufficiently large \(n\), proving \(K\subset\mathcal Q_n\).

Next, fix \(x\in\overline{\mathcal Q_\infty}\), choose
\(x_n\in\mathcal Q_n\) with \(x_n\to x\), and let \(0<\lambda<1\).
Star-shapedness with respect to \(B(z_n,\rho_\star)\) gives
\[
  B\bigl(\lambda x_n+(1-\lambda)z_n,\,
         (1-\lambda)\rho_\star\bigr)\subset\mathcal Q_n.
\]
Every point of the limiting open ball belongs to these balls for all
large \(n\), so that ball is contained in
\(\overline{\mathcal Q_\infty}\). Since \(\mathcal Q_\infty\) is
Lipschitz, it equals the interior of its closure; hence the limiting
ball lies in \(\mathcal Q_\infty\). After translating \(z_\infty\)
to the origin, we obtain
\[
  \lambda\overline{\mathcal Q_\infty}
  +B(0,(1-\lambda)\rho_\star)
  \subset\mathcal Q_\infty
  \qquad(0<\lambda<1).
\]

Extend \(u\) by zero to \(\mathbb R^d\), dilate by \(u_\lambda(x)=u(x/\lambda)\), and mollify at a scale smaller than the displayed interior margin.  Zero extension in \(H^1_0\), dilation and mollification have their standard Sobolev properties \cite[Proposition~9.18\textup{(i)$\Rightarrow$(iii)}, Remark~20, Lemma~9.1 and Theorem~4.22]{Brezis}; dilation is continuous in \(H^1(\mathbb R^d)\) by approximation with smooth compactly supported functions; because \(\mathcal K_\star\) is a linear subspace, each operation preserves the condition \(e(u)\in\mathcal K_\star\).  Thus there exist \(u^{(m)}\in\mathbf C^\infty_c(\mathcal Q_\infty)\cap\mathbf V(\mathcal Q_\infty,\mathcal K_\star)\) with \(u^{(m)}\to u\) in \(\mathbf H^1\).  For fixed \(m\), the compact support of \(u^{(m)}\) is contained in every sufficiently large \(\mathcal Q_n\), so the same field belongs to \(\mathbf V(\mathcal Q_n,\mathcal K_\star)\); the \(C^1(\overline{\mathcal P_\star};\mathbb R^d)\) convergence of the charts and the chain rule give \(u^{(m)}\circ\chi_n\to u^{(m)}\circ\chi_\infty\) in \(\mathbf H^1_0(\mathcal P_\star)\).  A diagonal choice in \((m,n)\) proves~\eqref{eq:appG-recovery}.
\end{proof}

For an inclusion $\omega^k$, let $\mathbf V(\omega^k)$ be as in Definition~\ref{def:constrained-spaces} and write
\[
  \|v\|_{\mathsf C_0+\mathsf C_1,\omega^k}^2
  :=\int_{\omega^k}(\mathsf C_0+\mathsf C_1)e(v):e(v)\,.
\]
Let us consider the orthogonal complement with respect to this energy inner product.

\begin{lemma}[Uniform Ehrling-type inequality on \(\mathbf V^\perp\)]\label{lem:ehrling-Vperp}
Suppose Assumption~\ref{ass:appG- } holds and every \(\omega^k\) is star-shaped with respect to a ball of radius \(\rho_\star>0\), uniformly in \((\omega,k)\).  Then, for every \(\eta>0\) there exists \(C_\eta\) independent of \((\omega,k)\) such that
\begin{equation}\label{eq:ehrling-Vperp}
  \|w\|_{\mathbf L^2(\omega^k)}
  \leq \eta\|w\|_{\mathsf C_0+\mathsf C_1,\omega^k}
  +C_\eta\|\Pi_{(\mathcal K^k(\omega))^\perp}e(w)\|_{[\mathbf L^2(\omega^k)]^d}
\end{equation}
for every \(w\in\mathbf V(\omega^k)^{\perp_{(\mathsf C_0+\mathsf C_1)}}\).
\end{lemma}

\begin{proof}
Suppose the assertion fails for some \(\eta_0>0\).  After normalisation, there are inclusions \(O_n=\omega_n^{k_n}\) and fields \(w_n\in\mathbf V(O_n)^\perp\) such that
\begin{equation}\label{eq:appG-contradiction-data}
  \|w_n\|_{\mathbf L^2(O_n)}=1,\qquad
  \|w_n\|_{\mathsf C_0+\mathsf C_1,O_n}\leq\eta_0^{-1},\qquad
  \|\Pi_{\mathcal K_n^\perp}e(w_n)\|_{[\mathbf L^2(O_n)]^d}\to0,
\end{equation}
where \(\mathcal K_n=\mathcal K^{k_n}(\omega_n)\).

\emph{Compactness on a reference domain.}
By the finiteness in hypotheses~\ref{hypG:charts} and~\ref{hypG:orbits}, after taking a subsequence we may use one reference domain \(\mathcal P_\star\), one reference kernel \(\mathcal K_\star\), mappings \(\varphi_n:\mathcal P_\star\to O_n\), and matrices \(B_n\to B_\infty\in GL(d)\) such that \(\mathcal K_n=B_n\mathcal K_\star B_n^\top\) and \(\|B_n\|+\|B_n^{-1}\|\leq M_B\).
Fix \(x_\star\in\mathcal P_\star\). Translate each \(O_n\), together with its fields and coefficients, by \(-\varphi_n(x_\star)\), retaining the same notation. This translation preserves the inequality, the constraint, and energy orthogonality. The recentred mappings satisfy \(\varphi_n(x_\star)=0\) and
\[
  \|\varphi_n\|_{L^\infty(\mathcal P_\star)}\leq C'\operatorname{diam}\mathcal P_\star,
  \qquad
  \|D\varphi_n\|_{L^\infty(\mathcal P_\star)}\leq\sqrt d\,C'.
\]
Together with~\eqref{eq:assum2-recall}, these estimates ensure uniformly bounded \(C^{1,\alpha_0}\)-norms. Proposition~\ref{prop:AA-diffeomorphisms} gives the convergence \(\varphi_n\to\varphi_\infty\) in \(C^1(\overline{\mathcal P_\star};\mathbb R^d)\), together with the uniform convergence of
\[
  A_n=(D\varphi_n)^{-1},\qquad J_n=|\det D\varphi_n|.
\]
The pulled-back tensors \(T_n=(\mathsf C_0+\mathsf C_1)(\varphi_n(\cdot),\omega_n)\) are uniformly bounded and equicontinuous by~\eqref{eq:common-modulus}; hence, again by Arzel\`a--Ascoli, \(T_n\to T_\infty\) uniformly.  The limit remains uniformly elliptic.  Since the congruence maps converge to an invertible limit, the projectors \(\Pi_n=\Pi_{\mathcal K_n^\perp}\) converge in norm to \(\Pi_\infty=\Pi_{(B_\infty\mathcal K_\star B_\infty^\top)^\perp}\).

Set \(\check w_n=w_n\circ\varphi_n\).  The bi-Lipschitz change of variables, the energy bound in~\eqref{eq:appG-contradiction-data}, and Korn's inequality give us a uniform \(\mathbf H^1_0(\mathcal P_\star)\)-bound.  Therefore
\begin{equation}\label{eq:appG-field-limit}
  \check w_n\rightharpoonup\check w\ \text{in }\mathbf H^1_0(\mathcal P_\star),
  \qquad
  \check w_n\to\check w\ \text{in }\mathbf L^2(\mathcal P_\star),
\end{equation}
and the change of variables yields \(\int_{\mathcal P_\star}|\check w_n|^2J_n\,\mathrm{d}y=1\).
The uniform upper bound on \(J_n\) gives a positive lower bound for \(\|\check w_n\|_{\mathbf L^2(\mathcal P_\star)}\). Strong \(L^2\) convergence then implies \(\check w\neq0\).

\emph{The limiting constraint.}
The Sobolev chain rule under a bi-Lipschitz map gives
\[
  e(w_n)\circ\varphi_n=(\nabla\check w_n A_n)^{\mathrm{sym}}.
\]
Thus the last convergence in~\eqref{eq:appG-contradiction-data}, together with the uniform convergence of \(A_n\) and \(\Pi_n\), yields
\begin{equation}\label{eq:limit-C1-vanishes}
  \Pi_\infty(\nabla\check w A_\infty)^{\mathrm{sym}}=0.
\end{equation}

\emph{Recovery and passage to the limit in the orthogonality relation.}
Put \(\chi_n=B_n^\top\varphi_n\) and \(\mathcal Q_n=\chi_n(\mathcal P_\star)=B_n^\top O_n\).  Then \(\chi_n\to\chi_\infty\) in \(C^1(\overline{\mathcal P_\star};\mathbb R^d)\).  If \(O_n\) is star-shaped with respect to \(B(z_n,\rho_\star)\), then \(\mathcal Q_n\) is star-shaped with respect to \(B(B_n^\top z_n,\rho_\star/M_B)\).  The transformed star-centres admit a convergent subsequence because the mappings are uniformly bounded.  For \(z=B_n^\top x\) and \(v(x)=B_nu(B_n^\top x)\), the chain rule gives
\[
  e_x(v)(x)=B_n e_z(u)(B_n^\top x)B_n^\top.
\]
Thus the pull-back of \(\mathbf V(O_n,\mathcal K_n)\) is
\begin{equation}\label{eq:kerL-identification}
  \bigl\{B_n(u\circ\chi_n):u\in\mathbf V(\mathcal Q_n,\mathcal K_\star)\bigr\}.
\end{equation}
Equation~\eqref{eq:limit-C1-vanishes} provides the corresponding representation \(\check w=B_\infty(u\circ\chi_\infty)\) for some \(u\in\mathbf V(\mathcal Q_\infty,\mathcal K_\star)\).  Proposition~\ref{prop:strong-recovery} supplies \(u_n\in\mathbf V(\mathcal Q_n,\mathcal K_\star)\) such that
\begin{equation}\label{eq:Vn-strong-convergence}
  \check v_n:=B_n(u_n\circ\chi_n)\longrightarrow\check w
  \qquad\text{strongly in }\mathbf H^1_0(\mathcal P_\star).
\end{equation}
Since \(\check v_n\) is the pull-back of a field in \(\mathbf V(O_n)\), the energy orthogonality of \(w_n\) gives
\[
  \int_{\mathcal P_\star}T_n(\nabla\check w_nA_n):(\nabla\check v_nA_n)J_n=0.
\]
Using~\eqref{eq:appG-field-limit}, the strong convergence~\eqref{eq:Vn-strong-convergence}, and the uniform convergence of all coefficients, we obtain
\[
  \int_{\mathcal P_\star}T_\infty(\nabla\check wA_\infty):(\nabla\check wA_\infty)J_\infty=0\,.
\]
Uniform ellipticity implies \((\nabla\check wA_\infty)^{\mathrm{sym}}=0\).  Pushing \(\check w\) forward by \(\varphi_\infty\), Korn's inequality on \(\mathbf H^1_0(\varphi_\infty(\mathcal P_\star))\) gives \(\check w=0\), contradicting the normalisation.  This proves~\eqref{eq:ehrling-Vperp} with a constant independent of \((\omega,k)\).
\end{proof}

\begin{corollary}\label{cor:H-star}
Under the hypotheses of Lemma~\ref{lem:ehrling-Vperp} we have
\[
  \sup_{\omega\in\Omega,\,k\in\mathbb N}C^k_\eta(\omega)<\infty
  \qquad(\eta>0),
\]
and Assumption~\ref{ass:H} holds.
\end{corollary}

\begin{proof}
Inequality~\eqref{eq:ehrling-Vperp} is precisely~\eqref{eq:ehrling-single} on \(O=\omega^k\), with a constant independent of \((\omega,k)\).  The conclusion follows from Definition~\ref{def:ehrling-constant} and \(\varepsilon C_\eta\to0\).
\end{proof}

\subsection{The degeneracy types of the examples}\label{subsec:appG-examples}

Throughout this subsection, the inclusions are bounded connected open sets of diameter at most \(\frac12\), with uniformly Lipschitz boundaries of common chart radius \(r_*\) and Lipschitz constant \(L_*\), as in Assumption~\ref{assumption1}\textup{(a)}.

For three of the kernels occurring in Section~\ref{examples}, the uniform estimate follows directly from standard inequalities and requires neither star-shapedness nor equicontinuity of the tensors.

\begin{proposition}[Direct bound for trivial, full and deviatoric kernels]\label{prop:ehrling-direct}
Let \(O\subset\mathbb R^d\) be an inclusion with the geometry specified above, and suppose the tensors satisfy the structural bounds~\eqref{simmetry}--\eqref{nonnegative} with constants \(\alpha,\beta\).  Assume \(\ker\mathsf C_1(y)=\mathcal K_\star\) a.e., where \(\mathcal K_\star\) is \(\{0\}\), \(\mathrm{Sym}_d\), or the deviatoric space
\(\mathcal K_{\mathrm{dev}}=\{\xi\in\mathrm{Sym}_d:\operatorname{tr}\xi=0\}\).  Then
\begin{equation}\label{eq:ehrling-direct}
  \|w\|_{\mathbf L^2(O)}
  \leq C_\star\|\Pi_{\mathcal K_\star^\perp}e(w)\|_{[\mathbf L^2(O)]^d}
  \qquad
 w\in\mathbf V(O)^{\perp_{(\mathsf C_0+\mathsf C_1)}},
\end{equation}
where \(C_\star\) depends only on \(d\) in the trivial case, is zero in the full case, and depends only on \(d,\beta/\alpha,r_*,L_*\) in the deviatoric case.
\end{proposition}

\begin{proof}
By Definition~\ref{def:constrained-spaces}, when \(\mathcal K_\star=\mathrm{Sym}_d\) one has \(\mathbf V(O)=\mathbf H^1_0(O)\), so its orthogonal complement is \(\{0\}\).  

When \(\mathcal K_\star=\{0\}\), Poincar\'e and Korn give \(\|w\|_{\mathbf L^2}\leq C(d)\|e(w)\|_{[\mathbf L^2]^d}\), which is precisely~\eqref{eq:ehrling-direct}.

When \(\mathcal K_\star=\mathcal K_{\mathrm{dev}}\), the constrained space is the divergence-free subspace and
\[
  \|\operatorname{div}w\|_{L^2(O)}
  =\sqrt d\,\|\Pi_{\mathcal K_{\mathrm{dev}}^\perp}e(w)\|_{[\mathbf L^2(O)]^d}.
\]
Since \(w\in\mathbf H^1_0(O)\), one has \(\int_O\operatorname{div}w=0\).  The Bogovski\u\i\ right inverse of the divergence on bounded Lipschitz domains \cite[Theorem~III.3.1]{Galdi} therefore gives \(\psi\in\mathbf H^1_0(O)\) such that
\[
  \operatorname{div}\psi=\operatorname{div}w,
  \qquad
  \|\nabla\psi\|_{[\mathbf L^2(O)]^d}\leq C_B\|\operatorname{div}w\|_{L^2(O)},
\]
with \(C_B\) depending only on \(d,L_*\) and \(\operatorname{diam}O/r_*\).  Indeed, the common boundary charts and the diameter bound give a uniformly bounded finite covering with controlled local geometry and connecting overlaps in the cited construction.  Thus \(C_B\) is uniform over the inclusions.  Since \(w-\psi\in\mathbf V(O)\), energy orthogonality gives \(\|w\|_{\mathsf C_0+\mathsf C_1,O}\leq\|\psi\|_{\mathsf C_0+\mathsf C_1,O}\).  Poincar\'e, Korn and the tensor bounds now imply
\[
  \|w\|_{\mathbf L^2(O)}
  \leq C(d)\sqrt{\beta/\alpha}\,C_B\sqrt d\,
  \|\Pi_{\mathcal K_{\mathrm{dev}}^\perp}e(w)\|_{[\mathbf L^2(O)]^d}. \qedhere
\]
\end{proof}

For laminar kernels, the explicit constrained spaces allow for a compactness argument to be carried out using the same uniform Lipschitz geometry and the common tensor modulus, without the reference mappings of hypothesis~\ref{hypG:charts}.

\begin{proposition}[Laminar kernels]\label{prop:ehrling-no-star}
Assume the inclusion geometry specified above, the structural bounds~\eqref{simmetry}--\eqref{nonnegative} and hypothesis~\ref{hypG:tensors}, and suppose every kernel is laminar, i.e.
\[
  \mathcal K^k(\omega)=\mathbb R^d\odot q^k(\omega)
  :=\{a\odot q^k(\omega):a\in\mathbb R^d\},
  \qquad |q^k(\omega)|=1.
\]
Then~\eqref{eq:ehrling-Vperp} holds with \(C_\eta\) independent of \((\omega,k)\).
\end{proposition}

\begin{proof}
For every bounded open \(O\) and every unit vector \(q\), the space in~\eqref{eq:V-kernel} satisfies
\begin{equation}\label{constrainedspaceanisotropic_general}
  \mathbf V(O,\mathbb R^d\odot q)
  =\{a q:a\in H^1_0(O)\}.
\end{equation}
Indeed, the reverse inclusion is immediate.  For the forward one, decompose \(v=v_\perp+(v\cdot q)q\).  The constraint gives zero symmetric gradient of \(v_\perp\) in the hyperplanes orthogonal to \(q\).  After extending by zero, Fubini's theorem and the infinitesimal rigid-displacement lemma on \(\mathbb R^{d-1}\) show that almost every transverse slice is an \(L^2\) rigid motion and hence vanishes.  Thus \(v_\perp=0\), proving~\eqref{constrainedspaceanisotropic_general}.

Suppose~\eqref{eq:ehrling-Vperp} fails for some \(\eta_0>0\), and choose \(O_n,w_n\) satisfying~\eqref{eq:appG-contradiction-data}, with \(\mathcal K_n=\mathbb R^d\odot q_n\).  Translate the domains, fields and coefficients into a fixed ball \(B\), and pass to a subsequence along which \(q_n\to q_\infty\).  Uniform Lipschitz compactness \cite[Remark~2.4.8 and Theorem~2.4.10]{henrot2018shape} gives a bounded Lipschitz limit \(O_\infty\), convergence of the characteristic functions, and eventual inclusion in \(O_n\) of every compact subset of \(O_\infty\).

Extend \(w_n\) by zero to \(B\).  The energy bound, ellipticity and Korn's inequality give, along a subsequence,
\[
  w_n\rightharpoonup w\ \text{in }\mathbf H^1_0(B),
  \qquad
  w_n\to w\ \text{in }\mathbf L^2(B),
  \qquad \|w\|_{\mathbf L^2(B)}=1.
\]
The convergence of the characteristic functions implies that \(w=0\) a.e.~outside \(O_\infty\), so \(w\in\mathbf H^1_0(O_\infty)\) by the zero-extension characterisation for Lipschitz sets \cite[Proposition~3.2.16]{henrot2018shape}.  The projectors \(\Pi_{\mathcal K_n^\perp}\) converge in norm, and the vanishing constraint in~\eqref{eq:appG-contradiction-data} therefore gives \(e(w)\in\mathbb R^d\odot q_\infty\).  By~\eqref{constrainedspaceanisotropic_general},
\[
  w=a q_\infty,\qquad a\in H^1_0(O_\infty).
\]

Write \(T_n=(\mathsf C_0+\mathsf C_1)(\cdot,\omega_n)\) for the translated tensors.  Their common modulus and uniform bounds give, by Arzel\`a--Ascoli and a diagonal extraction, \(T_n\to T_\infty\) uniformly on compact subsets of \(O_\infty\), with the same ellipticity bounds.  For every \(\phi\in C_c^\infty(O_\infty)\), the field \(\phi q_n\) belongs to \(\mathbf V(O_n)\) for all sufficiently large \(n\).  Using energy orthogonality and passing to the limit we obtain
\[
  0=\int_{O_n}T_n e(w_n):e(\phi q_n)
  \longrightarrow
  \int_{O_\infty}T_\infty e(w):e(\phi q_\infty).
\]
By density of \(C_c^\infty(O_\infty)\) in \(H^1_0(O_\infty)\), take \(\phi\to a\).  Then \(\int_{O_\infty}T_\infty e(w):e(w)=0\), and ellipticity and Korn's inequality imply \(w=0\), contradicting the normalisation condition above.  This concludes the proof of the uniform estimate.
\end{proof}

\begin{corollary}[Assumption~\ref{ass:H} in the examples]\label{cor:H-examples}
Assume the inclusion geometry specified above and the structural bounds~\eqref{simmetry}--\eqref{nonnegative}.  Suppose every inclusion has a constant kernel of trivial, full, deviatoric or laminar type, with mixtures allowed, and assume the common modulus~\eqref{eq:common-modulus} on the laminar inclusions.  Then
\[
  \sup_{\omega\in\Omega,\,k\in\mathbb N}C^k_\eta(\omega)<\infty
  \qquad(\eta>0),
\]
and Assumption~\ref{ass:H} holds.  No tensor equicontinuity is required on inclusions of trivial, full or deviatoric type.
\end{corollary}

\begin{proof}
Apply Proposition~\ref{prop:ehrling-direct} on inclusions of trivial, full or deviatoric type and Proposition~\ref{prop:ehrling-no-star} on those of laminar type.  Both estimates are uniform under the common Lipschitz geometry.  Taking the maximum over the four types gives the claimed bound, which implies Assumption~\ref{ass:H} as in Corollary~\ref{cor:H-star}.
\end{proof}

% !TEX root = main.tex

\section{Proof of Theorem~\ref{theorem4.7}}
\label{AppendixF}

We represent the operator $\mathcal{A}_0$ as a direct integral of the
inclusion operators $\mathcal{A}_0^{\omega^k}$. Throughout, we use the
geometric and tensor assumptions of Theorem~\ref{theorem4.7}.
The measurable constructions require Lipschitz inclusions, but not the
uniformity of their Lipschitz constants.

\subsection{Measurable inclusions and disintegration}

Fix an enumeration $\mathbb Q^d=\{q_1,q_2,\ldots\}$ with $q_1=0$.
By \cite[Lemma~5.1]{Cherdantsev25012019}, applied after translation,
the event that two rational points belong to the same inclusion
is measurable. Ordering the inclusions by their first rational
point therefore gives a measurable enumeration
$\{\omega^k(\omega)\}_{k\ge1}$. On
$\mathcal O=\{\omega:0\in\widetilde\omega\}$, the inclusion
containing the origin is $\omega^1(\omega)$.

Following the translation used in
\cite[Section~5, (33)]{Cherdantsev25012019}, define
\begin{equation}\label{infomega}
 x_0^k(\omega)_j:=\inf\{x_j:x\in\omega^k(\omega)\},
 \qquad
 \widehat\omega^k(\omega):=\omega^k(\omega)-x_0^k(\omega)
 \subset[0,\tfrac12]^d.
\end{equation}
The coordinate shifts are measurable. Moreover, for each $k$, the maps
\[
 (z,\omega)\mapsto\mathds{1}_{\widehat\omega^k(\omega)}(z),
 \qquad
 (z,\omega)\mapsto
 \operatorname{dist}\!\left(z,\mathbb R^d\setminus
 \widehat\omega^k(\omega)\right)
\]
are $\mathcal B(\mathbb R^d)\otimes\mathcal F$-measurable; cf.\
\cite[Appendix~B, Lemmas~B.1--B.3]{cherdantsev2024}. For $\omega\in\mathcal O$, denote $a(\omega):=x_0^1(\omega)$ and define
\[
 \pi(\omega)
 :=
 \bigl(T_{a(\omega)}\omega,\widehat\omega^1(\omega)\bigr),
 \qquad
 \mathfrak X:=\pi(\mathcal O).
\]
Equip $\mathfrak X=\pi(\mathcal O)$ with the quotient
$\sigma$-algebra
\[
 \mathcal F_{\mathfrak X}
 :=
 \{A\subseteq\mathfrak X:
   \pi^{-1}(A)\in\mathcal F|_{\mathcal O}\}.
\]
For $\xi=(\eta,\widehat\omega)\in \mathfrak X$, set
$n(\xi):=\min\{j:q_j\in\widehat\omega\}$ and
$s(\xi):=T_{q_{n(\xi)}}\eta$.
The minimum exists because $\widehat\omega$ is nonempty and open.
This translation places the origin inside the inclusion, so
$s(\xi)\in\mathcal O$, and
\eqref{eq:AppF_translation_coordinates} gives $\pi(s(\xi))=\xi$. The shift $a(\omega)$ is
measurable, so joint measurability of the action gives measurability of
$s(\pi(\omega))=T_{a(\omega)+q_{n(\pi(\omega))}}\omega$.
By the definition of the quotient $\sigma$-algebra, $s$ is therefore
a measurable right inverse of $\pi$.
Since $\mathcal F|_{\mathcal O}$ is countably generated, so is
the quotient $\sigma$-algebra $\mathcal F_{\mathfrak X}$.

Set $\mu:=\pi_\#(P|_{\mathcal O})$, the push-forward measure relative to $\pi$. For $\xi=(\eta,\widehat\omega)\in\mathfrak X$,
\begin{equation}\label{eq:AppF_translation_coordinates}
 \pi(T_z\eta)=\xi,
 \qquad
 a(T_z\eta)=-z,
 \qquad z\in\widehat\omega.
\end{equation}
Thus the fibre $\pi^{-1}(\{\xi\})$ is parametrised bijectively by
$z\mapsto T_z\eta$, $z\in\widehat\omega$. Set
\begin{equation}\label{eq:AppF_nu}
 d\nu(\xi)
 :=
 \frac{d\mu(\xi)}{|\widehat\omega|},
 \qquad\text{equivalently}\qquad
 \nu
 =
 \pi_\#\!\left(
 \frac{1}{|\omega^1(\omega)|}\,P|_{\mathcal O}
 \right).
\end{equation}
The measure $\mu$ is finite and $\nu$ is $\sigma$-finite.

\begin{lemma}[Disintegration over the inclusions]
\label{lem:AppF_disintegration}
For every nonnegative measurable function $\overline h$ on $\Omega$,
\begin{equation}\label{eq:AppF_disintegration}
 \begin{split}
 \int_{\mathcal O}\overline h(\omega)\,dP(\omega)
 &=
 \int_{\mathfrak X}
 \frac{1}{|\widehat\omega|}
 \int_{\widehat\omega}\overline h(T_z\eta)\,dz\,d\mu(\xi)\\
 &=
 \int_{\mathfrak X}
 \int_{\widehat\omega}\overline h(T_z\eta)\,dz\,d\nu(\xi).
 \end{split}
\end{equation}
The same identity holds for integrable functions.
\end{lemma}

\begin{proof}
Let $\overline h\ge0$ be measurable. For $\omega\in\mathcal O$ and
$x\in\omega^1(\omega)$, we have
\[
 \omega^1(T_x\omega)=\omega^1(\omega)-x;
\]
in particular, $-x\in\omega^1(T_x\omega)$ and
$|\omega^1(T_x\omega)|=|\omega^1(\omega)|$.
Thus stationarity, applied for each fixed $x$, and Tonelli's theorem give
\begin{equation}\label{eq:AppF_scalar_average}
 \begin{aligned}
 &\mathbb E\!\left[
 \frac{\mathds1_{\mathcal O}}{|\omega^1(\omega)|}
 \int_{\omega^1(\omega)}\overline h(T_x\omega)\,dx
 \right]\\
 &\quad=
 \int_{\mathbb R^d}
 \mathbb E\!\left[
 \frac{\mathds1_{\mathcal O}\mathds1_{\omega^1(\omega)}(x)}
 {|\omega^1(\omega)|}\,\overline h(T_x\omega)
 \right]dx\\
 &\quad=
 \int_{\mathbb R^d}
 \mathbb E\!\left[
 \frac{\mathds1_{\mathcal O}\mathds1_{\omega^1(\omega)}(-x)}
 {|\omega^1(\omega)|}\,\overline h(\omega)
 \right]dx\\
 &\quad=\mathbb E[\mathds1_{\mathcal O}\overline h].
 \end{aligned}
\end{equation}

For $\pi(\omega)=(\eta,\widehat\omega)$, we have
\[
 \omega^1(\omega)=a(\omega)+\widehat\omega,
 \qquad
 \eta=T_{a(\omega)}\omega.
\]
Hence the substitution $z=x-a(\omega)$ yields
\[
 \frac1{|\omega^1(\omega)|}
 \int_{\omega^1(\omega)}\overline h(T_x\omega)\,dx
 =
 \frac1{|\widehat\omega|}
 \int_{\widehat\omega}\overline h(T_z\eta)\,dz.
\]
The right-hand side depends only on $\pi(\omega)$.
Using \eqref{eq:AppF_scalar_average}, we obtain
\[
\begin{aligned}
\int_{\mathcal O}\overline h(\omega)\,dP(\omega)
&=
\int_{\mathcal O}
\frac{1}{|\omega^1(\omega)|}
\int_{\omega^1(\omega)}\overline h(T_x\omega)\,dx\,dP(\omega)\\
&=
\int_{\mathfrak X}
\frac{1}{|\widehat\omega|}
\int_{\widehat\omega}\overline h(T_z\eta)\,dz\,d\mu(\xi)\\
&=
\int_{\mathfrak X}
\int_{\widehat\omega}\overline h(T_z\eta)\,dz\,d\nu(\xi).
\end{aligned}
\]
The second equality follows from the substitution above and the
integration formula for the pushforward measure
$\mu=\pi_\#(P|_{\mathcal O})$
\cite[Proposition~2.6.8]{Cohn}.
The last equality follows from \eqref{eq:AppF_nu}.
\end{proof}

The disintegration transfers the almost-sure tensor assumptions to
$\nu$-almost every $\xi$ and almost every $z\in\widehat\omega$.

\subsection{Measurable inclusion operators}

For $\xi=(\eta,\widehat\omega)$, use
$\mathbf V(\widehat\omega)$ and $\mathbf H(\widehat\omega)$ from
Definition~\ref{def:constrained-spaces} and~\eqref{eq:V-closure},
with tensors
$\mathsf C_i(z,\eta)=\overline{\mathsf C}_i(T_z\eta)$.
Write
\[
 \mathfrak a_\xi(u,v)
 :=
 \int_{\widehat\omega}\mathsf C_0(z,\eta)e(u):e(v)\,dz,
 \qquad u,v\in\mathbf V(\widehat\omega).
\]
Its associated operator is $\mathcal A_0^{\widehat\omega}$.
Coercivity and compactness follow from
Corollary~\ref{lem:uniformKornEllipticity}
and Theorem~\ref{thm:spectral}.

Let $\mathcal H:=\mathbf L^2([0,\tfrac12]^d)$, let $J_\xi$ denote
extension by zero from $\widehat\omega$, and let $P_\xi$ be the
orthogonal projection onto $J_\xi\mathbf H(\widehat\omega)$.
Set
\begin{equation}\label{eq:AppF_Kxi}
 K_\xi
 :=
 J_\xi(\mathcal A_0^{\widehat\omega}+1)^{-1}J_\xi^*P_\xi.
\end{equation}

\begin{lemma}[Measurable inclusion operators]
\label{lem:AppF_measurable_family}
As $\xi=(\eta,\widehat\omega)$ varies in $\mathfrak X$, the spaces
$\mathbf H(\widehat\omega)$, with the $\mathbf L^2(\widehat\omega)$
inner product, and $\mathbf V(\widehat\omega)$, with the form inner
product
\[
 (u,v)_{\mathfrak a_\xi,1}
 :=\mathfrak a_\xi(u,v)+(u,v)_{\mathbf L^2(\widehat\omega)},
\]
form measurable fields of Hilbert spaces in the sense of
\cite[Definition~2.3]{DelloSchiavo2023}. The inclusions
$\mathbf V(\widehat\omega)\hookrightarrow\mathbf H(\widehat\omega)$
preserve measurable sections. Hence the forms $\mathfrak a_\xi$
constitute a measurable field of closed forms in the sense of
\cite[Definition~2.11(a)--(c)]{DelloSchiavo2023}.

The operators $K_\xi$ are weakly measurable on $\mathcal H$.
Moreover, for every open interval $I\subset\mathbb R$, the set
\[
 E_I:=\{\xi\in\mathfrak X:
          \sigma(\mathcal A_0^{\widehat\omega})\cap I\ne\varnothing\}
\]
is measurable.
\end{lemma}

\begin{proof}
Both the space $\mathbf H(\widehat\omega)$ and the form domain
$\mathbf V(\widehat\omega)$ vary with the inclusion. To give meaning
to measurability in these spaces, we use a criterion of Dello Schiavo
\cite[Proposition~2.4 and Definition~2.11]{DelloSchiavo2023}.
Once we have a countable family with dense span and measurable
pairwise scalar products, we can test whether a choice of functions
$\xi\mapsto u_\xi$ is measurable by taking its scalar products with
the members of that family. We construct such a family by first
proving, through penalisation, see \eqref{eq:AppF_penalty_forms}, that the resolvent $K_\xi$ is measurable
on the fixed space $\mathcal H$. Applying $K_\xi$ to a fixed dense
sequence and restricting to $\widehat\omega$ then gives test functions
that work for both the $\mathbf L^2$ and the form inner products.
Finally, a continuous function of $K_\xi$ gives a measurable test
for whether the inclusion spectrum meets the interval $I$.

\smallskip
\noindent\emph{Measurability of $K_\xi$.}
For $t\geq 1$, define
\begin{equation}\label{eq:AppF_penalty_forms}
 \mathfrak a_{t,\xi}(u,v)
 :=
 \int_{\widehat\omega}
   (\mathsf C_0(z,\eta)+t\mathsf C_1(z,\eta))e_z(u):e_z(v)\,dz,
 \qquad u,v\in\mathbf H^1_0(\widehat\omega).
\end{equation}
By~\eqref{ellipticity_inclusion}, \eqref{nonnegative} and Korn's
inequality, the norm induced by
$\mathfrak a_{t,\xi}(u,u)+\|u\|_{\mathbf L^2(\widehat\omega)}^2$
is equivalent to the $\mathbf H^1_0(\widehat\omega)$ norm.
Let $\mathcal A_{t,\xi}$ be the associated operator in
$\mathbf L^2(\widehat\omega)$ and set
\[
 R_{t,\xi}:=J_\xi(\mathcal A_{t,\xi}+1)^{-1}J_\xi^*.
\]
For $f\in\mathcal H$, completing the square at
$u=(\mathcal A_{t,\xi}+1)^{-1}J_\xi^*f$ gives
\begin{equation}\label{eq:MeasurableR}
 (R_{t,\xi}f,f)_{\mathcal H}
 =
 \sup_{u\in\mathbf H^1_0(\widehat\omega)}
 \left\{
  2(f,J_\xi u)_{\mathcal H}
  -\mathfrak a_{t,\xi}(u,u)
  -\|u\|_{\mathbf L^2(\widehat\omega)}^2
 \right\}.
\end{equation}

We can take this supremum over a countable family. Indeed, for each
finite union $U$ of balls with rational centres and radii, choose a
countable subset of $C_c^\infty(U;\mathbb R^d)$ dense in
$\mathbf H^1_0(U)$. Let $\Phi$ be the union of these families together
with the zero function. Every compact subset of $\widehat\omega$ lies
in such a $U$ with $\overline U\subset\widehat\omega$. Hence the
members of $\Phi$ supported compactly in $\widehat\omega$ are dense
in $\mathbf H^1_0(\widehat\omega)$.

For each nonzero $\varphi\in\Phi$, the condition
$\operatorname{supp}\varphi\Subset\widehat\omega$ is measurable in
$\xi$. Indeed, it is equivalent to
\[
 \inf_{z\in\operatorname{supp}\varphi}
       \operatorname{dist}(z,\widehat\omega^c)>0,
\]
and the infimum can be taken over a fixed countable dense subset of
$\operatorname{supp}\varphi$. On this measurable set, the expression
in braces at $u=\varphi$ is measurable in $\xi$ by joint measurability
of the tensors and of the inclusion indicator. Taking the countable
supremum proves that $\xi\mapsto(R_{t,\xi}f,f)_{\mathcal H}$ is
measurable.

The forms $\mathfrak a_{t,\xi}$ increase with $t$. For
$u\in\mathbf H^1_0(\widehat\omega)$, their energies stay bounded as
$t\to\infty$ precisely when
\[
 \int_{\widehat\omega}\mathsf C_1(z,\eta)e_z(u):e_z(u)\,dz=0.
\]
By~\eqref{nonnegative}, this is equivalent to
$\mathsf C_1(\cdot,\eta)e_z(u)=0$ almost everywhere in
$\widehat\omega$, that is, to $u\in\mathbf V(\widehat\omega)$.
The limiting form is therefore $\mathfrak a_\xi$, and the
$\mathbf L^2$-closure of its domain is $\mathbf H(\widehat\omega)$
by~\eqref{eq:V-closure}. The monotone convergence theorem for
closed forms \cite[Theorems~3.1 and~4.1]{Simon1978monotone} gives
\[
 R_{m,\xi}f\longrightarrow K_\xi f
 \quad\text{in }\mathcal H,\qquad m\to\infty.
\]
Here the limiting resolvent acts as zero on
$(J_\xi\mathbf H(\widehat\omega))^\perp$, as in~\eqref{eq:AppF_Kxi}.
Passing to the limit in $(R_{m,\xi}f,f)_{\mathcal H}$ and using the polarisation identity in \eqref{eq:MeasurableR},
shows that $\xi\mapsto(K_\xi f,g)_{\mathcal H}$ is measurable for
every $f,g\in\mathcal H$. Since $\mathcal H$ is separable,
$\xi\mapsto K_\xi f$ is strongly measurable.

\smallskip
\noindent\emph{Measurability of the forms $\mathfrak a_\xi$.}
Equip $\mathbf H(\widehat\omega)$ with the
$\mathbf L^2(\widehat\omega)$ inner product and
$\mathbf V(\widehat\omega)$ with the inner product $(\cdot,\cdot)_{\mathfrak a_\xi,1}$.
Fix a dense sequence $(g_n)$ in $\mathcal H$ and set
$v_{n,\xi}:=J_\xi^*K_\xi g_n$. The resolvent equation reads
\[
 (v_{n,\xi},u)_{\mathfrak a_\xi,1}
 =(g_n,J_\xi u)_{\mathcal H},
 \qquad u\in\mathbf V(\widehat\omega).
\]
If the left-hand side vanishes for every $n$, then $J_\xi u$ is
orthogonal to a dense subset of $\mathcal H$, so $u=0$. Thus the
$v_{n,\xi}$ have dense span in $\mathbf V(\widehat\omega)$ for the
form norm. Since the form norm dominates the $\mathbf L^2$ norm,
their span is also dense in $\mathbf H(\widehat\omega)$
by~\eqref{eq:V-closure}.

For every $n,j$, the two scalar products are
\[
 \begin{aligned}
 (v_{n,\xi},v_{j,\xi})_{\mathfrak a_\xi,1}
   &=(g_n,K_\xi g_j)_{\mathcal H},\\
 (v_{n,\xi},v_{j,\xi})_{\mathbf L^2(\widehat\omega)}
   &=(K_\xi g_n,K_\xi g_j)_{\mathcal H}.
 \end{aligned}
\]
Both right-hand sides are measurable in $\xi$. Hence the sections
$v_{n,\xi}$ generate measurable fields of Hilbert spaces for both
inner products \cite[Proposition~2.4]{DelloSchiavo2023}. Moreover,
a measurable section of $\mathbf V(\widehat\omega)$ can be
approximated pointwise in the form norm by measurable linear
combinations of the $v_{n,\xi}$. The same approximations converge in
$\mathbf L^2(\widehat\omega)$, so the section is also measurable in
$\mathbf H(\widehat\omega)$. This verifies
\cite[Definition~2.11]{DelloSchiavo2023} for a measurable field of forms $\{\mathfrak a_\xi\}_{\xi \in \mathfrak{X}}$.

\smallskip
\noindent\emph{Measurability of $E_I$.}
For an open interval $I\subset\mathbb R$, set
\[
 B_I:=\{r\in(0,1]:r^{-1}-1\in I\},
 \qquad
 h_I(r):=\operatorname{dist}\bigl(r,[0,1]\setminus B_I\bigr).
\]
The continuous function $h_I$ is positive on $B_I$ and
vanishes at zero. By spectral mapping, the nonzero spectral values
of $K_\xi$ are exactly $(1+\lambda)^{-1}$ with
$\lambda\in\sigma(\mathcal A_0^{\widehat\omega})$. Consequently,
\[
 E_I
 =\{\xi:h_I(K_\xi)\ne0\}
 =\bigcup_{n\geq1}
   \{\xi:(h_I(K_\xi)g_n,g_n)_{\mathcal H}>0\}.
\]
The last equality uses positivity of $h_I(K_\xi)$ and density of
$(g_n)$ in $\mathcal H$. Each scalar function in the union is
measurable by continuous functional calculus
\cite[Lemma~2.9]{DelloSchiavo2023}. Hence $E_I$ is measurable.
\end{proof}

\subsection{Direct-integral representation and spectrum}

\begin{lemma}\label{lem:AppF_decoupling}
For $\overline{\boldsymbol u},\overline{\boldsymbol v}
\in\mathbf V(\Omega)$, with stationary extensions
$\boldsymbol u,\boldsymbol v$, it holds that
\begin{align}
 \mathbb E[
 \overline{\mathsf C}_0e_\omega(\overline{\boldsymbol u}):
 e_\omega(\overline{\boldsymbol v})]
 &=
 \mathbb E\!\left[
 \frac{\mathds1_{\mathcal O}}{|\omega^1|}
 \int_{\omega^1}
 \mathsf C_0e(\boldsymbol u):e(\boldsymbol v)\,dx
 \right],
 \label{eq:decoupling}\\
 \mathbb E[
 \overline{\boldsymbol u}\cdot\overline{\boldsymbol v}]
 &=
 \mathbb E\!\left[
 \frac{\mathds1_{\mathcal O}}{|\omega^1|}
 \int_{\omega^1}\boldsymbol u\cdot\boldsymbol v\,dx
 \right].
 \label{eq:decoupling_L2}
\end{align}
\end{lemma}

\begin{proof}
Apply~\eqref{eq:AppF_scalar_average} to the two integrands,
using the correspondence between stochastic derivatives and
derivatives of stationary extensions.
\end{proof}

By \eqref{eq:AppF_translation_coordinates}, and
~\eqref{eq:AppF_disintegration}, the map
\begin{equation}\label{eq:AppF_unitary}
 (U\overline{\boldsymbol u})_\xi(z)
 :=
 \overline{\boldsymbol u}(T_z\eta)
\end{equation}
is unitary from $\mathbf L^2_0(\Omega)$, see \eqref{L^2_0}, onto
$\int_{\mathfrak X}^{\oplus}\mathbf L^2(\widehat\omega)\,d\nu(\xi)$, while its inverse is
\begin{equation}\label{eq:AppF_reconstruction}
 (U^{-1}f)(\omega)
 =
 \begin{cases}
 f_{\pi(\omega)}(-a(\omega)),&\omega\in\mathcal O,\\
 0,&\omega\notin\mathcal O.
 \end{cases}
\end{equation}

\begin{proposition}[Direct-integral representation]
\label{prop:AppF_direct_integral}
The restriction of $U$ is unitary from $\mathbf H(\Omega)$ onto
\[
 \mathcal H_\oplus
 :=
 \int_{\mathfrak X}^{\oplus}
 \mathbf H(\widehat\omega)\,d\nu(\xi),
\]
and
\begin{equation}\label{eq:AppF_direct_integral}
 U\mathcal A_0U^{-1}
 =
 \int_{\mathfrak X}^{\oplus}
 \mathcal A_0^{\widehat\omega}\,d\nu(\xi).
\end{equation}
\end{proposition}

\begin{proof}
We show that $U$ maps $\mathbf V(\Omega)$ onto the domain of the
integrated form and preserves the energy.

Let $\overline{\boldsymbol u}\in\mathbf V(\Omega)$ and write
$u_\xi=(U\overline{\boldsymbol u})_\xi$. For $\omega\in\mathcal O$
and $\xi=\pi(\omega)=(\eta,\widehat\omega)$, the definitions of
$\pi$ and $U$ give
\[
 \widehat\omega=\omega^1(\omega)-a(\omega),
 \qquad
 u_\xi(z)=\boldsymbol u(z+a(\omega),\omega)
 \quad\text{for a.e. }z\in\widehat\omega.
\]
By Remark~\ref{rem:component-dirichlet},
$\boldsymbol u|_{\omega^1(\omega)}\in\mathbf H^1_0(\omega^1(\omega))$
for $P$-almost every $\omega\in\mathcal O$. Translating this restriction
and applying Proposition~\ref{markedstochasticderivativeprop} gives,
for $\nu$-almost every $\xi$ by~\eqref{eq:AppF_nu},
\[
 u_\xi\in\mathbf H^1_0(\widehat\omega),
 \qquad
 e_z(u_\xi)(z)=e_\omega(\overline{\boldsymbol u})(T_z\eta)
 \quad\text{for a.e. }z\in\widehat\omega.
\]
Since $\overline{\mathsf C}_1e_\omega(\overline{\boldsymbol u})=0$
by~\eqref{vspace}, equation~\eqref{eq:AppF_disintegration} gives
$\mathsf C_1(\cdot,\eta)e_z(u_\xi)=0$ almost everywhere in
$\widehat\omega$. Thus $u_\xi\in\mathbf V(\widehat\omega)$
by~\eqref{eq:V}.

For $\overline{\boldsymbol v}\in\mathbf V(\Omega)$, write
$v_\xi=(U\overline{\boldsymbol v})_\xi$. Applying
\eqref{eq:AppF_disintegration} to the energy and using
\eqref{C0_vanishing}, we obtain
\[
 \int_{\mathfrak X}\mathfrak a_\xi(u_\xi,v_\xi)\,d\nu(\xi)
 =
 \mathbb E\!\left[
 \overline{\mathsf C}_0 e_\omega(\overline{\boldsymbol u})
 :e_\omega(\overline{\boldsymbol v})\right].
\]

Conversely, let $f=(f_\xi)$ belong to the domain of the integrated
form, so that $f_\xi\in\mathbf V(\widehat\omega)$ for
$\nu$-almost every $\xi$ and
$\int_{\mathfrak X}\mathfrak a_\xi(f_\xi,f_\xi)\,d\nu(\xi)<\infty$.
By~\eqref{eq:uniformEllipticity},
\[
 \int_{\mathfrak X}\|\nabla_z f_\xi\|_{L^2(\widehat\omega)}^2\,d\nu(\xi)
 \leq \beta_\ast^{-1}
 \int_{\mathfrak X}\mathfrak a_\xi(f_\xi,f_\xi)\,d\nu(\xi).
\]
The gradients are measurable, as can be seen by taking difference
quotients of the zero extensions of $f_\xi$. We may therefore set
$\overline{\boldsymbol u}=U^{-1}f$ and
$\overline G=U^{-1}((\nabla_z f_\xi)_\xi)$, with $U^{-1}$ acting
entrywise.

Fix $j$ and let $\overline{\boldsymbol\varphi}\in D(\partial_j^\omega)\subset L^2(\Omega)$, domain of the stochastic differential operator.
Writing $\boldsymbol\varphi_\xi(z)=\overline{\boldsymbol\varphi}(T_z\eta)$,
we obtain from~\eqref{eq:AppF_disintegration} and
Proposition~\ref{markedstochasticderivativeprop} that
\[
 \begin{aligned}
 \mathbb E[\overline{\boldsymbol u}\cdot
            \partial_j^\omega\overline{\boldsymbol\varphi}]
 &=\int_{\mathfrak X}\int_{\widehat\omega}
       f_\xi\cdot\partial_{z_j}\boldsymbol\varphi_\xi\,dz\,d\nu(\xi)\\
 &=-\int_{\mathfrak X}\int_{\widehat\omega}
       \partial_{z_j}f_\xi\cdot\boldsymbol\varphi_\xi\,dz\,d\nu(\xi)
  =-\mathbb E[\overline G_{\cdot j}\cdot
               \overline{\boldsymbol\varphi}].
 \end{aligned}
\]
The integration by parts uses $f_\xi\in\mathbf H^1_0(\widehat\omega)$.
Since $\partial_j^\omega$ is skew-adjoint, this proves
$\nabla_\omega\overline{\boldsymbol u}=\overline G$.
Formula~\eqref{eq:AppF_reconstruction} gives
$\overline{\boldsymbol u}=0$ on $\mathcal O^c$, and
\[
 \overline{\mathsf C}_1 e_\omega(\overline{\boldsymbol u})
 =U^{-1}\!\left(
   \bigl(\mathsf C_1(\cdot,\eta)e_z(f_\xi)\bigr)_\xi
   \right)=0.
\]
Hence $\overline{\boldsymbol u}\in\mathbf V(\Omega)$.

Thus $U$ identifies the two form domains and preserves their forms.
By Lemma~\ref{lem:AppF_measurable_family} and
\cite[Proposition~2.13(i)]{DelloSchiavo2023}, the integrated form is
closed and densely defined in $\mathcal H_\oplus$. Taking
$\mathbf L^2$ closures in~\eqref{eq:V-closure} therefore gives
$U\mathbf H(\Omega)=\mathcal H_\oplus$. Finally,
\cite[Proposition~2.16]{DelloSchiavo2023} identifies the operator
associated with the integrated form and yields~\eqref{eq:AppF_direct_integral}.
\end{proof}

\begin{proof}[Proof of Theorem~\ref{theorem4.7}]
Given Equation \eqref{eq:AppF_direct_integral}, we apply the direct-integral spectral formula
\cite[Theorem~XIII.85(d)]{reed1978analysis}, obtaining
\begin{equation}\label{eq:AppF_essential_spectrum}
 \lambda\in\sigma(\mathcal A_0)
 \quad\Longleftrightarrow\quad
 \nu(E_{(\lambda-\delta,\lambda+\delta)})>0
 \quad\text{for every }\delta>0,
 \qquad \lambda\ge0.
\end{equation}

Fix an interval $I$ with rational endpoints.
If $\nu(E_I)=0$, then~\eqref{eq:AppF_nu} gives probability zero
that the origin lies in an inclusion whose spectrum meets $I$.
Stationarity and a countable union over rational spatial points
show that almost surely no inclusion has this property.
If $\nu(E_I)>0$, the event that such an inclusion exists has
positive probability; it is translation invariant, so ergodicity
gives probability one. Taking the intersection of these full-measure events over all open
intervals with rational endpoints and using
\eqref{eq:AppF_essential_spectrum}, we obtain
\[
 \sigma(\mathcal A_0)
 =
 \overline{\bigcup_{k\ge1}\sigma(\mathcal A_0^{\omega^k})}
 \qquad\text{for }P\text{-almost every }\omega.
\]
\end{proof}

\subsection{Two-scale convergence and resolvent properties on inclusions}

Here $\mathbf V(\mathcal I^\varepsilon(\omega))$ uses the
rescaled tensor in~\eqref{eq:V-scaled}.

\begin{proposition}\label{prop:softtwoscaleresolvent}
Let $\lambda\in\mathbb R$ and let
$\boldsymbol f^\varepsilon\in
\mathbf L^2(\mathcal I^\varepsilon(\omega))$
be uniformly bounded after extension by zero, with
$\boldsymbol f^\varepsilon\xrightharpoonup{2}
\overline{\boldsymbol f}$ in $\mathbf L^2(S\times\Omega)$.
Suppose that
$\boldsymbol z^\varepsilon\in
\mathbf V(\mathcal I^\varepsilon(\omega))$ satisfies
\begin{equation}\label{eq:zeps-abstract}
 \varepsilon^2\int_{\mathcal I^\varepsilon(\omega)}
 \mathsf C_0^\varepsilon\nabla\boldsymbol z^\varepsilon:
 \nabla\boldsymbol v
 -\lambda\int_{\mathcal I^\varepsilon(\omega)}
 \boldsymbol z^\varepsilon\cdot\boldsymbol v
 =
 \int_{\mathcal I^\varepsilon(\omega)}
 \boldsymbol f^\varepsilon\cdot\boldsymbol v
\end{equation}
for every $\boldsymbol v\in
\mathbf V(\mathcal I^\varepsilon(\omega))$, and
\[
 \varepsilon\|\nabla\boldsymbol z^\varepsilon\|_{[\mathbf L^2]^d}
 +\|\boldsymbol z^\varepsilon\|_{\mathbf L^2}\le C.
\]
Every two-scale limit
$\overline{\boldsymbol z}$ belongs to
$L^2(S;\mathbf V(\Omega))$ and satisfies, for almost every $x\in S$,
\begin{equation}\label{eq:zlimit-abstract}
 \mathbb E[
 \overline{\mathsf C}_0\nabla_\omega
 \overline{\boldsymbol z}(x,\cdot):
 \nabla_\omega\overline{\boldsymbol v}]
 -\lambda\mathbb E[
 \overline{\boldsymbol z}(x,\cdot)\cdot
 \overline{\boldsymbol v}]
 =
 \mathbb E[
 \overline{\boldsymbol f}(x,\cdot)\cdot
 \overline{\boldsymbol v}]
\end{equation}
for every $\overline{\boldsymbol v}\in\mathbf V(\Omega)$.
\end{proposition}

\begin{proof}
Proposition~\ref{propertiestwoscaleconvergence}(a),(d) gives
compactness and identifies the limit of
$\varepsilon\nabla\boldsymbol z^\varepsilon$.
The support and constraint imply
$\overline{\boldsymbol z}\in L^2(S;\mathbf V(\Omega))$,
as in~\eqref{eq:z-limit}.
Testing~\eqref{eq:zeps-abstract} with the fields
$\widetilde{\boldsymbol\Psi}^\varepsilon$
from~\eqref{eq:modulatedtest} gives
\eqref{eq:zlimit-abstract} for the dense family
$\mathcal D_{\mathbf V}$ of Lemma~\ref{lem:admissible}.
Continuity extends the identity to $\mathbf V(\Omega)$.
\end{proof}

Let $\mathcal T^\varepsilon$ be the self-adjoint operator in
$\mathbf H(\mathcal I^\varepsilon(\omega))$ generated by
$\varepsilon^2\int_{\mathcal I^\varepsilon(\omega)}
\mathsf C_0^\varepsilon\nabla u:\nabla v$
on $\mathbf V(\mathcal I^\varepsilon(\omega))$.

\begin{lemma}\label{rem:softresolventbound}
For $P$-almost every $\omega$ and every $\varepsilon>0$,
\begin{equation}\label{eq:Tespec}
 \sigma(\mathcal T^\varepsilon)
 =
 \bigcup_{k\in K^\varepsilon_\omega}
 \sigma(\mathcal A_0^{\omega^k})
 \subseteq\sigma(\mathcal A_0).
\end{equation}
If $d_\lambda:=
\operatorname{dist}(\lambda,\sigma(\mathcal T^\varepsilon))>0$,
the solution of~\eqref{eq:zeps-abstract} satisfies
\begin{equation}\label{eq:resolventbound}
 \varepsilon\|\nabla\boldsymbol z^\varepsilon\|_{[\mathbf L^2]^d}
 +\|\boldsymbol z^\varepsilon\|_{\mathbf L^2}
 \le
 C\left(1+\frac{1+\sqrt{|\lambda|}}{d_\lambda}\right)
 \|P_{\mathbf H(\mathcal I^\varepsilon(\omega))}
 \boldsymbol f^\varepsilon\|_{\mathbf L^2},
\end{equation}
where $C$ depends only on the constant in
Corollary~\ref{lem:uniformKornEllipticity}.
If $\mathbf H(\mathcal I^\varepsilon(\omega))=\{0\}$,
the solution is zero and
$\operatorname{dist}(\lambda,\varnothing)=+\infty$.
\end{lemma}

\begin{proof}
Separation and boundedness of $S$ give a finite orthogonal direct
sum of rescaled inclusion operators. Spatial rescaling identifies
their spectra with those of $\mathcal A_0^{\omega^k}$, proving
\eqref{eq:Tespec} by Theorem~\ref{theorem4.7}.
The spectral theorem gives
\[
 \|\boldsymbol z^\varepsilon\|_{\mathbf L^2}
 \le d_\lambda^{-1}
 \|P_{\mathbf H(\mathcal I^\varepsilon(\omega))}
 \boldsymbol f^\varepsilon\|_{\mathbf L^2}.
\]
Testing~\eqref{eq:zeps-abstract} with
$\boldsymbol z^\varepsilon$ and using
\eqref{eq:uniformEllipticity} yields
\[
 \beta_\ast\varepsilon^2
 \|\nabla\boldsymbol z^\varepsilon\|_{[\mathbf L^2]^d}^2
 \le
 (|\lambda|+\tfrac12)\|\boldsymbol z^\varepsilon\|_{\mathbf L^2}^2
 +\tfrac12
 \|P_{\mathbf H(\mathcal I^\varepsilon(\omega))}
 \boldsymbol f^\varepsilon\|_{\mathbf L^2}^2.
\]
Combining these estimates proves~\eqref{eq:resolventbound}.
\end{proof}

\printbibliography

\end{document}